\documentclass[11pt,a4paper]{amsart}
\usepackage[margin=26mm]{geometry}

\usepackage[T1]{fontenc}
\usepackage{lmodern}
\usepackage{microtype}
\usepackage{placeins}

\usepackage{amssymb,mathtools,mathrsfs}
\usepackage{enumitem}
\usepackage{aliascnt}
\usepackage{tikz}
\usetikzlibrary{arrows.meta,calc,positioning,decorations.pathreplacing,fit,backgrounds}
\usepackage{pgfplots}
\pgfplotsset{compat=1.17}

\usepackage[colorlinks=true,allcolors=black]{hyperref}
\hypersetup{pdftitle={Higher regularity and analyticity of C\string^(1,alpha) singular strata},
  pdfauthor={Aria Halavati and Luca Spolaor},
  bookmarksnumbered=true,bookmarksdepth=2}
\usepackage[capitalize,nameinlink]{cleveref}

\usepackage{etoolbox}
\definecolor{LeanInk}{HTML}{315E76}
\makeatletter
\newcommand{\leanrevision}{91ec21a6a68b7de28fb7e4c6a856e50d612f6f18}
\let\lean@target\@empty
\newcommand{\leanproof}[2]{\gdef\lean@target{#1.lean\#L#2}}
\newcommand{\lean@mark}{%
  \ifx\lean@target\@empty\else
    \llap{\smash{\hbox{\normalfont\sffamily\fontsize{7}{8}\selectfont
      \href{https://github.com/ariahala/analytic-cylinderical-singular-set/blob/\leanrevision/Schauder/\lean@target}%
        {\color{LeanInk}\rule[-3pt]{0pt}{11pt}Lean\kern.10em$\nearrow$}}}\kern7pt}%
    \global\let\lean@target\@empty
  \fi}
\patchcmd{\@begintheorem}{\thm@indent}{\thm@indent\lean@mark}{}%
  {\PackageError{leanlinks}{Cannot attach the Lean link to the AMS heading}{}}
\makeatother

\allowdisplaybreaks[1]
\makeatletter
\renewcommand{\l@subsection}{\@tocline{2}{0pt}{2.6pc}{5pc}{}}
\patchcmd{\@tocline}{\hfil\hbox to\@pnumwidth}%
  {\kern.35em{\normalfont\color{black!65}\leaders\hbox to .52em{%
     \hss\footnotesize.\hss}\hfill}\hbox to\@pnumwidth}{}%
  {\PackageError{articlecontents}{Cannot add dotted leaders to the AMS contents}{}}
\makeatother
\numberwithin{equation}{section}
\numberwithin{figure}{section}

\newtheorem{introtheorem}{Theorem}

\crefname{introtheorem}{Theorem}{Theorems}
\Crefname{introtheorem}{Theorem}{Theorems}
\newtheorem{generaltheorem}{Theorem}

\crefname{generaltheorem}{Theorem}{Theorems}
\Crefname{generaltheorem}{Theorem}{Theorems}
\newaliascnt{proposition}{theorem}
\newtheorem{proposition}[proposition]{Proposition}
\aliascntresetthe{proposition}
\newaliascnt{lemma}{theorem}
\newtheorem{lemma}[lemma]{Lemma}
\aliascntresetthe{lemma}
\newaliascnt{corollary}{theorem}
\newtheorem{corollary}[corollary]{Corollary}
\aliascntresetthe{corollary}
\theoremstyle{definition}
\newaliascnt{definition}{theorem}
\newtheorem{definition}[definition]{Definition}
\aliascntresetthe{definition}
\newaliascnt{hypothesis}{theorem}
\newtheorem{hypothesis}[hypothesis]{Hypothesis}
\aliascntresetthe{hypothesis}
\crefname{hypothesis}{Hypothesis}{Hypotheses}
\Crefname{hypothesis}{Hypothesis}{Hypotheses}
\theoremstyle{remark}
\newaliascnt{remark}{theorem}
\newtheorem{remark}[remark]{Remark}
\aliascntresetthe{remark}

\newcommand{\R}{\mathbb R}
\newcommand{\N}{\mathbb N}
\newcommand{\C}{\mathcal C}
\newcommand{\K}{\mathcal K}
\newcommand{\G}{\Gamma}
\newcommand{\Sg}{\mathscr S}
\newcommand{\HH}{\mathcal H}
\newcommand{\E}{\mathbf E}
\newcommand{\X}{\mathbb X}
\newcommand{\Y}{\mathbb Y}
\newcommand{\dist}{\operatorname{dist}}
\newcommand{\sing}{\operatorname{sing}}
\newcommand{\reg}{\operatorname{reg}}
\newcommand{\spt}{\operatorname{spt}}
\newcommand{\Tan}{\operatorname{Tan}}
\newcommand{\Id}{\operatorname{Id}}
\newcommand{\diver}{\operatorname{div}}
\newcommand{\Ar}{\operatorname{Ar}}
\newcommand{\Nbundle}{\mathcal N}
\newcommand{\Aop}{\mathcal A}
\newcommand{\Dq}[2]{\mathsf D^{#1}_{#2}}

\begin{document}

\title[Analyticity of cylindrical singular strata]
  {Higher regularity and analyticity\\ of $C^{1,\alpha}$ singular strata}
\author[A. Halavati]{Aria Halavati}
\address{Department of Decision Sciences and BIDSA, Bocconi University, Milano, Italy}
\email{aria.halavati@unibocconi.it}

\author[L. Spolaor]{Luca Spolaor}
\address{Department of Mathematics, UC San Diego, AP\&M, La Jolla, California, USA}
\email{lspolaor@ucsd.edu}


\begin{abstract}
In this article we build on Simon's theory of cylindrical tangent
cones and prove higher regularity estimates.  More precisely, we show
that for minimal submanifolds of arbitrary codimension, near a
multiplicity-one cylindrical tangent cone, the $C^{1,\alpha}$
regularity of the singular set given by cylindrical excess decay can
be upgraded to real analyticity.  We also prove the analogous result
for harmonic maps into analytic targets near cylindrical tangent maps.
In particular, for energy-minimizing maps from a $d$-dimensional
domain into the round two-sphere, assuming the cylindrical excess
decay underlying Simon's announced regularity theorem, the singular
set is a union of real-analytic $(d-3)$-dimensional submanifolds away
from a relatively closed exceptional set of Hausdorff dimension at
most $d-4$ (empty when $d=3$).  The main ingredient is a family of
weighted Schauder estimates of edge type in iterated product norms.
For minimal submanifolds, we have formalized the proof in Lean~4
starting from the geometric conclusions of Simon's cylindrical theorem.
\end{abstract}

\maketitle
\tableofcontents

\section{Introduction}
\label{sec:introduction}

The study of minimal surfaces is one of the classical subjects of the
calculus of variations. A smooth $k$-dimensional submanifold of a
Riemannian manifold is minimal if it is a critical point of the
$k$-dimensional area functional. The existence theory for the Plateau
problem led to the weak formulations of geometric measure theory,
including the integral currents of Federer and Fleming
\cite{FedererFleming60} and the varifolds introduced by Almgren
\cite{Almgren64}. Stationary varifolds provide a weak formulation of
the minimal surface equation, with Allard's theorem
\cite{Allard72} supplying the basic regularity result near a
multiplicity-one plane. Singularities nevertheless occur even for
area-minimizing hypersurfaces: the Simons cone
\cite{Simons68}, the cone over
$\mathbb S^3(1/\sqrt2)\times\mathbb S^3(1/\sqrt2)\subset\mathbb S^7$,
was proved to be area minimizing by Bombieri, De Giorgi, and Giusti
\cite{BombieriDeGiorgiGiusti69}. Its products with $\R^n$ give
examples with higher-dimensional cylindrical singular sets.

The size and structure of singular sets have been studied extensively.
For a $d$-dimensional area-minimizing hypersurface with $d\geq7$, Federer's
dimension-reduction theorem gives the bound $d-7$ on the Hausdorff
dimension of the singular set \cite{Federer70}. Simon
\cite{Simon95Surveys} established its countable
$(d-7)$-rectifiability, and Naber and Valtorta
\cite{NaberValtorta20} proved local finiteness and quantitative bounds
for its $(d-7)$-dimensional measure, as well as rectifiability of the
symmetry strata of stationary integral varifolds. In arbitrary
codimension, the work of De Lellis and Skorobogatova and of De Lellis,
Minter, and Skorobogatova establishes $(d-2)$-rectifiability of the
singular set of a $d$-dimensional area-minimizing integral current and
uniqueness of tangent cones at $\HH^{d-2}$-almost every singular point
\cite{DeLellisSkorobogatova26,DeLellisMinterSkorobogatova23}.
These structural conclusions leave open the higher regularity of
individual singular strata.

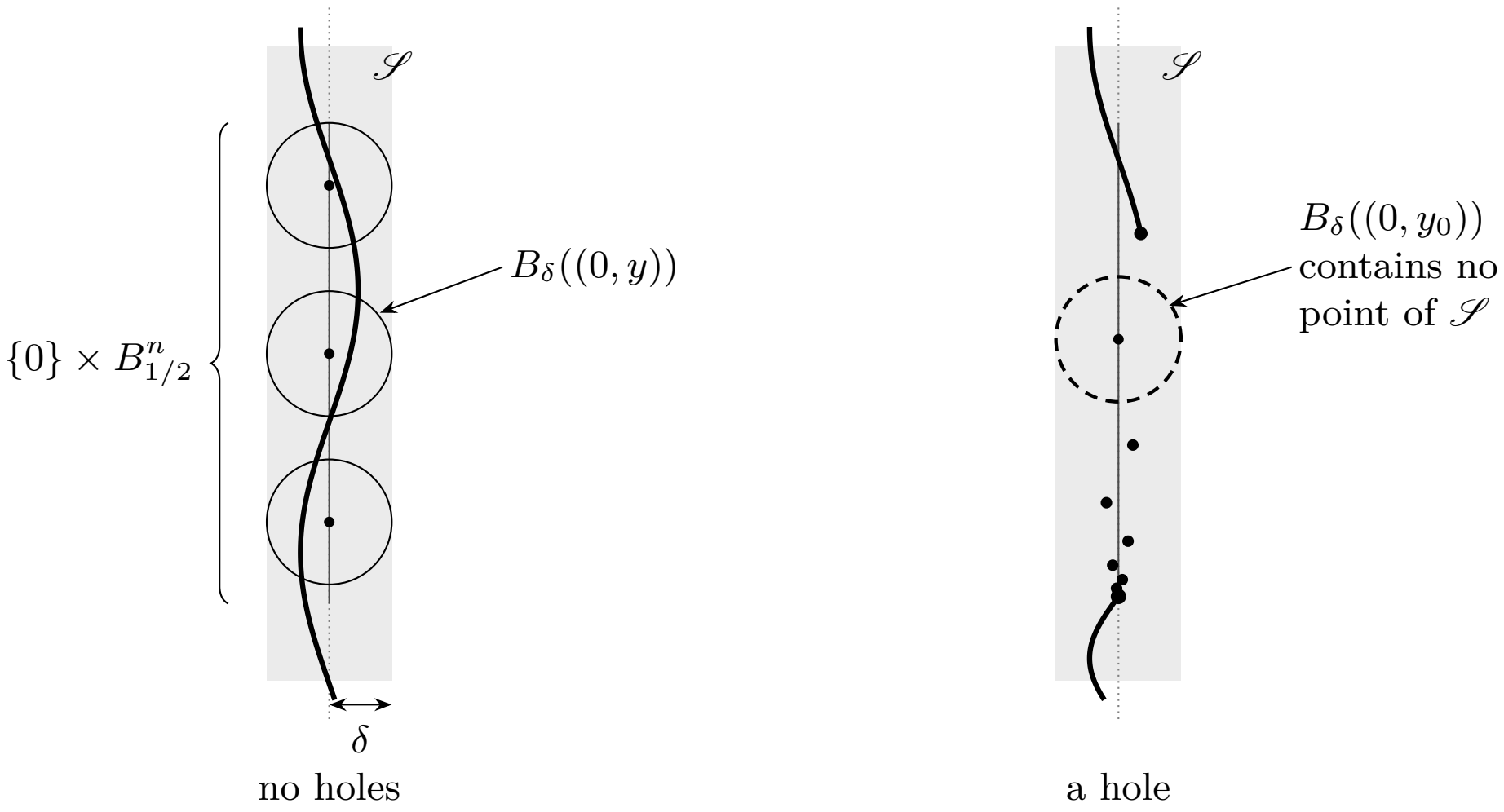
\begin{figure}[tbp]
\centering
\begin{tikzpicture}[font=\footnotesize, >={Stealth[length=4pt]},
  brace/.style={decorate, decoration={brace, amplitude=4pt}}]
\begin{scope}[scale=3.9]
 \def\d{0.13}
 \fill[black!8] (-\d,-0.66) rectangle (\d,0.66);
 \draw[black!50, densely dotted] (0,-0.74) -- (0,0.74);
 \draw[black!70] (0,-0.5) -- (0,0.5);
 \draw[very thick] plot[domain=-0.7:0.7, samples=90, smooth]
   ({0.06*sin(330*\x+40)},\x);
 \foreach \yc in {0.37,0.02,-0.33}{
   \draw (0,\yc) circle (\d);
   \fill (0,\yc) circle (0.011);
 }
 \draw[brace] (-0.21,-0.5) -- node[left=4pt] {$\{0\}\times B^n_{1/2}$}
   (-0.21,0.5);
 \draw[<-] (0.105,0.105) -- (0.36,0.2)
   node[right, inner sep=1.5pt] {$B_{\delta}((0,y))$};
 \node[anchor=west, inner sep=2pt] at (0.07,0.62) {$\Sg$};
 \draw[<->] (0,-0.71) -- node[below=1pt] {$\delta$} (\d,-0.71);
 \node at (0,-0.88) {no holes};
\end{scope}
\begin{scope}[shift={(6.4,0)}, scale=3.9]
 \def\d{0.13}
 \fill[black!8] (-\d,-0.66) rectangle (\d,0.66);
 \draw[black!50, densely dotted] (0,-0.74) -- (0,0.74);
 \draw[black!70] (0,-0.5) -- (0,0.5);
 \draw[very thick] plot[domain=0.27:0.7, samples=40, smooth]
   ({0.06*sin(330*\x+40)},\x);
 \fill ({0.06*sin(330*0.27+40)},0.27) circle (0.014);
 \foreach \yc/\xc in {-0.17/0.03, -0.29/-0.025, -0.37/0.02, -0.42/-0.012,
   -0.45/0.008, -0.468/-0.004}{
   \fill (\xc,\yc) circle (0.012);
 }
 \fill (0,-0.485) circle (0.016);
 \draw[very thick] plot[domain=-0.7:-0.485, samples=30, smooth]
   ({0.06*sin(700*(\x+0.485))},\x);
 \draw[densely dashed, thick] (0,0.05) circle (\d);
 \fill (0,0.05) circle (0.011);
 \draw[<-] (0.105,0.12) -- (0.36,0.2)
   node[right, inner sep=1.5pt, align=left]
   {$B_{\delta}((0,y_0))$\\ contains no\\ point of $\Sg$};
 \node[anchor=west, inner sep=2pt] at (0.07,0.62) {$\Sg$};
 \node at (0,-0.88) {a hole};
\end{scope}
\end{tikzpicture}
\caption{Simon's alternative at one scale.
The vertical line is the spine of the comparison cylindrical cone, the thick
set is the density stratum $\Sg$ of $M$, defined in
\cref{subsec:introduction-minimal} below, and $\delta$ is a fixed small
radius.  Left: there are no holes, i.e.\ every ball of radius $\delta$
centered at a point of $\{0\}\times B^n_{1/2}$ contains a point of
$\Sg$; in this case the excess of $M$ improves at a smaller scale, with
respect to a nearby cylindrical cone.  Right: a hole, i.e.\ a ball of radius
$\delta$ centered at a point of the spine which contains no point of
$\Sg$.  \Cref{hyp:no-hole} requires the picture on the left at every
scale and around every point of $\Sg$.}
\label{fig:dichotomy}
\end{figure}

Near a multiplicity-one tangent cone with an isolated singularity,
the asymptotic theory of Allard and Almgren \cite{AllardAlmgren81}
and Simon \cite{Simon83} gives uniqueness and a graphical
description over the cone; see also Adams and Simon
\cite{AdamsSimon88} for convergence rates and
Engelstein, Spolaor, and Velichkov
\cite{EngelsteinSpolaorVelichkov19} for almost area-minimizing
currents. For minimizing quadratic cones, Edelen and Spolaor
\cite{EdelenSpolaor23} obtain a finer description of nearby stationary
varifolds in terms of the cone and the leaves of its associated
foliation. Cylindrical tangent cones present an additional difficulty,
since convergence away from the spine does not determine the surface
near the spine. In \cite{Simon93}, Simon proved an excess-decay
dichotomy near a multiplicity-one cylindrical cone whose
isolated-singularity cross-section is integrable:
either there is a \emph{hole} in the relevant density stratum, i.e.\ a
ball of a fixed small radius, centered at a point of the spine, which
contains no point whose density is at least that of the cylindrical cone, or,
on a smaller scale, the surface is closer to another nearby cylindrical cone;
see \cref{fig:dichotomy}.
Under the hypotheses of that theory, a no-holes condition at every
scale yields a $C^{1,\alpha}$ singular stratum. The related
uniqueness problem was studied in \cite{Simon94}; subsequent work
of Sz\'ekelyhidi \cite{SzekelyhidiUniqueness26} and Firester, Tsiamis,
and Wang \cite{FiresterTsiamisWang26} treats the remaining quadratic
cylindrical cones with one-dimensional spine for area-minimizing
hypersurfaces.

The no-holes condition is of fundamental importance. Sz\'ekelyhidi
\cite{Szekelyhidi26} constructed Euclidean minimal hypersurfaces
with an isolated singularity and a cylindrical tangent cone,
including area-minimizing examples. For suitable smooth ambient
metrics close to the Euclidean metric, Simon \cite{Simon23}
constructed strictly stable minimal hypersurfaces whose singular set
is an arbitrary prescribed closed subset of the spine. In
\cite{HalavatiSpolaor26}, we constructed a minimal hypersurface in
a smooth conformally Euclidean metric with isolated conical
singularities accumulating at a cylindrical singularity, so that the
no-holes condition fails at the accumulation points.  Complementary
existence results were recently obtained in breakthrough result by Mazzeo
and Parker \cite{MazzeoParker26}, who construct nonproduct minimal
submanifolds with smooth cylindrical singular curves under a
spectral rigidity hypothesis.

Another perspective comes from free boundary problems: the singular
stratum plays the role of an unknown boundary of higher codimension.
For classical elliptic free boundary problems, including
Bernoulli-type problems, Kinderlehrer and Nirenberg \cite{KN77} and
Kinderlehrer, Nirenberg, and Spruck \cite{KNS78} developed hodograph
methods that proved analyticity using classical estimates of Morrey
\cite{Morrey}.  Related ideas yield analyticity of the regular
free boundary in the elliptic Signorini problem
\cite{KochPetrosyanShi15}. For minimal hypersurfaces, analyticity
of triple junctions, which are singular sets of codimension one, was
proved in \cite[Theorem~5.1]{KNS78}.
Krummel extended this result to stationary unions of three or more
$C^{1,\alpha}$ hypersurfaces meeting along a common boundary
\cite[Theorem~1]{Krummel14}, and subsequently to submanifolds of
arbitrary ambient codimension \cite[Theorem~A]{Krummel19}, provided
the tangent planes of the sheets do not all coincide.

A natural question is whether one can also upgrade the
$C^{1,\alpha}$ structure of singular strata of higher codimension
within the minimal submanifold to analyticity.  In this article we
answer this question in the affirmative.  We establish a general local
analyticity theorem for singular strata modeled on multiplicity-one
cylindrical tangent cones whose transverse factor is a nonflat minimal
cone with an isolated singularity: under the quantitative cylindrical
decay hypotheses stated below, \emph{we upgrade the $C^{1,\alpha}$ structure
of these strata to real analyticity}.  We develop the argument for
minimal submanifolds and adapt it to harmonic maps into real-analytic
targets under the corresponding decay assumptions.  We expect that the
method and its blueprint will also be useful in other geometric
variational problems.

The main ingredients are weighted norms in product spaces and
Schauder estimates adapted to those norms.  The method of Cauchy
majorants \cite{MorreyNirenberg57,Morrey} then yields factorial bounds
on tangential derivatives, and hence analyticity in those variables.
We claim analyticity only in the tangential variables; in the radial
variable the solution is controlled in a weighted norm, which is what
the linearization requires.

Recently, Mazzeo and Parker
\cite{MazzeoParker26} prove analyticity of the singular curves of
their construction by carrying out a Nash--Moser
argument in tangentially analytic edge spaces and using uniqueness to
identify the resulting solutions with their smooth construction
\cite[Theorem~1.6 and Sections~10--13]{MazzeoParker26}.
Here we prove analyticity in a general local setting starting from
$C^{1,\alpha}$ data under quantitative cylindrical decay assumptions,
using weighted Schauder estimates and factorial bounds on tangential
derivatives.

\subsection{Minimal submanifolds}
\label{subsec:introduction-minimal}
In this subsection we state our main result for minimal submanifolds.  We
first describe the model cylindrical cone and the stratum of singular points
associated with it, and then the coordinates in which the result is
formulated.

Let
\[
 \C=\C^{(0)}\times\R^n\subset\R^{k+m}\times\R^n,
 \qquad
 \C^{(0)}=\{r\theta:r\geq0,\ \theta\in\G\},
\]
where $k\geq2$, $m\geq1$, $n\geq1$, and $\C^{(0)}$ is a $k$-dimensional
multiplicity-one minimal cone with an isolated singularity and smooth
compact embedded link $\G\subset\mathbb S^{k+m-1}$.  We consider a
minimal submanifold $M$ close to $\C$, through its associated
multiplicity-one stationary $(k+n)$-varifold, as in \cite{Simon93}.
Our standing assumptions are
\cref{hyp:class,hyp:no-hole,hyp:integrability}: closeness to the model
cylindrical cone, a no-holes condition at all scales, and integrability of
every degree-one normal Jacobi field of $\C^{(0)}$.  The last condition
ensures that Simon's cylindrical excess decay holds; it is not needed
in the upgrade from $C^{1,\alpha}$ regularity to analyticity, as we
show in \cref{thm:nonintegrable-minimal}.

The density stratum associated with this cylindrical cone is
\[
 \Sg=\{p\in\spt M:\Theta_M(p)\geq\Theta_\C(0)\},
\]
where $\Theta$ denotes varifold density.  The conclusions
of \cref{prop:Simon-package,lem:nonlinear-coordinates} identify
$\Sg$ locally with an $n$-dimensional $C^{1,\sigma_{\rm S}}$ graph
and show that it is the entire singular set in a sufficiently small
neighborhood of the origin.  Our main theorem establishes the real
analyticity of this graph and of its family of tangent cylindrical cones.

\leanproof{Analyticity/TheoremAProof}{14}
\begin{introtheorem}[Analytic cylindrical strata]
\label{thm:introduction-main}
Assume \cref{hyp:class,hyp:no-hole,hyp:integrability}.  After
decreasing $\varepsilon_0$, depending only on $\C$ and the class in
\cref{hyp:class}, there are $\tau>0$ and a real-analytic map
$\Phi_0:B^n_\tau\to\R^{k+m}$ such that
\begin{align}
 \Phi_0(0)&=0,
 \qquad D\Phi_0(0)=0,
 \qquad s(y):=(\Phi_0(y),y),
 \notag\\
 \sing M\cap U_{\tau/2}
 &=\Sg\cap U_{\tau/2} =\{s(y):|y|<\tau\}\cap U_{\tau/2}\,,
 \label{eq:intro-analytic-stratum}
\end{align}
where $U_\tau=B^{k+m}_\tau\times B^n_\tau$. At every $s(y)$, $|y|<\tau$, the tangent cone is unique and is the
centered minimal cylindrical cone
\begin{align}
 \K_y&=R_{D\Phi_0(y)}\bigl(\C_{b_y}^{(0)}\times\R^n\bigr),
 \notag\\
 \lambda(\K_y)&=(D\Phi_0(y),b_y),
 &b_0&=0.
 \label{eq:intro-analytic-cylinders}
\end{align}
The map $y\mapsto\lambda(\K_y)$ is real analytic.  Here
$\C_b^{(0)}$ is the analytic family of nearby minimal cones in
\eqref{eq:comparison-cylinder-coordinates}, and $R_L$ and $\lambda$
are the rotation and the coordinates of embedded cylindrical cones in
\cref{eq:spine-rotation,eq:lambda-definition}.
\end{introtheorem}

The theorem contains two statements.  The first is that, near the
origin, the singular set is an analytic $n$-dimensional graph.  The
second is that the tangent cylindrical cones vary analytically along it.  This
concerns the tilt of their spines, which is $D\Phi_0(y)$, and their
cross-sections $\C^{(0)}_{b_y}$, which are not determined by the
stratum when the family of minimal cones near $\C^{(0)}$ is nontrivial.
For comparison, Simon's theorem, in the form of
\cref{prop:Simon-package}, gives $\Phi_0\in C^{1,\sigma_{\rm S}}$ and
a H\"older continuous map $y\mapsto\lambda(\K_y)$: this is the
regularity from which we start.

\begin{remark}[Tangentially analytic conormal regularity]
\label{rem:intro-conormal}
After subtracting the terms of the tangent cylindrical cones, the slice remainder
satisfies
\[
 F\in\left(r^{1+\epsilon}
       \underline{e}^{-\sigma_rD_{\mathrm{tan}}}C_b^\infty\right)_{\mathrm{loc}},
 \qquad
 \sigma_r=\sigma(1-r/R),
\]
for some $\epsilon,\sigma,R>0$, with $\sigma$ independent of the
conormal order.  We use the local version of Mazzeo--Parker's notation
\cite[Sections~10 and~13]{MazzeoParker26} in our slice coordinates;
the definitions and proof are in \cref{sec:conormal-analyticity}.
\end{remark}

Our conclusion concerns analyticity in the tangential variables $y$
and does not assert analyticity in the radial variable $r$.
Radial asymptotics are related to the analysis of isolated
singularities in \cite{AllardAlmgren81,Simon83,AdamsSimon88} and to
the theory of elliptic edge operators \cite{Mazzeo91}.
Establishing a full radial expansion, potentially involving
noninteger powers and logarithmic terms, lies beyond the present work.

\subsection{Minimizing maps into the two-sphere}
The methods and the linear theory developed for minimal submanifolds
can be readily applied, with minor modifications, to
$\mathbb S^2$-valued harmonic maps.  Let $d\geq3$ and let
$u:\Omega\to\mathbb S^2$ be a locally
energy-minimizing map on an open set $\Omega\subset\R^d$.
The basic partial regularity theory is due to Schoen and Uhlenbeck
\cite{SU82}; see also \cite{Simon96} for the singularity theory.
The
cylindrical model is the hedgehog
\[
 u_*(x,y)=\frac{x}{|x|},
 \qquad (x,y)\in\R^3\times\R^{d-3},
\]
which is singular exactly along $\{0\}\times\R^{d-3}$; see
\cref{fig:hedgehog}.
By the classification of homogeneous minimizers in
\cite[Theorems~7.3 and~7.4]{BCL86}, the top
stratum $\Sigma_{\mathrm{top}}$ of $\sing u$ consists of the points at
which some tangent map equals $u_*$ up to orthogonal changes of the
domain and target.  Its relative openness in $\sing u$ and its local
bi-H\"older manifold structure are established in \cite{Miskiewicz19}.
Rectifiability of the singular set of energy-minimizing maps into
real-analytic targets was proved earlier by Simon \cite{Simon95}, and
rectifiability of all strata of stationary harmonic maps, in particular of
minimizing ones, by Naber and Valtorta \cite{NaberValtorta17}.

Compared with \cref{thm:introduction-main}, neither an integrability
hypothesis nor a no-holes condition is needed for this model.
The first point is integrability.
The nearby transverse minimizing tangent maps form
the rotation family described by
\cite[Theorems~7.3 and~7.4]{BCL86}. The corresponding rotational
Jacobi fields integrate through this family; the distinguished
angular modes are described in \eqref{eq:hm-distinguished-modes}.
The remaining degree-one Jacobi fields are the spine tilts, generated
by the family $u_{P,Q}$ in \eqref{eq:hm-tangent-cylinder}, and the
infinitesimal conformal boosts of $\mathbb S^2$; the latter do not come
from stationary maps, and they are excluded by the Neumann condition
\eqref{eq:hm-translation-neumann}.  Thus no integrability hypothesis is
needed.  The second point is the no-holes condition: topology makes it
automatic for
$\mathbb S^2$-valued minimizing maps, as shown in
\cref{lem:hm-no-hole}.

The cylindrical excess decay, on the other hand, is assumed.
Simon announces the harmonic-map analogues of his cylindrical results in
\cite[p.~586]{Simon93} and explicitly states the corresponding
$C^{1,\beta}$ regularity theorem in
\cite[Lecture~4, \S1, Theorem~3, p.~143]{Simon96Sendai}; see
\cref{thm:simon-announced-harmonic}.
The latter refers to his \emph{On the singularities of harmonic maps},
listed there as ``in preparation.''  We retain the quantitative
excess-decay estimate in \cref{hyp:CIP} as an explicit assumption.
Starting from the resulting $C^{1,\sigma}$ regularity, we
prove the following theorem.

\begin{introtheorem}[Analytic harmonic-map strata]
\label{thm:introduction-harmonic}
Let $d\geq3$, let $\Omega\subset\R^d$ be open, and let
$u\in W^{1,2}_{\mathrm{loc}}(\Omega;\mathbb S^2)$ be locally energy
minimizing.  Let $\Sigma_{\mathrm{top}}\subset\sing u$ consist of
the points at which some tangent map is, up to orthogonal changes
of domain and target coordinates, the hedgehog cylindrical cone
\[
 u_*(x,y)=\frac{x}{|x|},
 \qquad (x,y)\in\R^3\times\R^{d-3}.
\]
Assume the cylindrical excess-decay property in \cref{hyp:CIP}.

Then $\Sigma_{\mathrm{top}}$ is an embedded real-analytic
$(d-3)$-dimensional submanifold of $\Omega$, relatively open in
$\sing u$, and near each of its points it coincides with
$\sing u$.  Its tangent maps depend real analytically on the
base point in a local analytic choice of normal frame.
If $d\geq4$, the set $\sing u\setminus\Sigma_{\mathrm{top}}$ is
relatively closed in $\Omega$ and has Hausdorff dimension at most
$d-4$.  If $d=3$, this set is empty and $\sing u$ is locally finite.
\end{introtheorem}

As in \cref{thm:introduction-main}, the new conclusion has two parts:
the analyticity of the stratum, and that of the tangent maps along it.
The last two assertions follow from the first one and from the known
stratification and classification results, and we record them for
completeness.

\subsection{General strategy and organization}
Both proofs use three ingredients.  The first is a geometric
parametrization by a triple $U=(h,A,B)$, together with a small initial
bound in a weighted mixed norm that is tailored to the problem.  The
second is a system of three projected equations, with analytic
nonlinearities and weighted Schauder estimates for its linear part.
The third is a localized estimate on nested domains, whose constant
grows only like the inverse of the gap between their radii.  We then
use the classical technique of Cauchy majorization
\cite{MorreyNirenberg57,Morrey} to obtain factorial bounds on
tangential derivatives and conclude analyticity in those variables.

The opening sections of \cref{part:minimal,part:harmonic} state the
three ingredients and deduce \cref{thm:introduction-main,thm:introduction-harmonic},
respectively.  The remaining sections of each part prove these ingredients.

While most analytical ingredients are similar in the two parts of the paper,
there are distinct geometric constructions for minimal submanifolds versus harmonic maps.
In the minimal submanifold setting, $A$ is a translation, $B$ parametrizes nearby
minimal links, and $h$ is the remaining normal height.  The three PDEs
are estimated in four spectral blocks: translations, degree-one modes,
and the superlinear and exceptional parts of the complementary modes.
For harmonic maps, the coordinates instead combine a domain translation,
a target rotation, and a residual tangent field on $\mathbb S^2$; see
\cref{fig:hedgehog}.
The translation equation has effective radial dimension one, so its
Neumann condition at the spine is an essential additional feature.
The two settings are compared in \cref{fig:dictionary}.

\begin{figure}[htbp]
\centering
\resizebox{0.87\linewidth}{!}{%
\begin{tikzpicture}[
  font=\scriptsize,
  box/.style={draw, rounded corners=2pt, align=center, text width=3.8cm,
    inner sep=2.5pt, fill=white, minimum height=8.5mm,
    execute at begin node={\hyphenpenalty=10000}},
  blk/.style={draw, rounded corners=2pt, align=center, text width=1.7cm,
    inner sep=2pt, fill=white, minimum height=8.5mm},
  thm/.style={box, very thick, font=\scriptsize\bfseries},
  grp/.style={draw=black!55, dashed, rounded corners=4pt, inner sep=3.5pt},
  arr/.style={-{Stealth[length=4pt]}, semithick}]
\node[box] (hyp) at (0,1.35)
  {Hypotheses \ref{hyp:class}--\ref{hyp:integrability}\\
   closeness, no holes, integrability};
\node[box] (a1) at (0,0)
  {Analytic family of minimal links\\ Lem.~\ref{app:lem:analytic-link-family}};
\node[box] (a2) at (0,-1.3)
  {Simon's cylindrical theorem\\ Prop.~\ref{prop:Simon-package}};
\node[box] (a3) at (0,-2.6)
  {Nonlinear slice $U=(h,A,B)$\\ Lem.~\ref{lem:nonlinear-coordinates}};
\node[box] (a4) at (0,-3.9)
  {Initial bound $\|U\|_{\X(1)}\leq C_0\varepsilon$\\
   Cor.~\ref{cor:minimal-initial-control}};
\node (t1) at (0,-4.72) {\itshape Ingredient 1, \S\ref{sec:geometry}};
\node[box] (b1) at (4.5,0)
  {Projected system, analytic quadratic source\\
   Prop.~\ref{prop:projected-pde}};
\node[blk] (b21) at (3.52,-1.25)
  {Translations\\ Prop.~\ref{prop:schauder-zero}};
\node[blk] (b22) at (5.48,-1.25)
  {Degree one\\ Prop.~\ref{prop:schauder-one}};
\node[blk] (b23) at (3.52,-2.5)
  {Superlinear\\ Prop.~\ref{prop:schauder-superlinear}};
\node[blk] (b24) at (5.48,-2.5)
  {Exceptional\\ Prop.~\ref{prop:schauder-exceptional}};
\node[box] (b3) at (4.5,-3.9)
  {Fixed-domain estimate\\ Prop.~\ref{prop:minimal-fixed-estimate}};
\node (t2) at (4.5,-4.72) {\itshape Ingredient 2, \S\ref{sec:core-schauder}};
\node[box] (c1) at (9.0,-3.9)
  {Localized estimate,\\ one factor $(R'-R)^{-1}$\\
   Lem.~\ref{lem:analytic-one-derivative}};
\node (t3) at (9.0,-4.72)
  {\itshape Ingredient 3, \S\ref{sec:minimal-localization}};
\begin{scope}[on background layer]
\node[grp, fit=(a1)(t1)] (G1) {};
\node[grp, fit=(b1)(b21)(b24)(t2)] (G2) {};
\node[grp, fit=(c1)(t3)] (G3) {};
\node[draw=black!55, rounded corners=3pt, inner sep=2.5pt,
  fit=(b21)(b24)] (B4) {};
\end{scope}
\node[box] (d1) at (4.5,-6.05)
  {Factorial bounds by Cauchy majorization,
   \S\ref{subsec:analytic-factorial}};
\node[box] (d2) at (4.5,-7.3)
  {Analytic traces and tangent cylindrical cones,
   \S\ref{subsec:analytic-traces}};
\node[thm] (T1) at (9.0,-7.3) {Theorem~\ref{thm:introduction-main}};
\node[box] (d3) at (9.0,-6.05)
  {Conormal regularity, Rem.~\ref{rem:intro-conormal},
   \S\ref{sec:conormal-analyticity}};
\draw[arr] (hyp) -- (a1);
\draw[arr] (a1) -- (a2);
\draw[arr] (a2) -- (a3);
\draw[arr] (a3) -- (a4);
\draw[arr] (a1) -- (b1);
\draw[arr] (B4) -- (b3);
\draw[arr] (b3) -- (c1);
\draw[arr] (G1.south) -- (d1);
\draw[arr] (G2.south) -- (d1);
\draw[arr] (G3.south) -- (d1);
\draw[arr] (d1) -- (d2);
\draw[arr] (d2) -- (T1);
\draw[arr] (d1) -- (d3);
\draw[black!40] (-2.1,-8.2) -- (11.1,-8.2);
\node[box] (e1) at (0,-9.2)
  {Part~\ref{part:harmonic}, Ingredient 1, \S\ref{sec:harmonic-geometry}\\
   Lem.~\ref{lem:hm-no-hole}, \ref{lem:hm-initial-regularity},
   \ref{lem:hm-gauge}, Cor.~\ref{cor:hm-initial-control}};
\node[box] (e2) at (4.5,-9.2)
  {Part~\ref{part:harmonic}, Ingredient 2, \S\ref{sec:harmonic-pde}\\
   Prop.~\ref{prop:hm-projected-system}, \ref{prop:hm-fixed-estimate}};
\node[box] (e3) at (9.0,-9.2)
  {Part~\ref{part:harmonic}, Ingredient 3,
   \S\ref{sec:harmonic-localization}\\
   Lem.~\ref{lem:hm-one-derivative}};
\node[thm] (T2) at (4.5,-10.55)
  {Theorem~\ref{thm:introduction-harmonic},
   \S\ref{subsec:hm-analytic-upgrade}};
\draw[arr] (e1) -- (T2);
\draw[arr] (e2) -- (T2);
\draw[arr] (e3) -- (T2);
\node[box, text width=12.9cm] (P3) at (4.5,-11.75)
  {Part~\ref{part:generalizations}: the same ingredients under assumed
   cylindrical power decay give Theorem~\ref{thm:nonintegrable-minimal}
   (\S\ref{subsec:generalization-non-int-cones}) and
   Theorem~\ref{thm:general-harmonic-target}
   (\S\ref{subsec:generalization-harmonic-map}, with the computations of
   \S\ref{sec:general-target-proofs})};
\end{tikzpicture}%
}
\caption{A chart of the paper.  Arrows point from a statement to the
statements whose proofs use it.  The three ingredients of
\cref{thm:introduction-main} are proved in
\cref{sec:geometry,sec:core-schauder,sec:minimal-localization} and
are combined in the factorial bounds.  The fixed-domain estimate is
the sum of the four block estimates, one for each spectral block, and
it is the input of the localization lemma.
\Cref{thm:introduction-harmonic} has the same structure.}
\label{fig:chart}
\end{figure}
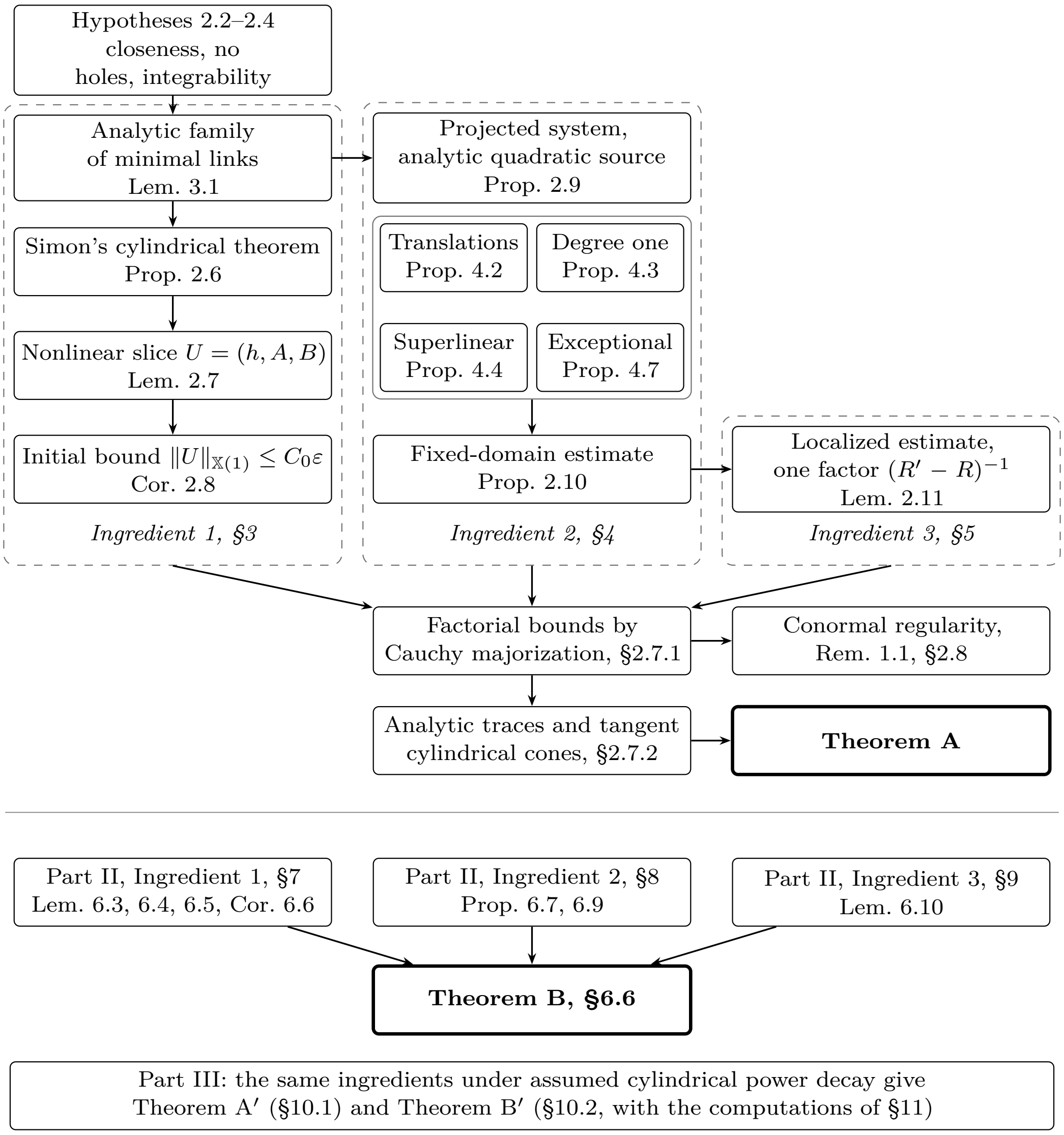

\noindent\textbf{A chart of the paper.}
\Cref{fig:chart} shows how the three ingredients combine into the
proofs of the main theorems, and where each statement is proved.
\Cref{part:minimal} proves \cref{thm:introduction-main}.
Its opening section, \cref{sec:minimal-proof}, defines the norms,
states the three ingredients, and deduces the theorem from them.
The following three sections prove the geometric ingredient
(\cref{sec:geometry}), the projected equations and their weighted
estimates (\cref{sec:core-schauder}), and the localized estimates
(\cref{sec:minimal-localization}).
\Cref{part:harmonic} follows the same order for
\cref{thm:introduction-harmonic}: the ingredients and deduction are in
\cref{sec:harmonic-maps}, followed by the distinct geometric construction
in \cref{sec:harmonic-geometry}.  The PDE and localization sections,
\cref{sec:harmonic-pde,sec:harmonic-localization}, detail the changes
from Part~\ref{part:minimal}, including the Neumann condition.
\Cref{part:generalizations} treats non-integrable minimal cones and
general analytic targets under explicit cylindrical power-decay
assumptions, and includes the geometric and variational computations
needed for those extensions.

\FloatBarrier
\subsection{Conventions}
We write $B_R^j$ for the open ball of radius $R$ centered at the origin
in $\R^j$.  In cylindrical coordinates, $r$ is the radial variable,
$\theta$ is the angular variable, and $y$ denotes the variables along
the spine.  In the weighted estimates, $D=(\partial_r,D_y)$ denotes
differentiation in the base variables; angular covariant derivatives
are written separately.  For a multiindex $\beta\in\N_0^n$, we use
$|\beta|=\beta_1+\cdots+\beta_n$,
$\beta!=\beta_1!\cdots\beta_n!$, and
$D_y^\beta=\partial_{y_1}^{\beta_1}\cdots\partial_{y_n}^{\beta_n}$.
Thus $|\beta|!$ denotes the factorial of the total order.
Laplacians have the sign convention $\Delta=\sum_i\partial_{ii}$,
with the corresponding nonpositive sign for connection Laplacians.

The mixed norms combine angular Sobolev regularity with joint
H\"older regularity in $(r,y)$, as defined in
\cref{subsec:function-spaces}; bundle notation is suppressed when the
bundle is clear from the context.  The letter $C$ denotes a positive
constant whose value may change from line to line, and $\approx$ denotes
two-sided bounds by positive constants.  The permitted dependence of
these constants is specified in the relevant statement or proof.

\subsection{Formalization in Lean}
\label{subsec:lean-formalization}
We formalized the proof of \cref{thm:introduction-main} in Lean~4~\cite{Lean4} using
\texttt{Mathlib}~\cite{Mathlib} and Tau Ceti~\cite{TauCeti}.
We assume the geometric conclusions of Simon's cylindrical theorem
(\cref{prop:Simon-package}).  From the $C^{1,\sigma_{\rm S}}$ regularity
of the singular stratum, the H\"older continuity of the tangent cylinder
parameters and Simon's quantitative estimates, we prove that the graphing
function $\Phi_0$ and the parameter map
\[ y\longmapsto\lambda(\K_y)=(D\Phi_0(y),b_y) \]
are both real analytic on a smaller ball.

The formalization covers all three ingredients in \cref{fig:chart}.
We construct the analytic family of nearby minimal links and the nonlinear
coordinates, derive the projected equations and analytic bounds on their
nonlinearities, and prove the weighted Schauder estimates for all four spectral blocks.
Localization along the spine and Cauchy majorization give factorial bounds for tangential
derivatives.  Taking traces at the spine yields analyticity.

For harmonic maps, we formalized the fixed-domain weighted Schauder estimate
of \cref{prop:hm-fixed-estimate}, including the spine traces and the Neumann
estimate for the translation modes in effective radial dimension one
(\cref{rem:schauder-zero-dimension-one}).  The formalization does not cover
the full proof of \cref{thm:introduction-harmonic}.

The Lean sources and verification instructions are available at
\begin{center}
\url{https://github.com/ariahala/analytic-cylinderical-singular-set}.
\end{center}

\subsection{The results in context}
\label{sec:results-in-context}

In this subsection we compare the analytic tools used in the paper with the
existing theory of elliptic equations which are singular along an
edge.

The equations of this paper are quasilinear perturbations of the
Jacobi operator $\mathscr J_\C$ of the cylindrical cone, defined in
\eqref{eq:cone-Jacobi}.  In the coordinates $(r,\theta,y)$,
\[
 r^2\mathscr J_\C
   =(r\partial_r)^2+(k-2)\,r\partial_r+r^2\Delta_y+\mathscr J_\G,
\]
where $\mathscr J_\G$ is an elliptic operator on the link $\G$.  Thus
$r^2\mathscr J_\C$ is elliptic in the vector fields $r\partial_r$,
$r\partial_{y_i}$ and the vector fields on $\G$, i.e.\ it is an
elliptic edge operator in the sense of Mazzeo \cite{Mazzeo91}, whose
edge is the spine $\{r=0\}$.

\noindent\textbf{The existing theory.}
For linear edge operators with smooth coefficients, the theory of
Mazzeo \cite{Mazzeo91}, see also \cite{MazzeoVertman14}, gives
Fredholm and semi-Fredholm estimates in weighted spaces, under
conditions on the indicial roots and on the normal operator.
H\"older estimates up to the edge were proved by Jeffres, Mazzeo, and
Rubinstein \cite{JeffresMazzeoRubinstein16} in the scalar conic
setting of K\"ahler metrics with edge singularities; in that work a
H\"older continuous trace at the edge is extended to the interior
before the remainder is estimated, as we do here.  Analyticity up to
an edge is known for linear problems with analytic data: Costabel,
Dauge, and Nicaise \cite{CostabelDaugeNicaise12} obtain weighted
analytic estimates in polyhedra, anisotropic along the edges, by
combining weighted estimates with estimates on nested domains.

For nonlinear problems, the closest results are of two kinds.  The
first are the analyticity results for free boundaries and for
junctions of minimal surfaces recalled in the introduction; in
\cite{KN77,KNS78,KochPetrosyanShi15} the free boundary is flattened by
a hodograph transformation.  The second is the recent work of Mazzeo
and Parker \cite{MazzeoParker26}, who prove the analyticity of the
singular curves of their minimal submanifolds by a Nash--Moser
argument in tangentially analytic edge spaces; in that argument the
linear estimates are applied to functions which already belong to an
analytic class.

\noindent\textbf{What is new.}
In our problem the solution is given, and we have to improve its
regularity.  The equation is quasilinear, the edge is the singular
stratum itself, and the solution has nonzero leading terms at the
edge, which are determined by the position of the stratum and by its
tangent cylindrical cones.  A priori the stratum is only a
$C^{1,\alpha}$ graph and its tangent cylindrical cones are only
H\"older continuous in $y$, and these are precisely the quantities
which we want to prove analytic.  The new parts of the paper are the
following three.

\emph{The unknowns.}  We do not flatten the stratum by a change of
variables.  Instead, we describe $M$ by the nonlinear slice
$U=(h,A,B)$ of \cref{subsec:cylinder-coordinates}, constructed in
\cref{sec:geometry}, for which the stratum and its tangent cylindrical
cones are read off from the traces of $U$ at $r=0$; see
\eqref{eq:minimal-geometric-traces}.  In these variables the equation
becomes a system whose linear part has coefficients which do not
depend on $y$, and whose nonlinearity is an analytic function of the
weighted derivatives of $U$; this is \cref{prop:projected-pde}, proved
in \cref{app:sec:projected-equations}.

\emph{The linear estimates.}  The norms of
\cref{subsec:function-spaces} measure $h/r$, $DA$ and $B$ in H\"older
spaces in $(r,y)$, up to the edge, with values in a fixed Sobolev
space on the link, and each further derivative after multiplication by
one power of $r$.  In particular, they contain the leading terms
together with their H\"older continuous coefficients, which in general
do not vanish even for an exact tilted cylindrical cone; see
\eqref{eq:cylinder-slice}.  The corresponding Schauder estimate,
\cref{prop:minimal-fixed-estimate}, holds for bounded solutions, with
no datum prescribed at the edge and no expansion assumed.  Its proof,
in \cref{sec:core-schauder}, is direct and does not use the edge
calculus, and it identifies the traces of the solution at the edge;
see \cref{fig:blocks}.  Compared with the scalar conic
setting, the unknowns are sections over a general link, and the
angular Sobolev index is kept fixed when we differentiate in $y$,
which is what the nonlinear terms and the next step require.

\emph{Analyticity along the edge.}  Elliptic regularity for an edge
operator controls the derivatives $r\partial_{y_i}$, while the
analyticity of the traces requires the derivatives $\partial_{y_i}$
themselves.  \Cref{lem:analytic-one-derivative}, proved in
\cref{sec:minimal-localization}, bounds one such derivative in the
same norm on a smaller domain, with a constant which grows only like
the inverse of the distance between the two domains.  In
\cref{subsec:analytic-factorial} we iterate this estimate, by the
method of Cauchy majorants \cite{MorreyNirenberg57,Morrey}, and we
obtain factorial bounds on all the derivatives in $y$.  The nested
domains have the same purpose as in \cite{CostabelDaugeNicaise12}; the
difference is that here the equation is quasilinear, and that we start
from the $C^{1,\alpha}$ regularity given by Simon's theorem
\cite{Simon93}.  In \cref{sec:conormal-analyticity} we show that,
after subtracting the leading terms, the slice belongs locally to the
tangentially analytic conormal spaces of \cite{MazzeoParker26}.  We do
not study the expansion of the solution in $r$ beyond its leading
terms; see the comments after \cref{rem:intro-conormal}.

\Cref{part:harmonic,part:generalizations} follow the same scheme.  The
main new point there is that the translation equation of harmonic maps
has radial dimension one, so that a condition at the edge is needed.
This is the Neumann condition \eqref{eq:hm-linear-weak-zero}, stated in
\cref{subsec:hm-projected-system} and treated in
\cref{sec:harmonic-pde}, and in \cref{subsec:neumann-datum} for general
targets.  \Cref{fig:chart} shows where each statement is proved.

\medskip
\noindent\currentpdfbookmark{Use of AI}{use-of-ai}\textbf{Use of AI.}
We began this work in the summer of 2025, using Sol~5.6 to solve
Bessel-type ordinary differential equations and derive the associated
estimates.  In the summer of 2026, we completed the implicit
parametrization scheme for the geometric problem and worked out the
Schauder estimates.

When Astra~6 became available, we used it to review the manuscript.
During this review, we identified an error in our definition of the
H\"older space.
We had originally required joint $C^{0,\alpha}$ regularity
in $(r,\theta,y)$ on the blown-up space.  Astra~6 suggested using the
mixed H\"older--Sobolev spaces of \eqref{eq:mixed-holder-sobolev-norm},
which measure H\"older regularity in $(r,y)$ with values in $H^j(\G)$.
We then realized that our Mikhlin-type multiplier estimates already
gave the required bounds in these spaces.  This suggestion was
Astra~6's main mathematical contribution to the paper.

We subsequently used Astra~6.2 and Sol~6.2, together with Scott
Armstrong's skill files, to automate the formalization of our proofs
in Lean~4.  The formalization follows the arguments in this paper and
covers the results described in \cref{subsec:lean-formalization}.

We prepared the figures in Ti\emph{k}Z with help from Astra~6 and Fable~5.2.
We also used Astra~6 to polish the prose and improve the organization of the manuscript.
We take full responsibility for the content of this paper and the
accompanying Lean formalization.

\medskip
\noindent\currentpdfbookmark{Acknowledgments}{acknowledgments}\textbf{Acknowledgments.}
A.H. was supported by the European Research Council under Grant
Agreement No.~101076411 (ANGEVA).  L.S. thanks the NSF for its support
through the grants DMS-2044954 --- CAREER: Fine Structure of the Singular
Set in Some Geometric Variational Problems and DMS-2603324 --- Higher
Multiplicity Singularities in Geometric Variational Problems.
Views and opinions expressed are, however, those of the authors only
and do not necessarily reflect those of the European Union or the
European Research Council.  Neither the European Union nor the granting
authority can be held responsible for them.

\clearpage
\part{Minimal submanifolds}
\label{part:minimal}

\section[Norms and the minimal-submanifold theorem]
  {The ingredients, and the proof of Theorem~\ref{thm:introduction-main}}
\label{sec:minimal-proof}\label{sec:analyticity}\label{sec:hypotheses}
In this section we reduce \cref{thm:introduction-main} to three
ingredients, whose proofs occupy the next three sections.  We first
fix the model cone, its Jacobi operator, and the weighted mixed norm
in which all estimates are stated.  We then state the geometric
ingredient (a nonlinear slice of $M$ with a small initial bound), the
PDE ingredient (the projected equations and their fixed-domain
estimate), and the localization ingredient (a derivative estimate on
nested domains).  Finally, in \cref{subsec:deduction-minimal}, we prove
\cref{thm:introduction-main} using only their statements.  In
particular, the reader who is willing to accept the three ingredients
can read this section independently of the next three.

\subsection{The model cone and its Jacobi operator}

In this subsection we fix the model cylindrical cone and its coordinates, the
regions near the spine on which the estimates are localized, and the
spectral decomposition of the Jacobi operator of the link, which
organizes the linear theory.

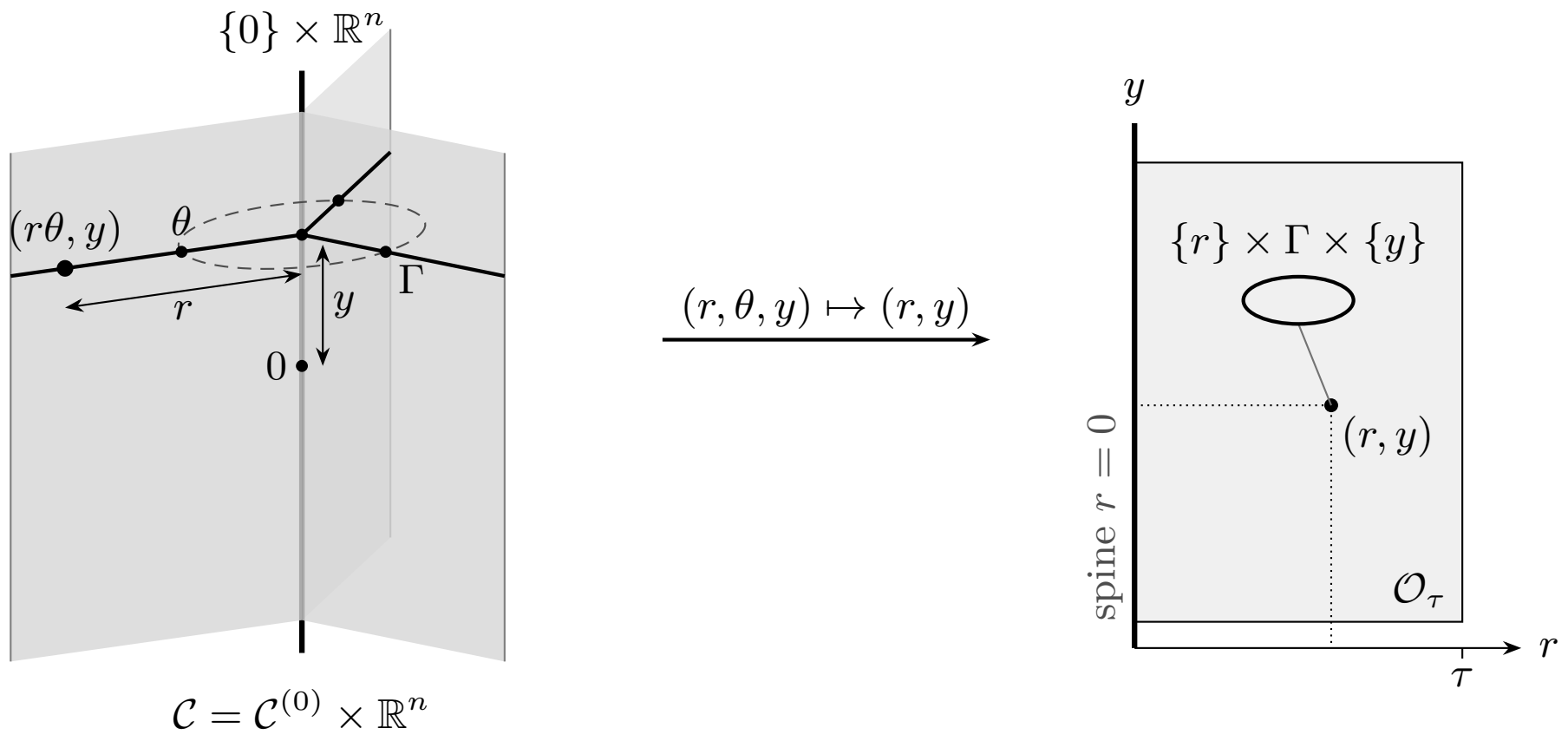
\begin{figure}[htbp]
\centering
\begin{tikzpicture}[font=\footnotesize, >={Stealth[length=4pt]}]
\begin{scope}[x={(1.45cm,0cm)}, y={(0.45cm,0.42cm)}, z={(0cm,1.25cm)}]
 \def\H{1.55}\def\L{1.5}\def\h{0.8}\def\r{1.22}\def\u{0.62}
 \fill[black!10] (0,0,-\H) -- (0,\L,-\H) -- (0,\L,\H) -- (0,0,\H) -- cycle;
 \draw[black!50] (0,\L,-\H) -- (0,\L,\H);
 \draw[very thick] (0,0,-\H-0.2) -- (0,0,\H+0.25);
 \foreach \a in {210,330}{
  \fill[black!16, opacity=0.8] (0,0,-\H) -- ({\L*cos(\a)},{\L*sin(\a)},-\H)
     -- ({\L*cos(\a)},{\L*sin(\a)},\H) -- (0,0,\H) -- cycle;
  \draw[black!50] ({\L*cos(\a)},{\L*sin(\a)},-\H)
     -- ({\L*cos(\a)},{\L*sin(\a)},\H);
 }
 \draw[densely dashed, black!70] plot[domain=0:360, samples=72]
   ({\u*cos(\x)},{\u*sin(\x)},\h);
 \foreach \a in {90,210,330}{
  \draw[thick] (0,0,\h) -- ({\L*cos(\a)},{\L*sin(\a)},\h);
  \fill ({\u*cos(\a)},{\u*sin(\a)},\h) circle (1.3pt);
 }
 \coordinate (pt) at ({\r*cos(210)},{\r*sin(210)},\h);
 \coordinate (th) at ({\u*cos(210)},{\u*sin(210)},\h);
 \coordinate (sp) at (0,0,\h);
 \fill (pt) circle (1.8pt);
 \node[anchor=south, inner sep=3.5pt] at (th) {$\theta$};
 \node[anchor=south, inner sep=3.5pt] at (pt) {$(r\theta,y)$};
 \draw[<->] ($(sp)+(0,0,-0.24)$) -- node[below, inner sep=2pt] {$r$}
   ($(pt)+(0,0,-0.24)$);
 \fill (0,0,0) circle (1.3pt);
 \node[anchor=east, inner sep=3pt] at (0,0,0) {$0$};
 \draw[<->] (0.11,0,0) -- node[right, inner sep=2pt] {$y$} (0.11,0,\h-0.06);
 \fill (sp) circle (1.3pt);
 \node[anchor=south] at (0,0,\H+0.25) {$\{0\}\times\R^n$};
 \node[anchor=north west, inner sep=2.5pt] at ({\u*cos(330)},{\u*sin(330)},\h)
   {$\G$};
 \node at (0,0,-\H-0.55) {$\C=\C^{(0)}\times\R^n$};
\end{scope}
\draw[->, thick] (2.75,0.2) -- node[above, inner sep=2pt]
  {$(r,\theta,y)\mapsto(r,y)$} (5.25,0.2);
\begin{scope}[shift={(6.35,-0.2)}]
 \fill[black!6] (0,-1.75) rectangle (2.5,1.75);
 \draw (0,1.75) -- (2.5,1.75) -- (2.5,-1.75) -- (0,-1.75);
 \draw[very thick] (0,-1.95) -- (0,2.05);
 \node[above] at (0,2.05) {$y$};
 \draw[->] (0,-1.95) -- (2.95,-1.95) node[right] {$r$};
 \node[anchor=south east, inner sep=3pt] at (2.5,-1.75) {$\mathcal O_\tau$};
 \node[rotate=90, text=black!70] at (-0.22,-0.95) {spine $r=0$};
 \coordinate (q) at (1.5,-0.1);
 \draw[densely dotted] (0,-0.1) -- (q) -- (1.5,-1.95);
 \fill (q) circle (1.5pt);
 \node[anchor=north west, inner sep=2pt] at (q) {$(r,y)$};
 \draw[black!55] (q) -- ($(q)+(-0.25,0.62)$);
 \draw[thick] ($(q)+(-0.25,0.8)$) ellipse (0.42 and 0.18);
 \node[anchor=south, inner sep=2pt] at ($(q)+(-0.25,1.0)$)
   {$\{r\}\times\G\times\{y\}$};
 \draw (2.5,-1.95) -- (2.5,-2.03) node[below, inner sep=2pt] {$\tau$};
\end{scope}
\end{tikzpicture}
\caption{The coordinates $(r,\theta,y)$ on the model cylindrical cone.}
\label{fig:model-coordinates}
\end{figure}

Let
\begin{equation}\label{eq:model}
 \C=\C^{(0)}\times\R^n
 \subset\R^{k+m}\times\R^n,
 \qquad
 \C^{(0)}=\{r\theta:r\geq0,\ \theta\in\G\},
\end{equation}
where $k\geq2$, $m\geq1$, $n\geq1$, and $\C^{(0)}$ is a $k$-dimensional
stationary cone of multiplicity one with $\sing\C^{(0)}=\{0\}$, so that its
link $\G=\C^{(0)}\cap\mathbb S^{k+m-1}$ is a smooth compact embedded
minimal submanifold of dimension $k-1$.  Put $N:=k+n$.  Since $\C^{(0)}$ is not a
plane, Allard's regularity theorem \cite{Allard72} gives $\Theta_\C(0)>1$.
The singular set of $\C$ is its spine $\{0\}\times\R^n$.  On its
regular part, the parametrization $(r,\theta,y)\mapsto(r\theta,y)$
induces the metric
\begin{equation}\label{eq:conical-metric}
 g_{\C}=dr^2+r^2g_{\G}+|dy|^2.
\end{equation}
For $\theta\in\G$ the normal space $\Nbundle_\theta$ of $\C^{(0)}$ at
$\theta$ is the normal space of $\G$ in $\mathbb S^{k+m-1}$; we write
$\Nbundle:=N^{\mathbb S}\G\to\G$ for this rank-$m$ bundle, whose radial
pullback is the normal bundle of $\C^{(0)}\setminus\{0\}$, and we
differentiate its sections with the normal connection $\nabla^\perp$.
No orientability or triviality of $\Nbundle$ is assumed.  Put
\begin{equation}\label{eq:basic-domain}
 U_\tau:=B^{k+m}_\tau\times B^n_\tau,
 \qquad
 \Omega_\tau:=(0,\tau)\times\G\times B^n_\tau,
 \qquad
 \mathcal O_\tau:=(0,\tau)\times B^n_\tau.
\end{equation}
Thus $(r,\theta,y)\mapsto(r\theta,y)$ maps $\Omega_\tau$ onto the
regular part of $\C\cap U_\tau$, and $\mathcal O_\tau$ is the
corresponding domain of the base variables $(r,y)$; see
\cref{fig:model-coordinates}.

\subsubsection{Norms and annular regions}
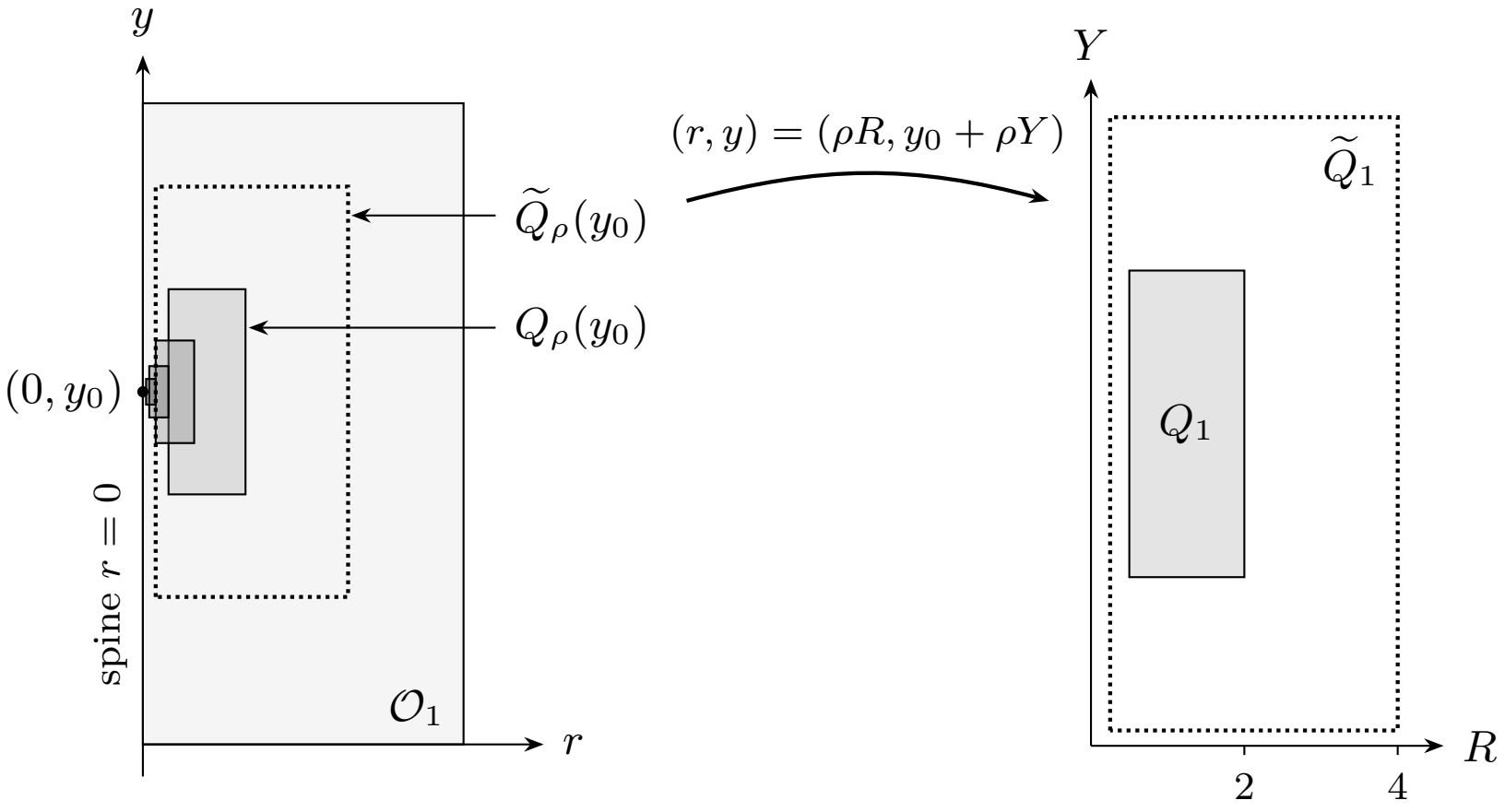
\begin{figure}[htbp]
\centering
\begin{tikzpicture}[font=\footnotesize, >={Stealth[length=4pt]}]
\begin{scope}[scale=2.3]
 \fill[black!4] (0,-1) rectangle (1,1);
 \draw (0,-1) rectangle (1,1);
 \node[anchor=south east] at (1,-1) {$\mathcal O_1$};
 \foreach \rh/\g in {0.16/30, 0.08/45, 0.04/60, 0.02/75}{
   \filldraw[fill=black!\g, fill opacity=0.35, draw=black]
     ({\rh/2},{0.1-2*\rh}) rectangle ({2*\rh},{0.1+2*\rh});
 }
 \draw[densely dotted, thick] (0.04,-0.54) rectangle (0.64,0.74);
 \draw[<-] (0.33,0.3) -- (1.1,0.3) node[right] {$Q_\rho(y_0)$};
 \draw[<-] (0.65,0.65) -- (1.1,0.65) node[right] {$\widetilde Q_\rho(y_0)$};
 \fill (0,0.1) circle (0.5pt);
 \node[left] at (0,0.1) {$(0,y_0)$};
 \draw[->] (0,-1.1) -- (0,1.15) node[above] {$y$};
 \draw[->] (0,-1) -- (1.25,-1) node[right] {$r$};
 \node[rotate=90, font=\scriptsize] at (-0.1,-0.5) {spine $r=0$};
\end{scope}
\begin{scope}[xshift=6.8cm, scale=0.55]
 \draw[densely dotted, thick] (0.25,-4) rectangle (4,4);
 \filldraw[fill=black!30, fill opacity=0.35, draw=black]
   (0.5,-2) rectangle (2,2);
 \node at (1.25,0) {$Q_1$};
 \node[anchor=north east] at (4,4) {$\widetilde Q_1$};
 \draw[->] (0,-4.2) -- (0,4.5) node[above] {$Y$};
 \draw[->] (0,-4.2) -- (4.6,-4.2) node[right] {$R$};
 \foreach \x in {2,4} \draw (\x,-4.2) -- (\x,-4.32)
   node[below, font=\scriptsize] {$\x$};
\end{scope}
\draw[->, thick] (3.9,1.6) to[bend left=15]
  node[above, font=\scriptsize] {$(r,y)=(\rho R,y_0+\rho Y)$} (6.5,1.6);
\end{tikzpicture}
\caption{The cylindrical annuli $Q_\rho(y_0)$ and their enlargements $\widetilde Q_\rho(y_0)$.}
\label{fig:domains}
\end{figure}

Derivatives of functions and of sections of $\Nbundle$ (and of the
associated tensor bundles) on $(0,\infty)\times\G\times\R^n$ are taken in
the conical orthonormal frame
\begin{equation}\label{eq:conical-frame}
 \partial_r,\qquad r^{-1}e_a\ (a=1,\dots,k-1),\qquad\partial_{y_i}\ (i=1,\dots,n),
\end{equation}
where $(e_a)$ is a local orthonormal frame of $T\G$, using $\nabla^\perp$
and the Levi-Civita connection in the angular directions.  In
particular, every derivative in the angular directions carries a factor
$r^{-1}$.  For
$0<\alpha<1$, a Banach space $E$, and a function $F$ of $(r,y)$ with
values in $E$, we put
\begin{equation}\label{eq:full-holder-convention}
 [F]_{C^{0,\alpha}}
 :=\sup_{(r,y)\neq(r',y')}
 \frac{\|F(r,y)-F(r',y')\|_E}{(|r-r'|+|y-y'|)^\alpha},
 \qquad
 \|F\|_{C^{0,\alpha}}:=\|F\|_\infty+[F]_{C^{0,\alpha}} .
\end{equation}
If $F$ is defined for $r>0$ and this norm is finite, then $F$ extends
continuously to $r=0$; norms over $[0,R]\times\overline{B_R}$ are
understood in this sense.  For $y_0\in\R^n$ and $\rho>0$ let
\begin{equation}\label{eq:small-annulus}
 \begin{gathered}
 Q_\rho(y_0):=\{\rho/2<r<2\rho,\ |y-y_0|<2\rho\},\\
 \widetilde Q_\rho(y_0):=\{\rho/4<r<4\rho,\ |y-y_0|<4\rho\},
 \end{gathered}
\end{equation}
regarded as subsets of $(0,\infty)\times\G\times\R^n$ or of
$(0,\infty)\times\R^n$, as the context requires, and $Q_1:=Q_1(0)$,
$\widetilde Q_1:=\widetilde Q_1(0)$.  The
rescaling $(r,\theta,y)=(\rho R,\theta,y_0+\rho Y)$ maps $Q_1$ onto
$Q_\rho(y_0)$.  These regions stay at distance comparable to their
size from the spine, so that the equations are uniformly elliptic on
them after rescaling, and they accumulate at every spine point; see
\cref{fig:domains}.

\subsubsection{The Jacobi operator of the link}
\label{subsec:link-jacobi}
The linearization of the minimal-submanifold equation at $\C$ is the
Jacobi operator of $\C$.  In the coordinates $(r,\theta,y)$ this
operator separates the angular variable, so its analysis reduces to the
spectral decomposition of an operator on the link.  We recall this
operator, we single out the two families of angular modes which come
from the symmetries of the problem, and we describe how the remaining
modes are classified by their eigenvalues.

Let $A_\G$ be the second fundamental form of $\G\subset\mathbb S^{k+m-1}$
and define the Simons endomorphism \cite{Simons68} of $\Nbundle$ by
\begin{equation}\label{eq:simons-endomorphism}
 \Aop_\G V
 :=\sum_{a,b=1}^{k-1}
 \langle A_\G(e_a,e_b),V\rangle A_\G(e_a,e_b),
 \qquad V\in\Nbundle_\theta.
\end{equation}
Let
\[
 \mathscr J_\G:=\Delta_\G^\perp+\Aop_\G,
\]
where $\Delta_\G^\perp=\operatorname{tr}(\nabla^\perp)^2\leq0$.  Thus
$\mathscr J_\G+(k-1)\Id$ is the Jacobi operator of $\G$ in $\mathbb
S^{k+m-1}$, and, since the second fundamental form of $\C^{(0)}$ at
$r\theta$ is $r^{-1}A_\G$ in the frame $r^{-1}e_a$, the Jacobi operator of
$\C$ is
\begin{equation}\label{eq:cone-Jacobi}
 \mathscr J_{\C}:= \partial_{rr}+\frac{k-1}{r}\partial_r+\Delta_y+r^{-2}\mathscr J_\G .
\end{equation}
\begin{itemize}
\item \emph{Translation modes.} Define
\[
 E_0:=\mathcal I_0(\R^{k+m}),
 \qquad \mathcal I_0a(\theta):=\pi_{\Nbundle_\theta}a,
 \qquad a\in\R^{k+m},
\]
where $\pi_{\Nbundle_\theta}$ is the orthogonal projection onto
$\Nbundle_\theta$.  The section $\mathcal I_0a$ is the normal part of
the constant vector field $a$, i.e.\ the Jacobi field generated by the
translations of $\C^{(0)}$ in the direction $a$.  The map $\mathcal I_0$
is injective,
since a cone with an isolated singularity is not invariant under a
translation.  We do not assume that $E_0$ exhausts $\ker\mathscr J_\G$,
since there may be other Jacobi fields which are homogeneous of degree
zero, possibly non-integrable.
\item \emph{Degree-one modes.} Define
\[
 E_1:=\ker\bigl(\mathscr J_\G+(k-1)\Id\bigr)
\]
to be the space of degree-one modes.  These are the angular profiles
$\varphi$ of the Jacobi fields $r\varphi$ of $\C^{(0)}$ which are
homogeneous of degree one; they include the fields generated by the
rotations of $\R^{k+m}$.  The integrability assumption in
\cref{hyp:integrability} says that all of them are generated by
families of minimal cones.

\item \emph{Projections.} Fix a Euclidean space $V_1$ and a linear isometric isomorphism
$\mathcal I_1:V_1\to E_1$, and let $P_0$, $P_1$ and $P_H:=I-P_0-P_1$ be the
$L^2$-orthogonal projections onto $E_0$, $E_1$ and $(E_0\oplus E_1)^\perp$.

\end{itemize}

Translations are Jacobi fields of degree zero, so
\eqref{eq:cone-Jacobi} gives
\begin{equation}\label{eq:E0-kernel}
 \mathscr J_\G(\mathcal I_0a)=0,
 \qquad\text{hence}\qquad E_0\perp E_1
\end{equation}
in $L^2(\G;\Nbundle)$.

The operator $-\mathscr J_\G$ is self-adjoint and elliptic on the
compact link.  It therefore has an orthonormal basis
$\{\varphi_\beta\}$ of smooth eigensections in $L^2(\G;\Nbundle)$,
with
\[
 -\mathscr J_\G\varphi_\beta=\mu_\beta\varphi_\beta,
 \qquad \mu_\beta\longrightarrow+\infty.
\]
For a real exponent $p$, the field $r^p\varphi_\beta$ is a Jacobi field
of $\C^{(0)}$ precisely when $p^2+(k-2)p=\mu_\beta$.  In particular,
the degree-one fields correspond exactly to $\mu_\beta=k-1$.
For a normal height $h=rq$, the corresponding exponent $\gamma=p-1$
of $q$ satisfies $\gamma^2+k\gamma=\mu_\beta-(k-1)$.  Thus
\begin{equation}\label{eq:spectral-exponent}
 \alpha_{\rm sp}
 :=\min\{\gamma>0:\gamma^2+k\gamma=\mu_\beta-(k-1),\ \mu_\beta>k-1\}>0
\end{equation}
is the first positive indicial exponent, for $h/r$, of the angular modes
above the degree-one eigenvalue.

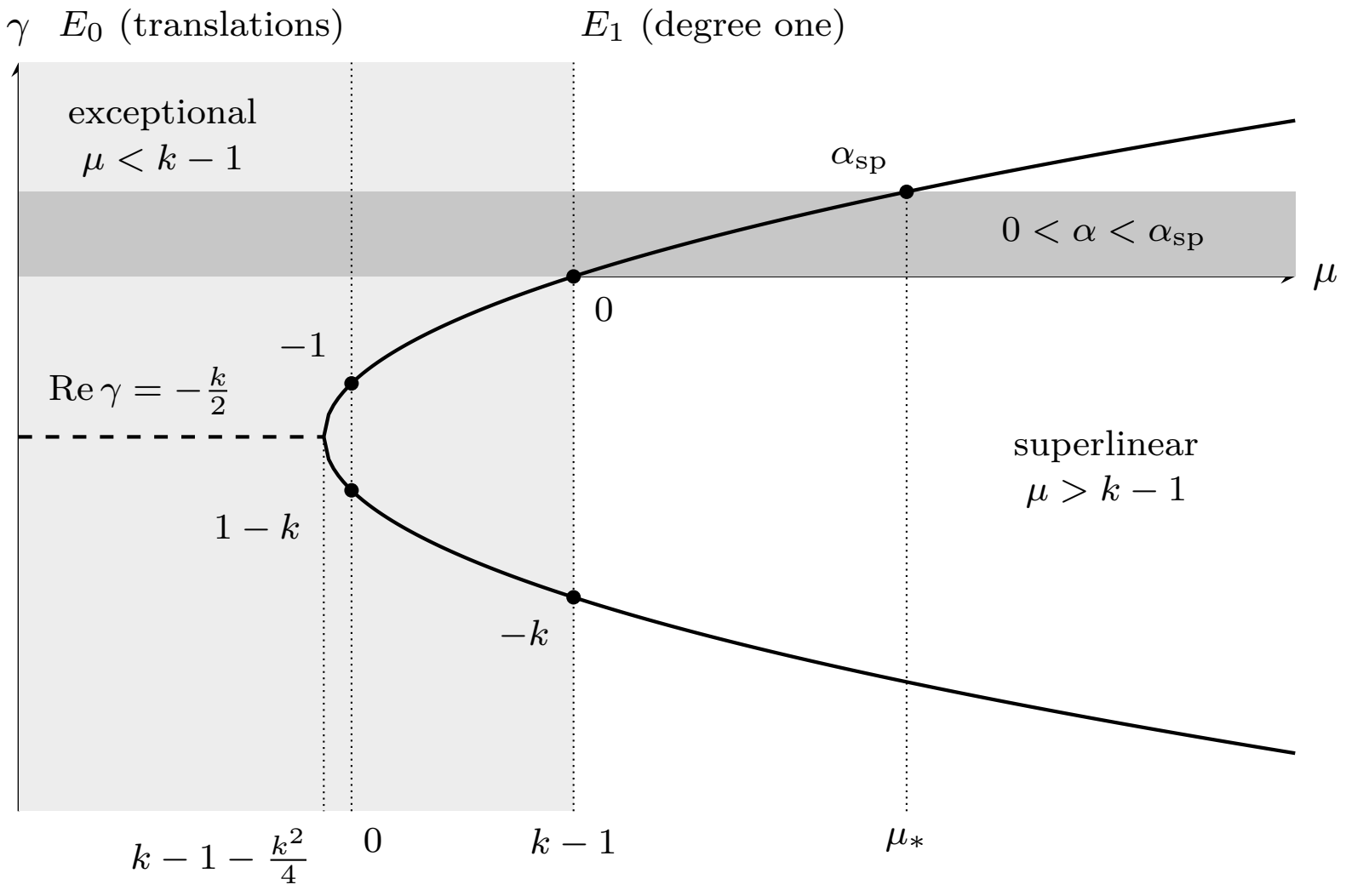
\begin{figure}[htbp]
\centering
\begin{tikzpicture}[font=\footnotesize]
\begin{axis}[
  width=11.5cm, height=7.4cm,
  xmin=-3, xmax=8.5, ymin=-5, ymax=2,
  axis x line=middle, axis y line=left,
  xlabel={$\mu$}, ylabel={},
  xlabel style={anchor=west},
  xtick=\empty, ytick=\empty,
  clip=false]
 \fill[black!7] (axis cs:-3,-5) rectangle (axis cs:2,2);
 \node[anchor=south] at (axis cs:-3,2) {$\gamma$};
 \node[font=\scriptsize, align=center] at (axis cs:-1.7,1.3)
   {exceptional\\ $\mu<k-1$};
 \node[font=\scriptsize, align=center] at (axis cs:6.8,-1.8)
   {superlinear\\ $\mu>k-1$};
 \fill[black!22] (axis cs:-3,0) rectangle (axis cs:8.5,0.7913);
 \node[font=\scriptsize, anchor=west] at (axis cs:5.7,0.4)
   {$0<\alpha<\alpha_{\rm sp}$};
 \addplot[thick, domain=-0.25:8.5, samples=200] {(-3+sqrt(4*x+1))/2};
 \addplot[thick, domain=-0.25:8.5, samples=200] {(-3-sqrt(4*x+1))/2};
 \addplot[thick, dashed, domain=-3:-0.25] {-1.5};
 \node[font=\scriptsize, anchor=south] at (axis cs:-1.9,-1.45)
   {$\operatorname{Re}\gamma=-\tfrac k2$};
 \draw[densely dotted] (axis cs:0,-5) -- (axis cs:0,2);
 \fill (axis cs:0,-1) circle (1.6pt) (axis cs:0,-2) circle (1.6pt);
 \node[font=\scriptsize, anchor=south east] at (axis cs:-0.06,-0.95) {$-1$};
 \node[font=\scriptsize, anchor=north east] at (axis cs:-0.3,-2.05) {$1-k$};
 \node[font=\scriptsize, anchor=south east] at (axis cs:0.1,2)
   {$E_0$ (translations)};
 \draw[densely dotted] (axis cs:2,-5) -- (axis cs:2,2);
 \fill (axis cs:2,0) circle (1.6pt) (axis cs:2,-3) circle (1.6pt);
 \node[font=\scriptsize, anchor=north west] at (axis cs:2.03,-0.03) {$0$};
 \node[font=\scriptsize, anchor=north east] at (axis cs:1.94,-3.05) {$-k$};
 \node[font=\scriptsize, anchor=south west] at (axis cs:1.9,2)
   {$E_1$ (degree one)};
 \draw[densely dotted] (axis cs:5,-5) -- (axis cs:5,0.7913);
 \fill (axis cs:5,0.7913) circle (1.6pt);
 \node[font=\scriptsize, anchor=south east] at (axis cs:5,0.8)
   {$\alpha_{\rm sp}$};
 \draw[densely dotted] (axis cs:-0.25,-1.5) -- (axis cs:-0.25,-5);
 \node[font=\scriptsize, anchor=north east] at (axis cs:-0.2,-5)
   {$k-1-\tfrac{k^2}4$};
 \node[font=\scriptsize, anchor=north west] at (axis cs:-0.05,-5) {$0$};
 \node[font=\scriptsize, anchor=north] at (axis cs:2,-5) {$k-1$};
 \node[font=\scriptsize, anchor=north] at (axis cs:5,-5) {$\mu_*$};
\end{axis}
\end{tikzpicture}
\caption{The indicial exponents $\gamma$ of $q=h/r$, i.e.\ the roots
of $\gamma^2+k\gamma=\mu-(k-1)$, as functions of the eigenvalue $\mu$
of $-\mathscr J_\G$, drawn for $k=3$.  The translations ($\mu=0$,
$\gamma\in\{-1,1-k\}$) and the degree-one fields ($\mu=k-1$,
$\gamma\in\{0,-k\}$) are treated by the operators $\mathscr L_0$ and
$\mathscr L_1$.  On the remaining modes, in the exceptional block
(shaded, $\mu<k-1$) both roots have negative real part, and they are
complex for $\mu<k-1-k^2/4$; in the superlinear block ($\mu>k-1$)
exactly one root is positive.  If $\mu_*$ is the first eigenvalue
above $k-1$, its positive root is $\alpha_{\rm sp}$, and the H\"older
exponent is chosen in the darker band $0<\alpha<\alpha_{\rm sp}$.}
\label{fig:spectrum}
\end{figure}

This relation between eigenvalues and exponents organizes the linear
theory of \cref{sec:core-schauder}, where the angular modes are
estimated in four blocks; see \cref{fig:spectrum}.  The translations
$E_0$ have $\mu_\beta=0$ and the degree-one fields $E_1$ have
$\mu_\beta=k-1$.  The remaining modes are \emph{superlinear} if
$\mu_\beta>k-1$, in which case $q$ has exactly one positive indicial
exponent, i.e.\ the corresponding homogeneous height $h=rq$ vanishes at
the spine faster than $r$, and \emph{exceptional} if $\mu_\beta<k-1$,
in which case
both indicial exponents of $q$ have negative real part, so that no
homogeneous solution has a bounded $q$; since
$\mu_\beta\to+\infty$, there are only finitely many exceptional modes.
The estimate for the superlinear block holds for H\"older exponents
below the first positive indicial exponent (see
\cref{rem:super-exponent-restriction}), and this is the reason for the
restriction $\alpha<\alpha_{\rm sp}$ in the standing choice of
exponents at the end of \cref{sec:standing-hypotheses}.

\noindent\textbf{Example: the Simons cylindrical cone.}
To fix ideas, let
$\C^{(0)}=\{(x',x'')\in\R^4\times\R^4:|x'|=|x''|\}$ be the Simons cone,
so that $k=7$, $m=1$ and
$\G=\mathbb S^3(1/\sqrt2)\times\mathbb S^3(1/\sqrt2)$.  The unit normal
of $\C^{(0)}$ at $\theta=(\theta',\theta'')\in\G$ is
$\nu_\theta=(\theta',-\theta'')$, and we identify the normal sections
with functions on $\G$.  The principal curvatures of $\G$ in
$\mathbb S^7$ are $\pm1$, each with multiplicity three, hence
$\mathscr J_\G=\Delta_\G+6$.  The eigenfunctions of $\Delta_\G$ are the
products of spherical harmonics of degrees $\ell_1$ and $\ell_2$ on the
two factors, and so the eigenvalues of $-\mathscr J_\G$ are
\[
 \mu=2\ell_1(\ell_1+2)+2\ell_2(\ell_2+2)-6,
 \qquad \ell_1,\ell_2\in\N_0.
\]
The first ones are $-6$, $0$, $6$, $10$ and $16$.  The value $\mu=0$
corresponds to $(\ell_1,\ell_2)\in\{(1,0),(0,1)\}$: these are the
functions $a\cdot\nu_\theta$, so that $\ker\mathscr J_\G=E_0$.  The
value $\mu=k-1=6$ corresponds to $(\ell_1,\ell_2)=(1,1)$: this is the
space $E_1$, of dimension sixteen, and it is generated by the rotations
of $\R^8$, so that \cref{hyp:integrability} holds.  The only exceptional
mode is the constant, with $\mu=-6$ and indicial exponents
$\gamma\in\{-3,-4\}$ for $q$, which correspond to the classical decay
rates $r^{-2}$ and $r^{-3}$ of the Jacobi fields of the Simons cone.
The first superlinear modes have
$(\ell_1,\ell_2)\in\{(2,0),(0,2)\}$ and $\mu_*=10$, so that
\[
 \alpha_{\rm sp}=\frac{\sqrt{65}-7}{2}\approx0.53.
\]
We will come back to this example in \cref{subsec:tangent-slices},
where we compute the slice of a tilted Simons cylindrical cone.

\subsection{Function spaces and weighted norms}
\label{subsec:function-spaces}

\begin{figure}[htbp]
\centering
\begin{tikzpicture}[font=\scriptsize, >={Stealth[length=4pt]},
  box/.style={draw, rounded corners=2pt, align=flush center, inner sep=2.5pt,
    fill=white, minimum height=8.5mm},
  arr/.style={-{Stealth[length=4pt]}, semithick}]
\begin{scope}
 \fill[black!5] (0,-1.75) rectangle (2.55,1.75);
 \draw (0,-1.75) rectangle (2.55,1.75);
 \draw[very thick] (0,-1.95) -- (0,2.0);
 \node[anchor=south east, inner sep=2pt] at (2.55,-1.75) {$\mathcal O_R$};
 \node[rotate=90, text=black!70] at (-0.2,0) {spine $r=0$};
 \coordinate (P) at (1.75,0.35);
 \coordinate (Q) at (1.0,-1.15);
 \draw[densely dotted, thick] (Q) -| (P);
 \foreach \pt in {P,Q}{
   \draw[black!55] (\pt) -- ($(\pt)+(-0.2,0.6)$);
   \draw[thick] ($(\pt)+(-0.2,0.78)$) ellipse (0.4 and 0.18);
   \fill (\pt) circle (1.3pt);
 }
 \node[anchor=west, inner sep=2.5pt] at (P) {$(r,y)$};
 \node[anchor=north, inner sep=3pt] at (Q) {$(r',y')$};
 \node[anchor=south, inner sep=1.5pt] at ($(P)+(-0.2,0.96)$) {$u(r,\cdot,y)$};
 \node[anchor=south, inner sep=1.5pt] at ($(Q)+(-0.2,0.96)$) {$u(r',\cdot,y')$};
\end{scope}
\def\ca{4.55}\def\cb{7.55}\def\cc{10.75}
\node[font=\scriptsize\itshape] at (\ca,2.0) {component};
\node[font=\scriptsize\itshape] at (\cb,2.0)
  {measured in $C^{0,\alpha}(\overline{\mathcal O_R}\,;\,\cdot\,)$};
\node[font=\scriptsize\itshape, align=center, anchor=south, inner sep=1pt]
  at (\cc,1.86) {on an exact\\ cylindrical cone};
\node[box, text width=1.85cm] (a1) at (\ca,1.1)
  {residual height\\ $z_H=rq$};
\node[box, text width=3.35cm] (b1) at (\cb,1.1)
  {$q\in H^{s+2}(\G)$,\quad $rDq\in H^{s+1}(\G)$,\\
   $r^2D^2q\in H^{s}(\G)$};
\node[box, text width=1.9cm] (c1) at (\cc,1.1)
  {$q=\chi_\K$,\\ $rDq=0$};
\node[box, text width=1.85cm] (a2) at (\ca,0)
  {translation\\ $z_0\in\R^{k+m}$};
\node[box, text width=3.35cm] (b2) at (\cb,0)
  {$Dz_0$,\quad $rD^2z_0$};
\node[box, text width=1.9cm] (c2) at (\cc,0)
  {$Dz_0=(a_\K,L)$,\\ $rD^2z_0=0$};
\node[box, text width=1.85cm] (a3) at (\ca,-1.1)
  {link parameter\\ $z_1\in V_1$};
\node[box, text width=3.35cm] (b3) at (\cb,-1.1)
  {$z_1$,\quad $rDz_1$,\quad $r^2D^2z_1$};
\node[box, text width=1.9cm] (c3) at (\cc,-1.1)
  {$z_1=\beta_\K$,\\ $rDz_1=0$};
\foreach \i in {1,2,3}{
  \draw[arr] (a\i) -- (b\i);
  \draw[arr] (b\i) -- (c\i);
}
\end{tikzpicture}
\caption{The norm $\X_{\alpha,s}(R)$ of \cref{def:mixed-spaces}.  Left:
a section $u$ on $\Omega_R$ is regarded as a function of the base
variables $(r,y)\in\mathcal O_R$ whose values are sections on the link
$\G$; the norm $\|u\|_{\alpha,j;R}$ is the H\"older norm of this
function, up to the spine, when its values are measured in $H^j(\G)$.
Right: the quantities which the norm measures for the three components
of $Z=(z_H,z_0,z_1)$, in the equivalent form \eqref{eq:mixed-q-norm},
and their values on the slice \eqref{eq:cylinder-slice} of an exact
cylindrical cone.  The first quantity of each row is constant, and in general
does not vanish; the others vanish.}
\label{fig:mixed-norm}
\end{figure}
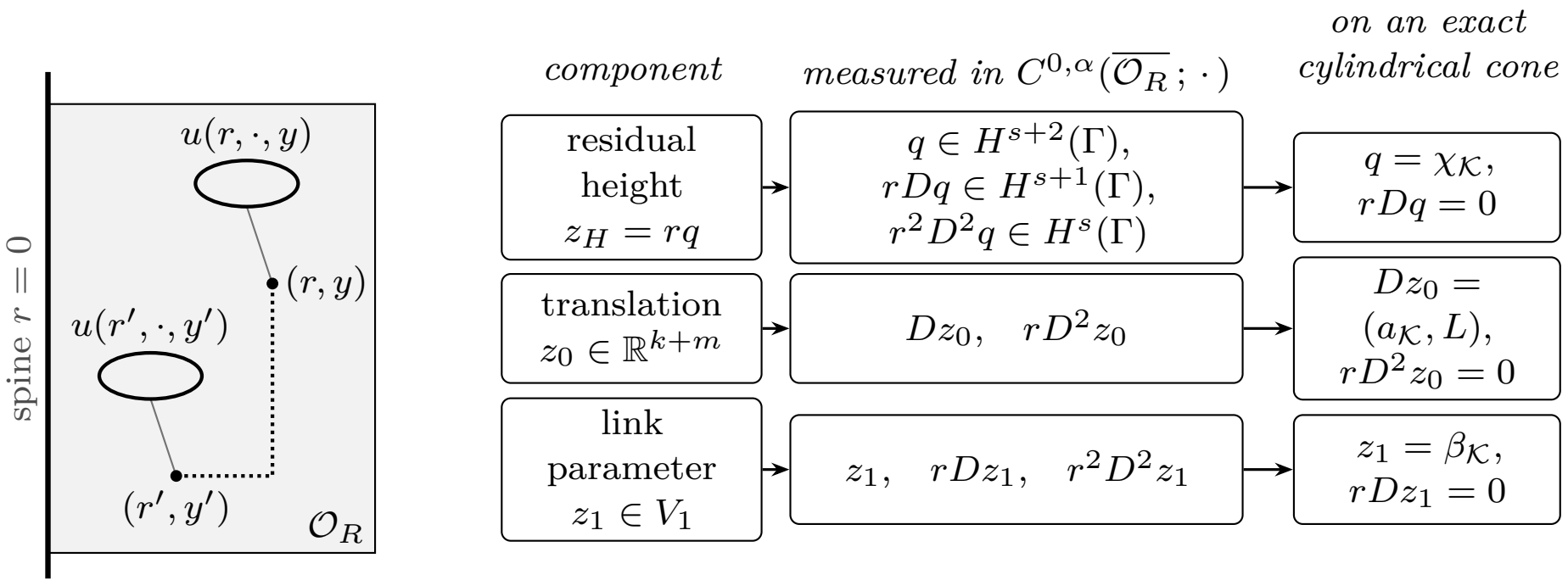

In this subsection we define the norms in which all the estimates of the
paper are stated.  Their form is dictated by the exact cylindrical cones.  We
will describe $M$ by a residual normal height $h$, a translation $A$
and a link parameter $B$, and we will see in \eqref{eq:cylinder-slice}
that for a centered cylindrical cone close to $\C$ these are
\[
 h=r\chi,\qquad A=Ly+ra,\qquad B=\beta,
\]
where $\chi$, $L$, $a$ and $\beta$ do not depend on $(r,y)$ and in
general do not vanish.  Thus $h/r$, $DA$ and $B$ are constant, and all
their further derivatives vanish.  Since $M$ is asymptotic to such a
cylindrical cone at each point of its singular stratum, we expect $h/r$, $DA$
and $B$ to be H\"older continuous up to the spine, with nonzero traces,
and each further derivative to be controlled after multiplication by
one power of $r$.  This is what the norm $\X_{\alpha,s}$ below
measures; see \cref{fig:mixed-norm}.

Fix $0<\alpha<1$ and an integer $s>(k-1)/2+2$.  We measure angular
regularity in Sobolev spaces on the fixed link $\G$, and regularity in
$(r,y)$ by the joint H\"older norm \eqref{eq:full-holder-convention}.
For a nonnegative integer $j$, the space $H^j(\G)$ is the completion of
smooth sections in the norm
\begin{align}
 \|v\|_{H^j(\G)}^2
 &:=\sum_{\ell=0}^j\int_\G
       |\nabla_\G^\ell v|^2\,d\HH^{k-1}.
 \label{eq:angular-sobolev-norm}
\end{align}
Here the bundle, either $\Nbundle$ or an associated tensor bundle, is
suppressed from the notation.  The derivatives use the normal and
Levi-Civita connections on $\G$, without radial weights.  Our choice of
$s$ gives the embedding $H^s(\G)\hookrightarrow C^2(\G)$ and the Sobolev
product estimates for sections and tensors; in particular, $H^s(\G)$ is
an algebra under pointwise multiplication.

For $0<R\leq1$, recall $\mathcal O_R=(0,R)\times B^n_R$.  We use the
following abbreviation for the mixed H\"older--Sobolev norm:
\begin{align}
 \|u\|_{\alpha,j;R}
 &:=\|u\|_{C^{0,\alpha}(\overline{\mathcal O_R};H^j(\G))}.
 \label{eq:mixed-holder-sobolev-norm}
\end{align}
Thus the H\"older seminorm controls simultaneous changes of $r$ and $y$
in the angular Sobolev norm.  For a function $a$ with values in a
finite-dimensional Euclidean space, we simply write
\begin{align}
 \|a\|_{\alpha;R}
 &:=\|a\|_{C^{0,\alpha}(\overline{\mathcal O_R})}.
 \label{eq:low-holder-norm}
\end{align}
Finite norms are understood to give the continuous extensions to the
closed domain, as in \eqref{eq:full-holder-convention}.

Write $D=(\partial_r,D_y)$ for differentiation in the base variables,
and $\nabla_\C$ for the full covariant derivative on the cone with metric
\eqref{eq:conical-metric}; its second derivative includes the
Levi-Civita connection of $g_\C$.  When applying the mixed norm to a
conical tensor, we express it in the frame \eqref{eq:conical-frame}.
Its radial, angular and axial components are thereby sections of fixed
tensor bundles over $\G$, on which the angular Sobolev norm above is
taken.

\begin{definition}[Mixed weighted spaces]\label{def:mixed-spaces}
We use triples $Z=(z_H,z_0,z_1)$, where $z_H$ is a normal section on
$\Omega_R$ satisfying $P_Hz_H=z_H$, while
$z_0:\mathcal O_R\to\R^{k+m}$ and $z_1:\mathcal O_R\to V_1$.
The corresponding normal heights are $z_H$, $\mathcal I_0z_0$ and
$r\mathcal I_1z_1$.  For forcing terms $F=(f_H,f_0,f_1)$ with the same
targets and $P_Hf_H=f_H$, set
\begin{align}
 \|Z\|_{\X_{\alpha,s}(R)}
 :={}&\|z_H/r\|_{\alpha,s;R}
      +\|\nabla_\C z_H\|_{\alpha,s;R}
      +\|r\nabla_\C^2z_H\|_{\alpha,s;R}
 \notag\\
 &+\|Dz_0\|_{\alpha;R}+\|rD^2z_0\|_{\alpha;R}
 \notag\\
 &+\|z_1\|_{\alpha;R}+\|rDz_1\|_{\alpha;R}
      +\|r^2D^2z_1\|_{\alpha;R},
 \label{eq:mixed-X-norm}\\
 \|F\|_{\Y_{\alpha,s}(R)}
 :={}&\|f_H\|_{\alpha,s;R}
      +\|f_0\|_{\alpha;R}+\|f_1\|_{\alpha;R}.
 \label{eq:mixed-Y-norm}
\end{align}
The spaces $\X_{\alpha,s}(R)$ and $\Y_{\alpha,s}(R)$ consist of triples
for which these quantities are finite, with derivatives understood
weakly on $r>0$.  We also use the lower-order norm, which we call
the \emph{anchor},
\begin{align}
 \|Z\|_{\mathbb A^0_s(R)}
 :={}&\|z_H\|_{L^\infty(\mathcal O_R;H^s(\G))}
      +\|z_0\|_{L^\infty(\mathcal O_R)}
 \notag\\
 &+\|rz_1\|_{L^\infty(\mathcal O_R)}.
 \label{eq:anchor-norm}
\end{align}
\end{definition}

Modulo constant translations in $z_0$, \eqref{eq:mixed-X-norm} is a
norm.  On representatives, adding the anchor \eqref{eq:anchor-norm}
gives a Banach norm.  The powers of $r$ in \eqref{eq:mixed-X-norm} are
chosen so that each component is unchanged by the dilation
\eqref{eq:analytic-dilation} below, except for the factor $\rho^\alpha$
in its H\"older seminorm.  In particular, the norm treats all scales
near the spine in the same way, and the estimates below can be
rescaled to cylinders of any radius.  The anchor is a weaker quantity,
which contains no derivatives in $(r,y)$ and no H\"older seminorms: it
will appear on the right-hand side of the linear estimates, where it
plays the role of the supremum of the solution in the classical
interior Schauder estimates.

For later use, writing $z_H=rq$ gives the equivalent form of the
high-component norm
\begin{align}
 &\|z_H/r\|_{\alpha,s;R}
   +\|\nabla_\C z_H\|_{\alpha,s;R}
   +\|r\nabla_\C^2z_H\|_{\alpha,s;R}
 \notag\\
 &\qquad\approx
   \|q\|_{\alpha,s+2;R}
   +\|rDq\|_{\alpha,s+1;R}
   +\|r^2D^2q\|_{\alpha,s;R}.
 \label{eq:mixed-q-norm}
\end{align}
The comparison constants depend only on $\G$ and $s$.  This follows by
expressing the conical derivatives of $rq$ in the frame
\eqref{eq:conical-frame} and using the angular elliptic estimate on
$\G$.  Higher regularity in the spine variables is measured by applying
the same norms to $D_y^\beta Z$, keeping $s$ fixed.

We now explain why the norms above have this form.  The quantities
which they measure, and the powers of $r$ in front of them, are
dictated by the exact cylindrical cones and by the dilations centered
at the spine, as explained above.  It remains to explain why the base
variables $(r,y)$ and the angular variable are measured in different
spaces.

The angular variable is the one in which the Jacobi operator
separates.  Write a normal height as $rq$ and a source as $f$, and
expand $q=\sum_\beta q_\beta\varphi_\beta$ and
$f=\sum_\beta f_\beta\varphi_\beta$ in the eigensections of
\cref{subsec:link-jacobi}.  Multiplying the equation
$\mathscr J_\C(rq)=r^{-1}f$ by $r$, we obtain from
\eqref{eq:cone-Jacobi} one equation for each eigenvalue,
\[
 r^2(\partial_{rr}+\Delta_y)q_\beta+(k+1)\,r\partial_rq_\beta
 -(\mu_\beta-k+1)\,q_\beta=f_\beta .
\]
These equations differ only in the constant $\mu_\beta-k+1$, and the
linear estimates of \cref{sec:core-schauder} treat them in the four
groups of \cref{fig:blocks}.  The superlinear group contains infinitely
many of them, so its estimate must hold with constants which do not
depend on the eigenvalue.  This is where the Hilbert structure on the
link is used: the norm of $H^s(\G)$ is equivalent to a weighted
$\ell^2$ norm of the coefficients, see \eqref{eq:super-spectral-Hilbert},
so that $-\mathscr J_\G$ is self-adjoint in it, and the spectral theorem
reduces the estimate for the whole superlinear group to a scalar
estimate, uniform in the eigenvalue; see
\cref{lem:super-uniform-interior}.  A H\"older norm on $\G$ is not of
this form, and the estimates for infinitely many modes could not be
combined in this way.  Notice also that $\theta$ is not changed by the
dilations centered at the spine and that, by \eqref{eq:conical-frame},
the derivatives on $\G$ have the same scaling as $r\partial_r$ and
$rD_y$; for this reason the angular norm carries no power of $r$.
Finally, only $z_H$ needs an angular norm, since $z_0$ and $z_1$ are
the coefficients of fixed angular profiles in $E_0$ and $E_1$.

The base variables $(r,y)$ carry the geometric information.  The stratum and
its tangent cylindrical cones, which we want to prove analytic, are
read off from the traces at $r=0$ of $A$, $\partial_rA$, $B$ and
$h/r$; see \eqref{eq:minimal-geometric-traces}.  A priori, Simon's
theorem (\cref{prop:Simon-package}) only says that the stratum is a
$C^{1,\sigma_{\rm S}}$ graph and that $M$ converges to its tangent
cylindrical cones with a power rate, so that these traces are only
H\"older continuous in $y$.  A H\"older norm in $(r,y)$ up to the
spine contains this information.  Indeed, if the norm
\eqref{eq:full-holder-convention} of $F$ is finite, then $F$ has a
trace at $r=0$ which is H\"older continuous in $y$, and comparing
$(r,y)$ with $(0,y)$ gives
\[
 \|F(r,y)-F(0,y)\|_E\leq[F]_{C^{0,\alpha}}\,r^\alpha,
\]
i.e.\ $F$ converges to its trace with the rate $r^\alpha$.  In
\cref{cor:minimal-initial-control} we transfer the conclusions of
Simon's theorem into this norm, using $\alpha<\sigma_{\rm S}$.
Moreover, $C^{0,\alpha}(\overline{\mathcal O_R};H^s(\G))$ is an
algebra, since both $C^{0,\alpha}$ and $H^s(\G)$ are, and this is what
allows the analytic nonlinearity of \cref{prop:projected-pde} to act
from $\X_{\alpha,s}$ to $\Y_{\alpha,s}$.

The two base variables $(r,y)$ carry the same weights, but their roles are
different.  The linear operators have coefficients which do not
depend on $y$, so the derivatives in $y$ of a solution solve the same
system, with sources given by the derivatives of the nonlinearity.
This is why, as said above, we measure all the derivatives
$D_y^\beta Z$ in the same norm, with $\alpha$ and $s$ fixed: by
\cref{lem:analytic-one-derivative} each derivative in $y$ costs only
one factor $(R'-R)^{-1}$, and the derivatives of the nonlinearity are
products of derivatives of the solution, all estimated in the same
algebra; see \cref{subsec:analytic-factorial}.  Nothing similar holds
in $r$: the operators are not invariant under translations in $r$, and
in general the solutions are not smooth in $r$ up to the spine.
Already the equations above have the homogeneous solutions
$q_\beta=r^\gamma$, with $\gamma^2+k\gamma=\mu_\beta-(k-1)$, and in
general $\gamma$ is not an integer.  For the first superlinear modes of
the Simons cylindrical cone, for instance,
$\gamma=\alpha_{\rm sp}\approx0.53$, so that $r\partial_rq_\beta$ is
bounded while $\partial_rq_\beta$ is not.  For this reason the
derivatives in $r$ appear only with weights, and we prove analyticity
only in $y$.

\subsubsection{Excess}
The closeness of $M$ to a cylindrical cone is measured in $L^2$, at each
scale, by the following quantity, which is the one that decays in
Simon's theorem.
For an $N$-varifold $M$ with weight measure $\|M\|$, a cylindrical cone $\K$
(a rotated and translated copy of a minimal cylindrical cone
$\C'\times\R^n$), a point $p$, and $\rho>0$, define the height excess by
\begin{equation}\label{eq:height-excess}
 \E(M,\K;p,\rho)^2
 :=\rho^{-N-2}\int_{B_\rho(p)}
 \dist^2(X,\K)\,d\|M\|(X).
\end{equation}

\subsection{Standing hypotheses}
\label{sec:standing-hypotheses}
In this subsection we state the three hypotheses under which
\cref{thm:introduction-main} is proved, and we say where each of them
is used.  They are the hypotheses under which Simon's cylindrical
theorem \cite{Simon93} gives the $C^{1,\alpha}$ regularity of the
stratum, in the form of \cref{prop:Simon-package} below.  The first two
are assumptions on $M$, while the third one concerns only the model
cone.

Let $M$ be a stationary integral $N$-varifold in $\R^{N+m}$.  We write
$\|M\|$ for its weight measure and define its density by
\begin{equation}\label{eq:density}
 \Theta_M(p):=\lim_{\rho\downarrow0}
 \frac{\|M\|(B_\rho(p))}{\omega_N\rho^N},
 \qquad \omega_N:=\HH^N(B^N_1).
\end{equation}
Here and below, balls without a dimension superscript are ambient balls
in $\R^{N+m}$.  As in the introduction, the density stratum associated
with the model cylindrical cone is
\begin{equation}\label{eq:density-stratum}
 \Sg:=\{X\in\spt M:\Theta_M(X)\geq\Theta_\C(0)\}.
\end{equation}
Except in \cref{subsec:generalization-non-int-cones}, we assume the
following three hypotheses in the minimal-submanifold setting.

\begin{hypothesis}[Closeness]\label{hyp:class}
$M$ has multiplicity one: it is the varifold associated with the closure
of the smooth minimal submanifold $\Sigma:=\reg M$, which is properly
embedded in $\R^{N+m}\setminus\sing M$.  It belongs to the class of
\cite[Section~1, (1.3) and Definition~1.11]{Simon93}, and for some $0<\varepsilon\leq\varepsilon_0$, where
$\varepsilon_0$ is a small constant, depending only on $\C$ and the class,
fixed in the course of the proofs,
\begin{align}
 \E(M,\C;0,2)&\leq\varepsilon,
 \label{eq:initial-excess}\\
 2^{-N-2}\int_{\C\cap B_2}
 \dist^2(X,\spt M)\,d\HH^N(X)&\leq\varepsilon^2,
 \label{eq:reverse-excess}\\
 0\in\Sg\quad\text{and}\quad
 \C&\in\Tan(M,0).
 \label{eq:normalization}
\end{align}
\end{hypothesis}

Here $\Tan(M,0)$ denotes the set of tangent varifolds of $M$ at the
origin.  The two excess bounds measure the closeness of $M$ to $\C$ and
of $\C$ to $\spt M$, respectively.  We use the class of \cite{Simon93}
only in two ways: through its compactness under varifold convergence,
which identifies tangent varifolds and, together with Allard's
regularity theorem, gives graphical representations on annuli in
\cref{app:sec:simon}; and through the hypotheses of
\cite[Lemma~1]{Simon93}, which enter the definition of admissible
rescalings below.

For the next hypothesis, a rescaling
\[
 T(X):=\frac{q(X-p)}{\rho},
 \qquad p\in\Sg\cap B_1,\quad 0<\rho\leq1,\quad q\in O(N+m),
\]
is \emph{admissible} if $T_\#M$ satisfies the hypotheses of
\cite[Lemma~1]{Simon93} for a centered cylindrical cone $\K$ with
$d_{\rm cyl}(\K,\C)\leq c_{\rm nh}\varepsilon_0$.
Here $d_{\rm cyl}$ is the distance between cylindrical cones defined in
\eqref{eq:cylinder-distance}; $c_{\rm nh}\geq1$ depends only on $\C$
and the class and is fixed in \cref{app:sec:simon} to include all
rescalings used in the iteration.

\begin{hypothesis}[No-holes condition]\label{hyp:no-hole}
There is a fixed $\delta_{\rm nh}\in(0,1/16]$ such that, after every
admissible rescaling $T$, each point of the model spine lies within
distance $\delta_{\rm nh}$ of the density stratum:
\begin{equation}\label{eq:no-hole}
 \dist\bigl((0,y),T(\Sg)\bigr)<\delta_{\rm nh}
 \qquad\text{for every }y\in B^n_{1/2}.
\end{equation}
The radius $\delta_{\rm nh}$ is no larger than the radius in Simon's
hole alternative \cite[Lemma~1]{Simon93}.
\end{hypothesis}

This condition is used at every scale of Simon's iteration, where it
excludes the hole alternative of \cite[Lemma~1]{Simon93}; see
\cref{app:sec:simon} and \cref{fig:dichotomy}.  It is also what makes
the density stratum a graph over a whole ball of the spine, and not
only a subset of such a graph; see \cref{fig:filling}.

\begin{hypothesis}[Integrability]\label{hyp:integrability}
The following condition is taken from
\cite[condition \((\ddagger\ddagger)\)]{Simon93}, with notation adapted
to the present paper:
\begingroup
\makeatletter
\tagsleft@true
\let\veqno\@@leqno
\makeatother
\begin{equation*}\label{eq:integrability-simon}
 \tag{\(\ddagger\ddagger\)}
 \begin{minipage}{0.80\linewidth}
 \itshape
 Every homogeneous degree $1$ normal field $v=r\varphi$
 with \mbox{$(\mathscr J_\G+(k-1)\Id)\varphi=0$} is generated,
 in the manner described in
 Example~1.13 of \cite{Simon93}, by a $1$-parameter family
 $\{\C_t\}_{|t|<1}$ of minimal cones, all stationary in
 $\R^{k+m}\setminus\{0\}$, with $\sing\C_t=\{0\}$ and
 $\C_0=\C^{(0)}$.
 \end{minipage}
\end{equation*}
\endgroup
\end{hypothesis}

The integrability hypothesis concerns the entire space $E_1$, including
any degree-one Jacobi fields beyond those induced by ambient rotations.
It is used in Simon's excess-improvement lemma and in the construction of
the analytic family of minimal links underlying the nonlinear slice;
see \cref{app:sec:simon,app:subsec:analytic-link-family}.  In the
latter construction we use \eqref{eq:integrability-simon} only through
the following consequence: for every $\zeta\in V_1$ there are normal
sections $w_t$, $0<t<t_0$, whose spherical normal graphs over $\G$ are
minimal links, with $\|w_t\|_{C^2(\G)}\to0$ and
$P_1w_t=t\,\mathcal I_1\zeta+o(t)$ as $t\downarrow0$.

\begin{remark}
The conditional extension to non-integrable cones is stated in
\cref{subsec:generalization-non-int-cones}, where the initial cylindrical
regularity and power decay are assumed directly.
\end{remark}

\noindent\textbf{Standing choice of exponents.}
From now on we fix an integer $s>(k-1)/2+2$ and
$0<\alpha<\min\{\sigma_{\rm S},\alpha_{\rm sp}\}$, where
$\sigma_{\rm S}$ is the exponent in \cref{prop:Simon-package} below.
The condition on $s$ gives the angular embedding and product estimates
of \cref{subsec:function-spaces}; the condition $\alpha<\sigma_{\rm S}$
is used to transfer Simon's power decay into the H\"older norm, and
the condition $\alpha<\alpha_{\rm sp}$ is used in the estimate for the
superlinear modes.  We abbreviate $\X_{\alpha,s}(R)$ and
$\Y_{\alpha,s}(R)$ to $\X(R)$ and $\Y(R)$.  All analytic estimates may
depend on these fixed choices.

\subsection{Ingredient 1: geometric parametrization and initial control}
\label{subsec:cylinder-coordinates}\label{sec:cylinder-coordinates}
The first ingredient is a nonlinear slicing which covers the regular
set, identifies its limiting cylindrical cone at each spine point, and bounds
its weighted mixed norm.  We first parametrize the cylindrical cones close to
$\C$, then state Simon's theorem, which gives the stratum and its
tangent cylindrical cones, and finally define the nonlinear slice $U=(h,A,B)$
and state its initial bound.  The analytic link family and all
geometric conclusions in this subsection are proved in
\cref{sec:geometry}, and are essentially consequences of Simon's work \cite{Simon93}.

\subsubsection{Nearby cylindrical cones}
\begin{figure}[htbp]
\centering
\begin{tikzpicture}[font=\footnotesize, >={Stealth[length=4pt]}]
\begin{scope}[scale=1.12]
 \def\ang{30.964}\def\e{1.75}
 \draw[->, black!60] (-1.6,0) -- (2.15,0) node[right, text=black] {$\R^{k+m}$};
 \draw[->, black!60] (0,-1.5) -- (0,2.3) node[above, text=black] {$\R^n$};
 \draw[very thick] ({-1.6*sin(\ang)},{-1.6*cos(\ang)})
    -- ({2.45*sin(\ang)},{2.45*cos(\ang)});
 \draw[thick, densely dashed] ({-1.55*cos(\ang)},{1.55*sin(\ang)})
    -- ({1.75*cos(\ang)},{-1.75*sin(\ang)});
 \coordinate (et) at (0,\e);
 \coordinate (im) at ({\e*sin(\ang)},{\e*cos(\ang)});
 \draw[->] (et) arc[start angle=90, end angle={90-\ang+2.2}, radius=\e];
 \node[anchor=south, inner sep=2.5pt] at ({(\e+0.02)*sin(\ang/2)},{(\e+0.02)*cos(\ang/2)})
   {$R_L$};
 \fill (et) circle (1.4pt) (im) circle (1.4pt) (0,0) circle (1.4pt);
 \node[anchor=east, inner sep=3pt] at (et) {$(0,\eta)$};
 \node[anchor=west, inner sep=6pt] at (im) {$(Ly,y)$};
 \draw[densely dotted] (0,{\e*cos(\ang)}) -- (im);
 \node[anchor=north, inner sep=2.5pt] at ({0.52*\e*sin(\ang)},{\e*cos(\ang)}) {$Ly$};
 \draw[<->] ({\e*sin(\ang)+0.3},0) -- node[right, inner sep=2pt] {$y$}
   ({\e*sin(\ang)+0.3},{\e*cos(\ang)-0.2});
 \draw[->] (1.45,0) arc[start angle=0, end angle={-\ang+2.5}, radius=1.45];
 \node[anchor=west, inner sep=2.5pt] at ({1.47*cos(\ang/2)},{-1.47*sin(\ang/2)})
   {$R_L$};
 \node[anchor=south west, inner sep=1.5pt] at ({2.45*sin(\ang)},{2.45*cos(\ang)})
   {spine of $\K$};
 \node[anchor=north, inner sep=3pt]
   at ({1.6*cos(\ang)},{-1.75*sin(\ang)})
   {$R_L\bigl(\C^{(0)}_b\times\{0\}\bigr)$};
\end{scope}
\begin{scope}[shift={(7.45,-1.75)}]
 \def\R{3.0}\def\v{1.5}
 \pgfmathsetmacro{\phi}{atan(\v/\R)}
 \coordinate (O) at (0,0);
 \coordinate (th) at (0,\R);
 \coordinate (tv) at (\v,\R);
 \coordinate (Th) at ({90-\phi}:\R);
 \draw[thick] (48:\R) arc[start angle=48, end angle=113, radius=\R];
 \node[anchor=east, inner sep=3pt] at (113:\R) {$\mathbb S^{k+m-1}$};
 \draw[densely dashed] (O) -- (th);
 \draw (O) -- (tv);
 \draw (0,{\R-0.17}) -- (0.17,{\R-0.17}) -- (0.17,\R);
 \draw[thick, ->] (th) -- (tv);
 \fill (O) circle (1.4pt) (th) circle (1.5pt) (tv) circle (1.4pt)
   (Th) circle (1.6pt);
 \node[anchor=north east, inner sep=2pt] at (O) {$0$};
 \node[anchor=south east, inner sep=2pt] at (th) {$\theta\in\G$};
 \node[anchor=south, inner sep=3pt] at ({0.5*\v},\R) {$v_b(\theta)$};
 \node[anchor=west, inner sep=3.5pt] at (tv) {$\theta+v_b(\theta)$};
 \draw[<-] ($(Th)+(0.08,-0.07)$) -- (2.05,1.95)
   node[anchor=north west, inner sep=1pt] {$\Theta(b,\theta)$};
 \node[anchor=east, inner sep=3.5pt] at (0,1.25) {$\C^{(0)}$};
 \node[anchor=west, inner sep=4pt] at ({1.25*\v/\R},1.25) {$\C^{(0)}_b$};
\end{scope}
\end{tikzpicture}
\caption{The coordinates $\lambda(\K)=(L,b)$ of a centered cylindrical cone
$\K=R_L(\C_b^{(0)}\times\R^n)$ close to $\C$.  Left: the tilt of the
spine.  The rotation $R_L$ sends the spine $\{0\}\times\R^n$ of $\C$
onto the graph of $L$ (thick), and the plane $\R^{k+m}\times\{0\}$ of
the cross-section onto its orthogonal complement (dashed); the point
$(0,\eta)$ goes to $(Ly,y)$, with $y=(I+L^TL)^{-1/2}\eta$.  Right: the
cross-section, drawn in the plane spanned by $\theta\in\G$ and
$v_b(\theta)$.  The link of the nearby minimal cone $\C_b^{(0)}$ is the
spherical normal graph of the section $v_b$ over $\G$: the point
$\theta$ is moved to $\theta+v_b(\theta)$, where $v_b(\theta)$ belongs
to the normal space $\Nbundle_\theta$, and then projected radially
onto the sphere, which gives $\Theta(b,\theta)$.  By
\eqref{eq:link-parameter-normalization}, the parameter $b$ is the
component of $v_b$ in the space $E_1$ of the degree-one modes.}
\label{fig:cylinder-parameters}
\end{figure}
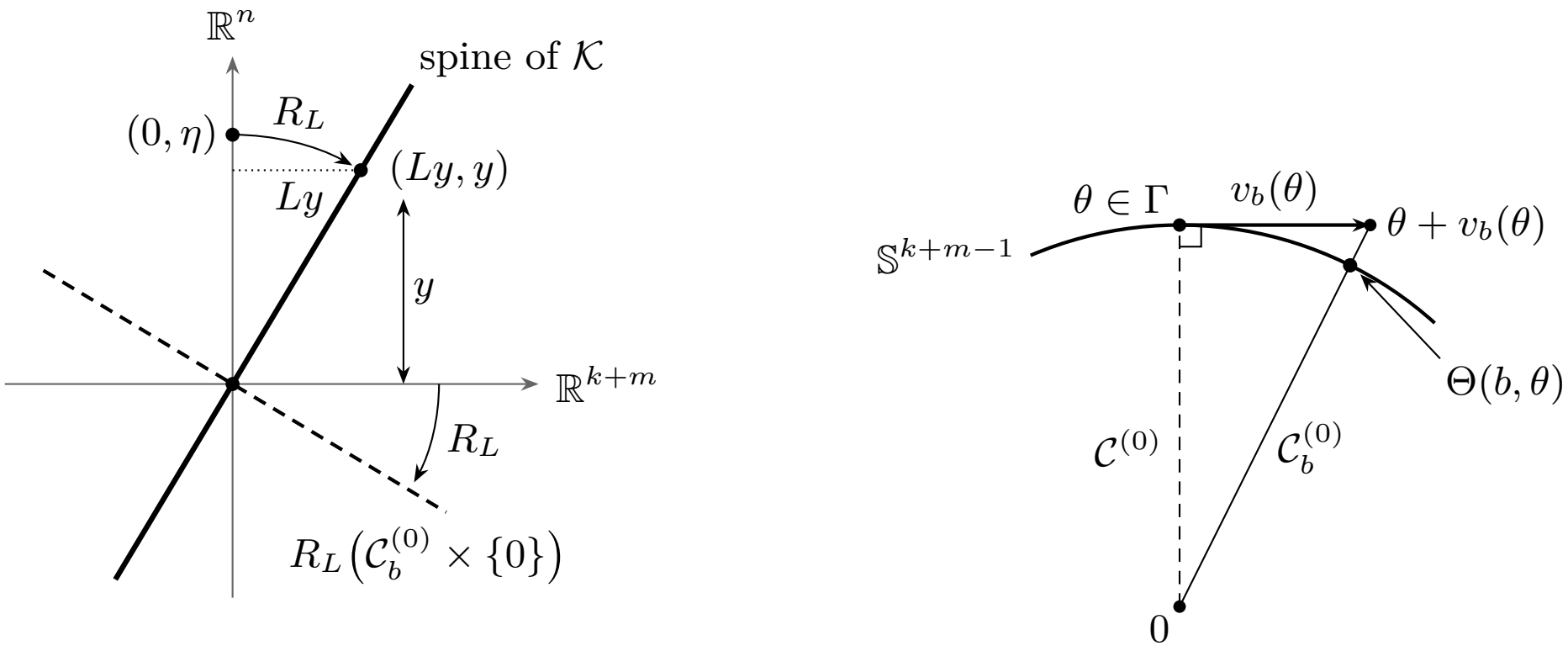

A cylindrical cone close to $\C$ is determined by its cross-section, which is a
minimal cone close to $\C^{(0)}$, and by its spine, which is an
$n$-dimensional subspace close to $\{0\}\times\R^n$.  We introduce
coordinates for both; see \cref{fig:cylinder-parameters}.

By \cref{app:lem:analytic-link-family}, the integrability hypothesis
provides an analytic family of spherical normal graphs
\begin{align}
 \Theta(b,\theta)
 &:=\frac{\theta+v_b(\theta)}{|\theta+v_b(\theta)|},
 &\C_b^{(0)}&:=\{r\Theta(b,\theta):r\geq0,\ \theta\in\G\},
 \label{eq:comparison-cylinder-coordinates}\\
 P_1v_b&=\mathcal I_1b,
 &v_0&=0,\qquad D_bv_0=\mathcal I_1.
 \label{eq:link-parameter-normalization}
\end{align}
Here $b$ belongs to a neighborhood $\mathcal V$ of $0$ in $V_1$.
After shrinking $\mathcal V$, each $\C_b^{(0)}$ is a minimal cone with
singular set $\{0\}$, and every minimal link sufficiently close to
$\G$ in $C^2$ occurs exactly once in this family.

A centered cylindrical cone close to $\C$ has a spine of the form
$\{(Ly,y):y\in\R^n\}$, for a small linear map
$L:\R^n\to\R^{k+m}$.  To fix the rotation which aligns this spine, set
\begin{align}
 R_L:=
 \begin{pmatrix}
 (I+LL^T)^{-1/2}&L(I+L^TL)^{-1/2}\\
 -L^T(I+LL^T)^{-1/2}&(I+L^TL)^{-1/2}
 \end{pmatrix}.
 \label{eq:spine-rotation}
\end{align}
This is an orthogonal map, analytic in $L$, which sends the standard
spine onto the graph of $L$: indeed, $R_L(0,\eta)=(Ly,y)$ with
$y=(I+L^TL)^{-1/2}\eta$.  Consequently each nearby centered
cylindrical cone has a unique representation
\begin{align}
 \K&=R_L(\C_b^{(0)}\times\R^n),
 &\lambda(\K)&:=(L,b).
 \label{eq:lambda-definition}
\end{align}
The parameters describe the cylindrical cone as an embedded set; transverse
rotations are already included among the link deformations.
For two such cylindrical cones, with parameters $(L,b)$ and $(L',b')$, define
\begin{align}
 d_{\rm cyl}(\K,\K')
 &:=|L-L'|+\|v_b-v_{b'}\|_{C^2(\G)}
 \approx |\lambda(\K)-\lambda(\K')|.
 \label{eq:cylinder-distance}
\end{align}
The equivalence follows from \eqref{eq:link-parameter-normalization}
and the smooth dependence of $v_b$.  For an affine cylindrical cone $p+\K$,
these coordinates refer to its centered part $\K$.

\subsubsection{The geometric consequence of Simon's cylindrical theorem}
The following is the form of Simon's cylindrical theorem that we will
use.  The graph over the whole spine ball follows from the no-holes
hypothesis; the estimates for higher derivatives away from the spine
follow from the minimal-submanifold equation.  The statement has three
parts: the density stratum is a $C^{1,\sigma_{\rm S}}$ graph; at each of
its points the tangent cone is a unique cylindrical cone, to which $M$
converges with a power rate; and, away from the stratum, $M$ is a graph
over this cylindrical cone, with estimates of every order at the scale of the
distance from the stratum.

\begin{proposition}[Simon's cylindrical theorem]
\label{prop:Simon-package}
Assume \cref{hyp:class,hyp:no-hole,hyp:integrability}.  There are
$\sigma_{\rm S}\in(0,1)$, $\tau_{\rm S}\in(0,1/32)$ and $C$, depending
only on the model cone and the class in \cref{hyp:class}, such that,
if $\varepsilon_0$ is sufficiently small, the following hold.
\begin{enumerate}[label=\textup{(\roman*)}]
\item The density stratum is a graph near the origin.  More precisely,
there is $\Phi_0\in C^{1,\sigma_{\rm S}}(B^n_{2\tau_{\rm S}};\R^{k+m})$
such that, writing $s(y):=(\Phi_0(y),y)$,
\begin{align}
 \Sg\cap U_{2\tau_{\rm S}}
 &=\{s(y):|y|<2\tau_{\rm S}\},
 \label{eq:S-graph}\\
 \Phi_0(0)&=0,\qquad D\Phi_0(0)=0,
 &\|\Phi_0\|_{C^{1,\sigma_{\rm S}}}&\leq C\varepsilon.
 \label{eq:Phi-normalization}
\end{align}
\item At every $s(y)$ there is a unique tangent cone $\K_y$, centered
at the origin.  Its spine is the tangent space to the stratum, and
\begin{align}
 \K_y&=R_{D\Phi_0(y)}(\C_{b_y}^{(0)}\times\R^n),
 &\lambda(\K_y)&=(D\Phi_0(y),b_y),
 \label{eq:tangent-cylinder-parameters}\\
 \lambda(\K_0)&=0,
 &|\lambda(\K_y)-\lambda(\K_{y'})|
 &\leq C\varepsilon|y-y'|^{\sigma_{\rm S}}.
 \label{eq:cylinder-Holder}
\end{align}
Moreover, for $|y|<\tau_{\rm S}$ and $0<\rho<\tau_{\rm S}$,
\begin{align}
 \E(M,s(y)+\K_y;s(y),\rho)
 &\leq C\varepsilon\rho^{\sigma_{\rm S}}.
 \label{eq:Simon-excess-decay}
\end{align}
\item Fix $|y_0|<\tau_{\rm S}$ and use the aligned coordinates
\begin{align}
 X\longmapsto R_{D\Phi_0(y_0)}^{-1}(X-s(y_0)).
 \label{eq:aligned-coordinates}
\end{align}
For $0<\rho<\tau_{\rm S}/16$, the surface is a single normal graph
$u_{y_0}$ over $\C_{b_{y_0}}^{(0)}\times\R^n$ on a neighborhood of the
base annulus $\widetilde Q_\rho(0)$.  The graph and the aligned support
of $M$ agree after restriction to the solid region
\[
 \{(X',X''): \rho/2<|X'|<2\rho,\ |X''|<2\rho\},
\]
which contains only regular points.  Identifying the base with
$(r,\theta,\eta)\mapsto(r\Theta(b_{y_0},\theta),\eta)$, put
\begin{align}
 \widehat u_{y_0,\rho}(R,\theta,Y)
 &:=\rho^{-1}u_{y_0}(\rho R,\theta,\rho Y).
 \notag
\end{align}
For every integer $j\geq2$ and $0<\gamma<1$,
\begin{align}
 \|\widehat u_{y_0,\rho}\|_{C^{j,\gamma}(\widetilde Q_1)}
 &\leq C_{j,\gamma}\varepsilon\rho^{\sigma_{\rm S}}.
 \label{eq:annular-conclusion-S}
\end{align}
\end{enumerate}
\end{proposition}

The proof, based on the excess-improvement alternative in
\cite[Lemma~1]{Simon93}, is given in \cref{app:sec:simon}.  At each
scale the no-holes condition rules out the hole alternative, so the
comparison cylindrical cones converge with a power rate. The annular
estimate \eqref{eq:annular-conclusion-S}, on the regions of
\cref{fig:domains}, and the H\"older continuity
\eqref{eq:cylinder-Holder} of the tangent cylindrical cones are the
quantitative information on $M$ from which all the bounds on the
nonlinear slice below are derived.

\subsubsection{The nonlinear slice}
We now define the coordinates in which the minimal-submanifold
equation will be written.  The idea is to write each horizontal
section of $M$, at each radius $r$, as a normal graph over a translated
copy of a nearby minimal cone, choosing the translation and the cone
so that the residual height has no translation component and no
degree-one component.  The normal spaces of the varying cones must
first be identified with a fixed bundle.  Let $\Nbundle_b$ be the normal bundle of $\C_b^{(0)}$
pulled back to $\G$ by $\Theta(b,\cdot)$.  The polar part of the
orthogonal projection from $\Nbundle$ to $\Nbundle_b$ gives isometries
\begin{align}
 \mathcal P_b(\theta)&:\Nbundle_\theta\longrightarrow(\Nbundle_b)_\theta,
 &\mathcal P_0&=\Id.
 \label{eq:normal-bundle-identification}
\end{align}
Their analytic dependence on $b$ is proved in
\cref{app:subsec:analytic-link-family}.

For fixed $r>0$, $y$, and small candidate parameters $(a,b)$,
seek the small normal section $\xi_{a,b}$ determined by
\begin{align}
 \bigl(a+r\Theta(b,\theta)+\mathcal P_b(\theta)\xi_{a,b}(r,\theta,y),\ y\bigr)
 &\in\Sigma.
 \label{eq:candidate-slice-point}
\end{align}
Smallness here is measured by $|a-\Phi_0(y)|/r$, $|b|$ and
$|\xi_{a,b}|/r$.  The intersection is taken on the local branch close
to the model cone.  We choose $A(r,y)$ and $B(r,y)$ by the two moment
conditions
\begin{align}
 P_0\xi_{A,B}(r,\cdot,y)&=0,
 &P_1\xi_{A,B}(r,\cdot,y)&=0,
 \label{eq:AB-defining-system}
\end{align}
and set $h:=\xi_{A,B}$.  Thus $A$ records translation, $B$ records the
minimal-link deformation, and $h$ has no component in $E_0\oplus E_1$.
The resulting parametrization is
\begin{align}
 \mathscr F(r,\theta,y)
 &=\bigl(A(r,y)+r\Theta(B(r,y),\theta)
       +\mathcal P_{B(r,y)}(\theta)h(r,\theta,y),\ y\bigr),
 \label{eq:nonlinear-param}\\
 P_Hh(r,\cdot,y)&=h(r,\cdot,y).
 \notag
\end{align}
All projections are taken on the fixed link $\G$.  The construction is
drawn in \cref{fig:nonlinear-slice}, and its behaviour as $r\downarrow0$
in \cref{fig:slice-radii} below.

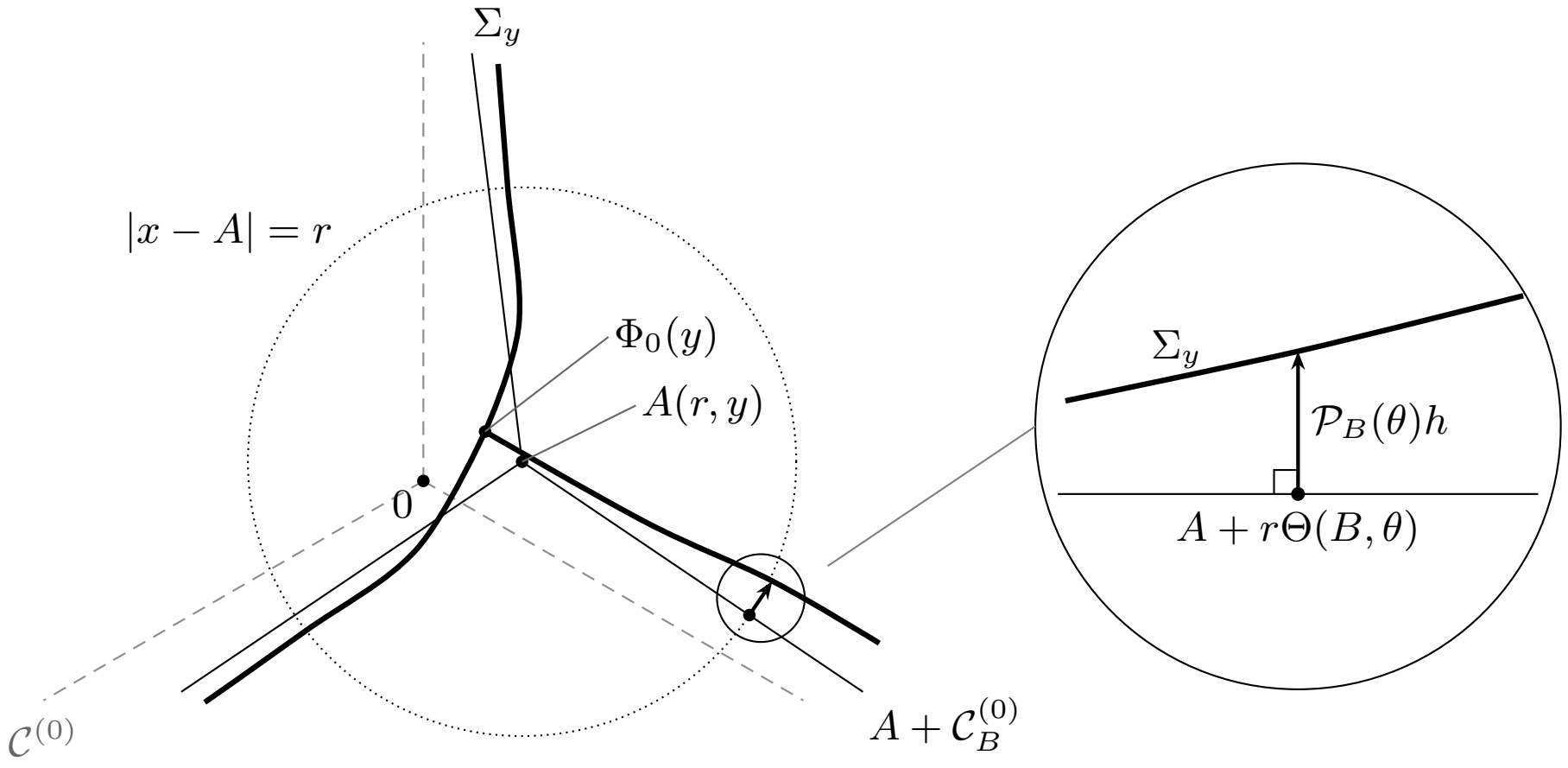
\begin{figure}[htbp]
\centering
\begin{tikzpicture}[font=\footnotesize, >={Stealth[length=4pt]}]
\begin{scope}[scale=1.05]
 \draw[densely dashed, black!45] (0,0) -- (0.000,3.200);
 \draw[densely dashed, black!45] (0,0) -- (-2.771,-1.600);
 \draw[densely dashed, black!45] (0,0) -- (2.771,-1.600);
 \draw[densely dotted] (0.720,0.140) circle (2.00);
 \draw[thin] (0.720,0.140) -- (0.354,3.118);
 \draw[thin] (0.720,0.140) -- (-1.767,-1.538);
 \draw[thin] (0.720,0.140) -- (3.207,-1.538);
 \draw[very thick] plot[smooth, tension=0.6] coordinates
   {(0.450,0.360) (0.697,1.145) (0.615,2.142) (0.545,3.040)};
 \draw[very thick] plot[smooth, tension=0.6] coordinates
   {(0.450,0.360) (-0.053,-0.502) (-0.860,-1.094) (-1.595,-1.614)};
 \draw[very thick] plot[smooth, tension=0.6] coordinates
   {(0.450,0.360) (1.627,-0.303) (2.546,-0.730) (3.326,-1.183)};
 \fill (0,0) circle (1.3pt) node[anchor=north east, inner sep=2pt] {$0$};
 \fill (0.450,0.360) circle (1.3pt);
 \fill (0.720,0.140) circle (1.3pt);
 \draw[black!60] (0.450,0.360) -- (1.35,1.05)
   node[anchor=west, text=black, inner sep=1pt] {$\Phi_0(y)$};
 \draw[black!60] (0.720,0.140) -- (1.55,0.55)
   node[anchor=west, text=black, inner sep=1pt] {$A(r,y)$};
 \draw[thick, ->] (2.378,-0.978) -- (2.546,-0.730);
 \fill (2.378,-0.978) circle (1.3pt);
 \draw (2.462,-0.854) circle (0.32);
 \node[anchor=south] at (0.545,3.040) {$\Sigma_y$};
 \node[anchor=north west, inner sep=1pt] at (3.207,-1.538)
   {$A+\C^{(0)}_B$};
 \node[anchor=north, text=black!60] at (-2.771,-1.600) {$\C^{(0)}$};
 \node[anchor=south east, inner sep=1pt] at (-0.62,1.62) {$|x-A|=r$};
\end{scope}
\begin{scope}[shift={(6.7,-0.1)}, scale=1.15]
 \draw (0,0.45) circle (1.75);
 \draw[thin] (-1.6,0) -- (1.6,0);
 \draw[very thick] plot[smooth] coordinates
   {(-1.55,0.62) (0,0.95) (1.5,1.32)};
 \draw (0,0) -- (0,0.16) -- (-0.16,0.16) -- (-0.16,0);
 \draw[thick, ->] (0,0) -- (0,0.95);
 \fill (0,0) circle (1.3pt);
 \node[anchor=north, align=center, inner sep=2pt] at (0,-0.04)
   {$A+r\Theta(B,\theta)$};
 \node[anchor=west, inner sep=2pt] at (0.02,0.47)
   {$\mathcal P_B(\theta)h$};
 \node[anchor=south east, inner sep=1pt] at (-0.6,0.8) {$\Sigma_y$};
\end{scope}
\draw[black!50] (2.95*1.05,-0.62*1.05) -- (6.7-1.75*1.15,-0.1+0.45*1.15);
\end{tikzpicture}
\caption{The nonlinear slice in one horizontal section
\mbox{$\{y=\text{const}\}$} (schematic, with $\C^{(0)}$ drawn as a cone
over finitely many points).
The section $\Sigma_y$ of $M$ (thick) emanates from the stratum point
$\Phi_0(y)$.  At radius $r$, the vertex of the reference cone is
moved to $A(r,y)$ and the link is deformed to $\Theta(B(r,y),\cdot)$,
which gives the cone $A+\C^{(0)}_B$; the point of $\Sigma_y$ with
coordinates $(r,\theta)$ is reached from $A+r\Theta(B,\theta)$ along
the normal space of this cone, by the residual height
$\mathcal P_B(\theta)h(r,\theta,y)$ (zoom on the right, where
$B=B(r,y)$ and $h=h(r,\theta,y)$).  The two
parameters $A$ and $B$ are fixed by the moment conditions
$P_0h=P_1h=0$: the residual height has no translation and no
degree-one component.}
\label{fig:nonlinear-slice}
\end{figure}

\noindent\textbf{Why the slice is nonlinear.}
A direct decomposition $v=P_0v+P_1v+P_Hv$ separates the linear modes
of a prescribed normal graph.  The conditions above instead determine
the reference translation and cone: changing $(a,b)$ changes the points
of the surface corresponding to $(r,\theta,y)$, so the residual
$\xi_{a,b}$ must also be recomputed.  The implicit function theorem
will determine this point correspondence and solve the coupled moment
conditions \eqref{eq:AB-defining-system}.

For example, \cref{app:subsec:analytic-link-family} constructs the
spherical normal height of an exact minimal link as
\[
 v_b=\mathcal I_1b+H(b),\qquad H(b)\in E_1^\perp,\qquad
 H(0)=DH(0)=0.
\]
Direct projection leaves the generally nonzero correction
$(I-P_1)v_b=H(b)$, whereas the nonlinear slice of the exact cylindrical cone
$(a+\C_b^{(0)})\times\R^n$ has $(A,B,h)=(a,b,0)$.
Thus the full family $\Theta$ incorporates the nonlinear corrections
to the degree-one modes.  The proof of the lemma below also gives
uniform control of the inverse passage from a surface to its slice coordinates; this
is the estimate needed to transfer annular geometric bounds to the
weighted derivatives in \eqref{eq:analytic-annular-jet}.

\leanproof{Analyticity/GeometricParametrization/InitialMixedControl/SimonSliceFromAnnularCoverage}{16}
\begin{lemma}[Existence of the nonlinear coordinates]
\label{lem:nonlinear-coordinates}
After decreasing $\varepsilon_0$, there is
$0<\tau_1<\tau_{\rm S}/64$ such that the preceding construction gives
a unique small triple $(A,B,h)$ on $\Omega_{\tau_1}$.  It is smooth for
$r>0$, and $\mathscr F$ is an embedding into $\Sigma$, with
\begin{align}
 \spt M\cap U_{\tau_1/4}
 &=\bigl[\mathscr F(\Omega_{\tau_1})
          \cup s(B^n_{\tau_1})\bigr]\cap U_{\tau_1/4}.
 \label{eq:slice-coverage}
\end{align}
Moreover,
\begin{align}
 \frac{|A(r,y)-\Phi_0(y)|}{r}
 +|B(r,y)|+\|h(r,\cdot,y)/r\|_{C^2(\G)}
 &\leq C\varepsilon.
 \label{eq:slice-smallness}
\end{align}
The construction depends only on the surface and commutes with
translations in $x$ and $y$ and with dilations, on the corresponding
translated or rescaled domains.
\end{lemma}

\subsubsection{Slice coordinates of tangent cylindrical cones}
\label{subsec:tangent-slices}
\begin{figure}[htbp]
\centering
\begin{tikzpicture}[font=\footnotesize, >={Stealth[length=4pt]}]
\begin{scope}[scale=1.3]
 \def\t{0.75}
 \fill[black!8] ({-1-\t*1.15},-1.15) -- ({1-\t*1.15},-1.15)
   -- ({1+\t*1.25},1.25) -- ({-1+\t*1.25},1.25) -- cycle;
 \draw[black!55] ({-1-\t*1.15},-1.15) -- ({-1+\t*1.25},1.25);
 \draw[black!55] ({1-\t*1.15},-1.15) -- ({1+\t*1.25},1.25);
 \draw[densely dotted] (0,-1.3) -- (0,1.5) node[above] {$y$};
 \draw[very thick] ({-\t*1.15},-1.15) -- ({\t*1.25},1.25);
 \draw[thick] (-1,0) -- (1,0);
 \draw[thick, densely dashed] (-0.64,0.48) -- (0.64,-0.48);
 \draw (0.078,0.104) -- (0.182,0.026) -- (0.104,-0.078);
 \fill (0,0) circle (1.2pt);
 \fill (-1,0) circle (1.2pt) (1,0) circle (1.2pt)
   (0.64,-0.48) circle (1.2pt) (-0.64,0.48) circle (1.2pt);
 \node[anchor=south, inner sep=2.5pt] at (0.62,0) {$s\rho$};
 \node[anchor=north east, inner sep=1.5pt] at (0.36,-0.3) {$\rho$};
 \node[anchor=west, inner sep=3pt] at (1,0) {horizontal section};
 \node[anchor=north west, inner sep=2pt, align=left] at (0.64,-0.5)
   {section orthogonal\\ to the spine};
 \node[anchor=south west, inner sep=2pt] at ({\t*1.25},1.25)
   {spine $\{x=Ly\}$};
 \node at (0.3,-1.65) {side view of $\K$};
\end{scope}
\begin{scope}[shift={(7.35,0)}, scale=1.2]
 \draw[->, black!60] (-1.6,0) -- (1.7,0) node[right] {$z_1'$};
 \draw[->, black!60] (0,-1.3) -- (0,1.32) node[right, inner sep=2pt] {$z_2'$};
 \draw[densely dashed] (0,0) circle (1);
 \draw[very thick] (0,0) ellipse (1.25 and 1);
 \foreach \a in {0,40,140,180,220,320}{
   \draw[->] ({cos(\a)},{sin(\a)}) -- ({1.25*cos(\a)},{sin(\a)});
 }
 \node[anchor=south, inner sep=1pt] at (0,1.52)
   {$\frac{(z_1')^2}{1+t^2}+(z_2')^2=\rho^2$};
 \node[fill=white, inner sep=1.5pt] at (0,-0.48) {$|z'|=\rho$};
 \node at (0,-1.79) {horizontal section at $|z''|=\rho$};
\end{scope}
\end{tikzpicture}
\caption{The residual height of a tilted cylindrical cone.  Left: a cylindrical cone
$\K=R_L(\C^{(0)}_b\times\R^n)$ seen from the side, in the plane spanned
by the direction of the tilt and by the corresponding direction of the
spine.  The section orthogonal to the spine (dashed) is the cone
$\C_b^{(0)}$, while the horizontal section (solid), in which the
slice is computed, cuts the cylindrical cone obliquely: lengths in the direction
of the tilt are multiplied by $s=\sqrt{1+|L|^2}$.  Right: the resulting
horizontal section for the Simons cone and $L=te_1$, drawn in the
plane of the first two coordinates.  The sphere $\{|z'|=\rho\}$
(dashed) is stretched to an ellipsoid (thick), so the horizontal section
is not a rotated copy of the Simons cone; its height over the Simons
cone is $r\chi_\K$, where $\chi_\K$ is computed in the text.}
\label{fig:tilted-cylinder}
\end{figure}
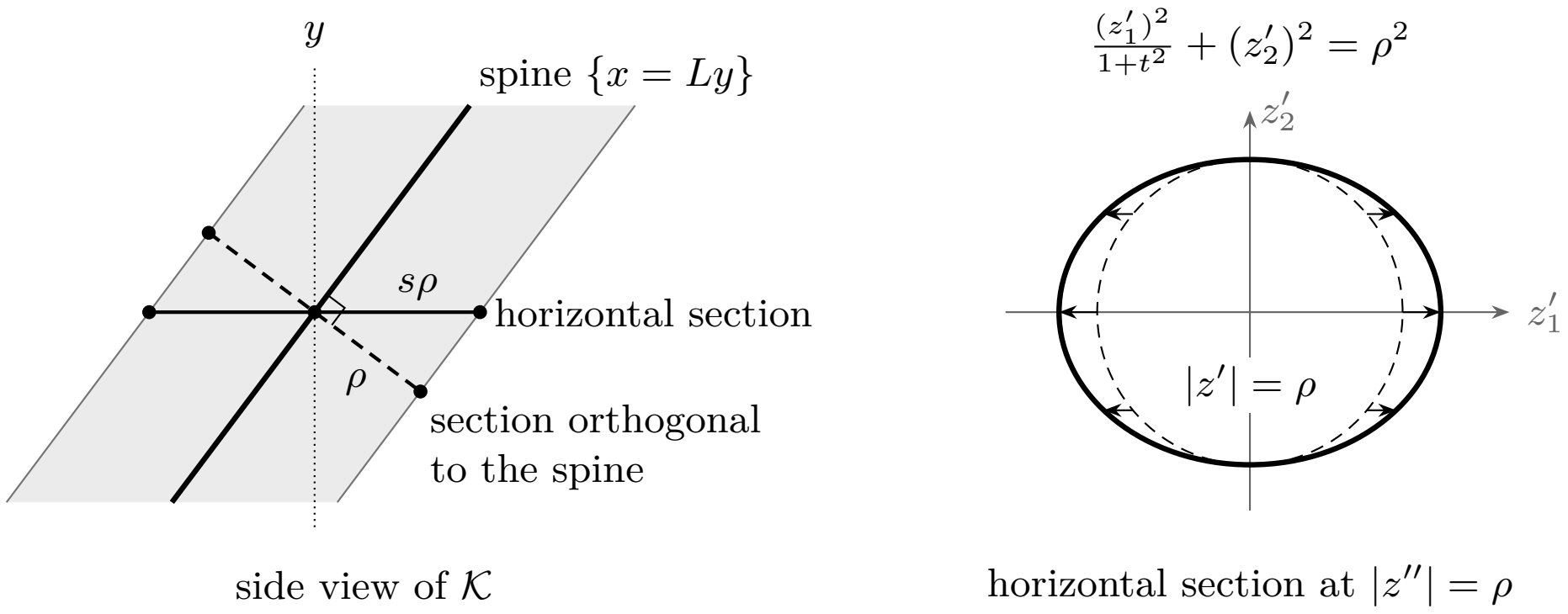

The parameters $(L,b)$ describe an embedded cylindrical cone, whereas the
nonlinear slice variables $(A,B,h)$ describe its horizontal sections.
We now relate these two descriptions.  Directly from
\eqref{eq:spine-rotation}, a cylindrical cone $\K=R_L(\C_b^{(0)}\times\R^n)$ has
horizontal sections
\begin{align}
 \{x:(x,y)\in\K\}
 &=Ly+(I+LL^T)^{1/2}\C_b^{(0)}.
 \label{eq:horizontal-tangent-section}
\end{align}
In words, the horizontal section at height $y$ is centered at the point
$Ly$ of the spine, and it is the cone $\C_b^{(0)}$ stretched by the
linear map $(I+LL^T)^{1/2}$: the horizontal planes cut the tilted
cylindrical cone obliquely, so lengths in the directions of the tilt are
increased, while the directions orthogonal to the range of $L$ are not
affected; see \cref{fig:tilted-cylinder}.
Translation and
dilation equivariance show that its nonlinear slice has the form
\begin{align}
 A_\K(r,y)&=Ly+r a_\K,
 &B_\K(r,y)&=\beta_\K,
 &h_\K(r,\theta,y)&=r\chi_\K(\theta),
 \label{eq:cylinder-slice}
\end{align}
where $a_\K$, $\beta_\K$ and $\chi_\K$ depend smoothly on $(L,b)$.
When $L=0$, they are $0$, $b$ and $0$, respectively.

\noindent\textbf{The residual height of a tilted cylindrical cone.}
For a tilted cylindrical cone, $\chi_\K$ can be nonzero, and this is where some
of the difficulty of the problem arises.  Indeed, the stretched cone
$(I+LL^T)^{1/2}\C_b^{(0)}$ is in general not a translate of a cone of
the family $\C_{b'}^{(0)}$, so that a remainder is left even after
subtracting the nearest cone.  Since $(I+LL^T)^{1/2}=I+O(|L|^2)$, this
remainder is of second order in the tilt $L$, but it is homogeneous of
degree one in $r$, like the cone itself.

To see this in an example, let $\C^{(0)}$ be the Simons cone of
\cref{subsec:link-jacobi}, let $n=1$, and tilt the spine in the
direction of the first coordinate, i.e.\ $L=te_1$.  By
\eqref{eq:horizontal-tangent-section}, the horizontal sections of
$\K=R_L(\C^{(0)}\times\R)$ are the translates by $Ly$ of the cone
\[
 (I+LL^T)^{1/2}\C^{(0)}
 =\Bigl\{(z',z'')\in\R^4\times\R^4:
   \frac{(z_1')^2}{1+t^2}+(z_2')^2+(z_3')^2+(z_4')^2=|z''|^2\Bigr\}.
\]
We claim that the slice of $\K$ is
\[
 A_\K=Ly,\qquad B_\K=0,\qquad h_\K=r\chi_\K,
 \qquad\text{with}\quad
 \chi_\K=\kappa\,\nu_\theta,
\]
where $\nu_\theta=(\theta',-\theta'')$ is the unit normal and
\[
 \kappa:=\frac{\varrho-1}{\varrho+1},
 \qquad
 \varrho(\theta):=\Bigl(1-\frac{2t^2(\theta_1')^2}{1+t^2}\Bigr)^{-1/2}.
\]
Indeed, since
$|\theta'|^2=|\theta''|^2=\frac12$, the point
$\theta+\kappa\nu_\theta=((1+\kappa)\theta',(1-\kappa)\theta'')$ belongs
to the stretched cone if and only if
$(1+\kappa)^2\varrho^{-2}=(1-\kappa)^2$, which is the formula for
$\kappa$.  Moreover, $\kappa$ depends on $\theta$ only through
$(\theta_1')^2$, so it is even in each of the eight coordinates, while
the elements of $E_0$ and of $E_1$ are, respectively, the functions
$a'\cdot\theta'-a''\cdot\theta''$ and the linear combinations of the
products $\theta_i'\theta_j''$.  Each of these terms is odd in one of
the coordinates, hence $P_0\chi_\K=P_1\chi_\K=0$, and the claim follows,
since the small solution of
\eqref{eq:candidate-slice-point}--\eqref{eq:AB-defining-system} is
unique.  In particular,
\[
 \chi_\K=\frac{t^2}{2}\,(\theta_1')^2\,\nu_\theta+O(t^4).
\]
The function $(\theta_1')^2$ is the sum of the constant $\frac18$, which
is the exceptional mode of the Simons cone, and of a spherical harmonic
of degree two on the first factor of the link, which is one of its first
superlinear modes.  Thus both the superlinear and the exceptional parts
of the residual height of $\K$ have a nonzero term of order $r$ at the
spine.  For this reason the norm of \cref{def:mixed-spaces} measures
$h/r$ up to the spine without requiring it to vanish there, and the
linear estimates of \cref{sec:core-schauder} must allow sources whose
trace at the spine does not vanish.

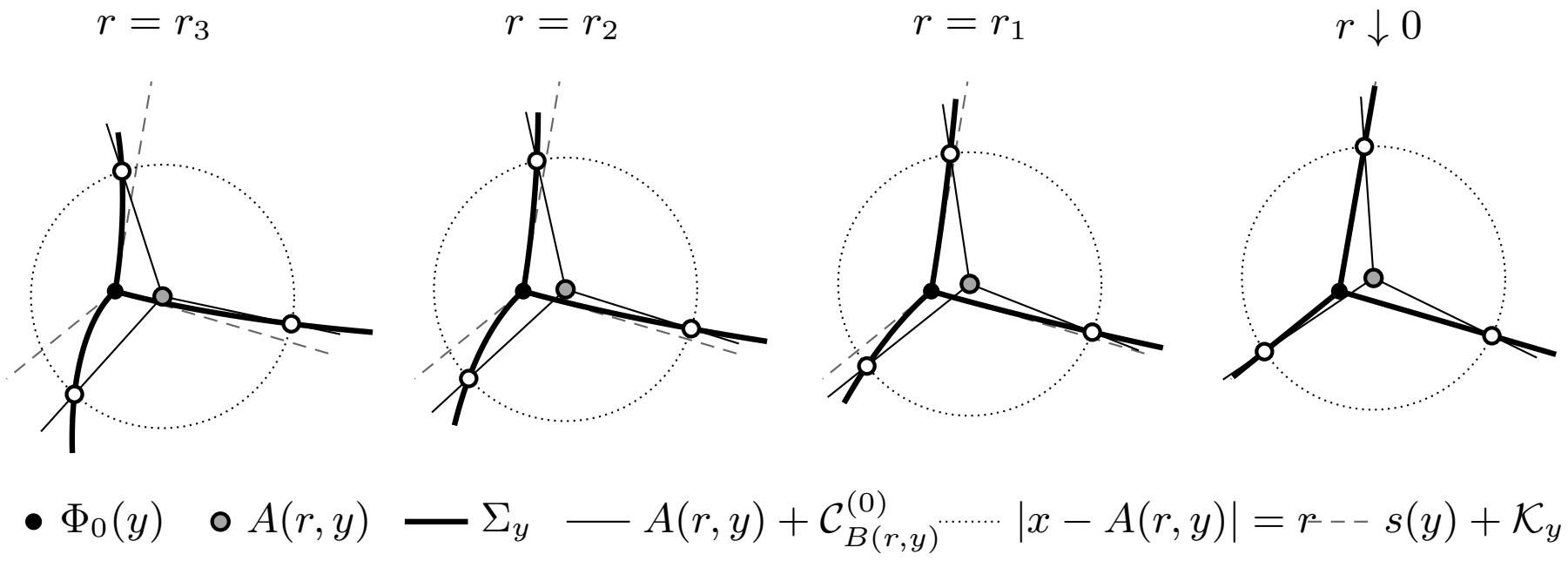
\begin{figure}[htbp]
\centering
\begin{tikzpicture}[font=\footnotesize, >={Stealth[length=4pt]},
  declare function={
    ahx(\s)=0.26+0.10*pow(\s,0.7);
    ahy(\s)=0.10-0.14*pow(\s,0.7);
    bet(\s)=4+14*pow(\s,0.7);}]
\foreach \rad/\sh/\lab in {1/0/{$r=r_3$}, 0.5/3.1/{$r=r_2$},
                           0.2/6.2/{$r=r_1$}, 0/9.3/{$r\downarrow0$}}{
 \begin{scope}[shift={(\sh,0)}, scale=1.0]
  \foreach \p in {90,210,330}{
    \draw[densely dashed, black!60] (0,0)
      -- ({1.45*(0.26+cos(\p+4))},{1.45*(0.10+sin(\p+4))});
  }
  \draw[densely dotted] ({ahx(\rad)},{ahy(\rad)}) circle (1);
  \foreach \p in {90,210,330}{
    \draw ({ahx(\rad)},{ahy(\rad)})
      -- ({ahx(\rad)+1.38*cos(\p+bet(\rad))},{ahy(\rad)+1.38*sin(\p+bet(\rad))});
  }
  \foreach \p in {90,210,330}{
    \draw[very thick] plot[domain=0:1.42, samples=40, smooth, variable=\t]
      ({\t*(ahx(\rad*\t)+cos(\p+bet(\rad*\t)))},
       {\t*(ahy(\rad*\t)+sin(\p+bet(\rad*\t)))});
    \filldraw[fill=white, draw=black, thick]
      ({ahx(\rad)+cos(\p+bet(\rad))},{ahy(\rad)+sin(\p+bet(\rad))})
      circle (1.7pt);
  }
  \fill (0,0) circle (1.8pt);
  \filldraw[fill=black!35, draw=black, thick] ({ahx(\rad)},{ahy(\rad)}) circle (1.8pt);
  \node at (0.3,2.0) {\lab};
 \end{scope}
}
\begin{scope}[shift={(-0.72,-1.75)}]
 \fill (0.1,0) circle (1.8pt);
 \node[anchor=west, inner sep=2pt] at (0.22,0) {$\Phi_0(y)$};
 \filldraw[fill=black!35, draw=black, thick] (1.52,0) circle (1.8pt);
 \node[anchor=west, inner sep=2pt] at (1.64,0) {$A(r,y)$};
 \draw[very thick] (2.92,0) -- (3.4,0);
 \node[anchor=west, inner sep=2pt] at (3.42,0) {$\Sigma_y$};
 \draw (4.15,0) -- (4.63,0);
 \node[anchor=west, inner sep=2pt] at (4.65,0) {$A(r,y)+\C^{(0)}_{B(r,y)}$};
 \draw[densely dotted] (6.98,0) -- (7.46,0);
 \node[anchor=west, inner sep=2pt] at (7.48,0) {$|x-A(r,y)|=r$};
 \draw[densely dashed, black!60] (9.78,0) -- (10.26,0);
 \node[anchor=west, inner sep=2pt] at (10.28,0) {$s(y)+\K_y$};
\end{scope}
\end{tikzpicture}
\caption{The slice at several radii.  Each panel shows the same
horizontal section, magnified by the factor $1/r$ about the point
$\Phi_0(y)$ of the stratum, for three radii $r_3>r_2>r_1$ and in the
limit $r\downarrow0$ (schematic, as in \cref{fig:nonlinear-slice}; the
residual height is not drawn).  The cone $A(r,y)+\C^{(0)}_{B(r,y)}$ is
used only on the sphere of radius $r$ around its vertex, where it gives
the points $A+r\Theta(B,\theta)$ (white dots); the residual height is
the displacement from these points to the section $\Sigma_y$.  The
vertex and
the link of the cone change with the radius, and after the
magnification they converge: by \eqref{eq:analytic-annular-jet},
$(A(r,y)-\Phi_0(y))/r\to a_{\K_y}$, $B(r,y)\to\beta_{\K_y}$ and
$h(r,\cdot,y)/r\to\chi_{\K_y}$, with the rate $r^{\sigma_{\rm S}}$.  In
the limit the section is the
horizontal section of the tangent cylindrical cone (dashed), which is a cone
with vertex $\Phi_0(y)$, and the limits are its slice
\eqref{eq:cylinder-slice}.  In particular, the vertex of the reference
cone leaves the stratum with the velocity $a_{\K_y}$, which in general
does not vanish.  These limits are the traces
\eqref{eq:minimal-geometric-traces}: the norm of
\cref{def:mixed-spaces} measures $DA$, $B$ and $h/r$ in $C^{0,\alpha}$
up to $r=0$.}
\label{fig:slice-radii}
\end{figure}

The following corollary is the starting point of the factorial
estimates.  It says that the slice of $M$ is small in the weighted
norm, and that its traces at the spine are the slice coordinates of
the tangent cylindrical cones; see \cref{fig:slice-radii}.

\leanproof{Analyticity/GeometricParametrization/InitialMixedControl/SimonSliceFromAnnularCoverage}{48}
\begin{corollary}[Initial mixed control]
\label{cor:minimal-initial-control}
After one fixed dilation and restriction, the slice $U=(h,A,B)$ is
defined on a neighborhood of $\Omega_1$ and satisfies
\begin{align}
 \|U\|_{\X(1)}+\|U\|_{\mathbb A^0_s(1)}
 &\leq C_0\varepsilon.
 \label{eq:analytic-initial-bound}
\end{align}

Here $C_0$ depends only on the model, the class, $s$, and $\alpha$.
The normalized slice converges on rescaled annuli to the slice of
the unique tangent cylindrical cone, with the power rate in
\eqref{eq:analytic-annular-jet}.
In particular, its spine traces satisfy
\begin{align}
 A(0,y)&=\Phi_0(y), &\partial_rA(0,y)&=a_{\K_y},\notag\\
 B(0,y)&=\beta_{\K_y}, &(h/r)(0,\cdot,y)&=\chi_{\K_y}.
 \label{eq:minimal-geometric-traces}
\end{align}
\end{corollary}

\subsection{Ingredient 2: the three PDEs and their weighted estimates}
\label{subsec:projected-system}

We now write the minimal-submanifold equation in the coordinates
$U=(h,A,B)$ of Ingredient 1.  Its linear part respects the
splitting into the residual normal height, translations, and
minimal-link deformations.  The remaining terms form an analytic,
quasilinear perturbation of this three-component system.  We first
record the three model operators and the variables on which the
nonlinearity depends; we then state the projected system, its weak
form across the spine, and the fixed-domain estimate for its linear
part.

\subsubsection{The model operators}
Recall that $D=(\partial_r,D_y)$ acts only on the base variables,
and that $\mathscr J_\C$ is defined in \eqref{eq:cone-Jacobi}.  Set
\begin{align}
 \mathscr L_H&:=\mathscr J_\C,
 \label{eq:projected-high-operator}\\
 \mathscr L_0
 &:=\partial_{rr}+\frac{k-1}{r}\partial_r+\Delta_y,
 \label{eq:projected-translation-operator}\\
 \mathscr L_1
 &:=\partial_{rr}+\frac{k+1}{r}\partial_r+\Delta_y.
 \label{eq:projected-link-operator}
\end{align}
The first operator is restricted to sections satisfying $P_Hz_H=z_H$;
it preserves this space because $P_H$ commutes with $\mathscr J_\G$.
The other two act componentwise on $\R^{k+m}$- and $V_1$-valued
functions.  They are precisely the operators induced by the Jacobi
operator on the two distinguished modes:
\begin{align}
 \mathscr L_H(\mathcal I_0a)&=\mathcal I_0(\mathscr L_0a),
 &\mathscr L_H(r\mathcal I_1b)&=r\mathcal I_1(\mathscr L_1b).
 \label{eq:projected-mode-identities}
\end{align}
In these identities $\mathscr L_H$ denotes the full differential
expression of $\mathscr J_\C$ on all normal sections.  The first
identity follows from $\mathscr J_\G\mathcal I_0=0$.  For the second
one we use $\mathscr J_\G\mathcal I_1=-(k-1)\mathcal I_1$ and
\[
 \Bigl(\partial_{rr}+\frac{k-1}{r}\partial_r\Bigr)(rb)
 =r\,\partial_{rr}b+(k+1)\,\partial_rb+\frac{k-1}{r}\,b,
\]
so that the terms of order zero cancel.  In particular, the additional
$2/r$ in $\mathscr L_1$ comes from factoring the degree-one height as
$r\mathcal I_1b$.  For the same reason, writing $z_H=rq$ gives
\begin{align}
 r\mathscr L_H(rq)
 &=\bigl(\mathscr J_\G+(k-1)\Id\bigr)q
   +(k+1)r\partial_rq+r^2(\partial_{rr}q+\Delta_yq).
 \label{eq:rLrq}
\end{align}
Thus the linear system with normalized source $F=(f_H,f_0,f_1)$ is
\begin{align}
 \begin{cases}
 \mathscr L_Hz_H=r^{-1}f_H,\\
 \mathscr L_0z_0=r^{-1}f_0,\\
 \mathscr L_1z_1=r^{-2}f_1.
 \label{eq:block-system}
 \end{cases}
\end{align}
These powers of $r$ agree with the weights in
$\X_{\alpha,s}$ and $\Y_{\alpha,s}$.  Notice that $\mathscr L_0$ and
$\mathscr L_1$ are the Laplacians of $\R^k\times\R^n$ and of
$\R^{k+2}\times\R^n$, acting on functions which are radial in the first
factor.  In the sequel we will refer to $k$ and $k+2$ as the
\emph{radial dimensions} of the two operators.

\subsubsection{The variables in the nonlinearity}
Put $q=h/r$.  The nonlinear sources depend on the weighted derivatives
\begin{align}
 q,\quad rDq,\quad r^2D^2q,\quad
 DA,\quad rD^2A,\quad B,\quad rDB,\quad r^2D^2B.
 \label{eq:normalized-jet}
\end{align}
Their mixed H\"older norms are controlled by $\|U\|_{\X_{\alpha,s}(R)}$
through \eqref{eq:mixed-q-norm}.  There is no dependence on the
undifferentiated translation $A$, since a constant translation does
not change the equation.

The following proposition says that the slice of a minimal submanifold
solves the linear system \eqref{eq:block-system}, with a source which
is an analytic function of the weighted derivatives
\eqref{eq:normalized-jet} and vanishes to second order at the model.

\leanproof{Analyticity/ProjectedSystem/StationarySystem/SimonStationaryTangentialSystemSource}{33}
\begin{proposition}[The projected minimal-submanifold system]
\label{prop:projected-pde}
After decreasing $\varepsilon_0$, the slice $U=(h,A,B)$ satisfies,
classically for $r>0$,
\begin{align}
 \mathscr L_Hh&=r^{-1}\mathcal Q_H[U],
 \label{eq:pde-high}\\
 \mathscr L_0A&=r^{-1}\mathcal Q_0[U],\label{eq:pde-zero-mode}\\
 \mathscr L_1B&=r^{-2}\mathcal Q_1[U].
 \label{eq:pde-one-mode}
\end{align}
Here $P_H\mathcal Q[U]=\mathcal Q_H[U]$.  The sources depend
analytically on the quantities in \eqref{eq:normalized-jet}, with the
angular derivatives described below.  Write
\begin{align}
 \mathcal Q[U]&:=\bigl(\mathcal Q_H[U],\mathcal Q_0[U],\mathcal Q_1[U]\bigr).
 \label{eq:projected-nonlinearity}
\end{align}
For triples with sufficiently small $\X_{\alpha,s}(R)$ seminorm,
$\mathcal Q$ is analytic with values in $\Y_{\alpha,s}(R)$ and satisfies
\begin{align}
 \mathcal Q[0]&=0,\qquad D\mathcal Q[0]=0.
 \label{eq:Q-quadratic}
\end{align}
These sources are defined for arbitrary triples whose displayed
weighted derivatives are sufficiently small, independently of whether
they parametrize a minimal submanifold.
\end{proposition}

The derivation and the properties below are proved in
\cref{app:sec:projected-equations}.  The following features will be
used in the estimates.

\subsubsection{Derivative structure}
The equations are quasilinear: each $\mathcal Q_i$, $i=H,0,1$, is
affine in the second derivatives
\begin{align}
 \nabla_\G^2q,\qquad \nabla_\G(rDq),\qquad r^2D^2q,
 \qquad rD^2A,\qquad r^2D^2B.
 \label{eq:nonlinear-second-derivatives}
\end{align}
Their coefficients depend analytically on the first-order variables
\begin{align}
 q,\qquad\nabla_\G q,\qquad rDq,\qquad DA,\qquad B,\qquad rDB.
 \label{eq:nonlinear-first-derivatives}
\end{align}
Angular derivatives use the fixed bundle connections.  The coefficients
also depend smoothly on $\theta$ through the model link and its
analytic family.  Angular projection and integration are included in
$\mathcal Q_i[U]$, so the sources can depend on the whole link at a
fixed $(r,y)$.  They are local in $(r,y)$ and have no explicit dependence
on $r$, $y$, or $A$ beyond the displayed variables.

\noindent\textbf{Quadratic vanishing and exact cylindrical cones.}
The cancellation \eqref{eq:Q-quadratic} concerns the complete projected
sources: their Taylor expansions start at degree two in the displayed
weighted derivatives.  In addition, for constants $a\in\R^{k+m}$ and
sufficiently small $b\in V_1$,
\begin{align}
 \mathcal Q_i[0,a,b]&=0,\qquad i=H,0,1.
 \label{eq:constant-link-cancellation}
\end{align}
Indeed, $h=0$, $A=a$ and $B=b$ describe the translated minimal cylindrical cone
$(a+\C_b^{(0)})\times\R^n$.  Thus there is no source depending only
on the constant link parameter.

\noindent\textbf{Bounds in the mixed spaces.}
For arbitrary triples $U,V$ with sufficiently small
$\X_{\alpha,s}(R)$ seminorms, analyticity and the Sobolev product
estimates give
\begin{align}
 \|\mathcal Q[U]\|_{\Y_{\alpha,s}(R)}
 &\leq C\|U\|_{\X_{\alpha,s}(R)}^2,
 \notag\\
 \|\mathcal Q[U]-\mathcal Q[V]\|_{\Y_{\alpha,s}(R)}
 &\leq C\bigl(\|U\|_{\X_{\alpha,s}(R)}
              +\|V\|_{\X_{\alpha,s}(R)}\bigr)
          \|U-V\|_{\X_{\alpha,s}(R)}.
 \label{eq:Q-mixed-estimates}
\end{align}
The constants are uniform for $0<R\leq1$.  In particular, the
linearization is small from $\X_{\alpha,s}$ to $\Y_{\alpha,s}$ when
$\|U\|_{\X_{\alpha,s}}$ is small.  These are properties of the nonlinear
sources; they do not assume here that the geometric slice has already
been estimated in the full mixed norm.

\subsubsection{The low-mode equations across the spine}
\begin{figure}[htbp]
\centering
\begin{tikzpicture}[font=\footnotesize, >={Stealth[length=4pt]}]
\begin{scope}
 \fill[black!10] (0,-1.3) rectangle (1.6,1.3);
 \draw[black!50] (0,1.3) -- (1.6,1.3) -- (1.6,-1.3) -- (0,-1.3);
 \draw[very thick] (0,-1.5) -- (0,1.5);
 \fill (1.0,0.3) circle (1.3pt);
 \node[anchor=south east, inner sep=2pt] at (1.0,0.3) {$(r,y)$};
 \node at (0.85,-0.75) {$A(r,y)$};
 \draw[->] (0,-1.5) -- (1.95,-1.5) node[right] {$r$};
 \node[above] at (0,1.5) {$y$};
\end{scope}
\draw[->, thick] (2.45,0.1) -- node[above] {$r=|x|$} (3.55,0.1);
\begin{scope}[shift={(5.6,0)}]
 \draw[black!45] (1.6,1.3) arc[start angle=0, end angle=180,
   x radius=1.6, y radius=0.42];
 \draw[black!45, densely dashed] (1.6,-1.3) arc[start angle=0, end angle=180,
   x radius=1.6, y radius=0.42];
 \draw[black!45, densely dashed] (1.0,0.3) arc[start angle=0, end angle=180,
   x radius=1.0, y radius=0.26];
 \fill[black!10, opacity=0.85] (0,-1.3) rectangle (1.6,1.3);
 \draw[black!50] (0,1.3) -- (1.6,1.3) -- (1.6,-1.3) -- (0,-1.3);
 \draw[black!45] (-1.6,1.3) arc[start angle=180, end angle=360,
   x radius=1.6, y radius=0.42];
 \draw[black!45] (-1.6,-1.3) arc[start angle=180, end angle=360,
   x radius=1.6, y radius=0.42];
 \draw[black!45] (-1.6,-1.3) -- (-1.6,1.3);
 \draw (-1.0,0.3) arc[start angle=180, end angle=360,
   x radius=1.0, y radius=0.26];
 \draw[very thick] (0,-1.75) -- (0,1.75);
 \fill (1.0,0.3) circle (1.3pt);
 \fill ({-0.643},{0.3-0.199}) circle (1.3pt);
 \draw (0,0.3) -- ({-0.643},{0.3-0.199});
 \node[anchor=north, inner sep=3pt] at (-0.62,0.08) {$x$};
 \draw[->] (0.3,1.62) arc[start angle=-60, end angle=240,
   x radius=0.6, y radius=0.16];
 \node[anchor=north, inner sep=2pt] at (0,-1.75) {$\{x=0\}$};
 \node[anchor=south, inner sep=1pt] at (0,2.0)
   {$\widetilde A(x,y)=A(|x|,y)$};
\end{scope}
\begin{scope}[shift={(8.75,-1.5)}]
 \draw[->] (0,0) -- (2.7,0) node[right] {$r$};
 \draw[->] (0,0) -- (0,3.3);
 \draw[thick] (0,0.55) -- (2.5,0.55); \node[above, inner sep=2pt] at (1.45,0.55) {$1$};
 \draw[thick, densely dashed] plot[domain=0.22:2.5, samples=50, smooth]
   (\x,{0.55/\x+0.75});
 \draw[thick, densely dotted] plot[domain=0.025:2.5, samples=60, smooth]
   (\x,{1.2-0.55*ln(\x/2.5)});
 \node[anchor=west, inner sep=2pt] at (0.42,2.85) {$r^{2-k}$};
 \node[anchor=west, inner sep=2pt] at (0.95,1.95) {$\log\frac1r$};
 \node[below] at (0,0) {$0$};
\end{scope}
\end{tikzpicture}
\caption{The low-mode equations across the spine.  Left: a function
$A(r,y)$ on the half-plane of the base variables is lifted to the
function $\widetilde A(x,y)=A(|x|,y)$ on $B^k\times B^n$, which is
obtained by rotating the half-plane around the spine (drawn for $k=2$).
The weak identities \eqref{eq:low-weak-system} say that
$\Delta_{x,y}\widetilde A=|x|^{-1}\mathcal Q_0$ in the sense of
distributions on the whole ball, including the points of the spine
$\{x=0\}$, which has codimension $k\geq2$.  Right: the solutions of
$\mathscr L_0u=0$ which depend only on $r$ are spanned by $1$ and by
$r^{2-k}$ (dashed), or $\log\frac1r$ if $k=2$ (dotted).  The second one
is unbounded, and its lift has a source on the spine.  For
$\mathscr L_1$ the same holds with $r^{-k}$.  Thus a bounded solution
carries no source on the spine, and no datum is prescribed there.}
\label{fig:spine-lift}
\end{figure}
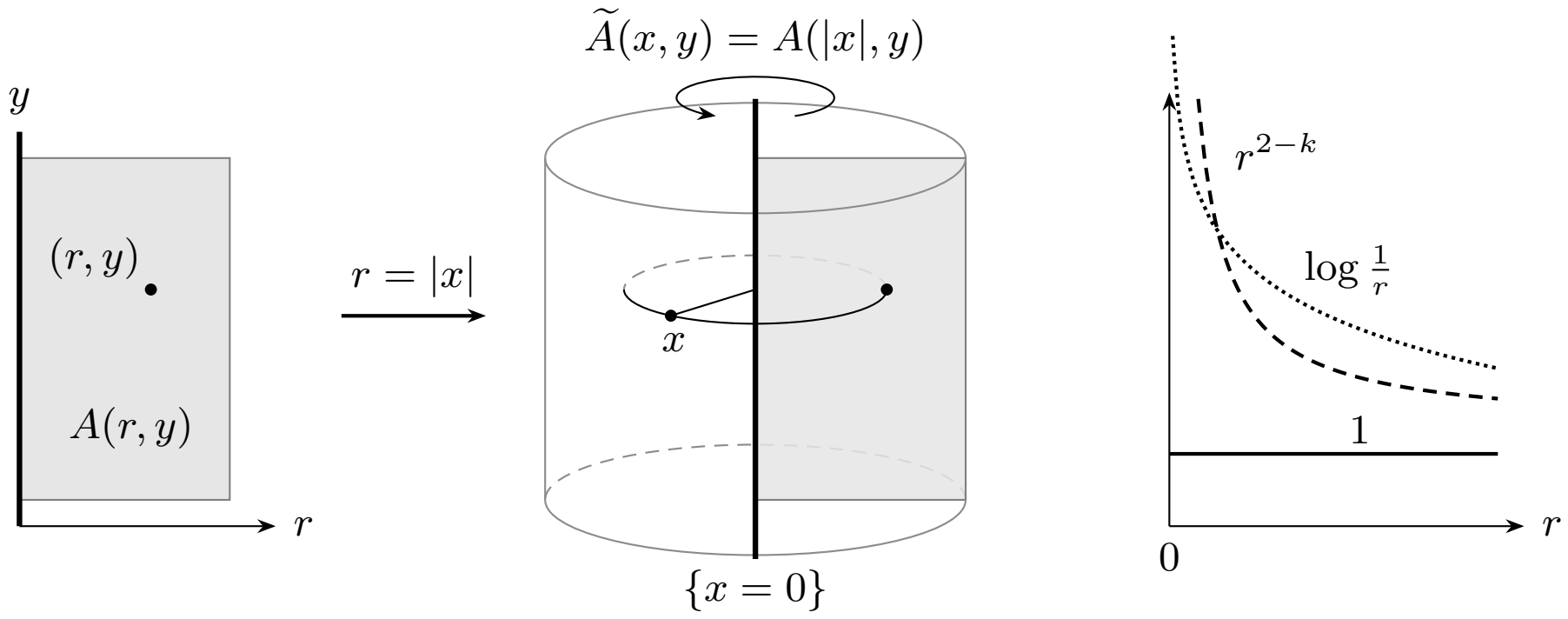

The equations for $A$ and $B$ also hold weakly across $r=0$, with
radial weights $r^{k-1}$ and $r^{k+1}$, respectively.  Explicitly, for
every scalar test function $\varphi$ compactly supported in
$[0,\tau_1)\times B^n_{\tau_1}$ that extends smoothly and evenly in $r$,
\begin{align}
 \int_{\mathcal O_{\tau_1}}A\,\mathscr L_0\varphi\,r^{k-1}\,dr\,dy
 &=\int_{\mathcal O_{\tau_1}}\mathcal Q_0[U]\,\varphi\,r^{k-2}\,dr\,dy,
 \notag\\
 \int_{\mathcal O_{\tau_1}}B\,\mathscr L_1\varphi\,r^{k+1}\,dr\,dy
 &=\int_{\mathcal O_{\tau_1}}\mathcal Q_1[U]\,\varphi\,r^{k-1}\,dr\,dy.
 \label{eq:low-weak-system}
\end{align}
This formulation expresses the absence of a source supported on the
spine.  To see this, consider the function
$\widetilde A(x,y):=A(|x|,y)$ on $B^k_{\tau_1}\times B^n_{\tau_1}$.
Since $\widetilde A$ is radial in $x$, it is enough to test it with
functions which are radial in $x$, and then the first identity in
\eqref{eq:low-weak-system} says that
\[
 \Delta_{x,y}\widetilde A=\frac{\mathcal Q_0[U](|x|,y)}{|x|}
\]
in the sense of distributions on the whole of
$B^k_{\tau_1}\times B^n_{\tau_1}$, including the points of the spine
$\{x=0\}$; see \cref{fig:spine-lift}.  The identity for $B$ has the
same meaning in $\R^{k+2}\times\R^n$.
The weak formulation follows from the annular bounds and $k\geq2$, without
prescribing additional values or normal derivatives at $r=0$.  This
is a key feature of the problem, which comes from the codimension
$k\geq2$ of the spine in the cone: the low-mode equations have radial
dimensions $k$ and $k+2$, so they admit no bounded singular solutions.
Indeed, the solutions of $\mathscr L_0u=0$ and of $\mathscr L_1u=0$
which depend only on $r$ are spanned by the constants and,
respectively, by $r^{2-k}$ (or $\log r$ if $k=2$) and by $r^{-k}$,
which are unbounded.
Thus no boundary data are prescribed at the spine, and the traces of
$A$ and $B$ there are determined by the solution itself.  In
\cref{part:harmonic} we will meet an equation of radial dimension one,
for which this is no longer true.

\subsubsection{The combined linear estimate}
The three equations have the following common estimate.  The high
component includes both its superlinear and finite exceptional
spectral parts; no additional PDE is introduced by that splitting.
The estimate is of interior type in the variable $y$, while in the
variable $r$ it reaches the spine: it bounds the weighted derivatives
of the solution on $\mathcal O_{1/2}$, up to $r=0$, in terms of the
source and of the size of the solution on $\mathcal O_1$, which is
measured by the anchor \eqref{eq:anchor-norm}.  No datum is prescribed
at the spine.

\leanproof{Proposition210Proof}{17}
\begin{proposition}[Fixed-domain minimal-submanifold estimate]
\label{prop:minimal-fixed-estimate}
Let $Z=(z_H,z_0,z_1)$ solve \eqref{eq:block-system} on $\Omega_1$
classically for $r>0$, with $P_Hz_H=z_H$.  Suppose that
$z_H/r\in C^2(\mathcal O_1;H^s(\G))$ takes values in
$H^{s+2}(\G)$ and is bounded in $H^s(\G)$, that $z_0,z_1$ are
bounded $C^2$ functions for $r>0$, and that $\|F\|_{\Y(1)}<\infty$.
Require the weak low-mode identities
\eqref{eq:schauder-zero-weak} and \eqref{eq:schauder-one-weak}.
Then
\begin{align}
 \|Z\|_{\X(1/2)}
 &\leq C\bigl(\|F\|_{\Y(1)}
                    +\|Z\|_{\mathbb A^0_s(1)}\bigr).
 \label{eq:analytic-combined-schauder}
\end{align}

The constant depends only on the model, $k,n,s,\alpha$.
\end{proposition}

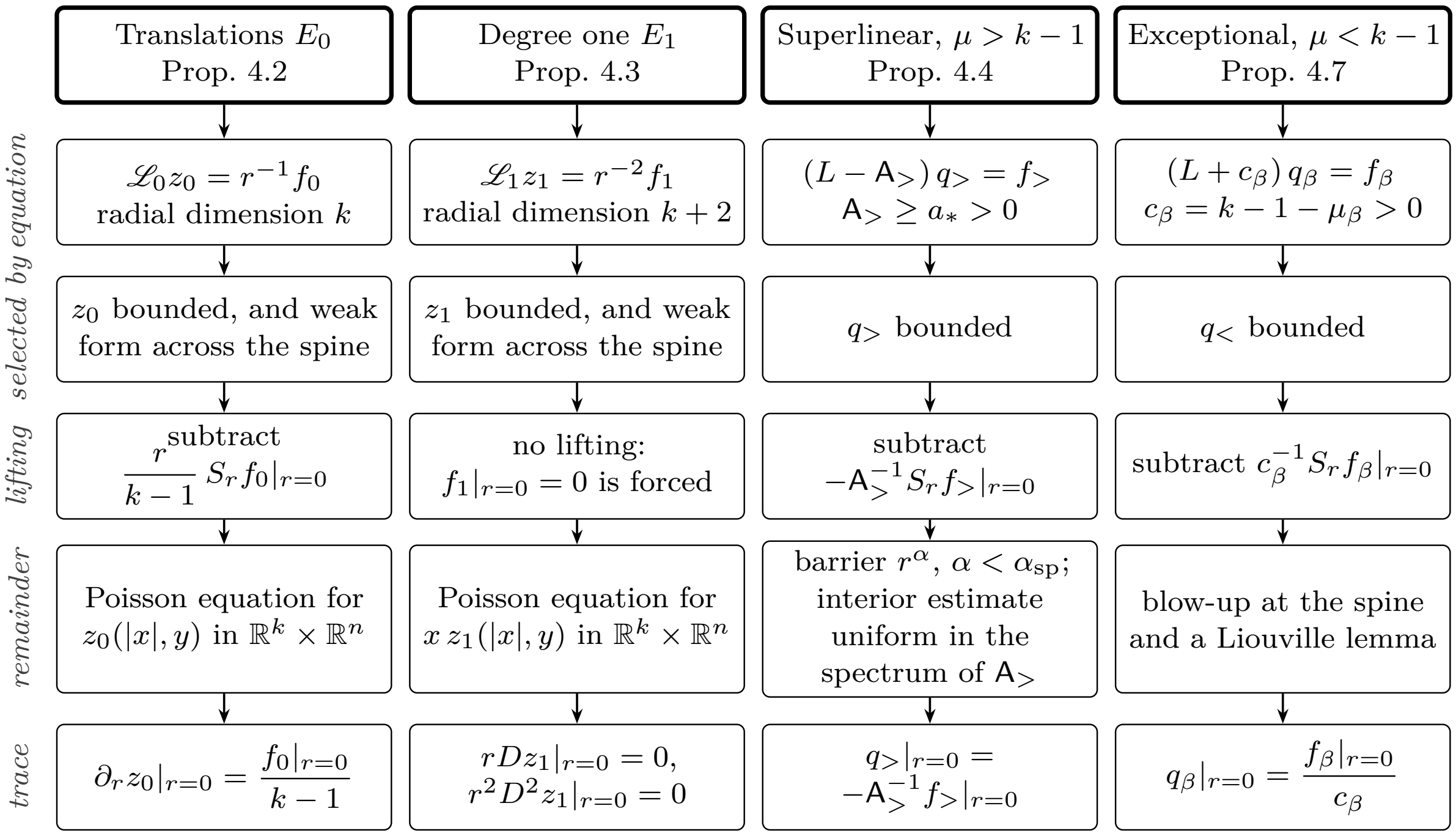
\begin{figure}[htbp]
\centering
\resizebox{\linewidth}{!}{%
\begin{tikzpicture}[
  font=\scriptsize,
  box/.style={draw, rounded corners=2pt, align=flush center,
    text width=3.0cm, inner sep=2.5pt, fill=white, minimum height=10mm,
    execute at begin node={\hyphenpenalty=10000}},
  head/.style={box, very thick, minimum height=9mm},
  row/.style={rotate=90, font=\scriptsize\itshape, text=black!75},
  arr/.style={-{Stealth[length=4pt]}, semithick}]
\def\xa{0}\def\xb{3.35}\def\xc{6.7}\def\xd{10.05}
\def\ya{0}\def\yb{-1.3}\def\yc{-2.6}\def\yd{-3.9}\def\ye{-5.35}\def\yf{-6.85}
\node[head] (a0) at (\xa,\ya)
  {Translations $E_0$\\ Prop.~\ref{prop:schauder-zero}};
\node[head] (b0) at (\xb,\ya)
  {Degree one $E_1$\\ Prop.~\ref{prop:schauder-one}};
\node[head] (c0) at (\xc,\ya)
  {Superlinear, $\mu>k-1$\\ Prop.~\ref{prop:schauder-superlinear}};
\node[head] (d0) at (\xd,\ya)
  {Exceptional, $\mu<k-1$\\ Prop.~\ref{prop:schauder-exceptional}};
\node[box] (a1) at (\xa,\yb)
  {$\mathscr L_0z_0=r^{-1}f_0$\\ radial dimension $k$};
\node[box] (b1) at (\xb,\yb)
  {$\mathscr L_1z_1=r^{-2}f_1$\\ radial dimension $k+2$};
\node[box] (c1) at (\xc,\yb)
  {$(L-\mathsf A_>)\,q_>=f_>$\\ $\mathsf A_>\geq a_*>0$};
\node[box] (d1) at (\xd,\yb)
  {$(L+c_\beta)\,q_\beta=f_\beta$\\ $c_\beta=k-1-\mu_\beta>0$};
\node[box] (a2) at (\xa,\yc)
  {$z_0$ bounded, and weak\\ form across the spine};
\node[box] (b2) at (\xb,\yc)
  {$z_1$ bounded, and weak\\ form across the spine};
\node[box] (c2) at (\xc,\yc) {$q_>$ bounded};
\node[box] (d2) at (\xd,\yc) {$q_<$ bounded};
\node[box] (a3) at (\xa,\yd)
  {subtract $\dfrac{r}{k-1}\,S_rf_0|_{r=0}$};
\node[box] (b3) at (\xb,\yd)
  {no lifting:\\ $f_1|_{r=0}=0$ is forced};
\node[box] (c3) at (\xc,\yd)
  {subtract $-\mathsf A_>^{-1}S_rf_>|_{r=0}$};
\node[box] (d3) at (\xd,\yd)
  {subtract $c_\beta^{-1}S_rf_\beta|_{r=0}$};
\node[box, minimum height=14mm] (a4) at (\xa,\ye)
  {Poisson equation for\\ $z_0(|x|,y)$ in $\R^k\times\R^n$};
\node[box, minimum height=14mm] (b4) at (\xb,\ye)
  {Poisson equation for\\ $x\,z_1(|x|,y)$ in $\R^k\times\R^n$};
\node[box, minimum height=14mm] (c4) at (\xc,\ye)
  {barrier $r^\alpha$, $\alpha<\alpha_{\rm sp}$;\\ interior estimate uniform
   in the spectrum of $\mathsf A_>$};
\node[box, minimum height=14mm] (d4) at (\xd,\ye)
  {blow-up at the spine\\ and a Liouville lemma};
\node[box] (a5) at (\xa,\yf)
  {$\partial_rz_0|_{r=0}=\dfrac{f_0|_{r=0}}{k-1}$};
\node[box] (b5) at (\xb,\yf)
  {$rDz_1|_{r=0}=0$,\\ $r^2D^2z_1|_{r=0}=0$};
\node[box] (c5) at (\xc,\yf)
  {$q_>|_{r=0}=-\mathsf A_>^{-1}f_>|_{r=0}$};
\node[box] (d5) at (\xd,\yf)
  {$q_\beta|_{r=0}=\dfrac{f_\beta|_{r=0}}{c_\beta}$};
\foreach \c in {a,b,c,d}{
  \foreach \i/\j in {0/1,1/2,2/3,3/4,4/5}{
    \draw[arr] (\c\i) -- (\c\j);
  }
}
\node[row] at (-1.95,\yb) {equation};
\node[row] at (-1.95,\yc) {selected by};
\node[row] at (-1.95,\yd) {lifting};
\node[row] at (-1.95,\ye) {remainder};
\node[row] at (-1.95,\yf) {trace};
\end{tikzpicture}%
}
\caption{The four blocks of the linear estimate
\eqref{eq:analytic-combined-schauder}, and the common pattern of their
proofs in \cref{sec:core-schauder}.  Here $q=z_H/r$,
$L=r^2(\partial_{rr}+\Delta_y)+(k+1)r\partial_r$, and $S_r$ is the
mollification in $y$ at scale $r$.  In each block the equation holds for
$r>0$ and no datum is prescribed at the spine: the solution is selected
by its boundedness and, for the two low modes, by the weak form of the
equation across the spine.  The trace of the source is removed by an
explicit lifting, the remainder is estimated, and the trace of the
solution at the spine is then read off from the equation.}
\label{fig:blocks}
\end{figure}

The proof in \cref{sec:core-schauder} combines
\cref{prop:schauder-zero,prop:schauder-one,prop:schauder-superlinear,prop:schauder-exceptional};
\cref{fig:blocks} summarizes these four statements and the common
pattern of their proofs.
The estimate is invariant under axial translations and the dilation
\begin{align}
 Z(r,y)&\longmapsto
 \bigl(\rho^{-1}z_H,\rho^{-1}z_0,z_1\bigr)
                 (\rho r,y_0+\rho y).
 \label{eq:analytic-dilation}
\end{align}
In a cylinder of radius $\rho$, the H\"older norms are consequently
scaled as $\|\cdot\|_\infty+\rho^\alpha[\cdot]_\alpha$, and the
lower-order term is multiplied by $\rho^{-1}$.

\subsection{Ingredient 3: localized estimates in the spine variables}
The following estimate retains only one inverse power of the distance
between the domains.  This is what makes the factorial bounds of
\cref{subsec:analytic-factorial} possible: each tangential derivative
costs one factor $(R'-R)^{-1}$, and no more.  The estimate is proved
in \cref{sec:minimal-localization}.  The proof splits a difference
quotient in $y$ into its mollification at the scale $d=R'-R$, which is
estimated directly, and a remainder, which is small in the anchor norm.
The remainder is estimated by the fixed-domain estimate, rescaled to
cylinders of radius comparable to $d$ centered at the points of the
spine, and by interior estimates away from the spine; see
\cref{fig:localization}.

\leanproof{Analyticity/SpineLocalization/TangentialLocalizationEstimate}{20}
\begin{lemma}[Localization in the spine variables]
\label{lem:analytic-one-derivative}
Let $1/2\leq R<R'\leq1$, $d=R'-R$, and let $Z$ solve
\eqref{eq:block-system} with source $F$ on $\Omega_{R'}$.
Assume the admissibility conditions of
\cref{prop:minimal-fixed-estimate} on $\Omega_{R'}$, with the weak
identities tested against functions supported in
$[0,R')\times B^n_{R'}$, and $\|Z\|_{\X(R')}<\infty$.
For $0<|t|<d/8$, put
\begin{align}
 \Dq{t}{j}Z(r,y)&:=\frac{Z(r,y+te_j)-Z(r,y)}{t}.
 \label{eq:analytic-difference-quotient}
\end{align}
Then
\begin{align}
 \|\Dq{t}{j}Z\|_{\X(R)}
 &\leq C\|\Dq{t}{j}F\|_{\Y(R'-d/4)}
                  +\frac{C}{d}\|Z\|_{\X(R')}.
 \label{eq:analytic-difference-localization}
\end{align}
In particular, whenever $\partial_{y_j}F\in\Y(R')$,
\begin{align}
 \|\partial_{y_j}Z\|_{\X(R)}
 &\leq C\|\partial_{y_j}F\|_{\Y(R')}
                  +\frac{C}{R'-R}\|Z\|_{\X(R')}.
 \label{eq:analytic-derivative-localization}
\end{align}
The constant is independent of $R,R',t$.
\end{lemma}

\subsection{Deduction of the minimal-submanifold theorem}
\label{subsec:deduction-minimal}
We use only the preceding ingredients to obtain factorial bounds,
then recover the singular graph and the actual tangent-cylindrical-cone
parameters from the analytic traces.  In particular,
\cref{cor:minimal-initial-control} supplies the initial smallness,
\cref{prop:projected-pde} supplies the analytic quadratic source, and
\cref{lem:analytic-one-derivative} supplies the derivative estimate.

\subsubsection{Factorial estimates by Cauchy majorization}
\label{subsec:analytic-factorial}

For the fixed admissible $s,\alpha$, we prove the tangential derivative
bounds below under a smallness threshold
$\varepsilon\leq\varepsilon_A(s,\alpha)\leq\varepsilon_0$.
The threshold and the constant in the final bound depend only on the
model, the class, $s$, and $\alpha$.

The argument has three steps.  We first record the bounds on the
derivatives of the nonlinearity $\mathcal Q$ which follow from its
analyticity.  We then show, by difference quotients, that all the
tangential derivatives of $U$ have finite norm on smaller cylinders;
this step gives no control on the growth of the constants with the
order of differentiation.  Finally, we derive a recurrence for suitably
weighted norms of the derivatives, and we compare it with the
recurrence satisfied by the Taylor coefficients of the solution of a
scalar analytic equation.

\emph{Bounds on the nonlinearity.}
The analyticity of $\mathcal Q$, the Sobolev product estimates on
$\G$, and \eqref{eq:mixed-q-norm} give constants $C_1,\Lambda$
such that, uniformly for $R\leq1$ and $\nu\geq1$,
\begin{align}
 \|D^\nu\mathcal Q[U](Z_1,\ldots,Z_\nu)\|_{\Y(R)}
 &\leq C_1\Lambda^\nu\nu!
                   \prod_{a=1}^\nu\|Z_a\|_{\X(R)},
 \label{eq:analytic-composition-bound}\\
 \|D\mathcal Q[U]Z\|_{\Y(R)}
 &\leq C_1\varepsilon\|Z\|_{\X(R)}.
 \label{eq:analytic-small-linearization}
\end{align}
To see the factorial in the first line, complexify the analytic
dependence on a fixed ball about zero and apply Cauchy's formula on a
smaller ball.  Cauchy's formula bounds the homogeneous polynomial
$Z\mapsto D^\nu\mathcal Q[U](Z,\ldots,Z)$; by polarization, the norm
of the corresponding symmetric $\nu$-linear map is larger by at most
$\nu^\nu/\nu!\leq e^\nu$.  The H\"older product inequality gives the
same bound for functions of $(r,y)$: the H\"older seminorm involves one
more derivative of $\mathcal Q$, which costs a factor
$(\nu+1)\Lambda\leq(2\Lambda)^\nu$.  These factors are absorbed by
increasing $\Lambda$.
The second line also uses $D\mathcal Q[0]=0$ and
\eqref{eq:analytic-initial-bound}.  In particular, the occurrence
of second derivatives in the nonlinearity causes no loss: the
term containing the highest tangential derivative of $U$ has a small
coefficient and will be absorbed.

\emph{Justifying the tangential differentiations.}
We induct on $p$, assuming the $\X$ bounds through order $p-1$
on a fixed larger cylinder.  For $|\gamma|=p-1$, set
\begin{align*}
 W_t&:=\Dq{t}{j}D_y^\gamma U.
\end{align*}
The differentiated equation holds in distributions.  The integral
difference formula for $p=1$, or the chain rule for $p>1$, together
with \eqref{eq:analytic-composition-bound},
\eqref{eq:analytic-small-linearization} and
\cref{lem:analytic-one-derivative}, gives
\begin{align}
 \|W_t\|_{\X(R)}
 &\leq C\varepsilon\|W_t\|_{\X(R')}
       +\frac{C_p}{R'-R},
 &R'-R&>8|t|.
 \label{eq:analytic-finite-order-iteration}
\end{align}
Here $C$ is independent of $p$, and $C_p$ depends only on the
lower-order bounds on the fixed larger cylinder.  Enlarge $C_p$
to include the elementary difference-quotient bound below; it is
independent of $t$ and the intermediate radii.

Choose $C\varepsilon<1/4$.  Fix $R$ and $d>0$ independently of $t$,
with $1/2\leq R<R+d<1$ within the larger cylinder.  The sequence of
radii is fixed as well; for each $0<|t|<d/32$, choose the stopping
index $m=m(t)\geq1$ so that
\begin{align*}
 R_\ell&:=R+d(1-2^{-\ell}),
 &\ell&\geq0,\\
 16|t|&\leq 2^{-m}d<32|t|,\\
 R_{\ell+1}-R_\ell&=2^{-\ell-1}d\geq2^{-m}d>8|t|,
 &0&\leq\ell<m.
\end{align*}
The terminal bound and iteration of
\eqref{eq:analytic-finite-order-iteration} give
\begin{align*}
 \|W_t\|_{\X(R_m)}
 &\leq\frac{2}{|t|}\|D_y^\gamma U\|_{\X(R+d)}
 \leq\frac{C_p}{|t|},\\
 \|W_t\|_{\X(R)}
 &\leq(C\varepsilon)^m\|W_t\|_{\X(R_m)}
       +\frac{2C_p}{d}\sum_{\ell=0}^{m-1}(2C\varepsilon)^\ell\\
 &\leq\frac{C_p}{d}\left(
       32(2C\varepsilon)^m
       +2\sum_{\ell=0}^{m-1}(2C\varepsilon)^\ell\right)
 \leq\frac{36C_p}{d}.
\end{align*}
As $t\to0$, only $m(t)$ increases; $R$, $d$ and $C_p$ remain fixed.
Since the slice is smooth for $r>0$, the weighted derivatives of $W_t$
converge pointwise there as $t\to0$.  The uniform bound and lower
semicontinuity of the supremum and of the H\"older quotients
therefore give
\begin{align*}
 \sup_{0<|t|<d/32}\|W_t\|_{\X(R)}&\leq\frac{36C_p}{d},\\
 \|D_{y_j}D_y^\gamma U\|_{\X(R)}
 &\leq\liminf_{t\to0}\|W_t\|_{\X(R)}
 \leq\frac{36C_p}{d}<\infty.
\end{align*}
This closes the induction.  Projections and the weak low-mode identities
are preserved under tangential differentiation.  The mixed bounds
control the normalized high component and $B$; the preceding $DA$
bound controls positive-order derivatives of $A$.  Thus the
Schauder estimates below remain applicable.

\emph{The coefficient recurrence.}
Put
\begin{align}
 N_p(R)&:=\max_{|\beta|=p}\|D_y^\beta U\|_{\X(R)},
 &p&\geq0.
 \label{eq:analytic-Np}
\end{align}
For $|\beta|=p\geq1$, separate the highest derivative in the source:
\begin{align}
 D_y^\beta\mathcal Q[U]
 &=D\mathcal Q[U]D_y^\beta U+\mathcal R_\beta,
 \label{eq:analytic-source-remainder}\\
 \frac{\|\mathcal R_\beta\|_{\Y(R)}}{p!}
 &\leq C_1\sum_{\nu=2}^p\Lambda^\nu
       \sum_{\substack{j_1+\cdots+j_\nu=p\\j_a\geq1}}
             \prod_{a=1}^\nu\frac{N_{j_a}(R)}{j_a!}.
 \label{eq:analytic-remainder-majorant}
\end{align}
The remainder is zero when $p=1$.  Formula
\eqref{eq:analytic-remainder-majorant} is the coefficient formula
for composing Taylor series: the factor $1/\nu!$ cancels the
$\nu!$ in \eqref{eq:analytic-composition-bound}.  Grouping the
multiindices by their lengths introduces no further loss, since
\begin{align}
 \sum_{\substack{\gamma_1+\cdots+\gamma_\nu=\beta\\
                         |\gamma_a|=j_a}}
       \frac{\beta!}{\gamma_1!\cdots\gamma_\nu!}
 &=\frac{p!}{j_1!\cdots j_\nu!}.
 \label{eq:analytic-multinomial-identity}
\end{align}

Apply \eqref{eq:analytic-derivative-localization} to
$D_y^{\beta-e_j}U$, with any $j$ for which $\beta_j>0$.
Equations \eqref{eq:analytic-small-linearization} and
\eqref{eq:analytic-source-remainder} yield
\begin{align}
 N_p(R)
 &\leq C\varepsilon N_p(R')+\frac{C}{R'-R}N_{p-1}(R')
            +C\max_{|\beta|=p}\|\mathcal R_\beta\|_{\Y(R')}.
 \label{eq:analytic-Np-recurrence}
\end{align}
Only one inverse power of the distance between the domains appears.
This is the point of \cref{lem:analytic-one-derivative}.

\begin{figure}[tbp]
\centering
\begin{tikzpicture}[font=\footnotesize, >={Stealth[length=4pt]},
  brace/.style={decorate, decoration={brace, amplitude=4pt}}]
\begin{scope}
 \draw[thick] (-0.4,0) -- (8.0,0);
 \foreach \x/\l in {0/{1/2}, 1.5/{R}, 3.5/{R'}, 7.5/{3/4}}{
   \draw (\x,0.12) -- (\x,-0.12) node[below] {$\l$};
 }
 \draw[brace] (1.5,0.25) -- node[above=4pt]
   {$R'-R=\frac{d}{p+1}$} (3.5,0.25);
 \draw[brace] (3.5,0.25) -- node[above=4pt]
   {$\frac34-R'=\frac{p}{p+1}\,d$} (7.5,0.25);
 \draw[brace] (7.5,-0.62) -- node[below=4pt] {$d=3/4-R$} (1.5,-0.62);
 \node[anchor=west, align=left] at (8.1,0)
   {$N_p(R)$ is estimated\\ by $N_p(R')$, $N_{p-1}(R')$};
\end{scope}
\begin{scope}[yshift=-2.9cm]
 \draw[thick] (-0.4,0) -- (7.0,0);
 \foreach \x/\l in {0/{R=R_0},3.2/{R_1},4.8/{R_2},5.6/{R_3},6.4/{R+d}}{
   \draw (\x,0.12) -- (\x,-0.12) node[below] {$\l$};
 }
 \foreach \x in {6.0,6.2,6.3}{ \draw (\x,0.08) -- (\x,-0.08); }
 \draw[brace] (0,0.25) -- node[above=4pt] {$d/2$} (3.2,0.25);
 \draw[brace] (3.2,0.25) -- node[above=4pt] {$d/4$} (4.8,0.25);
 \draw[brace] (4.8,0.25) -- node[above=4pt] {$d/8$} (5.6,0.25);
 \node[anchor=south west] at (5.65,0.3) {$\cdots$};
 \node[anchor=west, align=left] at (7.1,0)
   {stop at $R_m$, where\\ $2^{-m}d$ is comparable to $|t|$};
\end{scope}
\end{tikzpicture}
\caption{Choices of radii in \cref{subsec:analytic-factorial}.  Top:
in the coefficient recurrence, $N_p(R)$ is estimated on the
intermediate radius $R'=R+d/(p+1)$, where $d=3/4-R$.  This costs the
factor $(R'-R)^{-1}=(p+1)/d$, while the weight $(3/4-R)^p$ in $a_p$
changes by at most the factor $(1+1/p)^p\leq e$.  Bottom: in the
finite-order argument, \eqref{eq:analytic-finite-order-iteration} is
iterated over the radii $R_\ell=R+d(1-2^{-\ell})$, with gaps
$d/2,d/4,\ldots$, up to the index $m$ at which $2^{-m}d$ is comparable
to $|t|$; the factors $(C\varepsilon)^\ell$ compensate the losses
$2^{\ell+1}/d$.}
\label{fig:radii}
\end{figure}
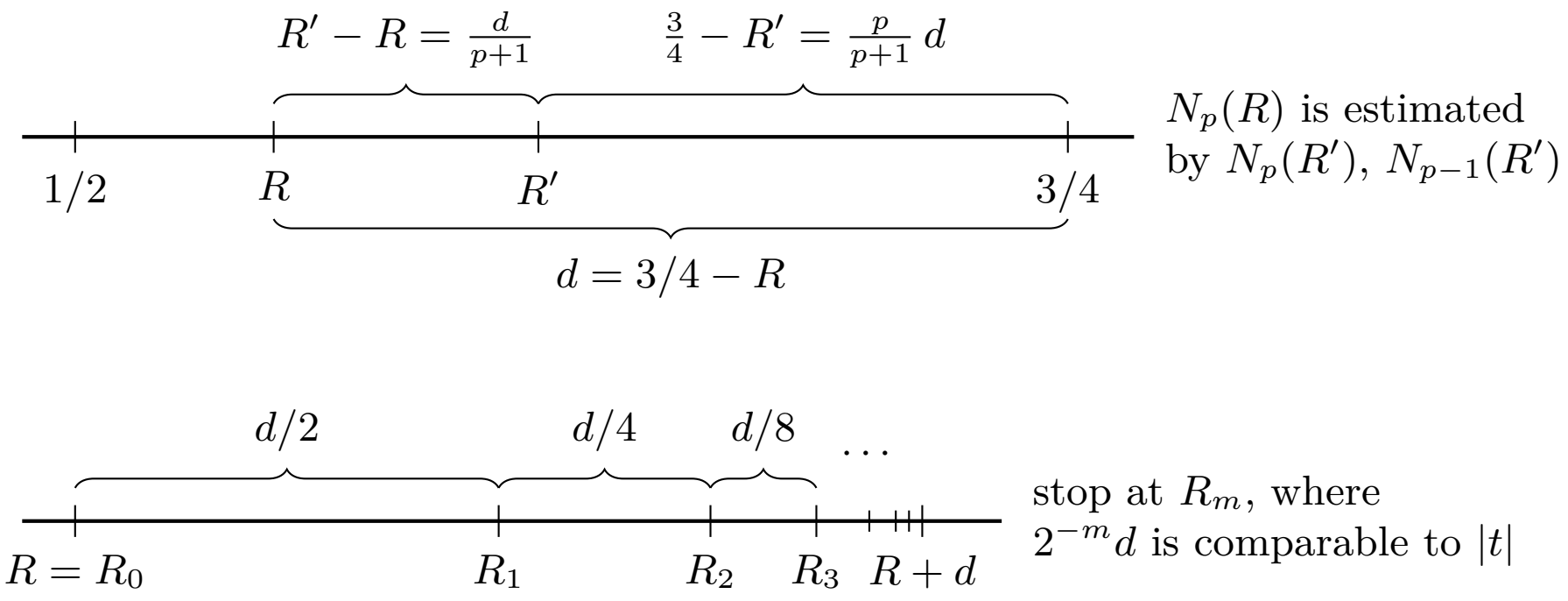

To keep track of this loss, set
\begin{align}
 a_0&:=N_0(3/4),
 &a_p&:=\sup_{1/2\leq R<3/4}
           \frac{(3/4-R)^p}{p!}N_p(R)\quad(p\geq1).
 \label{eq:analytic-weighted-coefficients}
\end{align}
These numbers are finite by the preceding finite-order argument,
and $a_0\leq C_0\varepsilon$.  The weight $(3/4-R)^p$ compensates the
$p$ losses of one power of the distance from the radius $3/4$, so that
the recurrence satisfied by the numbers $a_p$ will have constants
independent of $p$, while the factor $1/p!$ makes them comparable with
Taylor coefficients.  For $p\geq1$ and
$1/2\leq R<3/4$, choose (see the top of \cref{fig:radii})
\begin{align*}
 R'&=R+\frac{3/4-R}{p+1},
 &\frac34-R'&=\frac{p}{p+1}\left(\frac34-R\right)>0.
\end{align*}
Thus $R<R'<3/4$, so $R'$ remains in the range of the supremum.
The bounds
\begin{align}
 \left(\frac{3/4-R}{3/4-R'}\right)^p
 &=\left(1+\frac1p\right)^p\leq e,\notag\\
 \frac{(3/4-R)^p}{p(R'-R)(3/4-R')^{p-1}}&\leq e
 \label{eq:analytic-distance-bounds}
\end{align}
show, after multiplication of \eqref{eq:analytic-Np-recurrence}
by $(3/4-R)^p/p!$, that the first term is at most
$eC\varepsilon a_p$.  For $p=1$, use $N_0(R')\leq a_0$ in
the second term.  Using \eqref{eq:analytic-remainder-majorant},
taking the supremum over $1/2\leq R<3/4$, and then absorbing
$eC\varepsilon a_p$ after decreasing $\varepsilon_A(s,\alpha)$
so that $eC\varepsilon\leq1/2$, we obtain
\begin{align}
 a_p&\leq C_2a_{p-1}
       +C_2\sum_{\nu=2}^p\Lambda^\nu
        \sum_{\substack{j_1+\cdots+j_\nu=p\\j_a\geq1}}
                       a_{j_1}\cdots a_{j_\nu}.
 \label{eq:analytic-scalar-recurrence}
\end{align}

It remains to show that the numbers $a_p$ grow at most geometrically.
To majorize this recurrence, consider the scalar equation
\begin{align}
 H&=C_2t(1+H)
       +C_2\frac{a_0\Lambda^2H^2}{1-a_0\Lambda H},
 &H(0)&=0.
 \label{eq:analytic-majorant-equation}
\end{align}
For $a_0$ and $|t|$ sufficiently small, the right-hand side maps
$|H|\leq1$ into itself and is a contraction there, uniformly in
$a_0$.  Its iterates starting at zero are holomorphic and converge
uniformly.  Hence $H$ is holomorphic and bounded by one on a fixed
disc $|t|<t_*$, independently of $\varepsilon$.

The Taylor coefficients of $H$ are nonnegative.  Multiplying
\eqref{eq:analytic-majorant-equation} by $a_0$ shows that the
coefficients of $a_0H$ satisfy
\eqref{eq:analytic-scalar-recurrence} with equality.  Since the
coefficient of order $p$ depends only on lower-order coefficients,
induction and Cauchy's estimate on $|t|=t_*/2$ give
\begin{align}
 a_p&\leq a_0\frac{H^{(p)}(0)}{p!}
       \leq a_0(2/t_*)^p,\notag\\
 N_p(1/2)&\leq4^p p!\,a_p
                \leq C_0\varepsilon(8/t_*)^p p!.
 \label{eq:analytic-factorial-bound}
\end{align}
This comparison also includes $a_0=0$: the recurrence then gives
$a_p=0$ for every $p$.  Enlarging one constant, we obtain
\begin{equation}
 \|D_y^\beta(h,A,B)\|_{\X_{\alpha,s}(1/2)}
 \leq\varepsilon C^{|\beta|+1}|\beta|!
 \qquad(\beta\in\N_0^n).
 \label{eq:tangential-factorial-bound}
\end{equation}

\subsubsection{Analytic traces and tangent cylindrical cones}
\label{subsec:analytic-traces}
\begin{figure}[htbp]
\centering
\begin{tikzpicture}[
  font=\scriptsize,
  box/.style={draw, rounded corners=2pt, align=flush center,
    text width=3.2cm, inner sep=3pt, fill=white, minimum height=13mm},
  arr/.style={-{Stealth[length=4pt]}, semithick},
  lab/.style={font=\scriptsize\itshape, inner sep=2pt}]
\def\xa{0}\def\xb{4.45}\def\xc{8.9}
\node[box] (b1) at (\xa,0)
  {traces at the spine\\[1pt]
   $\Phi_0$,\quad $\partial_rA|_{r=0}$,\quad $B_0$,\quad $\chi_0$};
\node[box] (b2) at (\xb,0)
  {horizontal link\\[1pt]
   $\Xi_y=\partial_rA|_{r=0}+\Theta(B_0,\cdot)$\\
   $\qquad{}+\mathcal P_{B_0}\chi_0$};
\node[box] (b3) at (\xc,0)
  {straightened link $\psi_y$:\\[1pt]
   $(I+L_yL_y^T)^{-1/2}\,\Xi_y$,\\ normalized to unit length};
\node[box] (b4) at (\xc,-2.1)
  {image of $\psi_y$: a minimal link\\[1pt]
   $\psi_y(\G)=\Theta(b_y,\G)$};
\node[box] (b5) at (\xb,-2.1)
  {area moments\\[1pt]
   $\mu(\psi_y)=\mu(\Theta(b_y,\cdot))$};
\node[box, very thick] (b6) at (\xa,-2.1)
  {$b_y$ and\\[1pt] $\lambda(\K_y)=(D\Phi_0(y),b_y)$};
\draw[arr] (b1) -- node[lab, above] {\eqref{eq:cylinder-slice}} (b2);
\draw[arr] (b2) -- node[lab, above] {\eqref{eq:horizontal-tangent-section}} (b3);
\draw[arr] (b3) -- node[lab, right] {\eqref{eq:analytic-straightened-link}} (b4);
\draw[arr] (b4) -- node[lab, above] {\eqref{eq:analytic-polynomial-moments}} (b5);
\draw[arr] (b5) -- node[lab, above] {\eqref{eq:analytic-moment-inverse}} (b6);
\end{tikzpicture}
\caption{From the traces of the slice to the parameters of the tangent
cylindrical cone, in \cref{subsec:analytic-traces}.  The traces give the
horizontal section of $\K_y$, which is a stretched cone, as in
\cref{fig:tilted-cylinder}.  Undoing the stretch, with
$L_y=D\Phi_0(y)$, gives a parametrization $\psi_y$ of the minimal link
of the cross-section of $\K_y$.  The parameter $b_y$ of this link is
recovered from finitely many area moments, which depend only on the
image of $\psi_y$ and whose dependence on $b$ is invertible.  Every
arrow is an analytic map, so $y\mapsto\lambda(\K_y)$ is analytic.}
\label{fig:reconstruction}
\end{figure}
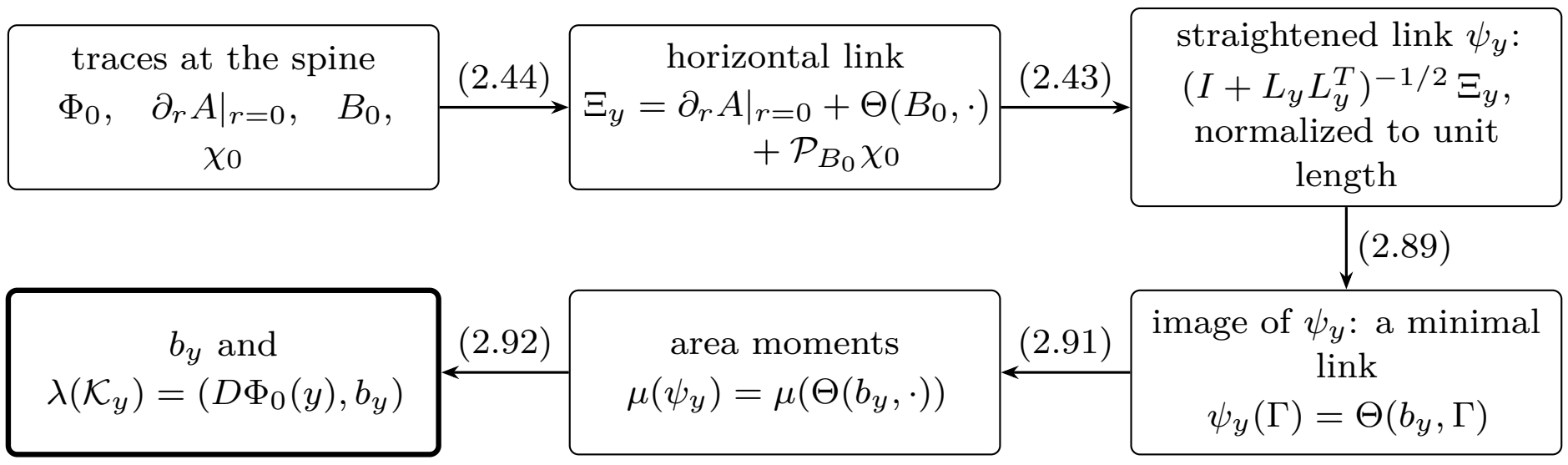

We first prove that the traces of the slice on the spine are analytic,
and then we use them to identify the tangent cylindrical cone and its
parameters analytically in $y$.  Since a tilt in the tangential
direction $y$ changes the horizontal section slightly, and with it the
nearby cone chosen by the slice, some argument is needed to show that
the parameters of the tangent cylindrical cone are analytic in $y$.  The steps
of this argument are summarized in \cref{fig:reconstruction}.

\emph{Analyticity of the spine traces.}
The weighted derivatives in \eqref{eq:normalized-jet}, applied to every
axial derivative of $U$, extend continuously to
the spine in their stated angular Sobolev spaces.  Write
\begin{align}
 B_0(y)&:=B(0,y),
 &\chi_0(y)&:=(h/r)(0,\cdot,y).
 \label{eq:analytic-spine-traces}
\end{align}
Also $A(r,y)\to\Phi_0(y)$ uniformly, by
\eqref{eq:slice-smallness}.  Taking traces in
\eqref{eq:analytic-factorial-bound} gives, for $p=|\gamma|$ and a
fixed $L\geq1$, with all supremum norms taken over $B_{1/2}$,
\begin{align}
 \|D_y^\gamma\partial_rA(0,\cdot)\|_\infty
 +\|D_y^\gamma B_0\|_\infty
 +\|D_y^\gamma\chi_0\|_{L^\infty(H^{s+2})}
 &\leq C\varepsilon L^p p!,
 \label{eq:analytic-trace-factorials}\\
 \|D_y^\gamma\Phi_0\|_\infty
 &\leq C\varepsilon L^{p-1}(p-1)!
       \qquad(p\geq1).
 \label{eq:analytic-spine-factorials}
\end{align}
These factorial bounds imply real analyticity directly:
Taylor's formula along the segment from $y$ to $y+z$ bounds the
remainder after order $p$ by
$C\varepsilon(L|z|_1)^{p+1}$.  It tends to zero for $L|z|_1<1$,
provided the segment stays in the domain.  This argument also
applies in $H^{s+2}(\G)$, so $\chi_0$ is analytic with values in
that space.

\emph{Identifying the tangent cylindrical cone.}
The annular comparison \eqref{eq:analytic-annular-jet} identifies
the traces with the slice of the unique tangent cylindrical cone:
\begin{align}
 \partial_rA(0,y)&=a_{\K_y},
 &B_0(y)&=\beta_{\K_y},
 &\chi_0(y)&=\chi_{\K_y}.
 \label{eq:analytic-trace-identification}
\end{align}
In particular, $B_0(y)$ need not equal $b_y$ when the cylindrical cone is
tilted.  To recover the latter parameter, put $L_y=D\Phi_0(y)$
and use the analytic family and normal identifications from
\cref{app:lem:analytic-link-family} to form
\begin{align}
 \Xi_y(\theta)
 &:=\partial_rA(0,y)+\Theta(B_0(y),\theta)
                +\mathcal P_{B_0(y)}(\theta)\chi_0(y,\theta),
 \label{eq:analytic-horizontal-link}\\
 \K_y
 &=\{(L_y\eta+r\Xi_y(\theta),\eta):
                 r\geq0,\ \theta\in\G,\ \eta\in\R^n\}.
 \label{eq:analytic-cylinder-reconstruction}
\end{align}
The second identity follows from \eqref{eq:cylinder-slice} and
the definition of the slice parametrization.  Straightening the
horizontal section as in \eqref{eq:horizontal-tangent-section}
and normalizing its radius gives
\begin{align}
 \psi_y(\theta)
 &:=\frac{(I+L_yL_y^T)^{-1/2}\Xi_y(\theta)}
              {|(I+L_yL_y^T)^{-1/2}\Xi_y(\theta)|},
 &\psi_y(\G)&=\Theta(b_y,\G).
 \label{eq:analytic-straightened-link}
\end{align}
The map $y\mapsto\psi_y$ is analytic into $C^1(\G)$: the traces
are analytic, $H^{s+2}$ embeds continuously into $C^1$, and all
operations in \eqref{eq:analytic-straightened-link} are analytic
near the model.  Each $\psi_y$ is an embedding close to the
inclusion of $\G$.

It remains to recover $b_y$ analytically from this parametrized
link, independently of its parametrization.  Choose a basis
$e_1,\ldots,e_d$ of $V_1$.  There are ambient polynomials
$p_1,\ldots,p_d$ for which the following matrix is invertible:
\begin{align}
 \left(\int_\G\langle\nabla p_i,\mathcal I_1e_j\rangle
       \,d\HH^{k-1}\right)_{i,j=1}^d.
 \label{eq:analytic-moment-matrix}
\end{align}
To construct them, first choose smooth functions
whose restrictions to $\G$ vanish and whose normal gradients
there equal $\mathcal I_1e_i$.  Their matrix is the Gram matrix
of these fields; approximation in $C^1$ on a compact neighborhood
by polynomials preserves invertibility.

For a $C^1$ embedding $\psi$ near the inclusion, define the
polynomial area moments
\begin{align}
 \mu_i(\psi)
 &:=\int_\G p_i(\psi)\,
       \sqrt{\det(g_\G^{-1}\psi^*g_{\rm eucl})}\,d\HH^{k-1},
 &i&=1,\ldots,d.
 \label{eq:analytic-polynomial-moments}
\end{align}
The map $\mu=(\mu_1,\ldots,\mu_d)$ is analytic and depends only
on the embedded image.  Since $\mathcal I_1e_j$ is normal to
$\G$ in the sphere and $\G$ is minimal there, its first area
variation vanishes pointwise.  Differentiation under the integral
therefore gives
\begin{align}
 \left.\frac{\partial}{\partial b_j}
       \mu_i(\Theta(b,\cdot))\right|_{b=0}
 &=\int_\G\langle\nabla p_i,\mathcal I_1e_j\rangle\,d\HH^{k-1}.
 \label{eq:analytic-moment-inverse}
\end{align}
Thus the map $b\mapsto\mu(\Theta(b,\cdot))$ has an invertible
derivative at $0$ and admits a local analytic inverse.
By \eqref{eq:analytic-straightened-link},
\begin{align}
 \mu(\Theta(b_y,\cdot))&=\mu(\psi_y),
 &\lambda(\K_y)&=(D\Phi_0(y),b_y).
 \label{eq:analytic-cylinder-parameters}
\end{align}
Applying this inverse to $\mu(\psi_y)$ shows that $b_y$, and
hence $\lambda(\K_y)$, depend analytically on $y$.
If $V_1=\{0\}$, the moment construction is unnecessary and $b_y=0$.

\begin{proof}[Completion of the proof of \cref{thm:introduction-main}]
For the qualitative assertions, fix one admissible $s,\alpha$
and decrease the standing smallness constant as above.  The
spine is analytic by \eqref{eq:analytic-spine-factorials}, and
\eqref{eq:analytic-cylinder-parameters} proves analytic dependence
of its unique centered tangent cylindrical cones.  Undoing the fixed
dilation and using \eqref{eq:slice-coverage} identifies the whole
singular set in the stated smaller neighborhood with the analytic
graph.  The normalizations at the origin and uniqueness of the
tangent cones are those of \cref{prop:Simon-package}.
This proves the theorem.
\end{proof}

\subsection{Tangential analyticity in conormal spaces}
\label{sec:conormal-analyticity}

In this subsection we prove \cref{rem:intro-conormal}, in the fixed
nonlinear slice; the result is not used in the rest of the paper.  The
factorial bounds \eqref{eq:tangential-factorial-bound} control the
tangential derivatives of the slice in a norm of finite order in the
remaining variables: two weighted derivatives in $(r,y)$ and $s+2$
derivatives on the link.  On the other hand,
away from the spine $M$ is smooth, with estimates of every order at the
scale of the distance from the spine.  Interpolating between these two
facts, we show that all the conormal derivatives of the remainder of
the slice are analytic in $y$, with a radius of analyticity which does
not depend on their order.

Using the analytic traces from \cref{subsec:analytic-traces}, set
\begin{align}
 (\chi_0,a_*,B_0)&:=\left.(h/r,\partial_rA,B)\right|_{r=0},\notag\\
 F(r,\theta,y)&:=\bigl(h-r\chi_0,\,
              A-\Phi_0-ra_*,\,r(B-B_0)\bigr).
 \label{eq:conormal-remainder}
\end{align}
The three entries are the remaining heights after removing the
terms of the tangent cylindrical cones.  Conormal differentiation means applying
$r\partial_r$, angular derivatives on $\G$, and derivatives in $y$.

Fix $0<R<1/2$ and $0<\epsilon<\alpha$.  For $\ell\in\N_0$, let
$\mathcal E_\ell$ be the transverse weighted Sobolev space with norm
\begin{equation}
 \|f\|_{\mathcal E_\ell}^2
 :=\sum_{j+a\leq\ell}\int_0^R
 \bigl\|(r\partial_r)^j(r^{-1-\epsilon}f)
       \bigr\|_{H^a(\G)}^2\,\frac{dr}{r}.
 \label{eq:conormal-space}
\end{equation}
For triples, the squared norms of the components are added; the
finite-dimensional components are viewed as constant in $\theta$.
The space $C_b^\infty((0,R)\times\G)$ consists of sections for which
all the transverse conormal seminorms
\[
 p_m(g):=\sum_{j+a\leq m}
 \bigl\|(r\partial_r)^j\nabla_\G^a g\bigr\|_{L^\infty},
 \qquad m\in\N_0,
\]
are finite.  For a closed real cube $Q$, write
\[
 Q_\rho:=\{z\in\mathbb C^n:\dist_\infty(z,Q)<\rho\}.
\]
The following proposition says that all the conormal derivatives of
the weighted remainder $G=r^{-1-\epsilon}F$ satisfy factorial bounds in
the tangential variables, with a radius $\rho$ which does not depend on
their order $m$.

\begin{proposition}[Tangentially analytic conormal data]
\label{prop:conormal-analyticity}
Under the hypotheses of \cref{thm:introduction-main}, with the
normalization and smallness used above, let $Q\Subset B^n_{1/2}$ be
a closed cube and set $G=r^{-1-\epsilon}F$.
There exist $\rho>0$ and finite constants $C_m$, $m\in\N_0$, such that
for every $m\in\N_0$ and $\beta\in\N_0^n$,
\begin{equation}
 \sup_{y\in Q}\sum_{j+a\leq m}
 \bigl\|(r\partial_r)^j\nabla_\G^aD_y^\beta G(\cdot,y)\bigr\|_{L^\infty}
 \leq C_m\varepsilon(2/\rho)^{|\beta|}\beta!.
 \label{eq:conormal-tangential-bounds}
\end{equation}
The radius $\rho$ depends only on $Q,R,\epsilon$ and the fixed model,
class, $s$, and $\alpha$; $C_m$ may additionally depend on $m$.
Neither depends on $\beta$ or the closeness parameter $\varepsilon$.
\end{proposition}

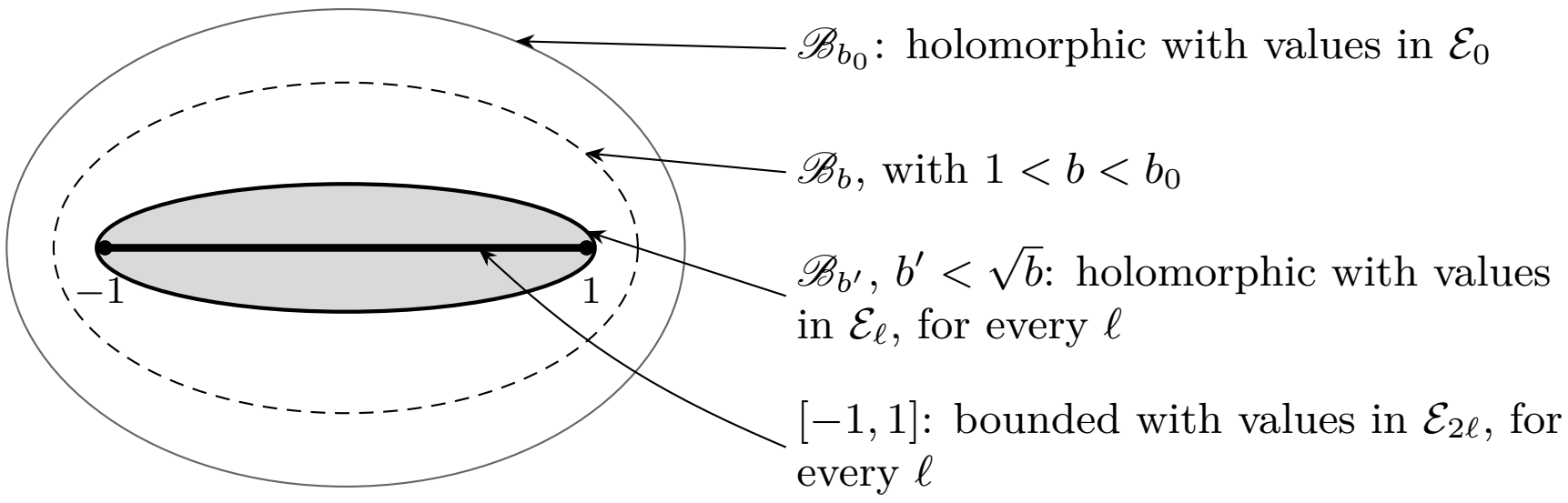
\begin{figure}[htbp]
\centering
\begin{tikzpicture}[font=\footnotesize, >={Stealth[length=4pt]},
  note/.style={align=flush left, text width=5.6cm, inner sep=2pt,
    anchor=west}]
\begin{scope}[scale=1.75]
 \draw[black!60] (0,0) ellipse (1.4083 and 0.9917);
 \draw[densely dashed] (0,0) ellipse (1.2132 and 0.6868);
 \filldraw[fill=black!15, draw=black, thick] (0,0)
   ellipse (1.0346 and 0.2654);
 \draw[line width=1.6pt] (-1,0) -- (1,0);
 \fill (-1,0) circle (0.9pt) (1,0) circle (0.9pt);
 \node[anchor=north, inner sep=1pt, font=\scriptsize] at (-1.02,-0.1) {$-1$};
 \node[anchor=north, inner sep=1pt, font=\scriptsize] at (1.02,-0.1) {$1$};
 \coordinate (o) at (60:1.4083 and 0.9917);
 \coordinate (m) at (35:1.2132 and 0.6868);
 \coordinate (i) at (15:1.0346 and 0.2654);
 \coordinate (re) at (0.55,0);
\end{scope}
\node[note] (n0) at (3.2,1.45)
  {$\mathscr B_{b_0}$: holomorphic with values in $\mathcal E_0$};
\node[note] (n1) at (3.2,0.55)
  {$\mathscr B_b$, with $1<b<b_0$};
\node[note] (n2) at (3.2,-0.35)
  {$\mathscr B_{b'}$, $b'<\sqrt b$: holomorphic with values in
   $\mathcal E_\ell$, for every $\ell$};
\node[note] (n3) at (3.2,-1.45)
  {$[-1,1]$: bounded with values in $\mathcal E_{2\ell}$, for every
   $\ell$};
\draw[->] (n0.west) -- (o);
\draw[->] (n1.west) -- (m);
\draw[->] (n2.west) -- (i);
\draw[->] (n3.west) to[bend left=10] (re);
\end{tikzpicture}
\caption{The interpolation in the proof of
\cref{prop:conormal-analyticity}, drawn for $n=1$ in the complexified
variable $y$, after rescaling the cube to $[-1,1]$.  The remainder $F$
extends holomorphically to a Bernstein ellipse $\mathscr B_{b_0}$, with
values in the space $\mathcal E_0$ of lowest conormal order, and on the
real segment it is bounded in every space $\mathcal E_{2\ell}$.
Interpolating its Legendre coefficients gives a holomorphic extension
with values in $\mathcal E_\ell$ on every ellipse $\mathscr B_{b'}$
with $b'<\sqrt b$: the ellipse shrinks, but it does not depend on
$\ell$.}
\label{fig:bernstein}
\end{figure}

\begin{proof}
We combine the tangential analytic estimate with ordinary conormal
regularity by interpolation.  The radial H\"older control in
\eqref{eq:tangential-factorial-bound}, after subtracting the traces,
gives
\begin{equation}
 \|D_y^\beta F(r,\cdot,y)\|_{L^2(\G)}
 \leq C\varepsilon L^{|\beta|}|\beta|!\,r^{1+\alpha}.
 \label{eq:conormal-low-analytic}
\end{equation}
For the translation component, use
$A-\Phi_0-ra_*=\int_0^r(\partial_rA(t,y)-a_*(y))\,dt$.
Since $\epsilon<\alpha$, the integral
$\int_0^R r^{2(\alpha-\epsilon)}\,dr/r$ is finite.  Thus
\eqref{eq:conormal-low-analytic} gives an $\mathcal E_0$-valued holomorphic
extension to a fixed complex neighborhood of any slightly larger
cube $Q'\Subset B^n_{1/2}$ containing $Q$.

Next apply the annular comparison of \cref{prop:Simon-package} at
arbitrary order, and transfer it to the slice as in the proof of
\eqref{eq:analytic-annular-jet}.  Freeze the comparison cylindrical cone at
the same $y$ at which the derivatives are evaluated.  Undoing the
radial dilation gives, for every $j,a$,
\[
 \sup_{y\in Q'}
 \|(r\partial_r)^jF(r,\cdot,y)\|_{H^a(\G)}
 \leq C_{j,a}\varepsilon r^{1+\sigma_{\rm S}}.
\]
The zeroth-order translation estimate follows by the same radial
integration.  Since $\epsilon<\alpha<\sigma_{\rm S}$, these estimates
give $\sup_{y\in Q'}\|F(y)\|_{\mathcal E_\ell}\leq C_\ell\varepsilon$ for
every $\ell$, under the same smallness assumption.  Indeed, the
$C^1$ neighborhood and the smaller annular domains in the slice
inversions are fixed once; differentiating the implicit equations
changes only the constants, not these domains or the smallness
threshold.

For completeness, the interpolation can be performed locally without
periodizing in $y$.
The substitution $t=-\log r$ identifies the spaces $\mathcal E_\ell$, after
multiplication by $r^{-1-\epsilon}$, with the usual Sobolev scale on
a half-cylinder.  An extension from the half-cylinder, bounded at
orders $0$ and $2\ell$, gives the interpolation inequality
\begin{equation}
 \|v\|_{\mathcal E_\ell}^2
 \leq C_\ell\|v\|_{\mathcal E_0}
                 \|v\|_{\mathcal E_{2\ell}}.
 \label{eq:conormal-interpolation}
\end{equation}
Applied to differences $F(y)-F(y')$, this also shows continuity in
each $\mathcal E_\ell$, using continuity in $\mathcal E_0$ and the
uniform real-variable bounds in $\mathcal E_{2\ell}$.

Rescale $Q'$ to $[-1,1]^n$.  Let $\mathscr B_b$ denote the product
of the filled Bernstein ellipses with parameter $b>1$, whose
boundaries are $z=(be^{it}+b^{-1}e^{-it})/2$; see \cref{fig:bernstein}.  Choose once
$1<b<b_0$ so that the $\mathcal E_0$-valued extension is bounded on
$\overline{\mathscr B_{b_0}}$.  Expand
$F=\sum_{\nu\in\N_0^n}f_\nu P_\nu$ in orthonormal tensor-product
Legendre polynomials.  Holomorphy on the larger ellipse and
Parseval on the real cube give, respectively,
\[
 \sum_\nu b^{2|\nu|}\|f_\nu\|_{\mathcal E_0}^2
 \leq C\varepsilon^2,
 \qquad
 \sum_\nu\|f_\nu\|_{\mathcal E_{2\ell}}^2
 \leq C_\ell\varepsilon^2.
\]
Coefficientwise interpolation and Cauchy--Schwarz yield
\[
 \sum_\nu b^{|\nu|}\|f_\nu\|_{\mathcal E_\ell}^2
 \leq C_\ell
 \left(\sum_\nu b^{2|\nu|}\|f_\nu\|_{\mathcal E_0}^2\right)^{1/2}
 \left(\sum_\nu\|f_\nu\|_{\mathcal E_{2\ell}}^2\right)^{1/2}
 \leq C_\ell\varepsilon^2.
\]
Fix $1<b'<\sqrt b$, independently of $\ell$.  The normalized
Legendre polynomials satisfy
$|P_\nu(z)|\leq C_n(1+|\nu|)^{n/2}(b')^{|\nu|}$ on
$\overline{\mathscr B_{b'}}$.  Consequently,
\begin{equation}
 \sup_{z\in\overline{\mathscr B_{b'}}}
 \sum_\nu\|f_\nu P_\nu(z)\|_{\mathcal E_\ell}
 \leq C_\ell\varepsilon
 \left(\sum_{\nu\in\N_0^n}(1+|\nu|)^n
             \left(\frac{(b')^2}{b}\right)^{|\nu|}\right)^{1/2}
 <\infty.
 \label{eq:conormal-common-radius}
\end{equation}
The geometric ratio $(b')^2/b<1$ is independent of the conormal
order; the order-dependent constant $C_\ell$ does not affect
convergence.  Thus the same series defines a holomorphic extension
in every $\mathcal E_\ell$ on the same product of ellipses, and agrees
with the original extension in $\mathcal E_0$.
Returning to the original coordinates, choose $\rho>0$ once so that
$\overline{Q_{2\rho}}$ lies inside this product.  Sobolev embedding
on the half-cylinder gives the $C_b^\infty$ bounds, and Cauchy
estimates on polydiscs of radius $\rho/2$ centered at $y\in Q$
give \eqref{eq:conormal-tangential-bounds}.  Neither step requires
an order-dependent reduction of $\rho$.
\end{proof}

The same interpolation argument on $\G$ applies to $\chi_0$, whose
angular derivatives of every order are bounded by its tangent-cylindrical-cone
representation.  Thus the leading data also have a common positive
tangential analytic radius at every angular order.

\begin{proof}[Proof of \cref{rem:intro-conormal}]
The Fr\'echet space used in Mazzeo--Parker's analytic Nash--Moser
argument is, in their notation,
\[
 \mathbb X^{\mu,\sigma,\infty}
 :=\bigcap_{q\geq s_0}
 r^{\mu+2}\underline{e}^{-\sigma_rD_\tau}H_{b,e}^{q,2},
\]
with the same $\sigma$ throughout the intersection
\cite[equation~(12.9) and Section~13]{MazzeoParker26}.
Membership requires finiteness of each exponentially weighted norm
from their Definition~10.10, with no prescribed growth in $q$.
In our local setting, \eqref{eq:conormal-tangential-bounds} gives,
for any fixed $0<\sigma<\rho/2$ and every $m\in\N_0$,
\[
 \sum_{\beta\in\N_0^n}\frac{\sigma^{|\beta|}}{\beta!}
 \sup_{y\in Q}p_m\bigl(D_y^\beta G(\cdot,y)\bigr)
 \leq\frac{C_m\varepsilon}{(1-2\sigma/\rho)^n}<\infty.
\]
Thus the tangential Taylor series converges in every conormal
seminorm at one fixed radius, regardless of the growth of $C_m$.
We use the local version of their holomorphic characterization
\cite[equations~(10.8),~(10.22)]{MazzeoParker26} for the comparison.
Their cone-volume measure is $dV=r^{k-1}\,dr\,d\theta\,dy$ in our
notation.  The $\mathcal E_\ell$ norm is equivalent to the transverse norm in
$r^{\mu+2}H_b^\ell$ with $\mu=k/2-1+\epsilon$.
The $\mathcal E_\ell$-valued extension constructed in the proof,
together with Cauchy estimates on a smaller fixed neighborhood,
has finite local holomorphic Sobolev norms at every order; this
also controls the two additional edge derivatives in $H_{b,e}^{q,2}$.
Write $D_{\mathrm{tan}}=\sqrt{-\Delta_y}$ for their tangential frequency
operator $D_\tau$.  In this local holomorphic interpretation,
\[
 F\in\left(r^{1+\epsilon}
       \underline{e}^{-\sigma_rD_{\mathrm{tan}}}C_b^\infty\right)_{\mathrm{loc}},
 \qquad
 \sigma_r=\sigma(1-r/R),\quad 0<\sigma<\rho/2.
\]
Here the subscript $\mathrm{loc}$ refers to this holomorphic
condition in our slice coordinates; it asserts neither a global
periodic extension nor identification with their normal-graph
parametrization.
\end{proof}

It remains to prove the statements of the three ingredients,
\cref{prop:Simon-package,lem:nonlinear-coordinates,cor:minimal-initial-control,prop:projected-pde,prop:minimal-fixed-estimate,lem:analytic-one-derivative};
this is the content of the next three sections.

\section{Proof of the geometric parametrization}
\label{sec:geometry}
In this section we prove Ingredient 1, that is,
\cref{prop:Simon-package}, \cref{lem:nonlinear-coordinates} and
\cref{cor:minimal-initial-control}.  We first construct the analytic
family of minimal links, which is where the integrability hypothesis
enters, and then obtain the stratum and the annular estimates from
Simon's theorem.  We then construct the nonlinear slice by the
implicit function theorem, compare it with the slices of the tangent
cylindrical cones, and finally transfer the annular estimates to the weighted
mixed norm in \cref{cor:minimal-initial-control}.

\subsection{The analytic family of minimal links}
\label{app:subsec:analytic-link-family}\label{app:sec:projected-system}

We prove that the directional integrability assumption gives a single
analytic family containing every nearby minimal link.  The family is
obtained by a Lyapunov--Schmidt reduction: we solve the minimal-surface
equation in the directions orthogonal to the kernel $E_1$ of its
linearization, and we show that integrability forces the remaining
finite-dimensional equation to vanish identically.  For a small
normal section $v$ of $\Nbundle\to\G$, write
\begin{align}
 F_v(\theta)&:=\frac{\theta+v(\theta)}{|\theta+v(\theta)|},
 &\G_v&:=F_v(\G).
\end{align}
For $\|v\|_{C^1}$ sufficiently small, $F_v$ is an embedding and this
spherical normal-graph representation is unique.

\leanproof{Analyticity/GeometricParametrization/LinkFamily/AnalyticCharts/LinkFamilyAnalyticMinimalLinks}{29}
\begin{lemma}[Analytic family of minimal links]
\label{app:lem:analytic-link-family}
Assume \cref{hyp:integrability} and fix $\gamma\in(0,1)$.  There are an
open neighborhood $\mathcal V\subset V_1$ of $0$, a number $\eta>0$,
and sections $v_b$, $b\in\mathcal V$, with the following properties.
\begin{enumerate}[label=\textup{(\roman*)}]
\item Each $\G_{v_b}$ is a smooth embedded minimal submanifold of
$\mathbb S^{k+m-1}$, and
\begin{align}
 v_0&=0,
 &P_1v_b&=\mathcal I_1b,
 &Dv_0[\zeta]&=\mathcal I_1\zeta.
\end{align}
\item If $v\in C^2(\G;\Nbundle)$, $\|v\|_{C^2}<\eta$, and $\G_v$ is
minimal, then $v=v_b$ for exactly one $b\in\mathcal V$.
\item For every integer $j\geq2$, the map
$b\mapsto v_b$ is real analytic from the same neighborhood
$\mathcal V$ into $C^{j,\gamma}(\G;\Nbundle)$.
\end{enumerate}
In particular,
\begin{align}
 \Theta(b,\theta)&:=F_{v_b}(\theta)
 \label{app:eq:analytic-link-parametrization}
\end{align}
is smooth jointly in $(b,\theta)$ and analytic in $b$ with values in
every $C^{j,\gamma}$ space.  There are also fiberwise linear isometries
$\mathcal P_b(\theta):\Nbundle_\theta\to
N^{\mathbb S}_{\Theta(b,\theta)}\G_{v_b}$, with $\mathcal P_0=\Id$,
which are smooth jointly and real analytic in $b$ with values in
$C^{j-1,\gamma}$ for every $j\geq2$.
\end{lemma}

\begin{proof}
\emph{Solving the equation perpendicular to the kernel.}
Let $\mathcal M(v)$ be the mean curvature vector of $\G_v$ in the
sphere, pulled back by $F_v$ and orthogonally projected onto $\Nbundle$.
For small $\|v\|_{C^1}$ the projection is invertible on the moving
normal fibers, so $\mathcal M(v)=0$ is equivalent to minimality.
With the sign convention of \eqref{eq:cone-Jacobi},
\begin{align}
  \mathcal M &: C^{2,\gamma}(\G;\Nbundle)\longrightarrow
              C^{0,\gamma}(\G;\Nbundle),
 \notag\\
 D\mathcal M(0)&=\mathscr J_\G+(k-1)\Id.
\end{align}
This map is real analytic near $0$: in local bundle coordinates its
coefficients depend analytically on $(v,\nabla_\G v)$ and smoothly on
$\theta$, and its dependence on $\nabla_\G^2v$ is linear.  The
linearization is self-adjoint and elliptic, with kernel $E_1$; hence
its restriction from $E_1^\perp\cap C^{2,\gamma}$ onto
$E_1^\perp\cap C^{0,\gamma}$ is an isomorphism.  The analytic implicit
function theorem \cite{Whittlesey65} therefore gives a real-analytic
map $H:\mathcal V\to E_1^\perp\cap C^{2,\gamma}$ satisfying
\begin{align}
 (I-P_1)\mathcal M(\mathcal I_1b+H(b))&=0,
 &H(0)&=0,
 &DH(0)&=0.
 \label{app:eq:link-complement-equation}
\end{align}
Moreover, these are all sufficiently small solutions of the projected
equation.  The remaining equation is the finite-dimensional analytic
map
\begin{align}
 \mathcal R(b)&:=P_1\mathcal M(\mathcal I_1b+H(b))\in E_1,
 &\mathcal R(0)&=0,
 &D\mathcal R(0)&=0.
 \label{app:eq:link-obstruction}
\end{align}

\emph{Integrability removes the remaining equation.}
We first recall a standard elliptic estimate for small minimal normal
graphs.  For each $j\geq2$, such a graph satisfies
\begin{align}
 \|w\|_{C^{j,\gamma}}&\leq C_j\|w\|_{C^2}.
 \label{app:eq:minimal-link-bootstrap}
\end{align}
Indeed, the normal-graph equation is uniformly elliptic when $w$ is
small in $C^1$.  A small $C^2$ bound controls the H\"older norms of its
coefficients; Schauder estimates on the compact link first give the
$C^{2,\gamma}$ estimate, and differentiation and iteration give the
higher estimates; see \cite{Morrey}.  The equation vanishes at $w=0$,
which gives the stated homogeneous bound.

Suppose $\mathcal R$ is not identically zero near $0$, and let
$\mathcal R_d$ be its first nonzero homogeneous Taylor term, of degree
$d\geq2$.  Given $\zeta\in V_1$, the generation requirement in
\cref{hyp:integrability} supplies a family of minimal cones whose
links, in the spherical normal-graph gauge, have heights $w_t$ with
\begin{align}
 w_t&\longrightarrow0\quad\text{in }C^2,
 &b(t):=\mathcal I_1^{-1}P_1w_t&=t\zeta+o(t).
\end{align}
The first variation is unchanged by spherical normalization and
normal-graph reparametrization, since $\mathcal I_1\zeta$ is normal
to $\G$ in the sphere.  By \eqref{app:eq:minimal-link-bootstrap},
$w_t\to0$ in $C^{2,\gamma}$ as well.  Uniqueness in
\eqref{app:eq:link-complement-equation} now gives
$w_t=\mathcal I_1b(t)+H(b(t))$.  Minimality implies
\begin{align}
 0=\mathcal R(b(t))
   &=t^d\mathcal R_d(\zeta)+o(t^d).
\end{align}
Thus $\mathcal R_d(\zeta)=0$ for every $\zeta\in V_1$, a contradiction.
Consequently $\mathcal R\equiv0$ near $0$.  Set
$v_b:=\mathcal I_1b+H(b)$ and shrink $\mathcal V$ if necessary.
This proves (i).  Estimate \eqref{app:eq:minimal-link-bootstrap} places
every sufficiently $C^2$-small minimal graph in the implicit function
theorem neighborhood, so the same uniqueness proves (ii); its
parameter is necessarily $b=\mathcal I_1^{-1}P_1v$.

\emph{Higher regularity on the same parameter neighborhood.}
Shrink $\mathcal V$ once so that
$(I-P_1)D\mathcal M(v_b)$, restricted to $E_1^\perp$, remains invertible
from $C^{2,\gamma}$ to $C^{0,\gamma}$ for every $b\in\mathcal V$.
Each $v_b$ is smooth by elliptic regularity.  At any fixed
$b_0\in\mathcal V$, elliptic regularity also makes this linearization
an isomorphism from $E_1^\perp\cap C^{j,\gamma}$ onto
$E_1^\perp\cap C^{j-2,\gamma}$ for every $j\geq2$; the finite-rank
projection $P_1$ has smooth image and does not affect this conclusion.
Applying the analytic implicit function theorem in these higher
spaces gives an analytic solution near $b_0$.  Uniqueness in
$C^{2,\gamma}$ identifies it with $H$.  Since $b_0$ was arbitrary,
(iii) holds on the same $\mathcal V$ for every $j$.  Formula
\eqref{app:eq:analytic-link-parametrization} then gives the assertions
about $\Theta$, including joint smoothness.

\emph{Identification of the normal bundles.}
Let $\Pi_b(\theta)$ be the orthogonal projection in $\R^{k+m}$ onto
$N^{\mathbb S}_{\Theta(b,\theta)}\G_{v_b}$, and put
\begin{align}
 A_b(\theta)&:=\Pi_b(\theta)|_{\Nbundle_\theta},
 &\mathcal P_b(\theta)&:=A_b(\theta)
       \bigl(A_b(\theta)^*A_b(\theta)\bigr)^{-1/2}.
\end{align}
For small $b$, $A_b^*A_b$ is positive definite and close to $\Id$.
The displayed polar factor is therefore an isometry onto the moving
normal space, with $\mathcal P_0=\Id$.  The projection $\Pi_b$ depends
analytically on $\Theta$ and its first angular derivatives, and the
inverse square root is analytic near $\Id$.  This proves the stated
analytic dependence in $C^{j-1,\gamma}$ and joint smoothness, without
requiring a trivialization of the normal bundle.
\end{proof}

\subsection{Consequences of Simon's cylindrical excess decay}
\label{app:sec:simon}

We explain how the standing hypotheses give
\cref{prop:Simon-package}.  The input from \cite{Simon93} is the
excess-improvement alternative and the comparison estimates used in
its iteration.  The no-holes hypothesis rules out the first alternative
at every scale.  We work in a fixed smaller neighborhood of the origin
and decrease $\tau_{\rm S}$ at the end, so that all enlarged balls and
annuli below remain in this neighborhood.

\subsubsection{The density stratum and tangent cylindrical cones}

We prove parts (i) and (ii) of \cref{prop:Simon-package}.

\emph{Excess decay and a unique tangent cylindrical cone.}
Let $p\in\Sg$ be close to the origin.
By \cite[Lemma~1 and Sections~5.1--5.2]{Simon93},
there are $\vartheta\in(0,1)$ and $\sigma_{\rm S}\in(0,1)$,
depending only on the model and the class,
for which the comparison cylindrical cones improve
at successive scales.
Indeed, each application of the lemma either finds
a hole in the density stratum or improves the excess
after changing the cylindrical cone.
Before each application we align the current comparison
spine with $\{0\}\times\R^n$.
The cylindrical cones remain within $C\varepsilon$ of $\C$,
also after this alignment.
Choosing $c_{\rm nh}$ larger than the resulting fixed
constant makes the rescalings admissible, and
\cref{hyp:no-hole} excludes the hole alternative.
After a fixed initial rescaling,
the iteration therefore gives centered cylindrical cones
$\K_j(p)$ satisfying
\begin{align}
 \E(M,p+\K_j(p);p,\vartheta^j)
 &\leq C\varepsilon\vartheta^{j\sigma_{\rm S}},
 \\
 d_{\rm cyl}\bigl(\K_{j+1}(p),\K_j(p)\bigr)
 &\leq C\varepsilon\vartheta^{j\sigma_{\rm S}}.
\end{align}
The second estimate follows by comparing the two normal graphs on a
fixed annulus; see \cite[Lemma~2.6 and the following remark]{Simon93}.
The summable increments give a limit $\K_p$, and summing from scale
$j$ onwards, then interpolating between consecutive scales, gives
\begin{align}
 d_{\rm cyl}\bigl(\K_j(p),\K_p\bigr)
 &\leq C\varepsilon\vartheta^{j\sigma_{\rm S}},
 \notag\\
 \E(M,p+\K_p;p,\rho)
 &\leq C\varepsilon\rho^{\sigma_{\rm S}}.
 \label{app:eq:simon-limit-excess}
\end{align}
Here and below the estimates hold throughout a fixed smaller range
of radii.  Compactness of the class and the multiplicity-one graphical
convergence on annuli identify every tangent varifold at $p$ with
$\K_p$.  Thus the tangent cylindrical cone is unique.

\emph{Compatibility between centers.}
For $p,p'\in\Sg$, compare their iterations at the first scale
comparable to $|p-p'|$.  The density-point estimates and cylindrical cone
comparison in \cite[Theorem~3.1, Corollary~3.2, and Section~5.2]{Simon93}
give
\begin{align}
 d_{\rm cyl}(\K_p,\K_{p'})
 &\leq C\varepsilon|p-p'|^{\sigma_{\rm S}},
 \label{app:eq:simon-coherence}\\
 \bigl|P_{S(\K_p)^\perp}(p'-p)\bigr|
 &\leq C\varepsilon|p-p'|^{1+\sigma_{\rm S}}.
 \label{app:eq:simon-spine-error}
\end{align}
Here $S(\K_p)$ is the linear spine and $P_{S(\K_p)^\perp}$ is
orthogonal projection onto its complement.  The second estimate says
that nearby density points lie close to the affine spine through $p$.

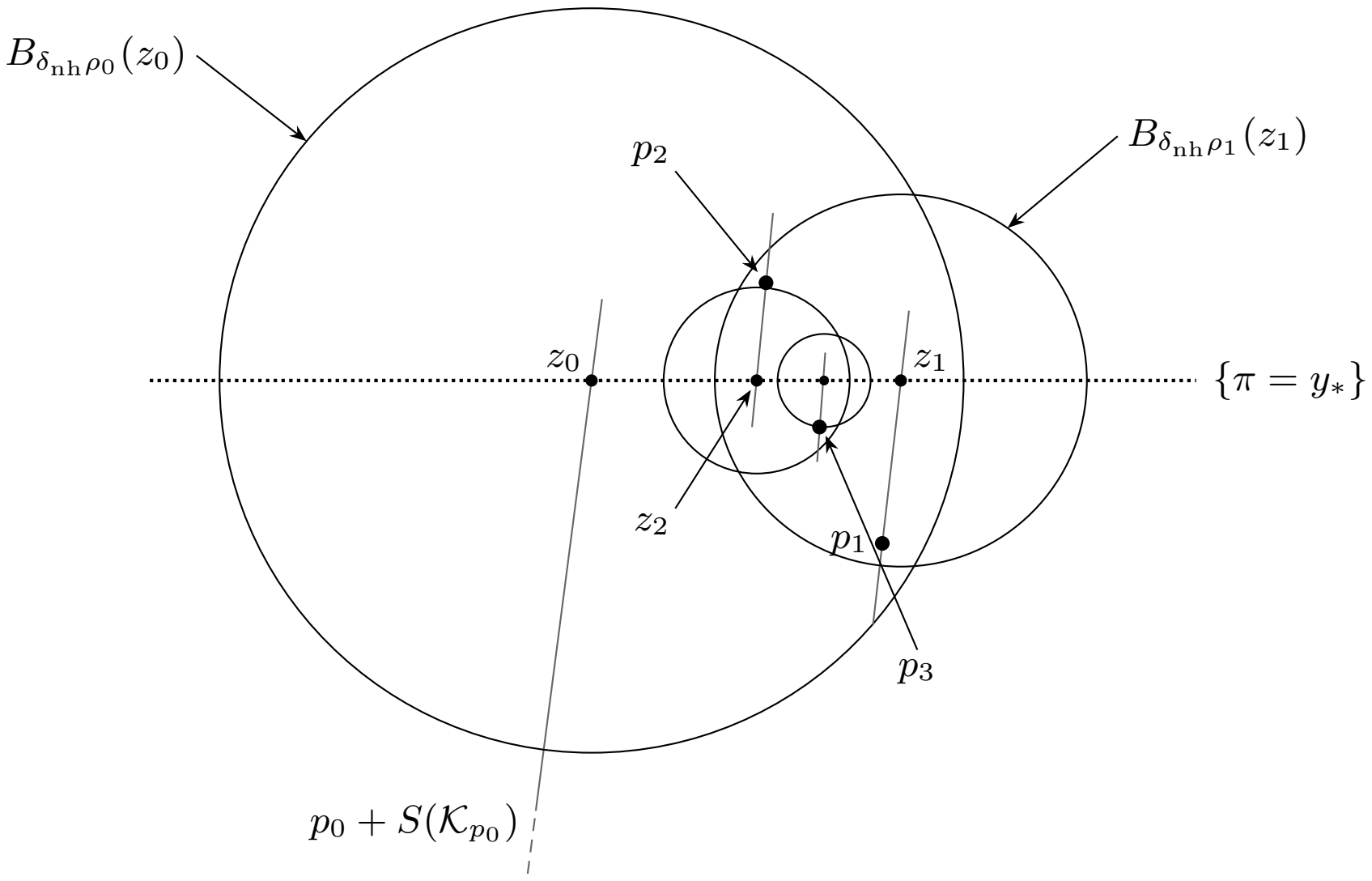
\begin{figure}[tbp]
\centering
\begin{tikzpicture}[font=\footnotesize, >={Stealth[length=4pt]}]
\begin{scope}[scale=1.9]
 \draw[densely dotted, thick] (-1.9,0) -- (2.6,0);
 \node[anchor=west] at (2.6,0) {$\{\pi=y_*\}$};
 \draw[black!60] (-0.24,-1.85) -- (0.045,0.35);
 \draw[black!60, densely dashed] (-0.275,-2.12) -- (-0.24,-1.85);
 \node[anchor=east, inner sep=3pt] at (-0.25,-1.9)
   {$p_0+S(\K_{p_0})$};
 \draw (0,0) circle (1.6);
 \fill (0,0) circle (0.75pt);
 \node[anchor=south east, inner sep=2pt] at (0,0) {$z_0$};
 \coordinate (p1) at (1.25,-0.7);
 \draw[black!60] ($(p1)+(-0.04,-0.35)$) -- (1.365,0.3);
 \draw (1.33,0) circle (0.8);
 \fill (p1) circle (0.9pt);
 \node[anchor=east, inner sep=3pt] at (p1) {$p_1$};
 \fill (1.33,0) circle (0.75pt);
 \node[anchor=south west, inner sep=2pt] at (1.34,0) {$z_1$};
 \coordinate (p2) at (0.75,0.42);
 \draw[black!60] ($(p2)+(0.03,0.3)$) -- (0.69,-0.2);
 \draw (0.71,0) circle (0.4);
 \fill (p2) circle (0.9pt);
 \fill (0.71,0) circle (0.75pt);
 \coordinate (p3) at (0.98,-0.2);
 \draw[black!60] ($(p3)+(-0.01,-0.15)$) -- (1.005,0.12);
 \draw (1.0,0) circle (0.2);
 \fill (p3) circle (0.9pt);
 \fill (1.0,0) circle (0.6pt);
 \coordinate (p2a) at ($(p2)+(-0.035,0.045)$);
 \coordinate (p2b) at (0.36,0.9);
 \coordinate (z2a) at (0.685,-0.04);
 \coordinate (z2b) at (0.36,-0.55);
 \coordinate (b0) at (140:1.6);
 \coordinate (b1) at ($(1.33,0)+(55:0.8)$);
\end{scope}
\draw[<-] (b0) -- ++(-0.9,0.7)
  node[left, inner sep=2pt] {$B_{\delta_{\rm nh}\rho_0}(z_0)$};
\draw[<-] (b1) -- ++(0.9,0.75)
  node[right, inner sep=2pt] {$B_{\delta_{\rm nh}\rho_1}(z_1)$};
\draw[<-] (p2a) -- (p2b) node[above left, inner sep=1pt] {$p_2$};
\draw[<-] (z2a) -- (z2b) node[below left, inner sep=1pt] {$z_2$};
\draw[<-] ($(p3)+(0.05,-0.07)$) -- ++(0.75,-1.75)
  node[below, inner sep=2pt] {$p_3$};
\end{tikzpicture}
\caption{How the no-holes condition gives a point of the density
stratum above every point $y_*$ of the spine, in the proof of
\cref{prop:Simon-package}\textup{(i)} (schematic).  The dotted line is
the fibre over $y_*$ of the projection $\pi(x,y)=y$.  Given
$p_j\in\Sg$, let $z_j$ be the point of the affine spine
$p_j+S(\K_{p_j})$ which lies in this fibre; the no-holes condition at
the scale $\rho_j=2^{-j}\rho_0$ gives a point $p_{j+1}\in\Sg$ in the
ball of radius $\delta_{\rm nh}\rho_j$ centered at $z_j$.  The radii
are halved at each step, so the points $p_j$ converge, and their limit
is a point of $\Sg$ in the fibre, since $\Sg$ is closed.}
\label{fig:filling}
\end{figure}

\emph{The stratum fills a graph.}
Write $\pi(x,y)=y$.  To show that its projection contains a ball,
we construct, above each point $y_*$, a sequence of points of $\Sg$
which converges to a point of the fibre $\pi^{-1}(y_*)$; see
\cref{fig:filling}.  To this end,
fix a sufficiently small $\rho_0>0$ and $y_*\in B^n_{\rho_0/4}$.
Set $p_0=0$ and $\rho_j=2^{-j}\rho_0$.  Suppose $p_j\in\Sg$ and
$|\pi(p_j)-y_*|\leq\rho_j/4$.  The spine of $\K_{p_j}$ has slope
$O(\varepsilon)$, so there is a unique
$z_j\in p_j+S(\K_{p_j})$ with $\pi(z_j)=y_*$, and
\[
 |z_j-p_j|\leq(1+C\varepsilon)\rho_j/4.
\]
Translate to $p_j$, align this spine with $\{0\}\times\R^n$, and
rescale by $\rho_j^{-1}$.  This is an admissible rescaling, and $z_j$
becomes a point $(0,\eta_j)$ with $|\eta_j|<1/2$.
By \cref{hyp:no-hole}, there is $p_{j+1}\in\Sg$ such that
\begin{align*}
 |p_{j+1}-z_j|&<\delta_{\rm nh}\rho_j\leq\rho_j/16,\\
 |\pi(p_{j+1})-y_*|&<\rho_j/16<\rho_{j+1}/4,\\
 |p_{j+1}-p_j|&\leq3\rho_j/8.
\end{align*}
The points stay in $B_{\rho_0}$ and converge to a point $p_*$ with
$\pi(p_*)=y_*$.  The set $\Sg$ is relatively closed, by upper
semicontinuity of the density, so $p_*\in\Sg$.

If $p,p'\in\Sg$ have the same projection, the small slope of the
spines and \eqref{app:eq:simon-spine-error} imply
\[
 |p-p'|\leq C\varepsilon|p-p'|^{1+\sigma_{\rm S}},
\]
which forces $p=p'$.  Consequently, after restricting to a smaller
cylindrical cone, $\Sg$ is precisely the graph $s(y)=(\Phi_0(y),y)$.
Let $L_y$ denote the slope of the spine of $\K_{s(y)}$.
Equations \eqref{app:eq:simon-coherence}--\eqref{app:eq:simon-spine-error}
now read
\begin{align*}
 |L_y-L_{y'}|&\leq C\varepsilon|y-y'|^{\sigma_{\rm S}},\\
 |\Phi_0(y')-\Phi_0(y)-L_y(y'-y)|
 &\leq C\varepsilon|y-y'|^{1+\sigma_{\rm S}}.
\end{align*}
Thus $D\Phi_0(y)=L_y$ and $\Phi_0\in C^{1,\sigma_{\rm S}}$.
Since $0\in\Sg$ and $\C\in\Tan(M,0)$, uniqueness gives
$\Phi_0(0)=0$, $\K_0=\C$, and $D\Phi_0(0)=0$.
The stated size and H\"older bounds follow by comparison with $y=0$.

\subsubsection{Annular graph estimates}

We prove part (iii) of \cref{prop:Simon-package}.  Fix $y_0$ and
$\rho$ in its stated ranges.  Translate by
$s(y_0)$, apply $R_{D\Phi_0(y_0)}^{-1}$, and dilate by $\rho^{-1}$.
The tangent cylindrical cone is now $\C_b^{(0)}\times\R^n$, and
\eqref{app:eq:simon-limit-excess}, applied at a fixed multiple of
$\rho$, bounds the rescaled height excess by
$C\varepsilon\rho^{\sigma_{\rm S}}$ on a fixed ball containing the
annulus under consideration.

On a slightly larger annulus separated from the spine, compactness of
the class and Allard's regularity theorem \cite{Allard72} give a
single normal graph over this cylindrical cone, with small $C^{1,\beta}$ norm
for some fixed $\beta\in(0,1)$; this is the graphical conclusion of
\cite[Lemma~2.6]{Simon93}.  The graph is defined on an open neighborhood
of the closed base annulus.  Its image describes the submanifold in
the smaller ambient region, so no identification of the two annular
boundaries is required.

In local normal frames the minimal-graph equation is a uniformly
elliptic quasilinear system.  The zero section is a solution because
the comparison cylindrical cone is minimal.  The small $C^{1,\beta}$ bound,
the $L^2$ height estimate, and interior elliptic estimates first give
\[
 \|\widehat u_{y_0,\rho}\|_{C^{1,\beta}}
 \leq C\|\widehat u_{y_0,\rho}\|_{L^2}
 \leq C\varepsilon\rho^{\sigma_{\rm S}}
\]
on a smaller annulus.  Differentiating the equation and using Schauder
estimates on nested annuli \cite{GiaquintaMartinazzi} then gives, for every $j\geq2$ and
$0<\gamma<1$,
\[
 \|\widehat u_{y_0,\rho}\|_{C^{j,\gamma}(\widetilde Q_1)}
 \leq C_{j,\gamma}\varepsilon\rho^{\sigma_{\rm S}}.
\]
The constants are uniform for small $b$, since the nearby links form a
smooth family.  This proves the annular assertion and completes the
proof of \cref{prop:Simon-package}.

\subsection{Construction and coverage of the nonlinear slice}

\begin{proof}[Proof of \cref{lem:nonlinear-coordinates}]
On a unit annulus, we first solve the intersection equation and impose
the moment conditions.  We then apply this construction to the annular
graphs from Simon's theorem, identify the coordinates on overlaps, and
prove injectivity, coverage, and equivariance.

\emph{Step 1: the intersection equation.}
Suppose that a nearby surface is written in
horizontal coordinates as $(t,\vartheta,y)\mapsto(\Upsilon(t,\vartheta,y),y)$.
Equation \eqref{eq:candidate-slice-point} becomes
\begin{align}
 \Upsilon(t,\vartheta,y)
 &=a+r\Theta(b,\theta)+\mathcal P_b(\theta)\xi.
 \label{eq:slice-intersection-equation}
\end{align}
At the model surface, $\Upsilon=t\vartheta$.  The differential in
$(t,\vartheta,\xi)$ at $(r,\theta,0)$ identifies the three summands
\[
 \R\theta\oplus T_\theta\G\oplus\Nbundle_\theta=\R^{k+m}.
\]
It is therefore invertible.  The implicit function theorem, uniformly
in a finite atlas of the compact link, produces a unique nearby
intersection and its smooth dependence on all parameters.

\emph{Step 2: the moment conditions.}
For the moment conditions, the differential at the model is
\begin{align}
 D_{(a,b)}(P_0\xi_{a,b},P_1\xi_{a,b})[\dot a,\dot b]
 &=(-\mathcal I_0\dot a,-r\mathcal I_1\dot b).
 \label{eq:AB-system-linearization}
\end{align}
Both maps are isomorphisms onto their ranges, and the cross terms vanish
because $E_0\perp E_1$.  A second application of the implicit function
theorem determines $(A,B)$ and hence $h$.  To see the uniformity in
the radius, translate the comparison point to the origin and, at fixed
$r$, put $\bar a=a/r$ and $\bar\xi=\xi/r$.  The differential of the
normalized moment equations at the model is then
\[
 D_{(\bar a,b)}(P_0\bar\xi,P_1\bar\xi)
       [\dot{\bar a},\dot b]
 =(-\mathcal I_0\dot{\bar a},-\mathcal I_1\dot b).
\]
Its inverse is bounded independently of $r$.  The intersection
Jacobian has the same uniformity after dilation to a unit annulus.

\emph{Step 3: dependence of the slice on the surface.}
We record the quantitative consequence of these two inversions.
Let $\mathcal A'\Subset\mathcal A$ be fixed annular coordinate
domains with radii bounded away from zero, and let
$\mathscr S(\Upsilon)=(h,A,B)$ denote the slice extracted from a
horizontal parametrization on $\mathcal A$.  For $N\geq3$ and
$0<\gamma<1$, two such parametrizations $\Upsilon_0,\Upsilon_1$
sufficiently close to the model in $C^1$, with uniformly bounded
$C^{N,\gamma}$ norms, satisfy
\[
 \|\mathscr S(\Upsilon_1)-\mathscr S(\Upsilon_0)\|_{C^{N-1,\gamma}(\mathcal A')}
 \leq C_{N,\gamma}
       \|\Upsilon_1-\Upsilon_0\|_{C^{N,\gamma}(\mathcal A)}.
\]
The norms here include the angular and base variables; the constant
depends on the fixed domains and the stated uniform bounds.
Indeed, interpolate by
$\Upsilon_\tau=(1-\tau)\Upsilon_0+\tau\Upsilon_1$.
For fixed candidate parameters $(a,b)$, write the intersection
equation as $F_\tau(z)=0$, with $z=(t,\vartheta,\xi)$ and
\[
 F_\tau(z)=\Upsilon_\tau(t,\vartheta,y)
            -a-r\Theta(b,\theta)-\mathcal P_b(\theta)\xi.
\]
Differentiating along this path gives
\[
 \partial_\tau z_\tau
 =-(D_zF_\tau)^{-1}
       (\Upsilon_1-\Upsilon_0)(t_\tau,\vartheta_\tau,y).
\]
Next put $M_\tau(a,b)=(P_0\xi_{\tau,a,b},P_1\xi_{\tau,a,b})$.
Differentiating $M_\tau(A_\tau,B_\tau)=0$ gives
\[
 \partial_\tau(A_\tau,B_\tau)
 =-[D_{(a,b)}M_\tau]^{-1}\partial_\tau M_\tau,
\]
evaluated at $(A_\tau,B_\tau)$, and the chain rule gives
$\partial_\tau h_\tau$ from
$h_\tau=\xi_{\tau,A_\tau,B_\tau}$.  Differentiating the original
implicit equations first gives uniform $C^{N,\gamma}$ bounds for
their solutions on the smaller domain.  Differentiating the path
identities
in the angular and base variables through order $N-1$, and taking
their $\gamma$-H\"older seminorms, gives uniform bounds in terms of
$\|\Upsilon_1-\Upsilon_0\|_{C^{N,\gamma}}$.  The inverse Jacobians
remain uniformly bounded along the path; the extra derivative of
$\Upsilon_i$ controls differentiation of their coefficients and the
change of point correspondence.  Integration in $\tau$ proves the
displayed coordinate estimate.

\emph{Step 4: the slice of $M$.}
To apply this construction to $M$, use
\cref{prop:Simon-package}(iii) on a slightly larger annulus.  The small
rotation in \eqref{eq:aligned-coordinates} can be undone while keeping
$y$ fixed: its axial component has derivative $I+O(\varepsilon)$, so
the implicit function theorem gives horizontal coordinates.  After
rescaling, these are $C^{j,\gamma}$-close to those of the tangent
cylindrical cone, and the tangent cylindrical cone is $C\varepsilon$-close to the model.
The preceding construction therefore applies uniformly.  Its local
uniqueness makes the coordinates agree on overlapping annuli, while
its quantitative bounds give smoothness and
\eqref{eq:slice-smallness}.  For the angular $C^2$ bound, use
\eqref{eq:annular-conclusion-S} at a sufficiently high order to obtain
the horizontal parametrizations in $C^{3,\gamma}$, and apply the
coordinate estimate with $N=3$.
The resulting comparison with the slice of the tangent cylindrical cone is recorded
explicitly in \eqref{eq:angular-slice-comparison} below.

\emph{Step 5: injectivity.}
The parametrization is close in $C^1$ to the conical parametrization on
each such annulus.  Moreover, \eqref{eq:slice-smallness} gives
\begin{align*}
 |\mathscr F(r,\theta,y)-s(y)|&=r\bigl(1+O(\varepsilon)\bigr).
\end{align*}
Coincident images must therefore have the same $y$ and comparable
radii.  They lie in a common annulus, where the projection of
$\mathscr F$ onto the model cone is a diffeomorphism onto its image
by $C^1$ closeness.  This proves injectivity.

\emph{Step 6: coverage and equivariance.}
For coverage, take $X\in\spt M\cap U_{\tau_1/4}$ outside the stratum
and choose a nearest point $s(y_0)$ of the stratum.  In the aligned
coordinates at $y_0$, the axial component of $X-s(y_0)$ is zero and
its transverse length is $\rho:=\dist(X,\Sg)$.  In the original
coordinates, however, $X$ lies in the horizontal section of height
$\pi(X)$, where $\pi(x,y)=y$, and $|\pi(X)-y_0|\leq C\varepsilon\rho$,
because the spine of $\K_{y_0}$ has slope $O(\varepsilon)$.  Rescale by
$\rho$.  By the annular graph assertion, near $X$ the horizontal
section of $M$ at height $\pi(X)$ is a single normal graph, small in
$C^1$, over the horizontal section \eqref{eq:horizontal-tangent-section}
of the tangent cylindrical cone; this holds over every connected component of
$\G$.  At this fixed height the slice map
$(r,\theta)\mapsto\mathscr F(r,\theta,\pi(X))$ is $C^1$-close to the
corresponding conical parametrization, so the inverse function theorem
shows that $X$ lies in its image.  The larger annuli used above provide
room for this inverse, and the smaller cylinder ensures that its
parameters belong to $\Omega_{\tau_1}$.  This proves
\eqref{eq:slice-coverage}.  Finally, the defining intersection and
moment conditions commute with translation and dilation, which proves
the last assertion.
\end{proof}

\subsection{Comparison with slices of the tangent cylindrical cones}
The horizontal section and frozen slice of a tangent cylindrical cone are
given in \eqref{eq:horizontal-tangent-section} and
\eqref{eq:cylinder-slice}.  We now transfer the annular geometric
comparison to those coordinates.

Rescale about $s(y)$ by $r^{-1}$.  The residual slice
heights of the rescaled surface and its tangent cylindrical cone are
$r^{-1}h(rR,\theta,y+rY)$ and $R\chi_{\K_y}(\theta)$, respectively.
The annular estimate \eqref{eq:annular-conclusion-S} at a sufficiently
high order,
followed by the quantitative implicit-function estimates above, bounds
their difference in $C^2$ on a fixed smaller annulus by
$C\varepsilon r^{\sigma_{\rm S}}$.  Evaluating at $(R,Y)=(1,0)$ gives
\begin{align}
 \|h(r,\cdot,y)/r-\chi_{\K_y}\|_{C^2(\G)}
 &\leq C\varepsilon r^{\sigma_{\rm S}},
 \label{eq:angular-slice-comparison}\\
 \|\chi_{\K_y}\|_{C^2(\G)}
 &\leq C|\lambda(\K_y)|\leq C\varepsilon.
 \label{eq:angular-cylinder-slice-bound}
\end{align}
The second line follows from the smooth dependence of the cylindrical cone
slice on its parameters and $\chi_\C=0$.  Together they give the
angular $C^2$ estimate in \eqref{eq:slice-smallness}, uniformly as
$r\downarrow0$.  The derivatives in this norm are taken only on the
fixed link $\G$; derivatives in $(r,y)$ retain their scaling weights.

\subsection{The initial mixed bound}
\label{subsec:analytic-initial-localization}

We prove \cref{cor:minimal-initial-control}.  The idea is to compare
the slice, on each region at distance $\rho$ from the spine, with the
slice of the tangent cylindrical cone at the nearby spine point, whose weighted
derivatives \eqref{eq:normalized-jet} are constant, and to use the
power rate of
\cref{prop:Simon-package}.  Fix $y_0$ and freeze the
tangent cylindrical cone at $s(y_0)$.  Its slice in \eqref{eq:cylinder-slice}
satisfies
\begin{align}
 h_{\K_{y_0}}/r&=\chi_{\K_{y_0}},
 &DA_{\K_{y_0}}&=(a_{\K_{y_0}},D\Phi_0(y_0)),
 &B_{\K_{y_0}}&=\beta_{\K_{y_0}}.
 \label{eq:analytic-frozen-jet}
\end{align}
These quantities are constant in the base variables.  The angular
profile $\chi_{\K_{y_0}}$ may be nonzero when the cylindrical cone is tilted;
all remaining weighted derivatives displayed in \eqref{eq:normalized-jet}
vanish for this frozen slice.

On a base ball of radius $c\rho$ about $(\rho,y_0)$, with $c>0$ fixed
and small, the annular comparison gives
\begin{align}
 \|T\|_\infty+\rho^\alpha[T]_\alpha
 &\leq C_s\varepsilon\rho^{\sigma_{\rm S}}
 \label{eq:analytic-annular-jet}
\end{align}
for each of
\[
 q-\chi_{\K_{y_0}},\qquad rDq,\qquad r^2D^2q,
\]
measured in $H^{s+2}(\G)$, $H^{s+1}(\G)$ and $H^s(\G)$, respectively,
and for each of the Euclidean-valued quantities
\[
 DA-(a_{\K_{y_0}},D\Phi_0(y_0)),\quad rD^2A,\quad
 B-\beta_{\K_{y_0}},\quad rDB,\quad r^2D^2B.
\]
All norms and H\"older seminorms in \eqref{eq:analytic-annular-jet}
are taken on this base ball, with the indicated angular norm.  The
frozen data at $y_0$ are held fixed throughout the ball.
We prove this by transferring the geometric comparison through the
implicit coordinate construction of \cref{lem:nonlinear-coordinates}.
Fix the center $y_0$, choose $\alpha<\gamma<1$ and an integer
$N>s+4$, and translate by $-s(y_0)$ and dilate by $\rho^{-1}$.
Translation and dilation equivariance identify the rescaled slice as
\begin{align*}
 \widehat h(R,\theta,Y)
   &=\rho^{-1}h(\rho R,\theta,y_0+\rho Y),\\
 \widehat A(R,Y)
   &=\rho^{-1}\bigl(A(\rho R,y_0+\rho Y)-\Phi_0(y_0)\bigr),\\
 \widehat B(R,Y)&=B(\rho R,y_0+\rho Y).
\end{align*}
The slice of the comparison cylindrical cone $\K_{y_0}$ is
\[
 (\widehat h_{\K},\widehat A_{\K},\widehat B_{\K})
 =\bigl(R\chi_{\K_{y_0}},\,
        D\Phi_0(y_0)Y+R a_{\K_{y_0}},\,
        \beta_{\K_{y_0}}\bigr).
\]
Its weighted derivatives have the constant values in \eqref{eq:analytic-frozen-jet}.

Apply \eqref{eq:annular-conclusion-S} at order $N+2$ on a slightly
larger annulus.  Undoing the aligning rotation and solving for the
axial variable gives horizontal parametrizations
$\widehat\Upsilon$ and $\widehat\Upsilon_{\K}$ on a common fixed
unit annulus $\mathcal A$, with
\[
 \|\widehat\Upsilon-\widehat\Upsilon_{\K}\|_{C^{N,\gamma}(\mathcal A)}
 \leq C_{N,\gamma}\varepsilon\rho^{\sigma_{\rm S}}.
\]
For this preliminary inversion the axial Jacobian is $I+O(\varepsilon)$;
the two extra derivatives allow for the change of parametrization.
Both horizontal parametrizations have uniformly bounded
$C^{N,\gamma}$ norms and are close to the model in $C^1$.
The quantitative coordinate estimate in the proof of
\cref{lem:nonlinear-coordinates} therefore gives, on a smaller fixed
annulus $\mathcal A'$,
\[
 \|\widehat U-\widehat U_{\K}\|_{C^{N-1,\gamma}(\mathcal A')}
 \leq C_{N,\gamma}
       \|\widehat\Upsilon-\widehat\Upsilon_{\K}\|_{C^{N,\gamma}(\mathcal A)}
 \leq C_{N,\gamma}\varepsilon\rho^{\sigma_{\rm S}}.
\]
Here $\widehat U=(\widehat h,\widehat A,\widehat B)$.
Since $R$ stays bounded away from zero, the expressions in
\eqref{eq:analytic-annular-jet} use at most two base derivatives,
with angular orders $s+2$, $s+1$ and $s$ for the high component.
The choice $N>s+4$ therefore bounds each rescaled expression in
$C^{0,\alpha}$ by $C_s\varepsilon\rho^{\sigma_{\rm S}}$ on a fixed
base ball $\mathcal B_c$ about $(1,0)$ with
$\mathcal B_c\times\G\subset\mathcal A'$.
These weighted derivatives are unchanged by rescaling: at
$(r,y)=(\rho R,y_0+\rho Y)$,
\begin{align*}
 R^jD_{R,Y}^j(\widehat h/R)&=r^jD_{r,y}^j(h/r)
 &&(j=0,1,2),\\
 R^{j-1}D_{R,Y}^j\widehat A&=r^{j-1}D_{r,y}^jA
 &&(j=1,2),\\
 R^jD_{R,Y}^j\widehat B&=r^jD_{r,y}^jB
 &&(j=0,1,2).
\end{align*}
Rescaling therefore leaves the supremum norm unchanged and multiplies
the original H\"older seminorm by $\rho^\alpha$, proving
\eqref{eq:analytic-annular-jet}.  The implicit function theorem is
used here to recover the slice coordinates with uniform quantitative
control from the annular surface data.  Direct projection of a fixed
graph does not supply the change of point correspondence or solve
the nonlinear moment conditions defining these coordinates.  This
step transfers the available annular regularity; the subsequent
improvement of regularity in $y$ uses the projected equations.

The smooth dependence of the cylindrical cone slice on its parameters and
the $C^{0,\sigma_{\rm S}}$ bound for $\lambda(\K_y)$ give
\begin{align}
 &\|\chi_{\K_y}\|_{C^{0,\sigma_{\rm S}}_y(H^{s+2})}
 +\|a_{\K_y}\|_{C^{0,\sigma_{\rm S}}_y}
 +\|D\Phi_0\|_{C^{0,\sigma_{\rm S}}_y}
 +\|\beta_{\K_y}\|_{C^{0,\sigma_{\rm S}}_y}
 \leq C_s\varepsilon.
 \label{eq:analytic-frozen-holder}
\end{align}
For two base points whose distance is smaller than a fixed fraction
of their radii, use \eqref{eq:analytic-annular-jet} on a common ball.
Otherwise, compare each weighted derivative with its frozen value in
\eqref{eq:analytic-frozen-jet}, and then use
\eqref{eq:analytic-frozen-holder}.  Since $\alpha<\sigma_{\rm S}$,
both comparisons give the required $\alpha$-H\"older bound.
Together with \eqref{eq:slice-smallness} and the bound for $\Phi_0$,
this proves \eqref{eq:analytic-initial-bound}.

With the initial bound \eqref{eq:analytic-initial-bound}, the
geometric ingredient is complete.  The rest of the argument uses the
slice mainly through the equations it satisfies: in the next section
we derive these equations and estimate their linear part.

\section{Proof of the three PDEs and their weighted estimates}
\label{sec:core-schauder}
In this section we prove Ingredient 2.  We first compute the area in
the slice coordinates and derive the projected equations, together
with the analytic structure of their sources
(\cref{prop:projected-pde}).  We then prove the fixed-domain estimate
of \cref{prop:minimal-fixed-estimate}.  The three PDEs correspond to
translations, degree-one deformations, and the complementary height.
The last component requires separate estimates on its superlinear and
finite exceptional spectral parts, so that the linear estimate is
proved in four blocks; see \cref{fig:spectrum}.

\subsection{The area in slice coordinates}
\label{app:sec:slice-area}

We derive the projected equations from stationarity, keeping the normal
bundle fixed throughout.  Write $d\mu_\G=d\HH^{k-1}|_\G$ and use the
conical orthonormal frame \eqref{eq:conical-frame}.  The area density
depends on the following first derivatives and normalized heights:
\begin{align}
 \mathfrak j&:=(q,B,\ell,\varsigma,m,p,t),
 &q&:=h/r,\qquad \ell:=\partial_rh,
 \notag\\
 \varsigma&:=r^{-1}\nabla_\G^\perp h,
 &m&:=D_yh,\qquad p:=DA,\qquad t:=rDB.
\end{align}
These quantities take values in the appropriate fixed bundles over
$\G$; $p$ and $t$ have no angular dependence.  Let $\mathscr F'$ denote
the first, $\R^{k+m}$-valued component of \eqref{eq:nonlinear-param}.
Suppressing the arguments $(B,\theta)$ of $\Theta$ and $\mathcal P$, its
derivatives are
\begin{align}
 \partial_r\mathscr F'
 &=\Theta+p_r+D_B\Theta[t_r]+\mathcal P_B\ell
       +D_B\mathcal P_B[t_r]q,
 \notag\\
 r^{-1}e_a\mathscr F'
 &=e_a\Theta+e_a(\mathcal P_Bq),
 \notag\\
 \partial_{y_\nu}\mathscr F'
 &=p_\nu+D_B\Theta[t_\nu]+\mathcal P_Bm_\nu
       +D_B\mathcal P_B[t_\nu]q.
 \label{app:eq:slice-tangent-vectors}
\end{align}
Here the angular derivatives on the right are ambient derivatives.
The term $e_a(\mathcal P_Bq)$ is linear in $q$ and
$\nabla_\G^\perp q=\varsigma$, with coefficients depending analytically
on $B$.  The axial component of $\partial_{y_\nu}\mathscr F$ is the
standard basis vector $e_\nu$, and the other tangent vectors have zero
axial component.

\leanproof{Analyticity/ProjectedSystem/AreaVariation/SimonCompactJacobiArea}{64}
\begin{lemma}[Area density and its second variation]
For small $\mathfrak j$, the area density relative to the model cone
is a real-analytic function $\mathfrak e(\theta;\mathfrak j)$, and
\begin{align}
 \Ar(h,A,B)
 &=\int_{\Omega_R}r^{k-1}\mathfrak e(\theta;\mathfrak j)
          \,dr\,d\mu_\G\,dy,
 &\mathfrak e&:=\sqrt{\det g},
 \label{app:eq:area-density}
\end{align}
where $g$ is the Gram matrix of the full tangent vectors described
above, including their axial components.  At $\mathfrak j=0$, $g=I$.
There is no dependence on $A$ itself or explicitly on $(r,y)$.

Let $G_0:=\mathcal I_0^*\mathcal I_0$, with the adjoint taken in
$L^2(\G;\Nbundle)$.  This is positive definite, while
$\mathcal I_1^*\mathcal I_1=I$ by our normalization of $\mathcal I_1$.
For a smooth variation $\dot U=(\dot h,\dot A,\dot B)$ compactly
supported in $r>0$, with $P_H\dot h=\dot h$, one has
\begin{align}
 D^2\Ar(0)[\dot U,\dot U]
 &=\int_{\mathcal O_R}r^{k-1}|D\dot A|_{G_0}^2\,dr\,dy
 \notag\\
 &\quad+\int_{\mathcal O_R}r^{k+1}|D\dot B|^2\,dr\,dy
 \notag\\
 &\quad+\int_{\Omega_R}r^{k-1}
  \bigl(|\partial_r\dot h|^2+|D_y\dot h|^2
    -r^{-2}\langle\mathscr J_\G\dot h,\dot h\rangle\bigr)
       \,dr\,d\mu_\G\,dy.
 \label{app:eq:quadratic-area}
\end{align}
\end{lemma}

\begin{proof}
The density assertion follows from \eqref{app:eq:slice-tangent-vectors}
and the analytic dependence of $\Theta$ and $\mathcal P_B$ proved in
\cref{app:lem:analytic-link-family}.  The square root of the determinant
is analytic near $g=I$; its coefficients and any fixed number of angular
derivatives are uniformly bounded after shrinking the parameter ball.

The initial velocity of the variation of $\mathscr F$ is
$\dot A+r\mathcal I_1\dot B+\dot h$, whose normal part is
$u=\mathcal I_0\dot A+r\mathcal I_1\dot B+\dot h$.  Since the model
cone is minimal, its second variation is
$\int_\C(|\nabla^\perp u|^2-\langle\mathcal A_\C u,u\rangle)$;
tangential terms and the acceleration contribute only divergences,
which integrate to zero for these variations.  The three components
of $u$ belong to mutually orthogonal invariant subspaces of
$\mathscr J_\G$, so all cross terms vanish after angular integration.
The translation term uses $\mathscr J_\G\mathcal I_0=0$.
For the degree-one term, $\mathscr J_\G\mathcal I_1=-(k-1)\mathcal I_1$,
and integration by parts gives
\begin{align}
 \int r^{k-1}
  \bigl(|\dot B+r\partial_r\dot B|^2+(k-1)|\dot B|^2\bigr)\,dr
 &=\int r^{k+1}|\partial_r\dot B|^2\,dr.
\end{align}
Indeed, the mixed term is
$\int r^k\partial_r|\dot B|^2=-k\int r^{k-1}|\dot B|^2$.
This cancels the entire zeroth-order contribution and proves
\eqref{app:eq:quadratic-area}.
\end{proof}

\subsection{The projected equations}
\label{app:sec:projected-equations}

We prove \cref{prop:projected-pde}.  Indices $j$ range over
$r,y_1,\ldots,y_n$, while $\nu$ ranges over the axial variables.
Repeated indices are summed over these ranges.
Partial derivatives of $\mathfrak e$ below treat the entries of
$\mathfrak j$ as independent.  Define the angularly integrated currents
\begin{align}
 C^A_j&:=\int_\G\mathfrak e_{p_j}\,d\mu_\G,
 &C^B_j&:=\int_\G\mathfrak e_{t_j}\,d\mu_\G,
 &S^B&:=\int_\G\mathfrak e_B\,d\mu_\G.
\end{align}
The high equation retains its angular variable.  With
$(\nabla_\G^\perp)^*$ denoting the formal adjoint on the compact link,
introduce the scaled Euler--Lagrange expressions
\begin{align}
 \mathcal E_H(U)
 &:=P_H\bigl[(k-1)\mathfrak e_\ell
       +r\partial_r\mathfrak e_\ell
       +r\partial_{y_\nu}\mathfrak e_{m_\nu}
 \notag\\
 &\hspace{3em}-\mathfrak e_q
       -(\nabla_\G^\perp)^*\mathfrak e_\varsigma\bigr],
 \notag\\
 \mathcal E_0(U)
 &:=G_0^{-1}\bigl[(k-1)C^A_r+r\partial_j C^A_j\bigr],
 \notag\\
 \mathcal E_1(U)
 &:=kC^B_r+r\partial_j C^B_j-S^B.
 \label{app:eq:scaled-Euler-Lagrange}
\end{align}
Write $\mathcal E=(\mathcal E_H,\mathcal E_0,\mathcal E_1)$.
The signs agree with the Jacobi-operator convention in Ingredient 2.

\emph{Stationarity and the linear terms.}
Variations of the slice with compact support in $r>0$ induce compactly
supported variations of its image in $\reg M$.  Stationarity and
integration by parts in \eqref{app:eq:area-density} give
\begin{align}
 \partial_j(r^{k-1}C^A_j)&=0,
 \notag\\
 \partial_j(r^kC^B_j)-r^{k-1}S^B&=0.
\end{align}
The $h$ variation gives $\mathcal E_H(U)=0$; the projection $P_H$
accounts for the constraint $P_H\dot h=\dot h$ on the allowed
variations.  Together these equations say $\mathcal E(U)=0$.
Differentiating these expressions at the model and using
\eqref{app:eq:quadratic-area} yields
\begin{align}
 D\mathcal E(0)[\dot U]
 &=\bigl(r\mathscr L_H\dot h,
         r\mathscr L_0\dot A,r^2\mathscr L_1\dot B\bigr).
 \label{app:eq:linearized-projected-system}
\end{align}
In particular, the degree-one operator has radial coefficient
$(k+1)/r$, because its quadratic energy has weight $r^{k+1}$.

For any triple with small first jet, whether or not its image is
minimal, define
\begin{align}
 \mathcal Q[U]
 &:=\bigl(r\mathscr L_Hh,r\mathscr L_0A,r^2\mathscr L_1B\bigr)
        -\mathcal E(U).
\end{align}
For the actual slice, $\mathcal E(U)=0$, so this gives exactly
\eqref{eq:pde-high}--\eqref{eq:pde-one-mode}.

\emph{Dependence on the weighted derivatives.}
The first-order variables $\mathfrak j$, their weighted base derivatives
$rD\mathfrak j$, and their angular derivatives are fixed linear
expressions in \eqref{eq:normalized-jet}, together with the angular
derivatives in \eqref{eq:nonlinear-second-derivatives} and
\eqref{eq:nonlinear-first-derivatives}.  For example,
\begin{align}
 \ell&=q+rq_r,
 &\varsigma&=\nabla_\G^\perp q,
 &m_\nu&=rq_{y_\nu},
 \notag\\
 r\partial_r\ell&=2rq_r+r^2q_{rr},
 &rD\varsigma&=\nabla_\G^\perp(rDq),
 &r\partial_r t_j&=t_j+r^2\partial_{rj}B.
\end{align}
The high component of \eqref{app:eq:scaled-Euler-Lagrange} therefore
takes values in $P_HH^s(\G;\Nbundle)$, and the two low components
in $\R^{k+m}$ and $V_1$.  The angular Sobolev product estimates and
the coefficient bounds show that each $\mathcal Q_i$ depends
analytically on the displayed weighted derivatives.  After decreasing
their allowed size, this dependence has a bounded holomorphic extension.
Only finitely many angular derivatives of the coefficients enter,
since $s$ is fixed: by \cref{app:lem:analytic-link-family}(iii) with
$j=s+4$, the density is a convergent power series in the first
variables whose coefficients are bounded in $C^{s+2}(\G)$ uniformly
for $B$ in a complex neighborhood of $0$.  This neighborhood may
depend on $s$, which is harmless because $s$ is fixed.
It is local in $(r,y)$, although the projections and currents involve
angular integration.  There is no dependence on the undifferentiated
translation $A$ or explicitly on $r$ or $y$.  The chain rule also shows
that second derivatives enter linearly, with coefficients depending
analytically on \eqref{eq:nonlinear-first-derivatives}.

The model cone gives $\mathcal Q[0]=0$, and
\eqref{app:eq:linearized-projected-system} gives $D\mathcal Q[0]=0$.
The vanishing of the linear term holds in every direction of the
displayed derivative arguments.  Indeed, at a point with $r>0$, prescribe smooth angular
coefficients for $q$, its first base derivatives and its symmetric
second base derivatives, and prescribe the corresponding derivatives
of $A,B$.  A polynomial of degree two in the base variables, multiplied
by a cutoff equal to one near the point, realizes these data; choose
its high coefficients in $P_H$.  Smooth angular coefficients are dense
in the indicated Sobolev norms, so continuity extends the cancellation
to all admissible derivative arguments.  This proves
\eqref{eq:Q-quadratic} independently of the equations satisfied by $U$.
It is the complete Euler--Lagrange remainder that is quadratic;
no such assertion about the separate currents is required.

If $h=0$, $A=a$ and $B=b$ are constant, the parametrization is a
translated minimal cylindrical cone.  Both $\mathcal E(U)$ and the linear
operators vanish, so $\mathcal Q[0,a,b]=0$ for every sufficiently small
$b$.  Thus a constant deformation within the minimal-link family
produces no forcing term.

For triples with sufficiently small finite $\X_{\alpha,s}(R)$
seminorm, \eqref{eq:mixed-q-norm} controls the mixed H\"older norms
of all the displayed weighted derivatives.  The angular Sobolev
product estimates, followed by the product estimate in $C^{0,\alpha}$
in $(r,y)$, show that $U\mapsto\mathcal Q[U]$ is analytic with values
in $\Y_{\alpha,s}(R)$.  Taylor's formula and
$\mathcal Q[0]=D\mathcal Q[0]=0$ give the bounds in
\eqref{eq:Q-mixed-estimates}.  These assertions concern the existing
mixed spaces whenever their defining quantities are finite; no
additional regularity at the spine is presumed here.

\emph{The low equations across the spine.}
For the actual slice, take the annular estimates of
\cref{prop:Simon-package} at order $s+4$ and transfer them through the
coordinate construction on a smaller fixed annulus.  After rescaling,
they bound the normalized derivatives through order $s+2$ by
$C\varepsilon$, including the corresponding terms of the tangent cylindrical cones.
Consequently the quantities in \eqref{eq:normalized-jet} are bounded
by $C\varepsilon$, in the angular norms of \eqref{eq:mixed-q-norm}
for the high component and the Euclidean norms for the low components,
uniformly for $r>0$.  This is a pointwise bound in the base variables;
it does not assert a joint H\"older estimate at the spine.
After decreasing $\varepsilon_0$, the weighted derivatives lie in the
range where the analytic source expressions are defined.
Thus $\mathcal Q_0,\mathcal Q_1$,
$A$, $DA$, $B$, and $rDB$ are bounded.  The sources $r^{-1}\mathcal Q_0$
and $r^{-2}\mathcal Q_1$ are locally integrable with the respective
weights $r^{k-1}$ and $r^{k+1}$, since $k\geq2$.
For the even test functions in \eqref{eq:low-weak-system}, integrate
the classical equations over $r>\eta$ and integrate by parts twice.
The inner boundary terms are bounded, respectively, by
\begin{align}
 C\eta^{k-1}\bigl(\|DA\|_\infty+\|A\|_\infty\bigr),
 \qquad
 C\eta^k\|rDB\|_\infty+C\eta^{k+1}\|B\|_\infty.
\end{align}
They tend to zero as $\eta\downarrow0$.  Passing to the limit proves
the weak identities \eqref{eq:low-weak-system}, with radial dimensions
$k$ and $k+2$.

\subsection{Linear estimates for the spectral blocks}

We estimate the three components of the projected system in four
different blocks: the translation and degree-one components, and the
superlinear and exceptional spectral parts of the complementary
component.  The four proofs share a pattern, which is summarized in
\cref{fig:blocks}.  The trace of the source
at the spine is first removed by an explicit lifting, smoothed at the
scale $r$ (for the degree-one block this trace vanishes).  The
remainder is then estimated near the spine: by lifting to a Poisson
equation in a Euclidean space for the two low blocks, by a barrier for
the superlinear block, and by a blow-up argument for the exceptional
block.  Finally, the traces at the spine are read off from the
equation.  Throughout the rest of this subsection, $D=(\partial_r,D_y)$,
the norms are those of \cref{subsec:function-spaces}, and
$s>(k-1)/2+2$ is fixed.  The estimates are stated from the unit
cylinder to the cylinder of radius $1/2$; their versions at other
scales are obtained by dilation.

For the translation and degree-one modes, the equations are understood
weakly across
$r=0$, as in \eqref{eq:low-weak-system}.  In the formulas below, test
functions are compactly supported in $[0,1)\times B^n_1$ and extend
smoothly and evenly in $r$.  All trace identities are on $B^n_{1/2}$.

\subsubsection{Translation modes}
\label{subsec:schauder-zero}

The translation parameter $z_0:\mathcal O_1\to\R^{k+m}$ satisfies
\begin{align}
 \mathscr L_0z_0&=r^{-1}f_0,
 &\mathscr L_0&=\partial_{rr}+\frac{k-1}{r}\partial_r+\Delta_y.
 \label{eq:schauder-zero-equation}
\end{align}
Its weak formulation at the spine is
\begin{align}
 \int_{\mathcal O_1}z_0\,\mathscr L_0\varphi\,r^{k-1}\,dr\,dy
 &=\int_{\mathcal O_1}f_0\varphi\,r^{k-2}\,dr\,dy.
 \label{eq:schauder-zero-weak}
\end{align}
This is the weak formulation of a radially symmetric Poisson equation
in $\R^{k+n}$, and the proof below uses this lifting.

\leanproof{Proposition42Proof}{20}
\begin{proposition}[Estimate for the translation modes]
\label{prop:schauder-zero}
For $k\geq2$, let $0<\alpha<1$.  Suppose that
$z_0\in C^2(\mathcal O_1;\R^{k+m})$ is bounded,
$\|f_0\|_{\alpha;1}<\infty$, and
\eqref{eq:schauder-zero-equation} holds both classically for $r>0$
and in the sense of \eqref{eq:schauder-zero-weak}.  Then
\begin{align}
 \|Dz_0\|_{\alpha;1/2}+\|rD^2z_0\|_{\alpha;1/2}
 &\leq C\bigl(\|f_0\|_{\alpha;1}
               +\|z_0\|_{L^\infty(\mathcal O_1)}\bigr),
 \label{eq:schauder-zero-estimate}
\end{align}
where $C$ depends only on $k,n,\alpha$.  The trace belongs to
$C^{1,\alpha}(B^n_{1/2};\R^{k+m})$, and
\begin{align}
 \partial_rz_0(0,y)&=\frac{f_0(0,y)}{k-1},
 &(rD^2z_0)|_{r=0}&=0.
 \label{eq:schauder-zero-traces}
\end{align}
\end{proposition}

\begin{proof}
Set
\[
 M:=\|f_0\|_{\alpha;1}+\|z_0\|_{L^\infty(\mathcal O_1)}.
\]
All constants below depend only on $k,n,\alpha$.  We first remove the
part of the solution responsible for its possibly nonzero radial
derivative at the spine.  The remainder can then be treated as a
radial solution of an ordinary Poisson equation in the lifted space $\R^{k+n}$.

\emph{Removing the trace of the source.}
Write $F(y):=f_0(0,y)$ and extend $F$ to a bounded $C^{0,\alpha}$
function on $\R^n$ with norm at most $CM$.  Such an extension is
obtained by composing $F$ with the nearest-point projection onto
$\overline{B^n_1}$.  Choose a smooth mollifier
$\eta\in C_c^\infty(B^n_1)$ with integral one, and set
\begin{align}
 S_rF(y)&:=\int_{\R^n}\eta(\zeta)F(y-r\zeta)\,d\zeta,
 &a_*(r,y)&:=\frac{r}{k-1}S_rF(y).
 \label{eq:zero-trace-lifting}
\end{align}
The smoothing scale is the distance $r$ to the spine; see
\cref{fig:mollified-lift}.  In particular,
we never differentiate the H\"older function $F$ itself.  The usual
mollifier estimates give
\begin{align}
 \|S_rF-F\|_{L^\infty(\R^n)}&\leq CM r^\alpha,
 &\|D^jS_rF\|_{L^\infty(\R^n)}&\leq C_jM r^{\alpha-j}
 \quad(j\geq1).
 \label{eq:zero-mollifier-bounds}
\end{align}
Here $D$ still includes both $\partial_r$ and $D_y$.
Moreover, $S_rF$ is jointly $C^{0,\alpha}$ in $(r,y)$, with norm
at most $CM$.  For $j=1,2$, the terms $r^jD^jS_rF$ have size
$CMr^\alpha$ and first derivative bounded by $CMr^{\alpha-1}$.
Comparing nearby points by this derivative bound, and points farther
apart by the size bound, shows that these terms are $C^{0,\alpha}$
with norm at most $CM$ and zero trace.

A calculation, retaining the radial derivatives of the mollifier,
gives
\begin{align}
 r\mathscr L_0a_*
 &=S_rF+\frac{(k+1)r\partial_rS_rF
                +r^2(\partial_{rr}+\Delta_y)S_rF}{k-1},
 \label{eq:zero-lifting-equation}\\
 \partial_ra_*&=\frac{S_rF+r\partial_rS_rF}{k-1},
 &D_ya_*&=\frac{rD_yS_rF}{k-1}.
 \label{eq:zero-lifting-gradient}
\end{align}
Consequently, if
\begin{align}
 v&:=z_0-a_*,
 &g&:=f_0-r\mathscr L_0a_*,
 \label{eq:zero-remainder-definition}
\end{align}
then
\begin{align}
 \|Da_*\|_{\alpha;1}+\|rD^2a_*\|_{\alpha;1}
       +\|g\|_{\alpha;1}&\leq CM,
 &g(0,y)&=0,
 \label{eq:zero-lifting-estimates}\\
 \mathscr L_0v&=r^{-1}g,
 &|g(r,y)|&\leq CM r^\alpha.
 \label{eq:zero-remainder-equation}
\end{align}
The function $a_*$ also satisfies its equation weakly across the
spine: $a_*=O(r)$ and $Da_*=O(1)$, so the boundary integrals at
$r=\epsilon$ are $O(\epsilon^{k-1})$ and tend to zero because
$k\geq2$.  Thus the weak formulation is preserved on subtracting
$a_*$.

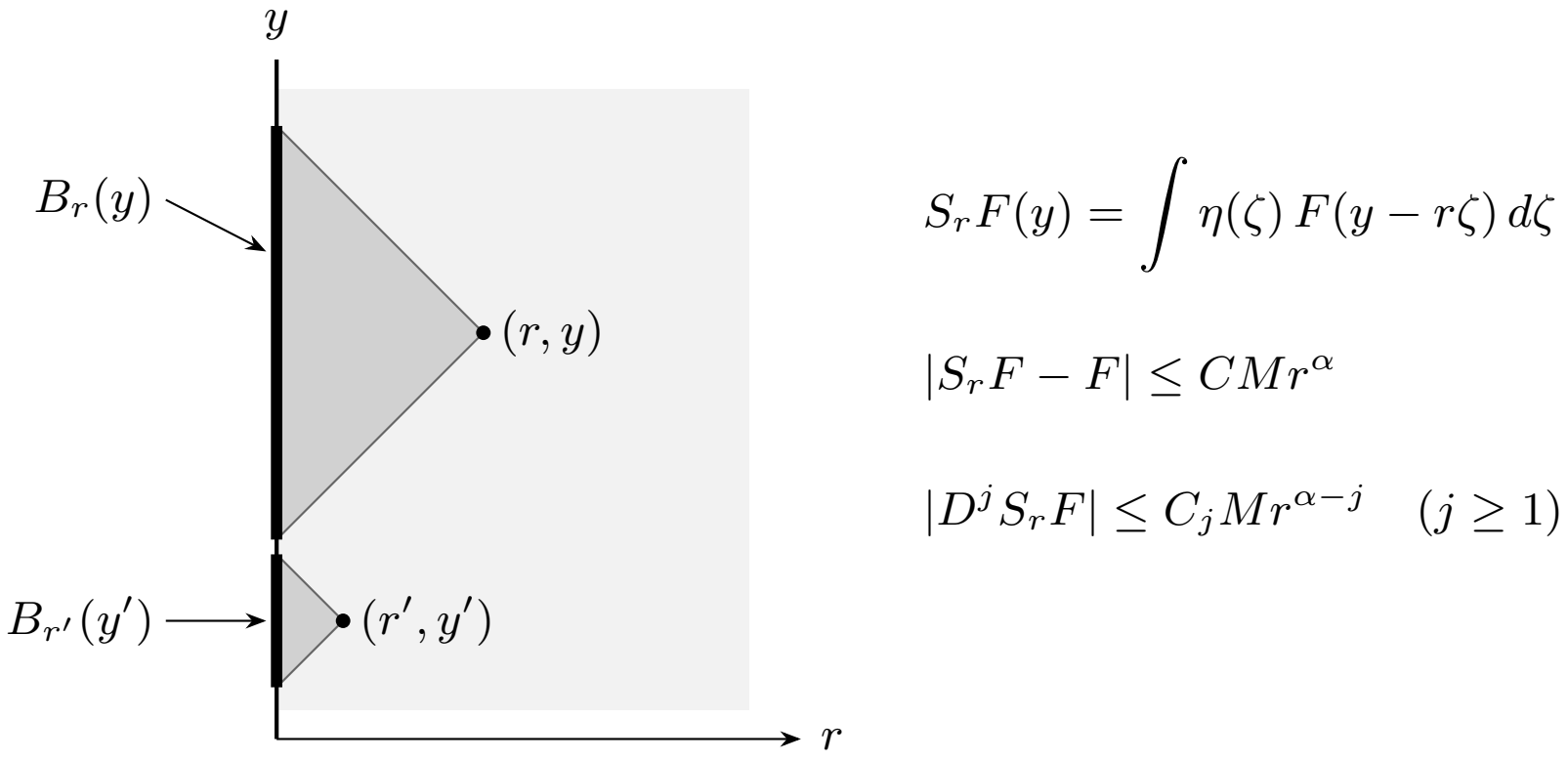
\begin{figure}[tbp]
\centering
\begin{tikzpicture}[font=\footnotesize, >={Stealth[length=4pt]},
  note/.style={align=flush left, text width=5.2cm, inner sep=2pt,
    anchor=west}]
\begin{scope}
 \fill[black!5] (0,-2.1) rectangle (3.2,2.1);
 \foreach \r/\y in {1.4/0.45, 0.45/-1.5}{
   \fill[black!18] (0,{\y-\r}) -- (\r,\y) -- (0,{\y+\r}) -- cycle;
   \draw[black!60] (0,{\y-\r}) -- (\r,\y) -- (0,{\y+\r});
   \draw[line width=2.2pt] (0,{\y-\r}) -- (0,{\y+\r});
   \fill (\r,\y) circle (1.4pt);
 }
 \draw[thick] (0,-2.3) -- (0,2.3);
 \node[anchor=west, inner sep=3pt] at (1.4,0.45) {$(r,y)$};
 \node[anchor=west, inner sep=3pt] at (0.45,-1.5) {$(r',y')$};
 \draw[->] (0,-2.3) -- (3.55,-2.3) node[right] {$r$};
 \node[above] at (0,2.3) {$y$};
 \draw[<-] (-0.07,1.0) -- (-0.75,1.35)
   node[left, inner sep=2pt] {$B_r(y)$};
 \draw[<-] (-0.07,-1.5) -- (-0.75,-1.5)
   node[left, inner sep=2pt] {$B_{r'}(y')$};
\end{scope}
\node[note] at (4.3,1.25)
  {$S_rF(y)=\displaystyle\int\eta(\zeta)\,F(y-r\zeta)\,d\zeta$};
\node[note] at (4.3,0.15)
  {$|S_rF-F|\leq CMr^\alpha$};
\node[note] at (4.3,-0.75)
  {$|D^jS_rF|\leq C_jMr^{\alpha-j}$\quad$(j\geq1)$};
\end{tikzpicture}
\caption{The lifting of the trace of the source.  The value at $(r,y)$
of $S_rF$ is an average of the trace $F=f_0(0,\cdot)$ over the ball
$B_r(y)$ of the spine (thick), so that the scale of the smoothing is
the distance from the spine.  Thus $S_rF$ converges to $F$ at the rate
$r^\alpha$ as $r\downarrow0$, while each derivative in $(r,y)$ costs a
factor $r^{-1}$, and the H\"older continuous function $F$ itself is
never differentiated.  The same lifting, with values in the angular
Sobolev spaces, is used for the superlinear and the exceptional
modes.}
\label{fig:mollified-lift}
\end{figure}

\emph{First derivatives of the remainder.}
Put $\mathcal D_R:=B^k_R\times B^n_R$ and lift $v$ radially:
\begin{align}
 \widetilde v(x,y)&:=v(|x|,y),
 &\Delta_{x,y}\widetilde v&=\frac{g(|x|,y)}{|x|}.
 \label{eq:zero-lifted-Poisson}
\end{align}
The source is locally integrable.  Spherical averaging of a smooth
test function in $x$, followed by polar integration, reduces this
identity to the weak formulation for $v$.  Thus it holds in
distributions throughout $\mathcal D_1$, including $x=0$.

We use the following elementary observation: if $q\in C^{0,\alpha}$
in $(r,y)$ and $q(0,y)=0$, then each
$q(|x|,y)x_i/|x|$, extended by zero at $x=0$, is $C^{0,\alpha}$
with norm at most $C\|q\|_{C^{0,\alpha}}$.
Indeed, radial and axial increments are controlled by the H\"older
bound for $q$, while on $|x|=|x'|=r$ the angular increment is at most
\[
 C\|q\|_{C^{0,\alpha}}r^\alpha
 \min\{1,|x-x'|/r\}
 \leq C\|q\|_{C^{0,\alpha}}|x-x'|^\alpha.
\]
Define, componentwise,
\[
 b(r,y):=\int_0^1 s^{k-2}g(sr,y)\,ds,
 \qquad A_i(x,y):=\frac{x_i}{|x|}b(|x|,y),\quad 1\leq i\leq k.
\]
Then $\|b\|_{\alpha;1}\leq CM$ and $|b(r,y)|\leq CM r^\alpha$,
so the observation gives $\|A\|_{C^{0,\alpha}(\mathcal D_1)}\leq CM$.
Moreover,
\[
 \diver_x A
 =r^{1-k}\partial_r(r^{k-1}b)=\frac{g(r,y)}r.
\]
This identity holds across the spine, since the boundary term on
$|x|=\epsilon$ is $O(\epsilon^{k-1+\alpha})$.
Hence $\Delta\widetilde v=\diver_x A$ in distributions.
Interior divergence-form Schauder estimates, applied to mollifications
and then passed to the limit, give
\begin{align}
 \|\widetilde v\|_{C^{1,\alpha}(\mathcal D_{3/4})}
 &\leq C\bigl(\|\widetilde v\|_{L^\infty(\mathcal D_1)}
             +\|A\|_{C^{0,\alpha}(\mathcal D_1)}\bigr)
 \leq CM.
 \label{eq:zero-remainder-C1alpha}
\end{align}
Rotational invariance gives $\nabla_x\widetilde v(0,y)=0$.
Restricting to a fixed radial ray and writing
$\psi(y):=\widetilde v(0,y)$, we obtain
\begin{align}
 \|\psi\|_{C^{1,\alpha}(B^n_{3/4})}&\leq CM,
 &|\partial_rv(r,y)|&\leq CM r^\alpha,
 \notag\\
 |D_yv(r,y)-D_y\psi(y)|&\leq CM r^\alpha,
 &|v(r,y)-\psi(y)|&\leq CM r^{1+\alpha}.
 \label{eq:zero-remainder-traces}
\end{align}

\emph{The weighted Hessian.}
For each $i$, the coordinate product $W_i:=x_i\widetilde v$ satisfies
\[
 \Delta_{x,y}W_i
 =\frac{x_i}{|x|}g(|x|,y)+2\partial_{x_i}\widetilde v.
\]
The observation above and \eqref{eq:zero-remainder-C1alpha} bound
the right-hand side in $C^{0,\alpha}(\mathcal D_{3/4})$ by $CM$.
Interior Schauder estimates \cite[Chapter~6]{GT} therefore give
$\|W_i\|_{C^{2,\alpha}(\mathcal D_{1/2})}\leq CM$.
Restrict $W_1$ to $x=re_1$ and set $w(r,y):=W_1(re_1,y)=rv(r,y)$.
The product rule gives
\begin{align}
 r\partial_{rr}v&=\partial_{rr}w-2\partial_rv,
 &r\partial_rD_yv&=\partial_rD_yw-D_yv,
 &rD_y^2v&=D_y^2w.
 \label{eq:zero-coordinate-product}
\end{align}
These identities prove the joint H\"older bound for $rD^2v$.
The function $w$ extends oddly in $r$, so $\partial_{rr}w(0,y)=0$;
also $w(0,y)=0$ and $\partial_rw(0,y)=\psi(y)$ imply
$D_y^2w(0,y)=0$ and $\partial_rD_yw(0,y)=D_y\psi(y)$.
Together with \eqref{eq:zero-remainder-traces}, these identities
show that every right-hand side in \eqref{eq:zero-coordinate-product}
has zero trace.  Hence
\begin{align}
 \|rD^2v\|_{\alpha;1/2}&\leq CM,
 &|rD^2v(r,y)|&\leq CM r^\alpha.
 \label{eq:zero-weighted-Hessian-global}
\end{align}
Adding \eqref{eq:zero-lifting-estimates} proves
\eqref{eq:schauder-zero-estimate}.

\emph{The trace identities.}
Since $a_*(0,y)=0$, the trace of $z_0$ is $\psi(y)$, which
belongs to $C^{1,\alpha}$.  Combining the mollifier bounds with
\cref{eq:zero-remainder-traces,eq:zero-weighted-Hessian-global}
gives, uniformly for $|y|<1/2$,
\begin{align}
 \left|z_0(r,y)-\psi(y)-\frac{rF(y)}{k-1}\right|
 &\leq CM r^{1+\alpha},
 \notag\\
 \left|\partial_rz_0(r,y)-\frac{F(y)}{k-1}\right|
       +|D_yz_0(r,y)-D_y\psi(y)|
 &\leq CM r^\alpha,
 \notag\\
 |rD^2z_0(r,y)|&\leq CM r^\alpha.
 \label{eq:zero-spine-expansion}
\end{align}
These estimates identify the one-sided radial derivative and the
weighted Hessian trace exactly as in \eqref{eq:schauder-zero-traces}.
As a check, we can now pass to the limit in the equation multiplied
by $r$:
\begin{align}
 r\partial_{rr}z_0+(k-1)\partial_rz_0+r\Delta_yz_0&=f_0,
 \notag\\
 (k-1)\partial_rz_0(0,y)&=f_0(0,y).
 \label{eq:zero-spine-equation}
\end{align}
Thus the radial derivative is determined by the source trace.  The
rotational argument gave a zero derivative for the remainder $v$;
the term $a_*$ restores the required derivative of $z_0$.
\end{proof}

In particular, the source $f_0$ may have a nonzero trace.  The equation
determines the radial derivative at the spine through
\eqref{eq:schauder-zero-traces}.  The value term on the right of
\eqref{eq:schauder-zero-estimate} is the translation component of
the anchor norm \eqref{eq:anchor-norm}.

\subsubsection{Degree-one modes}
\label{subsec:schauder-one}

After writing the degree-one height as $r\mathcal I_1z_1$, its
parameter $z_1:\mathcal O_1\to V_1$ satisfies
\begin{align}
 \mathscr L_1z_1&=r^{-2}f_1,
 &\mathscr L_1&=\partial_{rr}+\frac{k+1}{r}\partial_r+\Delta_y.
 \label{eq:schauder-one-equation}
\end{align}
The corresponding weak formulation is
\begin{align}
 \int_{\mathcal O_1}z_1\,\mathscr L_1\varphi\,r^{k+1}\,dr\,dy
 &=\int_{\mathcal O_1}f_1\varphi\,r^{k-1}\,dr\,dy.
 \label{eq:schauder-one-weak}
\end{align}
This is the weak formulation of a radially symmetric Poisson equation
in $\R^{k+2+n}$ with source $f_1/r^2$.
The estimate below holds componentwise for every integer $k\geq1$
and any finite-dimensional target space; in particular, $k=1$
corresponds to effective radial dimension three.  The case $k=1$ is
needed only in \cref{part:harmonic,part:generalizations}.

\leanproof{Proposition43Proof}{49}
\begin{proposition}[Estimate for the degree-one modes]
\label{prop:schauder-one}
For $k\geq1$, let $0<\alpha<1$.  Suppose that $z_1\in C^2(\mathcal O_1;V_1)$
is bounded, $\|f_1\|_{\alpha;1}<\infty$, and
\eqref{eq:schauder-one-equation} holds both classically for $r>0$
and in the sense of \eqref{eq:schauder-one-weak}.  Then necessarily
\begin{align}
 f_1(0,y)&=0.
 \label{eq:schauder-one-compatibility}
\end{align}
Moreover, the following estimate holds:
 \begin{align}
 \|z_1\|_{\alpha;1/2}
 +\|rDz_1\|_{\alpha;1/2}
 +\|r^2D^2z_1\|_{\alpha;1/2}
 &\leq C\bigl(\|f_1\|_{\alpha;1}
               +\|rz_1\|_{L^\infty(\mathcal O_1)}\bigr),
 \label{eq:schauder-one-estimate}
\end{align}
where $C$ depends only on $k,n,\alpha$.  Moreover,
\begin{align}
 (rDz_1)|_{r=0}&=0,
 &(r^2D^2z_1)|_{r=0}&=0.
 \label{eq:schauder-one-traces}
\end{align}
\end{proposition}

\begin{proof}
\emph{Compatibility at the spine.}
For $\varphi\in C_c^\infty(B^n_1)$, set
\begin{align}
 b_\varphi(r)&:=\int z_1(r,y)\varphi(y)\,dy,
 &F_\varphi(r)&:=\int f_1(r,y)\varphi(y)\,dy,
 \notag\\
 H_\varphi(r)&:=\int z_1(r,y)\Delta_y\varphi(y)\,dy.
 \label{eq:one-averaged-functions}
\end{align}
Testing the classical equation in $y$ gives
\begin{align}
 (r^{k+1}b_\varphi')'
 &=r^{k-1}F_\varphi-r^{k+1}H_\varphi.
 \label{eq:one-averaged-ODE}
\end{align}
The functions $b_\varphi,H_\varphi$ are bounded, and
$F_\varphi(r)=F_\varphi(0)+O_\varphi(r^\alpha)$.
Thus the right-hand side is integrable at zero, and
$r^{k+1}b_\varphi'$ has a finite limit $c_\varphi$.
Integrating twice yields
\begin{align}
 b_\varphi'(r)
 &=c_\varphi r^{-k-1}+\frac{F_\varphi(0)}{kr}
       +O_\varphi(r^{\alpha-1}+r),
 \label{eq:one-log-derivative}\\
 b_\varphi(r)
 &=-\frac{c_\varphi}{k}r^{-k}
       +\frac{F_\varphi(0)}{k}\log r+O_\varphi(1).
 \label{eq:one-log-obstruction}
\end{align}
Boundedness first forces $c_\varphi=0$ and then $F_\varphi(0)=0$.
Since $\varphi$ is arbitrary and $f_1$ is continuous, this proves
\eqref{eq:schauder-one-compatibility} pointwise.  Put
\[
 M:=\|f_1\|_{\alpha;1}+\|rz_1\|_{L^\infty(\mathcal O_1)}.
\]
All constants below depend only on $k,n,\alpha$, and
$|f_1(r,y)|\leq Mr^\alpha$.

\emph{Lifting the equation.}
Set $\mathcal D_R:=B^k_R\times B^n_R$, and, for $1\leq i\leq k$,
\[
 W_i(x,y):=x_i z_1(|x|,y),\qquad W_i(0,y):=0.
\]
For $r=|x|>0$, direct differentiation gives
\begin{align}
 \Delta_{x,y}W_i
 &=x_i\mathscr L_1z_1=\frac{x_i}{r^2}f_1(r,y).
 \label{eq:one-height-equation}
\end{align}
Testing against the first spherical harmonics reduces the weak
form of this identity to \eqref{eq:schauder-one-weak}, so it holds
across $x=0$.  When $k=1$, this amounts to writing each smooth
odd test function as $x\varphi(|x|,y)$, with $\varphi$ smooth and
even in $r$; even tests vanish by parity.
For $k\geq2$, define
\[
 b(r,y):=\int_0^1s^{k-2}f_1(sr,y)\,ds,
 \qquad T_{ij}(x,y):=b(r,y)\frac{x_ix_j}{r^2},
\]
with $T=0$ at $x=0$.
Then $\|b\|_{\alpha;1}\leq CM$ and $b=O(Mr^\alpha)$.
The angular H\"older argument in the proof of
\cref{prop:schauder-zero}, applied to $x_ix_j/r^2$, gives
$\|T\|_{C^{0,\alpha}(\mathcal D_1)}\leq CM$.
Moreover,
\[
 \sum_{j=1}^k\partial_{x_j}T_{ij}
 =\frac{x_i}{r}\left(\partial_rb+\frac{k-1}{r}b\right)
 =\frac{x_i}{r^2}f_1(r,y).
\]
The flux on $r=\epsilon$ is $O(M\epsilon^{k-1+\alpha})$, so this
identity also holds across the spine.  Extend each row of $T$ by
zero in the axial directions.

For $k=1$, use the functions $b,c$ constructed in
\cref{rem:schauder-zero-dimension-one} (in \cref{sec:harmonic-pde},
where the translation equation of effective radial dimension one is
treated), with $f_1$ in place of $f_0$; this is legitimate, since that
construction only uses a H\"older source with zero trace, and
$f_1(0,\cdot)=0$ by the first step.  Set
\[
 T(x,y):=\bigl(b(|x|,y),\operatorname{sgn}(x)c(|x|,y)\bigr).
\]
For $n=0$, take $S_t=\Id$ and omit $c$.
The same joint H\"older bounds and zero traces give
$\|T\|_{C^{0,\alpha}}\leq CM$ and
$\diver_{x,y}T=f_1(|x|,y)/x$ in distributions.
Thus, in every case, \eqref{eq:one-height-equation}
is a divergence-form equation with H\"older data.  Interior
Schauder estimates, justified by mollification as above, give
\begin{align}
 \|W\|_{C^{1,\alpha}(\mathcal D_{3/4})}
 &\leq C\bigl(\|T\|_{C^{0,\alpha}(\mathcal D_1)}
              +\|W\|_{L^\infty(\mathcal D_1)}\bigr)
 \leq CM,
 \label{eq:one-height-estimate}
\end{align}
since $|W(x,y)|=r|z_1(r,y)|$.
Next set $Q:=\sum_i x_iW_i=|x|^2z_1(|x|,y)$.  The product rule
in distributions gives
\[
 \Delta_{x,y}Q=f_1(|x|,y)+2\sum_i\partial_{x_i}W_i.
\]
The right-hand side is $C^{0,\alpha}$ on $\mathcal D_{3/4}$ with
norm at most $CM$.  Ordinary interior Schauder estimates
\cite[Chapter~6]{GT} therefore yield
\begin{align}
 \|Q\|_{C^{2,\alpha}(\mathcal D_{1/2})}&\leq CM.
 \label{eq:one-quadratic-product-estimate}
\end{align}

\emph{Weighted estimates and traces.}
Restrict to $x=re_1$ and write
$w(r,y):=W_1(re_1,y)=rz_1(r,y)$ and
$q(r,y):=Q(re_1,y)=r^2z_1(r,y)$.
Since $w(0,y)=0$,
\begin{align}
 z_1(r,y)&=\int_0^1\partial_rw(sr,y)\,ds.
 \label{eq:one-trace-representation}
\end{align}
Thus $z_1$ extends in $C^{0,\alpha}$ to the spine, with
$\|z_1\|_{\alpha;3/4}\leq CM$ and trace
$\psi(y):=\partial_rw(0,y)$.
The identities
\begin{align}
 r\partial_rz_1&=\partial_rw-z_1,
 &rD_yz_1&=D_yw,
 \notag\\
 r^2\partial_{rr}z_1&=\partial_{rr}q-4r\partial_rz_1-2z_1,
 &r^2\partial_rD_yz_1&=\partial_rD_yq-2rD_yz_1,
 \notag\\
 r^2D_y^2z_1&=D_y^2q
 \label{eq:one-coordinate-products}
\end{align}
and \cref{eq:one-height-estimate,eq:one-quadratic-product-estimate}
prove \eqref{eq:schauder-one-estimate}.

At $r=0$, $D_yw=0$ and $\partial_rw=\psi$, so the first line
of \eqref{eq:one-coordinate-products} has zero trace.
Also $q(0,y)=\partial_rq(0,y)=0$ and
$q(r,y)=r^2\psi(y)+O(Mr^{2+\alpha})$, whence
\[
 \partial_{rr}q(0,y)=2\psi(y),\qquad
 \partial_rD_yq(0,y)=D_y^2q(0,y)=0.
\]
The remaining lines of \eqref{eq:one-coordinate-products} therefore
have zero trace as well.  Their H\"older bounds give, uniformly for
$|y|<1/2$,
\begin{align}
 |z_1(r,y)-\psi(y)|+|rDz_1(r,y)|+|r^2D^2z_1(r,y)|
 &\leq CM r^\alpha.
 \label{eq:one-spine-trace-rates}
\end{align}
This proves \eqref{eq:schauder-one-traces}.
\end{proof}

Although the estimate uses only the weaker anchor $\|rz_1\|_\infty$,
the qualitative boundedness of $z_1$ itself is essential: it excludes
the singular branches $r^{-k}$ and $\log r$ in the first step of the
proof, which gives the compatibility condition
\eqref{eq:schauder-one-compatibility}.

\subsubsection{Superlinear modes}
\label{subsec:schauder-superlinear}

Let $\Pi_>$ be the angular spectral projection onto the eigensections
of $-\mathscr J_\G$ with eigenvalue $\mu>k-1$.  Its range is contained
in $P_HL^2(\G;\Nbundle)$.  Set $z_>:=\Pi_>z_H$ and
$f_>:=\Pi_>f_H$.  The equation on this subspace is
\begin{align}
 \mathscr L_Hz_>&=r^{-1}f_>,
 &\mathscr L_H&=\partial_{rr}+\frac{k-1}{r}\partial_r+\Delta_y
                  +\frac{1}{r^2}\mathscr J_\G.
 \label{eq:schauder-superlinear-equation}
\end{align}
These modes have positive homogeneous exponents greater than one
for the height $z_>$.  For the normalized height $q_>:=z_>/r$, the
equation takes the form
\begin{align}
 &r^2(\partial_{rr}q_>+\Delta_yq_>)
 +(k+1)r\partial_rq_>-\mathsf A_>q_>=f_>,
 \label{eq:schauder-superlinear-normalized}\\
 &\mathsf A_>:= -\mathscr J_\G-(k-1)\Id
 \quad\text{on }\operatorname{ran}\Pi_>.
 \label{eq:schauder-positive-angular-operator}
\end{align}
The operator $\mathsf A_>$ is strictly positive.  The first positive
indicial exponent for $q_>$ is $\alpha_{\rm sp}$ from
\eqref{eq:spectral-exponent}.

\leanproof{Proposition44Proof}{24}
\begin{proposition}[Estimate for the superlinear modes]
\label{prop:schauder-superlinear}
For $k\geq1$, let $0<\alpha<\min\{1,\alpha_{\rm sp}\}$.  Suppose that
$\Pi_>q_>=q_>$, that
$q_>\in C^2(\mathcal O_1;H^s(\G))$ takes values in $H^{s+2}(\G)$,
and that $q_>$ is bounded in $H^s(\G)$ on $\mathcal O_1$.
If \eqref{eq:schauder-superlinear-normalized} holds for $r>0$ with
$\|f_>\|_{\alpha,s;1}<\infty$, then
\begin{align}
 &\|q_>\|_{\alpha,s+2;1/2}
 +\|rDq_>\|_{\alpha,s+1;1/2}
 +\|r^2D^2q_>\|_{\alpha,s;1/2}
 \notag\\
 &\qquad\leq C\bigl(\|f_>\|_{\alpha,s;1}
        +\|z_>\|_{L^\infty(\mathcal O_1;H^s(\G))}\bigr),
 \qquad z_>=rq_>.
 \label{eq:schauder-superlinear-estimate}
\end{align}
Here $C$ depends only on the model link, $k,n,s,\alpha$.
The traces satisfy
\begin{align}
 q_>(0,\cdot,y)&=-\mathsf A_>^{-1}f_>(0,\cdot,y),
 \notag\\
 (rDq_>)|_{r=0}&=0,
 &(r^2D^2q_>)|_{r=0}&=0.
 \label{eq:schauder-superlinear-traces}
\end{align}
\end{proposition}

For the proof, we use the Hilbert space $E=\Pi_>H^s(\G)$ with its equivalent
spectral norm
\begin{align}
 \|v_>\|_E^2
 &:=\sum_{\mu_\beta>k-1}(1+\mu_\beta)^s
             |\langle v_>,\varphi_\beta\rangle_{L^2(\G)}|^2.
 \label{eq:super-spectral-Hilbert}
\end{align}
In this norm $\mathsf A_>$ is self-adjoint and positive.  If
$a_*:=\min_{\mu_\beta>k-1}(\mu_\beta-k+1)$, then
\begin{align}
 \mathsf A_>&\geq a_*\Id,
 &a_*&=\alpha_{\rm sp}(\alpha_{\rm sp}+k),
 \notag\\
 \|\mathsf A_>v_>\|_E&\approx\|v_>\|_{H^{s+2}(\G)},
 &\|\mathsf A_>^{1/2}v_>\|_E&\approx\|v_>\|_{H^{s+1}(\G)}.
 \label{eq:super-graph-norms}
\end{align}
The last two equivalences follow from the spectral weights and the
positive lower bound $a_*$.  Our equation is
\begin{align}
 (L-\mathsf A_>)q_>&=f_>, &L&:=r^2(\partial_{rr}+\Delta_y)+(k+1)r\partial_r.
 \label{eq:super-P-definition}
\end{align}

We first isolate the elliptic estimate needed on rescaled balls.  Its
point is that the constant does not depend on the size of the angular
eigenvalues: the angular operator $\mathsf A_>$ enters only as a
nonnegative self-adjoint parameter in a resolvent estimate for the
Laplacian in the base variables.

\leanproof{Estimates/Superlinear/Spectral/SuperlinearSpectralInterior}{34}
\begin{lemma}[Interior estimate uniform in the angular spectrum]
\label{lem:super-uniform-interior}
Let $0<\alpha<1$, and let $E$ and
$\mathsf A_>$ be as above.
Let $V\Subset W$ be fixed balls in $\R^{n+1}$, and suppose
\begin{align}
 \Delta u_>+b\,\partial_1u_>-a\mathsf A_>u_>&=g_>\quad\text{on }W,
 \notag\\
 a\geq\Lambda^{-1},\qquad
 \|a\|_{C^{0,1}(W)}+\|b\|_{C^{0,\alpha}(W)}&\leq\Lambda.
 \label{eq:super-interior-equation}
\end{align}
Here $a,b$ are scalar functions, $u_>\in C^2(W;E)$ takes values in
$\Pi_>H^{s+2}(\G)$, and $g_>\in C^{0,\alpha}(W;E)$.  Then
\begin{align}
 &\|(u_>,Du_>,\mathsf A_>u_>,D^2u_>,\mathsf A_>^{1/2}Du_>)\|_{C^{0,\alpha}(V;E)}
 \notag\\
 &\qquad\leq C\bigl(\|g_>\|_{C^{0,\alpha}(W;E)}
                        +\|u_>\|_{L^\infty(W;E)}\bigr),
 \label{eq:super-uniform-interior}
\end{align}
where tuple norms denote sums of component norms.  The constant
depends on $V,W,n,\alpha,\Lambda$, and is independent of the largest
angular eigenvalue.
\end{lemma}

\begin{proof}
For the constant-coefficient estimate, fix
$a_0\in[\Lambda^{-1},\Lambda]$, put $\mathsf d=n+1$, and consider
\begin{align}
 v_>&=(1+a_0\mathsf A_>-\Delta)^{-1}F_>,
 &R_>(\xi)&:=(1+a_0\mathsf A_>+|\xi|^2)^{-1}.
 \label{eq:super-resolvent}
\end{align}
The Fourier multipliers for
$v_>,D_iv_>,a_0\mathsf A_>v_>,D_iD_jv_>,
\sqrt{a_0}\mathsf A_>^{1/2}D_iv_>$ are, respectively,
\begin{align}
 &R_>(\xi),\qquad i\xi_iR_>(\xi),\qquad
 a_0\mathsf A_>R_>(\xi),
 \notag\\
 &-\xi_i\xi_jR_>(\xi),\qquad
 i\xi_i\sqrt{a_0}\mathsf A_>^{1/2}R_>(\xi).
 \label{eq:super-multiplier-symbols}
\end{align}
The spectral theorem reduces their operator norms to scalar
bounds with $\mathsf A_>$ replaced by $\lambda\geq0$.  Put
$S=1+a_0\lambda+|\xi|^2$.  Differentiating the scalar resolvent gives
\begin{align}
 \partial_\xi^\beta S^{-1}
 &=\sum_{\ell,\nu}c_{\ell,\nu}\xi^\nu S^{-1-\ell},
 &|\nu|&=2\ell-|\beta|,
 \notag\\
 |\partial_\xi^\beta S^{-1}|
 &\leq C_\beta S^{-1-|\beta|/2},
 \label{eq:super-scalar-resolvent-bounds}
\end{align}
since $|\xi|\leq S^{1/2}$.  For each numerator
$q\in\{1,i\xi_i,a_0\lambda,-\xi_i\xi_j,
 i\xi_i\sqrt{a_0\lambda}\}$, the product rule and
$\sqrt{a_0\lambda}\leq S^{1/2}$ therefore give
\begin{align}
 |\partial_\xi^\beta(q/S)|
 &\leq C_\beta S^{-|\beta|/2}
 \leq C'_\beta(1+|\xi|)^{-|\beta|}.
 \label{eq:super-scalar-symbol-bounds}
\end{align}
Indeed, each derivative of a numerator lowers its degree in $\xi$
by one.  If $m(\xi)$ is any of the five operator symbols and
$m_\lambda(\xi)$ its scalar counterpart, spectral calculus now yields
\begin{align}
 \|\partial_\xi^\beta m(\xi)\|_{\mathcal L(E)}
 &\leq\sup_{\lambda\in\sigma(\mathsf A_>)}
                  |\partial_\xi^\beta m_\lambda(\xi)|
 \notag\\
 &\leq C_\beta(1+|\xi|)^{-|\beta|}.
 \label{eq:super-multiplier-bounds}
\end{align}
The uniform scalar bounds also justify differentiation in operator
norm.  The constants are independent of $a_0$ and of the upper
end of the angular spectrum.

Let $\{\varphi_j\}_{j\geq0}$ be a smooth inhomogeneous dyadic partition
of unity on $\R^{\mathsf d}$, and let $\Delta_j=\varphi_j(D)$ be the
corresponding Littlewood--Paley projections \cite{LittlewoodPaley1931}.
For $0<\alpha<1$, H\"older spaces coincide with the Besov spaces
$B^\alpha_{\infty,\infty}$:
\begin{align}
 \|F_>\|_{C^{0,\alpha}(\R^{\mathsf d};E)}
 &\approx\sup_{j\geq0}2^{j\alpha}
                 \|\Delta_jF_>\|_{L^\infty(E)}.
 \label{eq:super-Holder-Besov}
\end{align}
For scalar functions see \cite[Section~2.5.7]{Triebel83}; the proof
uses only Bernstein's inequality and the telescoping sum
$F_>=\sum_j\Delta_jF_>$, so it applies verbatim to functions with
values in the Hilbert space $E$; compare \cite{GirardiWeis2003}.

We now check that the symbol bounds
\eqref{eq:super-multiplier-bounds} imply that each Fourier multiplier
$T_m$ is bounded on $C^{0,\alpha}(\R^{\mathsf d};E)$, uniformly in
$a_0$ and the angular spectrum.  Put
$\widetilde\varphi_j=\varphi_{j-1}+\varphi_j+\varphi_{j+1}$, with
$\varphi_{-1}=0$, and $\widetilde\Delta_j=\widetilde\varphi_j(D)$.  Then
$\Delta_jT_mF_>=K_j*\widetilde\Delta_jF_>$, where
$K_j:=\mathcal F^{-1}(\varphi_jm)$ is an $\mathcal L(E)$-valued Bochner
integral.  For $j\geq1$ the support of $\varphi_j$ has measure at most
$C2^{j\mathsf d}$, so $\|K_j(x)\|_{\mathcal L(E)}\leq C2^{j\mathsf d}$.
Moreover, for $|\beta|=\mathsf d+1$, the Leibniz rule and
\eqref{eq:super-multiplier-bounds} give
$\|\partial_\xi^\beta(\varphi_jm)\|_{L^1}\leq C2^{-j}$, and integration
by parts gives $|x|^{\mathsf d+1}\|K_j(x)\|_{\mathcal L(E)}\leq C2^{-j}$.
Splitting the integral at $|x|=2^{-j}$ yields
$\|K_j\|_{L^1(\R^{\mathsf d};\mathcal L(E))}\leq C$, and the same bound
holds for $j=0$.  Hence
\[
 \|\Delta_jT_mF_>\|_{L^\infty(E)}
 \leq C\|\widetilde\Delta_jF_>\|_{L^\infty(E)}
 \leq C2^{-j\alpha}\sup_{i\geq0}2^{i\alpha}\|\Delta_iF_>\|_{L^\infty(E)},
\]
and \eqref{eq:super-Holder-Besov} gives the claim.  The constants
depend only on $\mathsf d$, $\alpha$ and the constants in
\eqref{eq:super-multiplier-bounds}; no geometric property of $E$ is
used.

Applying the bound to the five symbols in
\eqref{eq:super-multiplier-symbols}, and using $a_0\geq\Lambda^{-1}$, yields
\begin{align}
 &\|(v_>,Dv_>,\mathsf A_>v_>,D^2v_>,\mathsf A_>^{1/2}Dv_>)\|_{C^{0,\alpha}(\R^{\mathsf d};E)}
 \notag\\
 &\qquad\leq C\|(1+a_0\mathsf A_>-\Delta)v_>\|_{C^{0,\alpha}(\R^{\mathsf d};E)}.
 \label{eq:super-constant-interior}
\end{align}
Here the constant may depend on $\Lambda$.

To obtain \eqref{eq:super-uniform-interior}, first restrict to a
finite sum of angular eigenspaces.  For each fixed truncation,
ordinary scalar Schauder regularity first gives
$u_>\in C^{2,\alpha}_{\rm loc}(W;E)$, so the local norms used below
are finite.  We now establish estimates independent of that
truncation.  Fix $x_0\in W$ and a cutoff
$\zeta$ supported in $B_{2\delta}(x_0)\Subset W$, equal to one on
$B_\delta(x_0)$.  Set $v_>=\zeta u_>$.  Then
\begin{align}
 (1+a(x_0)\mathsf A_>-\Delta)v_>
 &=v_>-\zeta g_>+\zeta b\,\partial_1u_>
 \notag\\
 &\quad+(a(x_0)-a)\mathsf A_>v_>
       -2D\zeta\cdot Du_>-(\Delta\zeta)u_>.
 \label{eq:super-frozen-equation}
\end{align}
The Lipschitz bound for $a$ gives
\begin{align}
 \|(a(x_0)-a)\mathsf A_>v_>\|_{C^{0,\alpha}}
 &\leq C\Lambda\delta^{1-\alpha}
                  \|\mathsf A_>v_>\|_{C^{0,\alpha}}.
 \label{eq:super-freezing-error}
\end{align}
Here the product is extended by zero outside the support of
$\zeta$.  Choose $\delta$ small enough to absorb this term in
\eqref{eq:super-constant-interior}.  The remaining cutoff and drift
terms involve only $u_>$ and $Du_>$.  On nested balls the usual
interpolation inequalities give, for each $\epsilon>0$,
\begin{align}
 \|u_>\|_{C^{0,\alpha}}+\|Du_>\|_{C^{0,\alpha}}
 &\leq\epsilon\|D^2u_>\|_{C^{0,\alpha}}
             +C_\epsilon\|u_>\|_{L^\infty},
 \label{eq:super-lower-interpolation}
\end{align}
where the norms on the right may be taken on a slightly larger
ball.  These inequalities hold for Hilbert-valued functions with
the same constants, by their difference-quotient proof.
Write $\mathcal N(t)$ for the full tuple norm in
\eqref{eq:super-uniform-interior} on $B_t(x_0)$, and set
$F=\|g_>\|_{C^{0,\alpha}(W;E)}+\|u_>\|_{L^\infty(W;E)}$.
Apply \eqref{eq:super-constant-interior} using a cutoff equal to one
on $B_t(x_0)$ and supported in $B_{(t+T)/2}(x_0)$.
After absorbing \eqref{eq:super-freezing-error}, substitution of
\eqref{eq:super-lower-interpolation}, with larger ball $B_T(x_0)$,
gives, for every $\eta>0$ and some fixed $m>0$,
\[
 \mathcal N(t)\leq\eta\mathcal N(T)+C_\eta(T-t)^{-m}F,
 \qquad \delta\leq t<T\leq2\delta.
\]
Choose $\eta2^m<1$ and iterate over
$t_j=2\delta-2^{-j}\delta$.  The error terms form a convergent
geometric series, while the remainder is bounded by
$\eta^j\mathcal N(2\delta)\to0$ for each fixed spectral truncation.
Thus $\mathcal N(\delta)\leq CF$; a finite covering of $V$ proves
\eqref{eq:super-uniform-interior}. Finally apply the estimate to
$\mathbf 1_{[0,N]}(\mathsf A_>)u_>$ and let $N\to\infty$.
The projections commute with the equation and are contractions on
$E$.  The spectral theorem and lower semicontinuity of the
supremum and H\"older quotients give the estimate for $u_>$;
in particular, the uniform bound for $\mathsf A_>^{1/2}D u_>$ on the truncations
shows that $Du_>$ takes values in $\Pi_>H^{s+1}(\G)$.
\end{proof}

\begin{proof}[Proof of \cref{prop:schauder-superlinear}]
We first treat a source with zero trace:
the spectral gap gives a barrier estimate for its solution, and the
interior estimate then controls the weighted derivatives.  For a
general source, we subtract a smoothed lifting of its trace and
apply the zero-trace estimate to the remainder.

\emph{Zero source trace and the spectral gap.}
Suppose first that $f_>(0,y)=0$, and put
\[
 M:=\|f_>\|_{C^{0,\alpha}(\overline{\mathcal O_1};E)}
              +\|rq_>\|_{L^\infty(\mathcal O_1;E)}.
\]
We first bound $q_>$ in $E$.  For $\eta>0$, let
$\phi_\eta=(\|q_>\|_E^2+\eta^2)^{1/2}$.  The convexity inequality
for the Hilbert norm and $\mathsf A_>\geq a_*\Id$ imply
\begin{align}
 L\phi_\eta
 &\geq\frac{\langle Lq_>,q_>\rangle_E}{\phi_\eta}
  =\frac{\langle f_>+\mathsf A_>q_>,q_>\rangle_E}{\phi_\eta},
 \notag\\
 (L-a_*)\phi_\eta
 &\geq-\|f_>\|_E-a_*\eta
 \geq-Mr^\alpha-a_*\eta.
 \label{eq:super-Kato}
\end{align}
The exponent restriction enters through the positive number
\begin{align}
 \delta_\alpha&:=a_*-\alpha(\alpha+k)>0,
 &(L-a_*)r^\alpha&=-\delta_\alpha r^\alpha.
 \label{eq:super-barrier-gap}
\end{align}
Indeed, $a_*=\alpha_{\rm sp}(\alpha_{\rm sp}+k)$, so this is exactly
$\alpha<\alpha_{\rm sp}$.

To keep only the weaker anchor in the estimate, we use a barrier
which blows up on the lateral boundary of $\mathcal O_1$; see
\cref{fig:barrier}.  Set
$d(y):=1-|y|^2$.  Its derivatives give
\begin{align}
 (L-a_*)\bigl(r^\alpha d^{-1-\alpha}\bigr)
 &\leq\bigl(-\delta_\alpha+C(r/d)^2\bigr)
                    r^\alpha d^{-1-\alpha}.
 \label{eq:super-tent-barrier}
\end{align}
Choose $c\in(0,1/2)$ so that the coefficient is at most
$-\delta_\alpha/2$ when $r<cd(y)$.  Let
$M_b:=\|q_>\|_{L^\infty(\mathcal O_1;E)}<\infty$ and, on the
truncated region $\{\epsilon<r<cd(y)\}$, compare $\phi_\eta$ with
\begin{align}
 w(r,y)&:=C_0M r^\alpha d(y)^{-1-\alpha}
       +M_b(\epsilon/r)^{k+\alpha_{\rm sp}}+\eta.
 \label{eq:super-comparison-function}
\end{align}
The middle term solves $(L-a_*)w=0$ when considered alone.  By
\cref{eq:super-Kato,eq:super-tent-barrier}, choosing $C_0$ large
enough gives $(L-a_*)(\phi_\eta-w)\geq0$.  On $r=\epsilon$ the
term $M_b$ bounds $\|q_>\|_E$, while on $r=cd(y)$ the first term
dominates
\[
 \|q_>\|_E\leq\frac{\|rq_>\|_\infty}{cd(y)}.
\]
Thus $\phi_\eta\leq w$ on the boundary, and the maximum principle
for $L-a_*$ gives the same inequality inside.  Let $\eta\downarrow0$
and then $\epsilon\downarrow0$.  The term involving $M_b$ disappears,
leaving
\begin{align}
 \|q_>(r,y)\|_E&\leq CM r^\alpha d(y)^{-1-\alpha}
 \quad\text{when }r<cd(y).
 \label{eq:super-zero-trace-barrier}
\end{align}
On $B^n_{7/8}$ the function $d$ is bounded below.  In the remaining
region $r\geq cd(y)$, the anchor gives the same bound with a larger
constant.  Consequently,
\begin{align}
 \|q_>(r,y)\|_E&\leq CM r^\alpha
 \quad\text{on }\mathcal O_{7/8}.
 \label{eq:super-zero-trace-size}
\end{align}

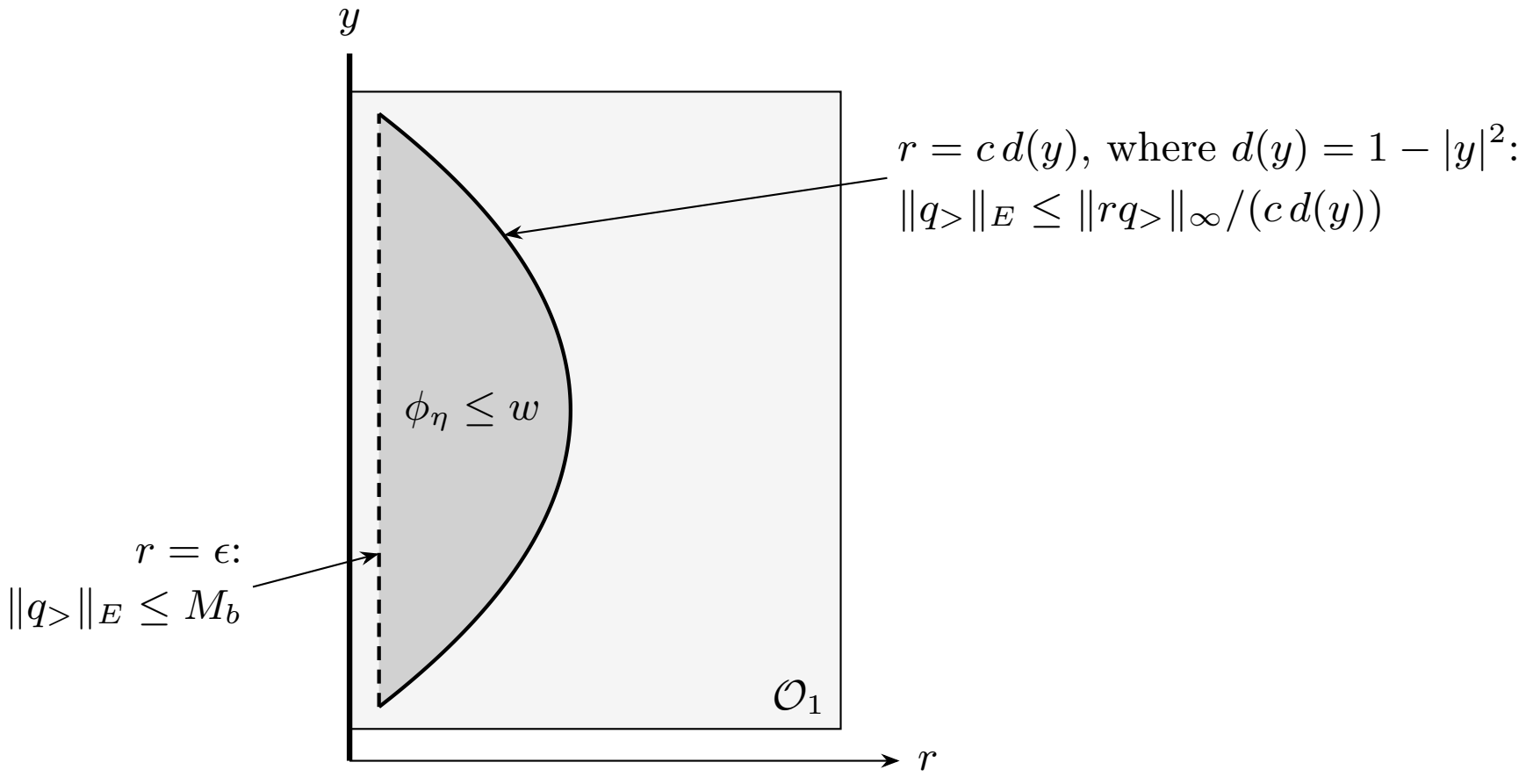
\begin{figure}[tbp]
\centering
\begin{tikzpicture}[font=\footnotesize, >={Stealth[length=4pt]}]
\begin{scope}[x=3.7cm, y=2.4cm]
 \fill[black!4] (0,-1) rectangle (1,1);
 \draw (0,1) -- (1,1) -- (1,-1) -- (0,-1);
 \fill[black!18] plot[domain=-0.9309:0.9309, samples=60, smooth]
   ({0.45*(1-\x*\x)},\x) -- (0.06,0.9309) -- (0.06,-0.9309) -- cycle;
 \draw[thick] plot[domain=-0.9309:0.9309, samples=60, smooth]
   ({0.45*(1-\x*\x)},\x);
 \draw[thick, densely dashed] (0.06,-0.9309) -- (0.06,0.9309);
 \draw[very thick] (0,-1.1) -- (0,1.12);
 \node[above] at (0,1.12) {$y$};
 \draw[->] (0,-1.1) -- (1.12,-1.1) node[right] {$r$};
 \node[anchor=south east, inner sep=3pt] at (1,-1) {$\mathcal O_1$};
 \node at (0.25,0) {$\phi_\eta\leq w$};
 \coordinate (curv) at ({0.45*(1-0.55*0.55)},0.55);
 \coordinate (inn) at (0.06,-0.45);
 \coordinate (cap) at (0.33,-0.3);
\end{scope}
\draw[<-] (curv) -- (4.05,1.75)
  node[right, inner sep=2pt, align=left]
  {$r=c\,d(y)$, where $d(y)=1-|y|^2$:\\[2pt]
   $\|q_>\|_E\leq\|rq_>\|_\infty/(c\,d(y))$};
\draw[<-] (inn) -- ++(-0.95,-0.25)
  node[left, inner sep=2pt, align=right]
  {$r=\epsilon$:\\[1pt] $\|q_>\|_E\leq M_b$};
\end{tikzpicture}
\caption{The comparison region in the proof of
\cref{prop:schauder-superlinear}.  The function
$\phi_\eta=(\|q_>\|_E^2+\eta^2)^{1/2}$ is compared with the barrier $w$
of \eqref{eq:super-comparison-function} on the region
$\{\epsilon<r<c\,d(y)\}$ (shaded).  On the curved part of the boundary
the first term of $w$ dominates $\|q_>\|_E$ through the anchor
$\|rq_>\|_\infty$ alone, since $d$ vanishes on the lateral boundary of
$\mathcal O_1$.  On the inner part $\{r=\epsilon\}$ the second term of
$w$ dominates, and this term disappears as $\epsilon\downarrow0$, since
its exponent is a negative indicial root.  Thus the qualitative bound
$M_b$ on $q_>$ does not enter the final estimate.}
\label{fig:barrier}
\end{figure}

\emph{Weighted derivatives for a source with zero trace.}
Fix $(\rho,y_0)\in\mathcal O_{1/2}$, and let $B^+$ and $B^-$ be
the base balls with this center and radii $\rho/8$ and $\rho/16$.
Under $(r,y)=(\rho R,y_0+\rho Y)$, put
$u_>(R,Y)=q_>(\rho R,y_0+\rho Y)$.  Dividing the rescaled equation by
$R^2$ gives
\begin{align}
 \Delta_{R,Y}u_>+\frac{k+1}{R}\partial_Ru_>-R^{-2}\mathsf A_>u_>
 &=R^{-2}f_>(\rho R,y_0+\rho Y).
 \label{eq:super-rescaled-equation}
\end{align}
On the fixed balls corresponding to $B^+$ and $B^-$, the
coefficients meet the assumptions of
\cref{lem:super-uniform-interior}, with constants independent of
$\rho$.  The supremum of $u_>$ and the rescaled H\"older norm of the
source are at most $CM\rho^\alpha$, by
\eqref{eq:super-zero-trace-size} and $f_>(0,\cdot)=0$.
Consequently, for each of the arrays
\begin{align}
 T=q_>,\qquad \mathsf A_>q_>,\qquad rDq_>,\qquad
 r\mathsf A_>^{1/2}Dq_>,\qquad r^2D^2q_>,
 \label{eq:super-controlled-arrays}
\end{align}
the interior estimate, after scaling back, gives
\begin{align}
 \|T\|_{L^\infty(B^-;E)}
       +\rho^\alpha[T]_{C^{0,\alpha}(B^-;E)}
 &\leq CM\rho^\alpha.
 \label{eq:super-annular-jets}
\end{align}
This is the step that gains two angular derivatives for $q_>$ and one
angular derivative for $rDq_>$.

For two points with radii $r\geq r'$ and separation
$\delta:=|r-r'|+|y-y'|<r/32$, the local seminorm in
\eqref{eq:super-annular-jets} bounds their difference by $CM\delta^\alpha$.
Otherwise $r'\leq r\leq32\delta$, and the pointwise bounds give
the same estimate.  This proves the joint H\"older bound for every
array $T$ in \eqref{eq:super-controlled-arrays}.
Each array therefore extends with zero trace and satisfies
\begin{align}
 \|T\|_{C^{0,\alpha}(\overline{\mathcal O_{1/2}};E)}&\leq CM,
 &\|T(r,y)\|_E&\leq CMr^\alpha.
 \label{eq:super-zero-trace-jets}
\end{align}
Using \eqref{eq:super-graph-norms}, this proves the desired estimate
when the source has zero trace, including zero traces in
$H^{s+2}$ for $q_>$, in $H^{s+1}$ for $rDq_>$, and in $H^s$ for
$r^2D^2q_>$.

\emph{A general source and the spine traces.}
Now let $f_>^0(y):=f_>(0,y)$, with no vanishing assumption.  Extend
$f_>^0$ to a bounded $C^{0,\alpha}$ function on $\R^n$ with values in
$E$, by composing with the nearest-point projection onto
$\overline{B^n_1}$.  For a smooth compactly supported mollifier
$\eta$ of integral one, set
\begin{align}
 S_rf_>^0(y)&:=\int\eta(\zeta)f_>^0(y-r\zeta)\,d\zeta,
 &q_>^{*}(r,y)&:=-\mathsf A_>^{-1}S_rf_>^0(y).
 \label{eq:super-trace-lifting}
\end{align}
As in \eqref{eq:zero-mollifier-bounds}, cancellation of the
differentiated mollifier gives
\begin{align}
 \|S_rf_>^0-f_>^0\|_{L^\infty(E)}
 &\leq Cr^\alpha\|f_>\|_{C^{0,\alpha}(E)},
 \notag\\
 \|D^jS_rf_>^0\|_{L^\infty(E)}
 &\leq C_jr^{\alpha-j}\|f_>\|_{C^{0,\alpha}(E)}
 \quad(j\geq1).
 \label{eq:super-trace-mollifier}
\end{align}
These are derivatives in $(r,y)$; no derivative of $f_>^0$ is
assumed.  The terms $r^jD^jS_rf_>^0$, $j\geq1$, have size
$O(r^\alpha)$ and first derivative $O(r^{\alpha-1})$, so the
near and far comparison makes them jointly $C^{0,\alpha}$ with
zero trace.  Also $S_rf_>^0$ itself is jointly $C^{0,\alpha}$.

Since $\mathsf A_>q_>^{*}=-S_rf_>^0$, direct calculation gives
\begin{align}
 (L-\mathsf A_>)q_>^{*}&=S_rf_>^0-\mathsf A_>^{-1}LS_rf_>^0,
 \notag\\
 (L-\mathsf A_>)(q_>-q_>^{*})&=g_>,
 &g_>&:=f_>-S_rf_>^0+\mathsf A_>^{-1}LS_rf_>^0.
 \label{eq:super-trace-remainder}
\end{align}
The source $g_>$ has zero trace.  By the mollifier estimates, the
boundedness of $\mathsf A_>^{-1}$ and $\mathsf A_>^{-1/2}$ on $E$, and
\eqref{eq:super-graph-norms},
\begin{align}
 &\|q_>^{*}\|_{\alpha,s+2;1}
 +\|rDq_>^{*}\|_{\alpha,s+1;1}
 +\|r^2D^2q_>^{*}\|_{\alpha,s;1}
 \notag\\
 &\qquad+\|g_>\|_{C^{0,\alpha}(\overline{\mathcal O_1};E)}
 \leq C\|f_>\|_{C^{0,\alpha}(\overline{\mathcal O_1};E)}.
 \label{eq:super-lifting-estimate}
\end{align}
The remainder $q_>-q_>^{*}$ is bounded in $E$, and its anchor satisfies
\begin{align}
 \|r(q_>-q_>^{*})\|_{L^\infty(E)}
 &\leq\|rq_>\|_{L^\infty(E)}
          +C\|f_>\|_{C^{0,\alpha}(E)}.
 \label{eq:super-remainder-anchor}
\end{align}
Apply the zero-trace estimate to this remainder and add
\eqref{eq:super-lifting-estimate}.  This proves
\eqref{eq:schauder-superlinear-estimate}, after replacing the
spectral norm by its equivalent $H^s$ norm.

The same argument gives the traces in their full stated angular
regularity.  With
$M=\|f_>\|_{C^{0,\alpha}(E)}+\|rq_>\|_{L^\infty(E)}$, the pointwise
part of \eqref{eq:super-zero-trace-jets} and the mollifier bounds
give, for $|y|<1/2$,
\begin{align}
 \|q_>(r,\cdot,y)+\mathsf A_>^{-1}f_>^0(y)\|_{H^{s+2}(\G)}
 &\leq CMr^\alpha,
 \notag\\
 \|rDq_>(r,\cdot,y)\|_{H^{s+1}(\G)}
       +\|r^2D^2q_>(r,\cdot,y)\|_{H^s(\G)}
 &\leq CMr^\alpha.
 \label{eq:super-strong-trace-rates}
\end{align}
In particular, $q_>(0,\cdot,y)=-\mathsf A_>^{-1}f_>^0(y)$ and the two weighted
derivative traces vanish.  The trace is
$C^{0,\alpha}$ in $y$ with values in $H^{s+2}(\G)$, and may be
nonzero.  These strong limits also justify passing to $r=0$ in
$(L-\mathsf A_>)q_>=f_>$: all terms in $Lq_>$ vanish in $E$, leaving
$-\mathsf A_>q_>(0,\cdot,y)=f_>^0(y)$.  Thus the trace is a consequence of the
equation and boundedness, rather than prescribed boundary data.
\end{proof}

\begin{remark}
\label{rem:super-exponent-restriction}
\emph{The restriction on the exponent.}
The condition $0<\alpha<1$ is the ordinary H\"older range used in
the multiplier and interpolation estimates.  The further condition
$\alpha<\alpha_{\rm sp}$ is precisely the strict barrier
inequality \eqref{eq:super-barrier-gap}; there is no additional loss
of exponent in the angular estimate or in the patching argument.
When $\alpha_{\rm sp}<1$, this spectral restriction is sharp for general
sources.  If $e$ is a lowest eigenvector, $\mathsf A_>e=a_*e$, then
$q_>=r^{\alpha_{\rm sp}}e$ solves $(L-\mathsf A_>)q_>=0$ and fails to be $C^{0,\alpha}$
at zero for any $\alpha>\alpha_{\rm sp}$.  At the endpoint there is the
resonance
\begin{align}
 q_>(r,y)&=\frac{r^{\alpha_{\rm sp}}\log r}{2\alpha_{\rm sp}+k}\,e,
 &(L-\mathsf A_>)q_>&=r^{\alpha_{\rm sp}}e.
 \label{eq:super-endpoint-resonance}
\end{align}
The source is $C^{0,\alpha_{\rm sp}}$ and $q_>$ is bounded, but
$q_>/r^{\alpha_{\rm sp}}$ is unbounded, so $q_>$ is not $C^{0,\alpha_{\rm sp}}$
at zero.  This explains why the endpoint is excluded from the
proposition.
\end{remark}

By \eqref{eq:mixed-q-norm}, the left-hand side of
\eqref{eq:schauder-superlinear-estimate} is equivalent to the
high-component norm of $z_>$.  The trace of $q_>$ is determined by
the source and may be nonzero.  Boundedness of $q_>$ selects the
admissible behavior at the spine.

\subsubsection{Sublinear exceptional modes}
\label{subsec:schauder-exceptional}

The remaining angular projection is $\Pi_<:=P_H-\Pi_>$; its range is
finite-dimensional and consists of the complementary eigensections
with $\mu<k-1$.  This includes any zero-eigenvalue fields orthogonal
to the translation space $E_0$.  Put $z_<:=\Pi_<z_H$ and
$f_<:=\Pi_<f_H$.  As above,
\begin{align}
 \mathscr L_Hz_<&=r^{-1}f_<,
 &\mathscr L_H&=\partial_{rr}+\frac{k-1}{r}\partial_r+\Delta_y
                  +\frac{1}{r^2}\mathscr J_\G.
 \label{eq:schauder-exceptional-equation}
\end{align}
Writing $q_<:=z_</r$, and taking the coefficient of an eigensection
$\varphi_\beta$ in this finite-dimensional space, gives
\begin{align}
 \mathscr P_\beta q_\beta&=f_\beta,
 &\mathscr P_\beta&:=r^2(\partial_{rr}+\Delta_y)
                    +(k+1)r\partial_r+c_\beta,
 \label{eq:schauder-exceptional-normalized}\\
 c_\beta&:=k-1-\mu_\beta>0,
 &q_\beta&:=\langle q_<,\varphi_\beta\rangle_{L^2(\G)},
 \qquad f_\beta:=\langle f_<,\varphi_\beta\rangle_{L^2(\G)}.
 \notag
\end{align}
The roots of $\gamma^2+k\gamma+c_\beta=0$ have negative real
part, including the possible repeated or nonreal roots.  Thus
boundedness of $q_<$ excludes the corresponding homogeneous
singular branches.  The forced exceptional component itself may
still be nonzero.

\leanproof{Proposition47Proof}{9}
\begin{proposition}[Estimate for the exceptional modes]
\label{prop:schauder-exceptional}
For $k\geq1$, let $0<\alpha<1$.  Suppose that $q_<$ is a bounded $C^2$ function on
$\mathcal O_1$ with values in $\operatorname{ran}\Pi_<$, and that
$z_<=rq_<$ solves \eqref{eq:schauder-exceptional-equation} for $r>0$
with $\|f_<\|_{\alpha,s;1}<\infty$.  Then
\begin{align}
 &\|q_<\|_{\alpha,s+2;1/2}
 +\|rDq_<\|_{\alpha,s+1;1/2}
 +\|r^2D^2q_<\|_{\alpha,s;1/2}
 \notag\\
 &\qquad\leq C\bigl(\|f_<\|_{\alpha,s;1}
        +\|z_<\|_{L^\infty(\mathcal O_1;H^s(\G))}\bigr),
 \label{eq:schauder-exceptional-estimate}
\end{align}
where $C$ depends only on the model link, $k,n,s,\alpha$.
For every exceptional eigensection, the traces satisfy
\begin{align}
 q_\beta(0,y)&=\frac{f_\beta(0,y)}{k-1-\mu_\beta},
 \notag\\
 (rDq_<)|_{r=0}&=0,
 &(r^2D^2q_<)|_{r=0}&=0.
 \label{eq:schauder-exceptional-traces}
\end{align}
\end{proposition}

This is an a priori estimate for solutions with bounded normalized
height $q_<=z_</r$.  Existence of such a solution for an arbitrary
H\"older source is a separate issue, which we do not address here.

Before proving \cref{prop:schauder-exceptional}, we state the following
Liouville lemma.  Its boundedness assumption is uniform as
$r\downarrow0$, but does not presuppose a continuous trace there.

\leanproof{Estimates/Exceptional/ExceptionalLiouville}{14}
\begin{lemma}
\label{lem:exceptional-Liouville}
Let $c>0$ and let $u\in C^2((0,\infty)\times\R^n)$ satisfy
\begin{align}
 r^2(\partial_{rr}u+\Delta_yu)+(k+1)r\partial_ru+cu&=0.
 \label{eq:exceptional-Liouville-equation}
\end{align}
If, for every $R>0$,
\begin{align}
 \sup_{0<r<R,\ y\in\R^n}|u(r,y)|&<\infty,
 \label{eq:exceptional-Liouville-growth}
\end{align}
then $u\equiv0$.  In particular, the conclusion applies when
$|u(r,y)|\leq C(1+r^\alpha)$ for $0<\alpha<1$.
\end{lemma}

\begin{proof}
We first localize in tangential frequency.  Choose
$\chi\in C_c^\infty(\R^n)$ equal to one near zero, and put
$u_\ell=\chi(D_y/\ell)u$, where $\ell\geq1$.
This is convolution in $y$ with a Schwartz kernel.  If
$\widetilde\chi\in C_c^\infty(\R^n)$ equals one on a neighborhood
of $\operatorname{supp}\chi$, then
\begin{align}
 \Delta_yu_\ell
 &=\mathcal F^{-1}\bigl(-|\xi|^2\widetilde\chi(\xi/\ell)\bigr)
                       *_yu_\ell,
 \notag\\
 \|\Delta_yu_\ell(r,\cdot)\|_\infty
 &\leq C\ell^2\|u_\ell(r,\cdot)\|_\infty.
 \label{eq:exceptional-frequency-bound}
\end{align}
Thus $\Delta_y$ is bounded on the closed subspace of $L^\infty$
with this fixed Fourier support.  Only the $L^1$ bound of a
Schwartz convolution kernel is used here; no Mikhlin theorem is
needed.

Set $t=\log r$ and $U_\ell(t)=u_\ell(e^t,\cdot)$.  The equation
becomes an ordinary differential equation in that subspace:
\begin{align}
 U_\ell''+kU_\ell'+cU_\ell&=-e^{2t}\Delta_yU_\ell.
 \label{eq:exceptional-log-ODE}
\end{align}
For each $T$, both $U_\ell$ and $U_\ell'$ are bounded on
$(-\infty,T]$.  For the derivative, rescale the usual interior
gradient estimate on balls of radius comparable to $r$ and use
\eqref{eq:exceptional-Liouville-growth}.  The same interior
estimates justify differentiating with values in $L^\infty$ on
compact $t$ intervals.

Let $G$ solve
\begin{align}
 G''+kG'+cG&=0,
 &G(0)&=0,
 &G'(0)&=1.
 \label{eq:exceptional-Euler-kernel}
\end{align}
Both roots of $\lambda^2+k\lambda+c=0$ have strictly negative real
part.  Consequently, for some $\delta>0$,
\begin{align}
 |G(s)|+|G'(s)|&\leq C(1+s)e^{-\delta s}
 \qquad(s\geq0).
 \label{eq:exceptional-Euler-decay}
\end{align}
This also covers the repeated-root and nonreal-root cases.
Duhamel's formula for \eqref{eq:exceptional-log-ODE}, with initial
time tending to $-\infty$, therefore gives
\begin{align}
 U_\ell(t)
 &=-\int_0^\infty G(s)e^{2(t-s)}\Delta_yU_\ell(t-s)\,ds.
 \label{eq:exceptional-Volterra}
\end{align}
Indeed, the homogeneous evolution decays forward, while the initial
values of $U_\ell$ and $U_\ell'$ remain bounded, so its contribution
vanishes in this limit.

Writing $M_T=\sup_{t\leq T}\|U_\ell(t)\|_\infty$, which is finite,
\cref{eq:exceptional-frequency-bound,eq:exceptional-Volterra} imply
\begin{align}
 M_T&\leq C\ell^2e^{2T}
       \left(\int_0^\infty|G(s)|e^{-2s}\,ds\right)M_T.
 \label{eq:exceptional-Volterra-contraction}
\end{align}
For $T$ sufficiently negative the coefficient is less than one;
hence $U_\ell=0$ on $(-\infty,T]$.  Uniqueness for the ordinary
differential equation with bounded spatial operator extends this
vanishing to every $t$.  Finally, letting $\ell\to\infty$ in the
Schwartz approximate identity gives $u=0$.
\end{proof}

\begin{proof}[Proof of \cref{prop:schauder-exceptional}]
The range of $\Pi_<$ is finite-dimensional.  We may therefore work
with one coefficient $q_\beta$, and sum the estimates at the end;
all angular Sobolev norms on this range are equivalent.  Throughout
the argument $c_\beta=k-1-\mu_\beta>0$ is fixed.

\emph{A source with zero trace: the value estimate.}
First suppose $f_\beta(0,y)=0$, and set
\begin{align}
 M_\beta&:=\|f_\beta\|_{C^{0,\alpha}(\overline{\mathcal O_1})}
                  +\|rq_\beta\|_{L^\infty(\mathcal O_1)}.
 \label{eq:exceptional-data-size}
\end{align}
We claim that
\begin{align}
 |q_\beta(r,y)|&\leq CM_\beta r^\alpha
 \quad\text{on }\mathcal O_{7/8}.
 \label{eq:exceptional-zero-trace-size}
\end{align}
We prove this by contradiction using the Liouville lemma.  This
step uses the assumed boundedness of $q_\beta$, but its bound will
not enter the final estimate.

Let $d(r,y)=\min\{1-r,1-|y|\}$, the distance to the top and lateral
boundary of $\mathcal O_1$.  For $0<\epsilon<1$ define
\begin{align}
 N_\epsilon
 &:=\sup_{\mathcal O_1}
      \frac{d(r,y)^{1+\alpha}|q_\beta(r,y)|}{(r+\epsilon)^\alpha}.
 \label{eq:exceptional-regularized-supremum}
\end{align}
This is finite because $q_\beta$ is bounded.  We show that
$N_\epsilon\leq CM_\beta$, uniformly in $\epsilon$.  If this fails,
there are solutions $q_{\beta,j}$, sources $f_{\beta,j}$ and
numbers $\epsilon_j$ for which $N_j/M_j\to\infty$, where $N_j$ and
$M_j$ denote the corresponding quantities above.  Choose
$(r_j,y_j)$ at which the supremum is attained within a factor two,
and put $d_j=d(r_j,y_j)$ and $a_j=|q_{\beta,j}(r_j,y_j)|>0$.
Then
\begin{align}
 \frac{d_j^{1+\alpha}a_j}{(r_j+\epsilon_j)^\alpha}
 &\geq\frac{N_j}{2},
 &r_ja_j&\leq M_j,
 \notag\\
 \left(\frac{r_j}{d_j}\right)^{1+\alpha}
 &\leq\frac{2M_j}{N_j}\longrightarrow0,
 &\frac{M_jr_j^\alpha}{a_j}
 &\leq\frac{2M_j}{N_j}\longrightarrow0.
 \label{eq:exceptional-blowup-scales}
\end{align}
In particular, the distance to the top and lateral boundary is
arbitrarily large compared with $r_j$.

Rescale about the point $(0,y_j)$ on the spine:
\begin{align}
 u_j(R,Y)&:=\frac{q_{\beta,j}(r_jR,y_j+r_jY)}{a_j},
 &|u_j(1,0)|&=1,
 \notag\\
 R^2(\partial_{RR}+\Delta_Y)u_j+(k+1)R\partial_Ru_j+c_\beta u_j
 &=\frac{f_{\beta,j}(r_jR,y_j+r_jY)}{a_j}.
 \label{eq:exceptional-blowup-equation}
\end{align}
The rescaled domains exhaust $(0,\infty)\times\R^n$.
By the definition of $N_j$,
\begin{align}
 |u_j(R,Y)|
 &\leq2\left(\frac{d_j}{d(r_jR,y_j+r_jY)}\right)^{1+\alpha}
       \left(\frac{r_jR+\epsilon_j}{r_j+\epsilon_j}\right)^\alpha.
 \label{eq:exceptional-blowup-growth}
\end{align}
On each compact subset the first ratio tends uniformly to one,
since $d$ is Lipschitz and $r_j/d_j\to0$.  The second ratio is
at most $\max\{1,R\}$.  Also, since $f_{\beta,j}$ has zero trace,
the right-hand side of \eqref{eq:exceptional-blowup-equation}
tends to zero in $C^{0,\alpha}$ on each compact subset, by the
last bound in \eqref{eq:exceptional-blowup-scales}.

Ordinary interior Schauder estimates away from $R=0$, followed by
a diagonal subsequence, give convergence in $C^2_{\rm loc}$ to a
solution $u$ of the homogeneous equation with
\begin{align}
 |u(1,0)|&=1,
 &|u(R,Y)|&\leq2\max\{1,R^\alpha\}.
 \label{eq:exceptional-blowup-limit}
\end{align}
This contradicts \cref{lem:exceptional-Liouville}.  Thus
$N_\epsilon\leq CM_\beta$.  Letting $\epsilon\downarrow0$ and
using $d\geq1/8$ on $\mathcal O_{7/8}$ proves
\eqref{eq:exceptional-zero-trace-size}.  No compactness at the
spine, or prior trace of $q_\beta$, was used in this argument.

\emph{Weighted derivatives and the joint H\"older bound.}
Fix $(\rho,y_0)\in\mathcal O_{1/2}$, and let $B^+$ and $B^-$ be
the base balls with this center and radii $\rho/8$ and $\rho/16$.
With $u_\beta(R,Y)=q_\beta(\rho R,y_0+\rho Y)$, the rescaled
equation divided by $R^2$ is
\begin{align}
 (\partial_{RR}+\Delta_Y)u_\beta
 +\frac{k+1}{R}\partial_Ru_\beta+\frac{c_\beta}{R^2}u_\beta
 &=\frac{f_\beta(\rho R,y_0+\rho Y)}{R^2}.
 \label{eq:exceptional-annular-equation}
\end{align}
On the corresponding fixed balls, the coefficients are uniformly
controlled.  The supremum of $u_\beta$ and the $C^{0,\alpha}$ norm
of the source are at most $CM_\beta\rho^\alpha$.  The usual
interior Schauder estimate \cite[Chapter~6]{GT} therefore gives,
after scaling back, for each of
$T_\beta=q_\beta,rDq_\beta,r^2D^2q_\beta$,
\begin{align}
 \|T_\beta\|_{L^\infty(B^-)}
       +\rho^\alpha[T_\beta]_{C^{0,\alpha}(B^-)}
 &\leq CM_\beta\rho^\alpha.
 \label{eq:exceptional-annular-jets}
\end{align}
Apply the two-point comparison following
\eqref{eq:super-annular-jets} to each $T_\beta$, using the local
seminorm and pointwise bounds in \eqref{eq:exceptional-annular-jets}.
This gives
\begin{align}
 \|q_\beta\|_{\alpha;1/2}
 +\|rDq_\beta\|_{\alpha;1/2}
 +\|r^2D^2q_\beta\|_{\alpha;1/2}&\leq CM_\beta,
 \notag\\
 |q_\beta(r,y)|+|rDq_\beta(r,y)|+|r^2D^2q_\beta(r,y)|
 &\leq CM_\beta r^\alpha.
 \label{eq:exceptional-zero-trace-jets}
\end{align}
All three quantities extend with zero trace in this case.

\emph{Removing a nonzero source trace.}
For a general source, let $f_\beta^0(y)=f_\beta(0,y)$ and extend
it to $\R^n$ by the nearest-point projection onto
$\overline{B^n_1}$.  With the mollifier used in
\eqref{eq:zero-trace-lifting}, set
\begin{align}
 S_rf_\beta^0(y)&:=\int\eta(\zeta)f_\beta^0(y-r\zeta)\,d\zeta,
 &q_\beta^*(r,y)&:=c_\beta^{-1}S_rf_\beta^0(y).
 \label{eq:exceptional-trace-lifting}
\end{align}
The mollifier estimates \eqref{eq:zero-mollifier-bounds} imply
\begin{align}
 |S_rf_\beta^0-f_\beta^0|
 &\leq C r^\alpha\|f_\beta\|_{\alpha;1},
 \notag\\
 |D^jS_rf_\beta^0|
 &\leq C_jr^{\alpha-j}\|f_\beta\|_{\alpha;1}
 \quad(j\geq1).
 \label{eq:exceptional-mollifier-bounds}
\end{align}
Thus $S_rf_\beta^0$ is jointly $C^{0,\alpha}$, and its weighted
derivatives of positive order are jointly $C^{0,\alpha}$ with zero
trace.  Direct substitution gives
\begin{align}
 \mathscr P_\beta(q_\beta-q_\beta^*)&=g_\beta,
 \notag\\
 g_\beta
 &:=f_\beta-S_rf_\beta^0
       -c_\beta^{-1}\bigl[r^2(\partial_{rr}+\Delta_y)
                     +(k+1)r\partial_r\bigr]S_rf_\beta^0.
 \label{eq:exceptional-lifted-equation}
\end{align}
In particular, $g_\beta(0,y)=0$, and
\begin{align}
 &\|q_\beta^*\|_{\alpha;1}
 +\|rDq_\beta^*\|_{\alpha;1}
 +\|r^2D^2q_\beta^*\|_{\alpha;1}
 +\|g_\beta\|_{\alpha;1}
 \leq C\|f_\beta\|_{\alpha;1}.
 \label{eq:exceptional-lifting-estimate}
\end{align}
The remainder is bounded, and
\begin{align}
 \|r(q_\beta-q_\beta^*)\|_\infty
 &\leq\|rq_\beta\|_\infty+C\|f_\beta\|_{\alpha;1}.
 \label{eq:exceptional-remainder-anchor}
\end{align}
Applying the zero-trace estimate to this remainder and adding the
lifting proves the coefficient estimate.  Summing over the finitely
many exceptional eigensections, and using equivalence of their
angular Sobolev norms, proves
\eqref{eq:schauder-exceptional-estimate}.

\emph{The spine traces and the additional zero modes.}
The pointwise bounds for the remainder and the lifting show,
uniformly for $|y|<1/2$, that
\begin{align}
 \left|q_\beta(r,y)-\frac{f_\beta^0(y)}{c_\beta}\right|
       +|rDq_\beta(r,y)|+|r^2D^2q_\beta(r,y)|
 &\leq CM_\beta r^\alpha.
 \label{eq:exceptional-strong-traces}
\end{align}
These are strong traces; after summation they hold in the angular
Sobolev spaces asserted in the proposition.  In particular, we may
now pass to the spine in \eqref{eq:schauder-exceptional-normalized}.
All differentiated terms vanish, leaving
\begin{align}
 c_\beta q_\beta(0,y)&=f_\beta(0,y).
 \label{eq:exceptional-spine-equation}
\end{align}
This derives the trace and both weighted derivative traces
without prescribing boundary data.

For an additional field in $\ker\mathscr J_\G\cap E_0^\perp$,
we have $\mu_\beta=0$; for $k\geq2$ it therefore lies in
$\operatorname{ran}\Pi_<$ and
\begin{align}
 c_\beta&=k-1,
 &\gamma^2+k\gamma+c_\beta&=(\gamma+1)(\gamma+k-1).
 \label{eq:exceptional-extra-zero-roots}
\end{align}
For $k>2$ the corresponding homogeneous radial branches of
$q_\beta$ are $r^{-1}$ and $r^{1-k}$; for $k=2$ they are
$r^{-1}$ and $r^{-1}\log r$.  All are excluded by boundedness of
$q_\beta$.  Thus a persistent degree-zero height is excluded,
but the extra zero eigenspace itself is retained.  Writing
$z_\beta=rq_\beta$, its forced component satisfies
\begin{align}
 q_\beta(0,y)&=\frac{f_\beta(0,y)}{k-1},
 &z_\beta(r,y)&=\frac{r f_\beta(0,y)}{k-1}
                         +O(M_\beta r^{1+\alpha}).
 \label{eq:exceptional-extra-zero-traces}
\end{align}
No integrability of these additional zero modes has been used.
For $k=1$ such fields have $\mu_\beta=k-1$ and do not belong to
$\operatorname{ran}\Pi_<$, so every exceptional mode has $c_\beta>0$
and the argument above applies without change; nothing in it uses
$k\geq2$, since the damping $k$ in \eqref{eq:exceptional-log-ODE} is
positive for every $k\geq1$.
Finally, the proof requires only $0<\alpha<1$: the Liouville lemma
applies to every $c_\beta>0$, so there is no restriction involving
the superlinear exponent $\alpha_{\rm sp}$.
\end{proof}

\begin{proof}[Proof of \cref{prop:minimal-fixed-estimate}]
Apply \cref{prop:schauder-zero,prop:schauder-one} to the two low
components.  Decompose $z_H$ into its superlinear and exceptional
spectral parts and apply
\cref{prop:schauder-superlinear,prop:schauder-exceptional}.
The projections are bounded in the fixed angular Sobolev spaces.
Summing the estimates and using \eqref{eq:mixed-q-norm} gives
\eqref{eq:analytic-combined-schauder}, with the anchor
\eqref{eq:anchor-norm}.
\end{proof}

This completes the proof of Ingredient 2.  In the next section we
apply the fixed-domain estimate, rescaled to small cylinders, to
prove the localized estimate of Ingredient 3.

\section{Proof of the localized estimates}
\label{sec:minimal-localization}
\begin{figure}[tbp]
\centering
\begin{tikzpicture}[font=\footnotesize, >={Stealth[length=4pt]}]
 \fill[black!4] (0,1.2) rectangle (5.4,5.4);
 \draw[thick] (0,5.4) -- (5.4,5.4) -- (5.4,1.2);
 \draw[thick, dashed] (0,3.6) -- (3.6,3.6) -- (3.6,1.2);
 \node[anchor=north east] at (5.4,5.4) {$\mathcal O_{R'}$};
 \node[anchor=north east] at (3.6,3.6) {$\mathcal O_R$};
 \foreach \yc in {1.65,2.55,3.45}{
   \filldraw[fill=black!18, draw=black] (0,\yc-0.45) rectangle (0.9,\yc+0.45);
 }
 \foreach \x in {1.1,1.35,1.6,1.85,2.1,2.35,2.6,2.85,3.1}{
   \draw (\x,2.3) circle (0.11);
   \draw (\x,2.55) circle (0.11);
 }
 \draw[<-] (3.25,2.5) -- (5.8,3.05)
   node[right, align=left, inner sep=1pt]
   {balls of radius $\rho\approx d$,\\ centered at $r_0\geq cd$,\\
    with $\rho<r_0/8$};
 \draw[<-] (0.75,1.85) -- (5.8,1.85) node[right, align=left, inner sep=1pt]
   {cylinders of radius\\ comparable to $d$};
 \draw (3.6,1.2) -- (3.6,1.05) node[below] {$R$};
 \draw (5.4,1.2) -- (5.4,1.05) node[below] {$R'$};
 \draw[<->] (3.6,0.55) -- node[below] {$d=R'-R$} (5.4,0.55);
 \draw[->] (0,1.0) -- (0,5.9) node[above] {$y$};
 \draw[->] (0,1.2) -- (6.0,1.2) node[right] {$r$};
\end{tikzpicture}
\caption{The covering in the proof of \cref{lem:analytic-one-derivative}
(schematic, not to scale; only the upper corner of the domains is
drawn).  The difference quotient is estimated on $\mathcal O_R$ from
$Z$ on $\mathcal O_{R'}$.  Near the spine the rescaled
fixed-domain estimate is used on cylinders of radius comparable to
$d$; away from the spine, interior estimates are used on balls of
radius $\rho\approx d$ centered at $r_0\geq cd$, with $\rho<r_0/8$.}
\label{fig:localization}
\end{figure}
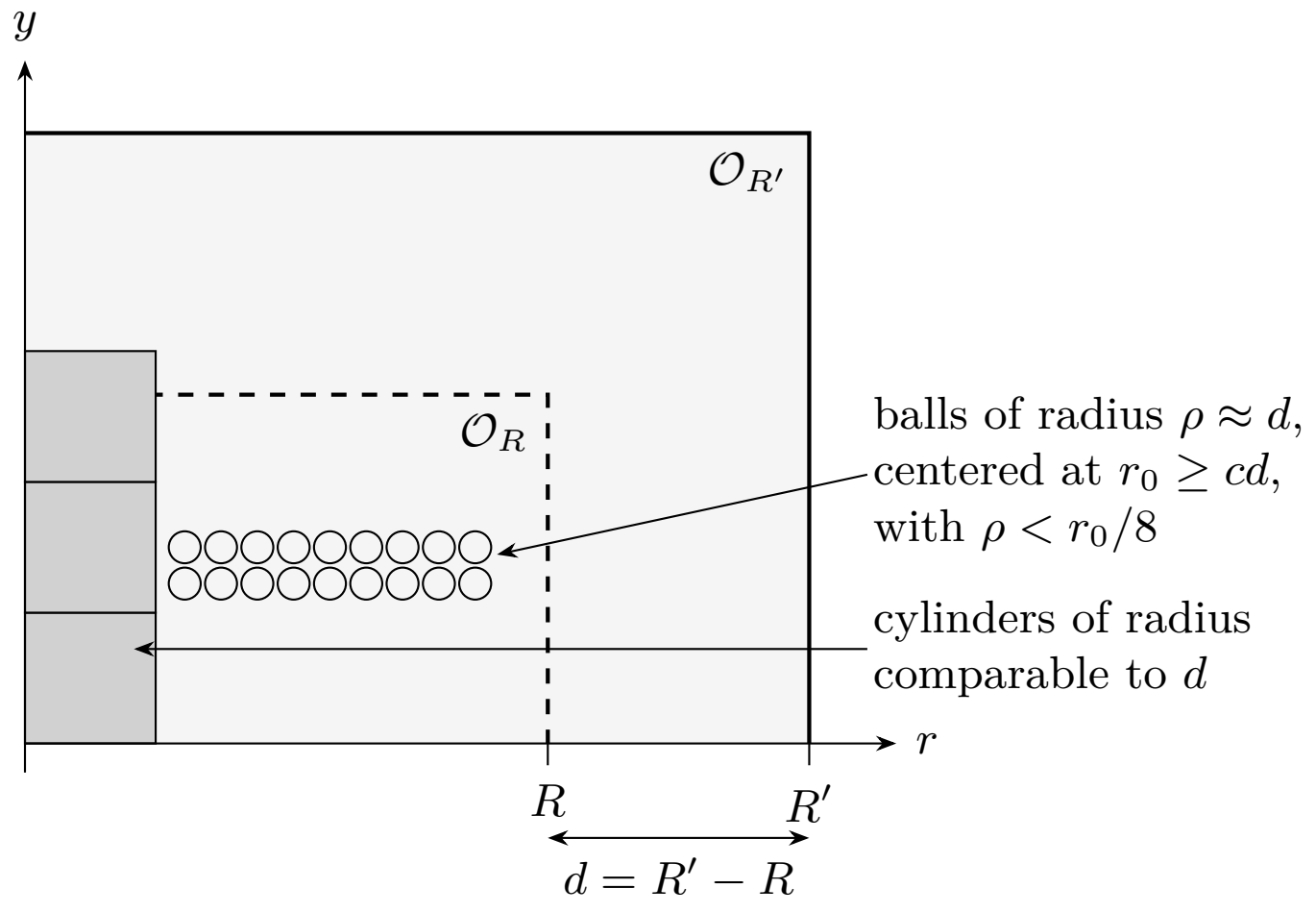

In this section we prove Ingredient 3, that is,
\cref{lem:analytic-one-derivative}, using the fixed-domain estimate
established in \cref{sec:core-schauder}.  The point is to estimate a
difference quotient in $y$ on $\mathcal O_R$ in terms of $Z$ on the
larger domain $\mathcal O_{R'}$, losing only one factor
$d^{-1}=(R'-R)^{-1}$.  To this end, the rescaled fixed-domain estimate
is applied on cylinders of radius comparable to $d$ near the spine,
and an interior estimate, uniform in the angular spectrum, is applied
on balls of radius comparable to $d$ away from it; see
\cref{fig:localization}.

\begin{proof}[Proof of \cref{lem:analytic-one-derivative}]
We split the difference quotient into a smoothed part, estimated
directly, and a remainder.  We estimate the remainder near and away
from the spine, then combine these bounds by a covering argument.

Write $M=\|Z\|_{\X(R')}$ and
$K=\|\Dq{t}{j}F\|_{\Y(R'-d/4)}$.  Let $S_\ell$ denote
convolution in $y$ with a smooth even mollifier of radius
$\ell=d/32$, and split
\begin{align}
 W:=\Dq{t}{j}Z
 &=S_\ell W+(I-S_\ell)W.
 \label{eq:analytic-smoothing-split}
\end{align}
The weighted derivatives commute with tangential convolution.  Moving the difference
quotient onto the kernel gives
\begin{align}
 \|S_\ell W\|_{\X(R'-d/2)}&\leq Cd^{-1}M.
 \label{eq:analytic-smoothed-bound}
\end{align}
Set $\widetilde W=(I-S_\ell)W$ and
$\widetilde F=(I-S_\ell)\Dq{t}{j}F$.  The elementary mollifier
bounds give, on the smaller domains used below,
\begin{align}
 \|\widetilde F\|_\infty&\leq Cd^\alpha K,
 & [\widetilde F]_\alpha&\leq CK,
 \notag\\
 \|\widetilde W_H\|_{L^\infty(H^s)}
 +\|\widetilde W_0\|_\infty
 +\|r\widetilde W_1\|_\infty&\leq Cd^\alpha M.
 \label{eq:analytic-smoothing-errors}
\end{align}
For the second line, the $y$-derivatives of
$(z_H,z_0,rz_1)$ are bounded in $C^{0,\alpha}$ by $M$.
Thus no value bound for the constant part of $z_0$ is needed.

Near the spine, apply the rescaled estimate
\eqref{eq:analytic-combined-schauder} on cylinders of radius
comparable to $d$.  It bounds each of
$r^jD^j(\widetilde W_H/r)$, $r^jD^j\widetilde W_1$ for $j=0,1,2$,
and $r^jD^{j+1}\widetilde W_0$ for $j=0,1$, by
\begin{align}
 \|T\|_\infty+d^\alpha[T]_\alpha
 &\leq Cd^\alpha(K+M/d).
 \label{eq:analytic-local-jet-bound}
\end{align}
where $T$ denotes any of these quantities.  The high-component terms
use the angular norm $H^{s+2-j}(\G)$, and the low-component terms
use their Euclidean norms.
Away from the spine, take a ball of radius $\rho\approx d$ centered
at radial coordinate $r_0\geq c d$, choosing the fixed comparison
constant so that $\rho<r_0/8$.  Evenness of the mollifier improves
the value bound on this ball.  In fact,
\begin{align}
 \|(I-S_\ell)\Dq{t}{j}v\|_\infty
 &\leq C\ell^{1+\alpha}[D_y^2v]_\alpha,
 \notag\\
 \|\widetilde W_H/r\|_{L^\infty(H^s)}
       +\|\widetilde W_1\|_\infty
 &\leq Cd^{1+\alpha}r_0^{-2}M,
 \notag\\
 \|\widetilde W_0\|_\infty
 &\leq Cd^{1+\alpha}r_0^{-1}M.
 \label{eq:analytic-even-smoothing}
\end{align}
The first inequality follows by writing the difference quotient as
an average of $\partial_{y_j}v$ and subtracting its affine Taylor
polynomial inside the convolution.

For the interior estimate, we need a constant uniform in the angular
spectrum.  Set $\omega=\rho/r_0$ and rescale the ball to unit size,
with coordinate $X$.  For the superlinear component
$w_>=\Pi_>(\widetilde W_H/r)$, the equation becomes
\begin{align}
 \Delta_Xw_>+\frac{(k+1)\rho}{r}\partial_{X_1}w_>
       -\omega^2\Bigl(\frac{r_0}{r}\Bigr)^2\mathsf A_>w_>
 &=\omega^2\Bigl(\frac{r_0}{r}\Bigr)^2\Pi_>\widetilde F_H.
 \label{eq:analytic-off-spine-equation}
\end{align}
The proof of \eqref{eq:super-uniform-interior} applies to
$\omega^2\mathsf A_>$ with the same constant: its scalar resolvent
bounds hold for every nonnegative spectral value.  Hence
\begin{align}
 &\|(w_>,D_Xw_>,\omega^2\mathsf A_>w_>,D_X^2w_>,
                 \omega\mathsf A_>^{1/2}D_Xw_>)\|_{C^{0,\alpha}_X(H^s)}
 \notag\\
 &\qquad\leq C\bigl(\omega^2
            \|\Pi_>\widetilde F_H\|_{C^{0,\alpha}_X(H^s)}
                          +\|w_>\|_{L^\infty(H^s)}\bigr).
 \label{eq:analytic-off-spine-spectral}
\end{align}
Multiplying the original weighted derivatives by $\omega^2$ gives the
quantities on the left, up to bounded factors and smaller powers
of $\omega$.  For example,
$\omega^2r^2D^2w_>=(r/r_0)^2D_X^2w_>$.
Using \eqref{eq:super-graph-norms},
\eqref{eq:analytic-smoothing-errors}, and
\eqref{eq:analytic-even-smoothing} therefore gives
\begin{align}
 \sum_{j=0}^2\|(r/\rho)^jD_X^jw_>\|_{C^{0,\alpha}_X(H^{s+2-j})}
 &\leq C\bigl(d^\alpha K+\omega^{-2}
                            d^{1+\alpha}r_0^{-2}M\bigr)
 \notag\\
 &\leq Cd^\alpha(K+M/d).
 \label{eq:analytic-off-spine-bound}
\end{align}
The finite exceptional block and the degree-one modes obey the same
estimate by ordinary interior Schauder estimates.  For the translation
modes the value term costs $r_0/\rho^2$, which is canceled by the
last line of \eqref{eq:analytic-even-smoothing}.  Thus
\eqref{eq:analytic-local-jet-bound} holds on all these balls as well.

Such balls and spine cylinders cover $\mathcal O_R$.  Pairs of
points at distance less than $c d$ lie in a common enlarged member
of the cover; for the other pairs use the supremum bound in
\eqref{eq:analytic-local-jet-bound}.  This proves
\eqref{eq:analytic-difference-localization}.  All operations preserve
the projections and the weak low-mode equations, since they act
only in $y$.  Finally, let $t\to0$ and use lower semicontinuity of
the supremum and H\"older quotients to obtain
\eqref{eq:analytic-derivative-localization}.  This uses the convergence
of the jets of the difference quotients for $r>0$: it is pointwise when
$Z$ is smooth for $r>0$, as for the slice and its tangential
derivatives, and in general it holds weakly in the angular Sobolev
spaces of \eqref{eq:normalized-jet}, by the uniform bound and weak
compactness in these Hilbert spaces.
\end{proof}

This completes the proof of the three ingredients, and hence, by
\cref{subsec:deduction-minimal}, of \cref{thm:introduction-main}.

\clearpage
\part{Harmonic maps into the two-sphere}
\label{part:harmonic}

\section[Norms and the harmonic-map theorem]
  {Norms, the three ingredients, and the proof of Theorem~\ref{thm:introduction-harmonic}}
\label{sec:harmonic-maps}
\begin{figure}[tbp]
\centering
\resizebox{\linewidth}{!}{%
\begin{tikzpicture}[
  font=\scriptsize,
  box/.style={draw, rounded corners=2pt, align=flush center,
    text width=4.9cm, inner sep=2.5pt, fill=white, minimum height=8.5mm,
    execute at begin node={\hyphenpenalty=10000}},
  head/.style={box, very thick, font=\scriptsize\bfseries},
  mid/.style={font=\scriptsize\itshape, align=center, text=black!80,
    inner sep=1pt}]
\def\xl{-3.9}\def\xr{3.9}
\node[head] at (\xl,0) {Part~\ref{part:minimal}: minimal submanifolds};
\node[head] at (\xr,0) {Part~\ref{part:harmonic}: minimizing maps into $\mathbb S^2$};
\foreach \y/\m/\l/\r in {
  -1.05/{model}/
    {cylindrical cone $\C=\C^{(0)}\times\R^n$,\\ density stratum $\Sg$}/
    {hedgehog cylindrical cone $u_*(x,y)=x/|x|$,\\
     density stratum $\mathcal S_\Theta(u)$},
  -2.05/{$A$}/
    {translation of the vertex of the cone,\\ $A\in\R^{k+m}$}/
    {translation of the domain,\\ $A\in\R^3$},
  -3.05/{$B$}/
    {parameter of the nearby minimal link,\\ $B\in V_1$}/
    {rotation of the target,\\ $B\in\R^3$},
  -4.05/{$h$}/
    {residual normal height,\\ $h\perp E_0\oplus E_1$}/
    {residual tangent field on $\mathbb S^2$,\\
     $h\perp\mathsf T\oplus\mathsf R$},
  -5.05/{equation\\ for $A$}/
    {$\mathscr L_0$, radial dimension $k\geq2$:\\
     no condition at the spine}/
    {$\mathscr L_0^{\rm hm}$, radial dimension $1$:\\
     Neumann condition $\partial_rA|_{r=0}=0$},
  -6.05/{equation\\ for $B$}/
    {$\mathscr L_1$, radial dimension $k+2$}/
    {$\mathscr L_1^{\rm hm}$, radial dimension $3$},
  -7.05/{equation\\ for $h$}/
    {superlinear and exceptional blocks,\\ $\alpha<\alpha_{\rm sp}$}/
    {$\mathsf A_{\rm hm}\geq4$: one superlinear block,\\
     first exponent $\gamma_*>1$},
  -8.05/{initial\\ regularity}/
    {Simon's theorem, under the no-holes\\ and integrability hypotheses}/
    {excess decay is assumed (Hyp.~\ref{hyp:CIP});\\
     the no-holes property is automatic}}{
  \node[box] (L) at (\xl,\y) {\l};
  \node[box] (R) at (\xr,\y) {\r};
  \node[mid] (M) at (0,\y) {\m};
  \draw[black!45] (L.east) -- (M.west -| -0.82,0);
  \draw[black!45] (M.east -| 0.82,0) -- (R.west);
}
\end{tikzpicture}%
}
\caption{The two settings.  The proof of
\cref{thm:introduction-harmonic} has the same three ingredients as that
of \cref{thm:introduction-main}, with the unknown $U=(h,A,B)$ read as
on the right.  The differences which matter for the analysis are in
the equation for the translation $A$, which has radial dimension one
and therefore needs a condition at the spine, and in the equation for
$h$, which has no exceptional modes.}
\label{fig:dictionary}
\end{figure}
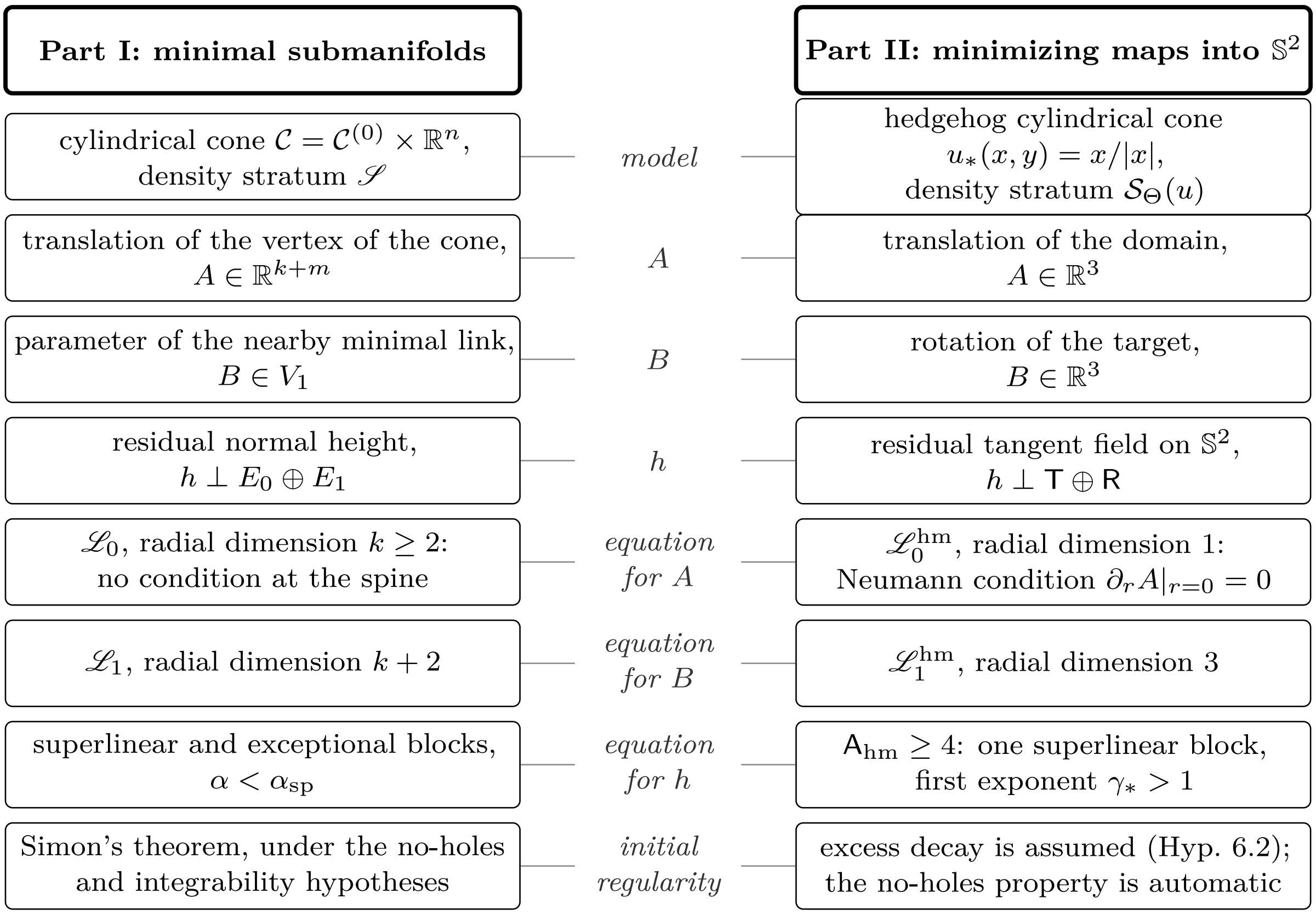

In this section we reduce \cref{thm:introduction-harmonic} to three
ingredients, with the same organization as in
Part~\ref{part:minimal}.  The geometric construction is a radial gauge
for a map, made of a domain translation, a target rotation parameter,
and a residual tangent field; see \cref{fig:hedgehog}.  The
translation equation has effective radial dimension one and requires
a Neumann condition.  We state these changes before applying the
factorial argument of \cref{subsec:analytic-factorial} in
\cref{subsec:hm-analytic-upgrade}.  The two settings are compared in
\cref{fig:dictionary}.  As in \cref{sec:minimal-proof}, the reader who
is willing to accept the three ingredients can read this section
independently of the next three.

\subsection{The model, angular spaces, and weighted norm}
In this subsection we fix the model map and the family of its rotated and
tilted copies, the Jacobi operator of its angular part, and the
weighted norm.  The role of the density stratum of
Part~\ref{part:minimal} is played by the set of points at which the
energy density of $u$ is at least that of the hedgehog cylindrical cone.

Let $d\geq3$, put $n=d-3$, and write $(x,y)\in\R^3\times\R^n$.
Let $u\in W^{1,2}_{\mathrm{loc}}(\Omega;\mathbb S^2)$ be locally
energy minimizing.  We use $\Sigma_{\mathrm{top}}$ and $u_*$ as in
\cref{thm:introduction-harmonic}, and set
\begin{align}
 \vartheta_u(p,r)&:=\frac12r^{2-d}\int_{B_r(p)}|Du|^2,
 &\vartheta_u(p)&:=\lim_{r\downarrow0}\vartheta_u(p,r),\notag\\
 \Theta_d&:=\frac12\int_{B_1^d}|Du_*|^2,
 &\mathcal S_\Theta(u)&:=\{p\in\Omega:\vartheta_u(p)\geq\Theta_d\}.
 \label{eq:hm-density-stratum}
\end{align}
The limit exists by monotonicity, and $\mathcal S_\Theta(u)$ is
relatively closed by upper semicontinuity of the density.  Tangent
maps are strong $W^{1,2}_{\rm loc}$ limits of blow-ups and are
homogeneous minimizing maps \cite{SU82,Simon96}.
By the classification in \cite[Theorems~7.3 and~7.4]{BCL86}, every
point of $\Sigma_{\mathrm{top}}$ has density $\Theta_d$; the
complementary singular stratum has Hausdorff dimension at most
$d-4$ when $d\geq4$, and is empty when $d=3$.

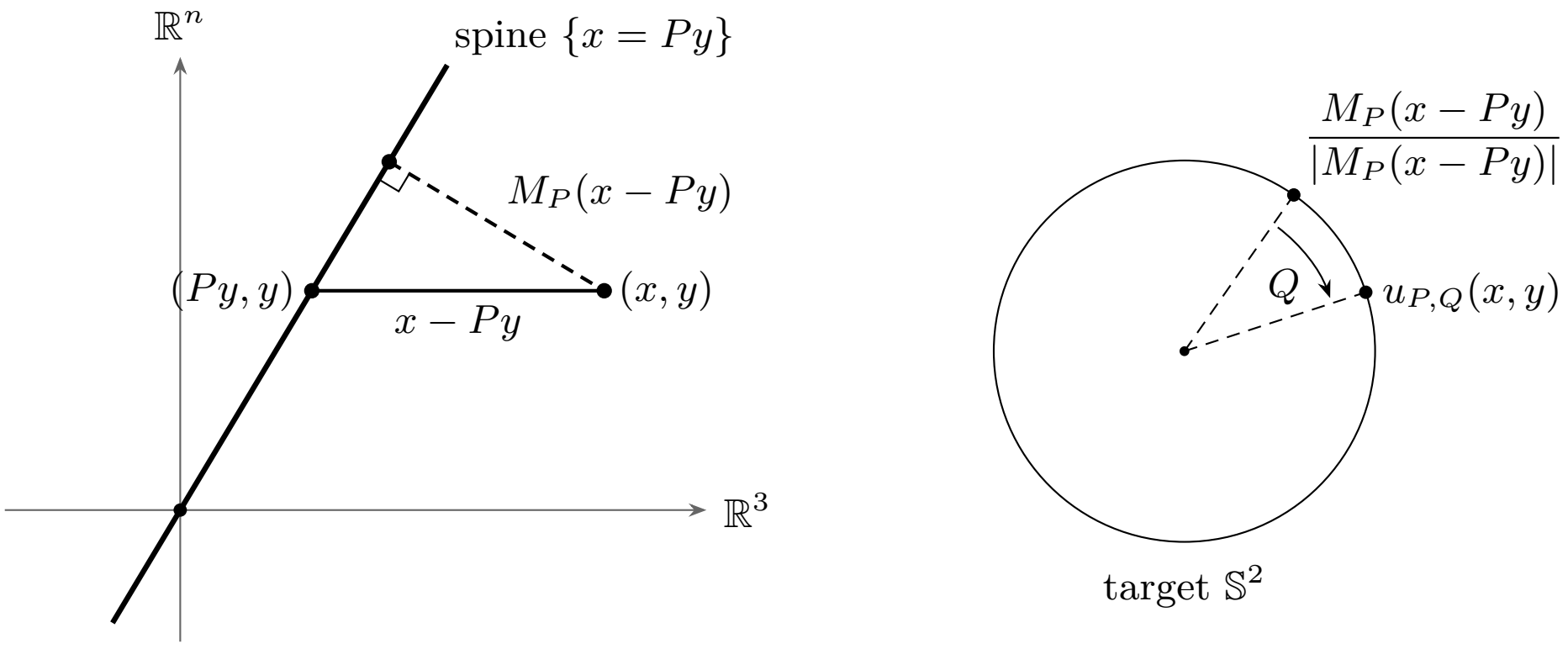
\begin{figure}[htbp]
\centering
\begin{tikzpicture}[font=\footnotesize, >={Stealth[length=4pt]}]
\begin{scope}[scale=1.15]
 \def\ang{30.964}
 \draw[->, black!60] (-1.2,0) -- (3.6,0) node[right, text=black] {$\R^3$};
 \draw[->, black!60] (0,-0.9) -- (0,3.1) node[above, text=black] {$\R^n$};
 \draw[very thick] ({-0.9*sin(\ang)},{-0.9*cos(\ang)})
    -- ({3.55*sin(\ang)},{3.55*cos(\ang)});
 \node[anchor=south west, inner sep=1.5pt] at ({3.55*sin(\ang)},{3.55*cos(\ang)})
   {spine $\{x=Py\}$};
 \coordinate (X) at (2.9,1.5);
 \coordinate (S) at (0.9,1.5);
 \coordinate (F) at ({(2.9*sin(\ang)+1.5*cos(\ang))*sin(\ang)},
                     {(2.9*sin(\ang)+1.5*cos(\ang))*cos(\ang)});
 \draw[thick] (S) -- (X);
 \draw[thick, densely dashed] (F) -- (X);
 \draw ($(F)!0.16cm!(X)$) -- ($(F)!0.16cm!(X)+({-0.14*sin(\ang)},{-0.14*cos(\ang)})$)
    -- ($(F)+({-0.14*sin(\ang)},{-0.14*cos(\ang)})$);
 \fill (X) circle (1.5pt) (S) circle (1.5pt) (F) circle (1.5pt) (0,0) circle (1.3pt);
 \node[anchor=west, inner sep=3pt] at (X) {$(x,y)$};
 \node[anchor=east, inner sep=3.5pt] at (S) {$(Py,y)$};
 \node[anchor=north, inner sep=3pt] at (1.9,1.5) {$x-Py$};
 \node[anchor=south west, inner sep=1pt] at ($(F)!0.5!(X)+(0.03,0.05)$)
   {$M_P(x-Py)$};
\end{scope}
\begin{scope}[shift={(7.9,1.25)}]
 \draw (0,0) circle (1.5);
 \fill (0,0) circle (1.1pt);
 \coordinate (w) at (55:1.5);
 \coordinate (u) at (18:1.5);
 \draw[densely dashed] (0,0) -- (w);
 \draw[densely dashed] (0,0) -- (u);
 \fill (w) circle (1.5pt) (u) circle (1.5pt);
 \draw[->] (53:1.22) arc[start angle=53, end angle=20, radius=1.22];
 \node[anchor=north east, inner sep=1.5pt] at (36:1.2) {$Q$};
 \node[anchor=south west, inner sep=2pt] at (w)
   {$\dfrac{M_P(x-Py)}{|M_P(x-Py)|}$};
 \node[anchor=west, inner sep=3.5pt] at (u) {$u_{P,Q}(x,y)$};
 \node[anchor=north] at (0,-1.55) {target $\mathbb S^2$};
\end{scope}
\end{tikzpicture}
\caption{The coordinates $(P,Q)$ of a hedgehog cylindrical cone close to $u_*$.
Left: the map $u_{P,Q}$ is constant in the directions of its spine,
which is the graph of $P$, so its value at $(x,y)$ depends only on the
component of $(x,y)$ orthogonal to the spine (dashed).  In the frame
$\mathbf N_P$ this component is $\mathbf N_P^T(x,y)=M_P(x-Py)$; it is
also the component of the horizontal vector $x-Py$, which joins $(x,y)$
to the point of the spine at the same height and is longer.  Right:
the value $u_{P,Q}(x,y)$ is the direction of $M_P(x-Py)$, rotated by
$Q$.  In particular, on the horizontal sphere $\{|x-Py|=r\}$ the map is
$\theta\mapsto QM_P\theta/|M_P\theta|$, which is not a rotated
hedgehog; the difference is the residual field $q_P$ of
\eqref{eq:hm-frozen-height}, drawn in \cref{fig:hm-spectrum}.}
\label{fig:hm-cylinder-parameters}
\end{figure}

Let $\mathscr H$ be the family of centered hedgehog cylindrical cones
$H=Q u_*\circ R^{-1}$, with $R\in O(d)$ and $Q\in O(3)$, and let
$S(H)$ denote their spines.  For a minimizing map $v$ on $B_8^d$,
define its cylindrical excess relative to $H$ by
\begin{align}
 \mathcal E_{\rm hm}(v,H)
 &:=\left(8^{-d}\int_{B_8^d}|v-H|^2\right)^{1/2}.
 \label{eq:hm-cylindrical-excess}
\end{align}
Near $u_*$, the cylindrical cones have the following local coordinates.
For a small linear map $P:\R^n\to\R^3$ and $Q\in SO(3)$ near $I$,
put
\begin{align}
 M_P&:=(I+PP^T)^{-1/2},
 &\mathbf N_P&:=\binom{M_P}{-P^TM_P},\notag\\
 u_{P,Q}(x,y)&:=Q\frac{M_P(x-Py)}{|M_P(x-Py)|}.
 \label{eq:hm-tangent-cylinder}
\end{align}
The columns of $\mathbf N_P$ are an orthonormal frame normal to the
graph of $P$, and $\mathbf N_P^T(x,y)=M_P(x-Py)$.  Thus $u_{P,Q}$ is the
hedgehog cylindrical cone whose spine is the graph of $P$, read in this normal
frame and composed with the rotation $Q$ of the target; see
\cref{fig:hm-cylinder-parameters}.
The rotation $R_P$ in \eqref{eq:spine-rotation}, with
$L=P$, satisfies $\mathbf N_P^TR_P(x,\eta)=x$.
When $n=0$, all axial variables and spine slopes are omitted.

Write $r=|x|$ and $\theta=x/r$.

\subsubsection{The angular Jacobi operator}
\begin{figure}[tbp]
\centering
\begin{tikzpicture}[font=\footnotesize, >={Stealth[length=3.5pt]}]
\begin{scope}[shift={(0,0.15)}]
 \draw (0,0) circle (1.6);
 \draw[densely dotted] (0,-2.05) -- (0,2.1) node[above] {$e=P/|P|$};
 \draw[black!50, densely dashed] (-1.6,0) -- (1.6,0);
 \foreach \p in {18,36,54,72}{
   \pgfmathsetmacro{\len}{1.5*sin(\p)*cos(\p)/(1-0.3*sin(\p)*sin(\p))}
   \foreach \s/\m in {1/1,1/-1,-1/1,-1/-1}{
     \draw[->, thick] ({\m*1.6*cos(\p)},{\s*1.6*sin(\p)})
       -- ++({\m*\len*sin(\p)},{-\s*\len*cos(\p)});
   }
 }
 \fill (0,1.6) circle (1.3pt) (0,-1.6) circle (1.3pt);
 \node[anchor=east, inner sep=3pt, text=black!70] at (-1.6,0)
   {$e^\perp$};
 \node at (0.6,0.32) {$q_P$};
 \node at (0,-2.45) {a meridian of $\mathbb S^2$};
\end{scope}
\begin{scope}[shift={(3.4,-2.3)}]
\begin{axis}[
  width=8.1cm, height=6.3cm,
  xmin=-2.2, xmax=21, ymin=-5.6, ymax=4.6,
  axis x line=middle, axis y line=left,
  xlabel={$\mu$}, xlabel style={anchor=west},
  xtick=\empty, ytick=\empty, clip=false]
 \node[anchor=south] at (axis cs:-2.2,4.6) {$\gamma$};
 \fill[black!20] (axis cs:-2.2,0) rectangle (axis cs:21,1);
 \node[font=\scriptsize, anchor=west] at (axis cs:13.2,0.5)
   {$0<\alpha<1$};
 \addplot[thick, domain=-0.25:21, samples=200] {(-1+sqrt(4*x+1))/2};
 \addplot[thick, domain=-0.25:21, samples=200] {(-1-sqrt(4*x+1))/2};
 \foreach \m/\gp/\gm in {0/0/-1, 4/1.5616/-2.5616, 10/2.7016/-3.7016,
   18/3.7720/-4.7720}{
   \edef\temp{\noexpand\draw[densely dotted] (axis cs:\m,-5.6)
     -- (axis cs:\m,\gp);
     \noexpand\fill (axis cs:\m,\gp) circle (1.6pt)
       (axis cs:\m,\gm) circle (1.6pt);}
   \temp
 }
 \node[font=\scriptsize, anchor=north] at (axis cs:0,-5.6) {$0$};
 \node[font=\scriptsize, anchor=north] at (axis cs:4,-5.6) {$4$};
 \node[font=\scriptsize, anchor=north] at (axis cs:10,-5.6) {$10$};
 \node[font=\scriptsize, anchor=north] at (axis cs:18,-5.6) {$18$};
 \node[font=\scriptsize, anchor=south, align=center] at (axis cs:0.4,4.6)
   {$\mathsf T\oplus\mathsf R$\\ $(\ell=1)$};
 \node[font=\scriptsize, anchor=north west, inner sep=1.5pt]
   at (axis cs:4.35,1.52) {$\gamma_*\approx1.56$};
 \node[font=\scriptsize, anchor=south east, inner sep=1.5pt]
   at (axis cs:10,2.72) {$2.70$};
 \node[font=\scriptsize, anchor=south east, inner sep=1.5pt]
   at (axis cs:18,3.78) {$3.77$};
 \node[font=\scriptsize, anchor=north west, inner sep=1.5pt]
   at (axis cs:0.1,-0.05) {$0$};
 \node[font=\scriptsize, anchor=north east, inner sep=1.5pt]
   at (axis cs:-0.1,-1.05) {$-1$};
 \node[font=\scriptsize, anchor=west] at (axis cs:11,-2.4)
   {$\ell=2,3,4,\dots$};
 \draw[densely dotted] (axis cs:0,-5.6) -- (axis cs:0,4.6);
\end{axis}
\end{scope}
\end{tikzpicture}
\caption{The angular modes of the hedgehog.  Left: the residual field
$q_P$ of the tilted model \eqref{eq:hm-frozen-gauge}, for $P=te$,
drawn on a meridian through the direction $e$ of the tilt.  It points
from the poles $\pm e$ to the equator $e^\perp$, and to leading order
it is $-\frac{t^2}{4}\nabla(e\cdot\theta)^2$, the gradient of a
spherical harmonic of degree two.  Right: the indicial exponents
$\gamma$ of $q=h/r$, i.e.\ the roots of $\gamma(\gamma+1)=\mu$, at the
eigenvalues $\mu=\ell(\ell+1)-2$ of $-\mathscr J_{\rm hm}$.  The kernel
$\mathsf T\oplus\mathsf R$ ($\ell=1$) is treated by the operators
$\mathscr L_0^{\rm hm}$ and $\mathscr L_1^{\rm hm}$.  All the remaining
modes are superlinear and their first positive exponent is
$\gamma_*=(\sqrt{17}-1)/2>1$, so every H\"older exponent $0<\alpha<1$
(shaded band) is admissible and there are no exceptional modes; compare
with \cref{fig:spectrum}.}
\label{fig:hm-spectrum}
\end{figure}
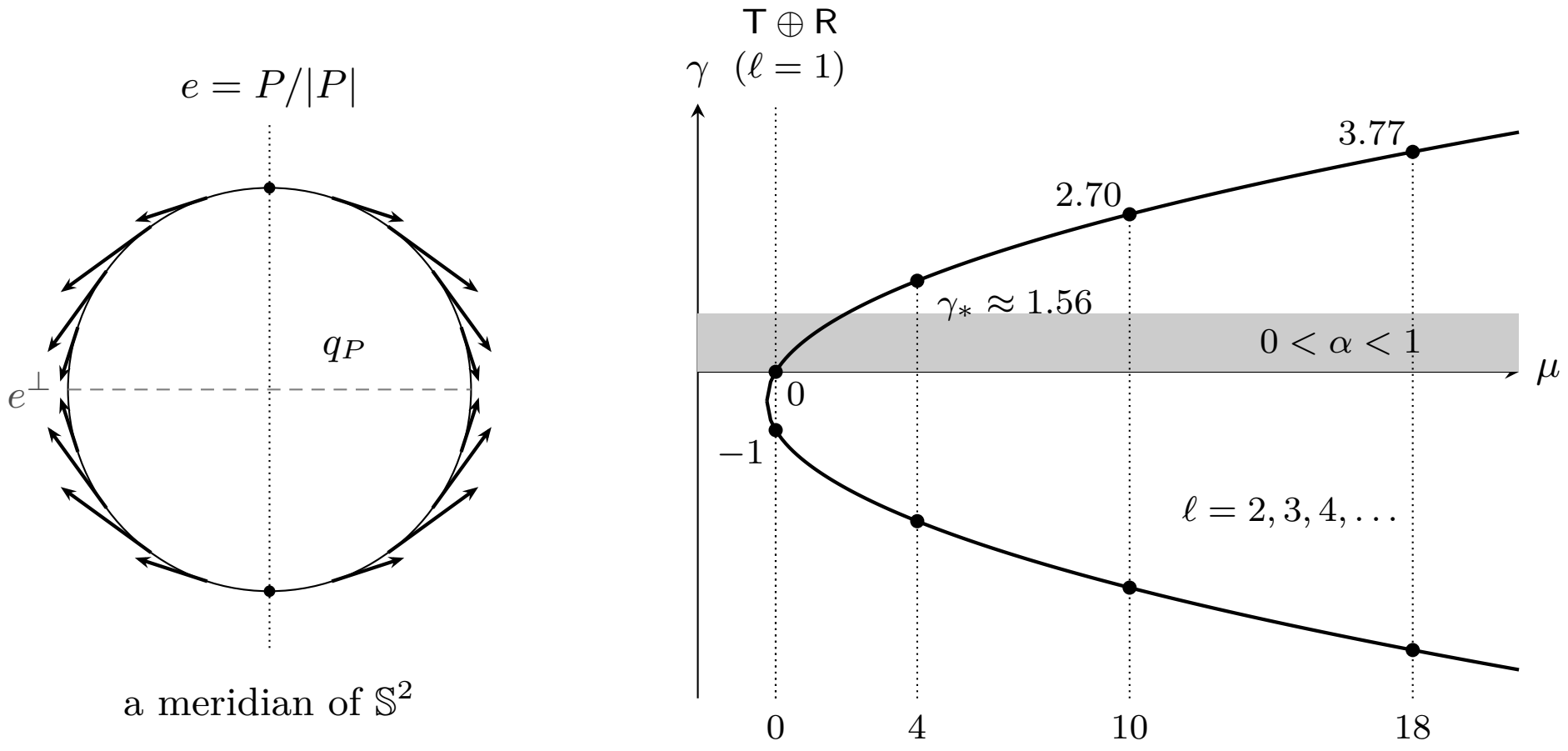

For a tangent field $w$ along $u_*$, differentiation of
$\Delta u+|Du|^2u=0$ gives
\begin{align}
 \mathcal L_{\rm hm}w
 &=\partial_{rr}w+\frac2r\partial_rw+\Delta_yw
       +r^{-2}\mathscr J_{\rm hm}w,
 &\mathscr J_{\rm hm}&:=\Delta^\nabla_{\mathbb S^2}+I.
 \label{eq:hm-Jacobi}
\end{align}
Here $\Delta^\nabla\leq0$ is the connection Laplacian on
$T\mathbb S^2$.  The tangential part of the componentwise angular
Laplacian is $\Delta^\nabla w-w$, while $|Du_*|^2=2/r^2$.
For a scalar spherical harmonic $Y_\ell$ of degree $\ell\geq1$,
the fields $\nabla Y_\ell$ and $\theta\times\nabla Y_\ell$ have
$\mathscr J_{\rm hm}$-eigenvalue $2-\ell(\ell+1)$.
The gradient and rotated-gradient decomposition of tangent fields
on $\mathbb S^2$ therefore gives
\begin{align}
 \ker\mathscr J_{\rm hm}&=\mathsf T\oplus\mathsf R,
 &\mathsf T&:=\{I_\theta c:c\in\R^3\},\notag\\
 I_\theta c&:=c-(c\cdot\theta)\theta,
 &\mathsf R&:=\{c\times\theta:c\in\R^3\}.
 \label{eq:hm-distinguished-modes}
\end{align}
The two spaces come from the symmetries of the problem.
Differentiating the translated maps $u_*(x-a,y)$ at $a=0$ gives the
fields $-r^{-1}I_\theta a$, and differentiating a family of rotations
of the target, applied to $u_*$, gives the fields $c\times\theta$.
Thus $\mathsf T$ is generated by the translations of the domain and
$\mathsf R$ by the rotations of the target.
Let $\Pi_{\mathsf T},\Pi_{\mathsf R}$ be the $L^2$-orthogonal
projections and set $\Pi_H=I-\Pi_{\mathsf T}-\Pi_{\mathsf R}$.
Then
\begin{align}
 \mathsf A_{\rm hm}:=-\mathscr J_{\rm hm}\geq4
 \quad\hbox{on }\operatorname{ran}\Pi_H.
 \label{eq:hm-gap}
\end{align}
The value $4$ is attained on the fields $\nabla Y_2$ and
$\theta\times\nabla Y_2$.  For the normalized field $q=h/r$ the
indicial exponents are the roots of $\gamma(\gamma+1)=\mu$, where $\mu$
is the eigenvalue of $\mathsf A_{\rm hm}$; see
\eqref{eq:hm-normalized-linear-high}.  The smallest positive one is
$\gamma_*=(\sqrt{17}-1)/2\approx1.56$.  In the terminology of
\cref{subsec:link-jacobi}, all the high modes are superlinear, with
first exponent larger than one, and there are no exceptional modes; see
\cref{fig:hm-spectrum}.  For this reason the H\"older exponent below is
restricted only by the exponent $\sigma$ of the initial regularity.

Throughout the analytic estimates, assume $n\geq1$.
Put $E_j:=\Pi_HH^j(\mathbb S^2;T\mathbb S^2)$ and fix $s=4$.
We use the joint H\"older norms in $(r,y)$ introduced in
\cref{def:mixed-spaces}, with $E_j$ in place of the angular Sobolev
spaces there.  Choose $0<\alpha<\sigma$, where $\sigma\in(0,1)$ is
the exponent in \cref{hyp:CIP}.

\begin{definition}[Harmonic-map mixed spaces]
\label{def:hm-mixed-spaces}
For $Z=(h,A,B)$ and $F=(f_H,f_0,f_1)$, put $q=h/r$ and define
\begin{align}
 \|Z\|_{\X_{\rm hm}(R)}
 &:=\|q\|_{\alpha,s+2;R}
       +\|rDq\|_{\alpha,s+1;R}
       +\|r^2D^2q\|_{\alpha,s;R}
 \notag\\
 &\qquad+\|DA\|_{\alpha;R}+\|rD^2A\|_{\alpha;R}
 \notag\\
 &\qquad+\|B\|_{\alpha;R}+\|rDB\|_{\alpha;R}
       +\|r^2D^2B\|_{\alpha;R},
 \label{eq:hm-mixed-norm}\\
 \|F\|_{\Y_{\rm hm}(R)}
 &:=\|f_H\|_{\alpha,s;R}
                +\|f_0\|_{\alpha;R}+\|f_1\|_{\alpha;R},
 \label{eq:hm-source-norm}\\
 \|Z\|_{\mathbb A^0_{s,\rm hm}(R)}
 &:=\|h\|_{L^\infty(\mathcal O_R;E_s)}
                    +\|A\|_{L^\infty(\mathcal O_R)}
                    +\|rB\|_{L^\infty(\mathcal O_R)}.
 \label{eq:hm-anchor-norm}
\end{align}
As before, $\X_{\rm hm}$ is a seminorm modulo constant translations
of $A$; adjoining the anchor gives a norm on representatives.
\end{definition}

\subsection{The cylindrical excess-decay hypothesis}
The analytic upgrade uses the following quantitative hypothesis.
Simon's announced regularity theorem is recorded separately in
\cref{sec:harmonic-geometry}; we keep the excess-decay assumption explicit.
The hypothesis plays the role of Simon's excess-improvement lemma in
Part~\ref{part:minimal}: it is one step of excess decay, under a
no-holes condition.

\begin{hypothesis}[Cylindrical excess decay for minimizing maps]
\label{hyp:CIP}
There are $\vartheta\in(0,1/8)$, $\sigma\in(0,1)$,
$\delta_0\in(0,1/4)$ and $\varepsilon_0>0$, depending only on $d$,
with the following property.  Let $v:B_8^d\to\mathbb S^2$ be
locally energy minimizing, and let $H\in\mathscr H$.  Assume
\begin{align}
 0&\in\mathcal S_\Theta(v),
 &\vartheta_v(0,8)&\leq2\Theta_d,
 &e:=\mathcal E_{\rm hm}(v,H)&\leq\varepsilon_0,
 \label{eq:hm-decay-assumptions}
\end{align}
and suppose that the density stratum has no holes along the
comparison spine:
\begin{align}
 \sup_{z\in S(H)\cap B_1^d}
          \dist\bigl(z,\mathcal S_\Theta(v)\bigr)&<\delta_0.
 \label{eq:hm-decay-no-holes}
\end{align}
Then there is $H'\in\mathscr H$ such that
\begin{align}
 \mathcal E_{\rm hm}\bigl(v(\vartheta\,\cdot),H'\bigr)
 &\leq\vartheta^\sigma e.
 \label{eq:hm-one-step-decay}
\end{align}
The assertion applies after translations, dilations and orthogonal
changes of domain and target coordinates.
\end{hypothesis}

Iterated at all scales, this hypothesis gives the initial
$C^{1,\sigma}$ regularity of \cref{lem:hm-initial-regularity} below.
The energy bound in \eqref{eq:hm-decay-assumptions} is preserved under
dilations by monotonicity.  The next lemma makes
\eqref{eq:hm-decay-no-holes} automatic once the excess is sufficiently
small.  Thus no separate no-holes assumption is imposed on $u$.
Simon \cite[p.~586]{Simon93} also announces harmonic-map analogues of
his cylindrical results.

\subsection{Ingredient 1: the radial gauge and initial control}
The geometric statements in this subsection are proved in
\cref{sec:harmonic-geometry}.  The degree obstruction first gives
the no-holes property; the quantitative decay then supplies the
singular graph and the annular comparisons needed to construct the gauge.

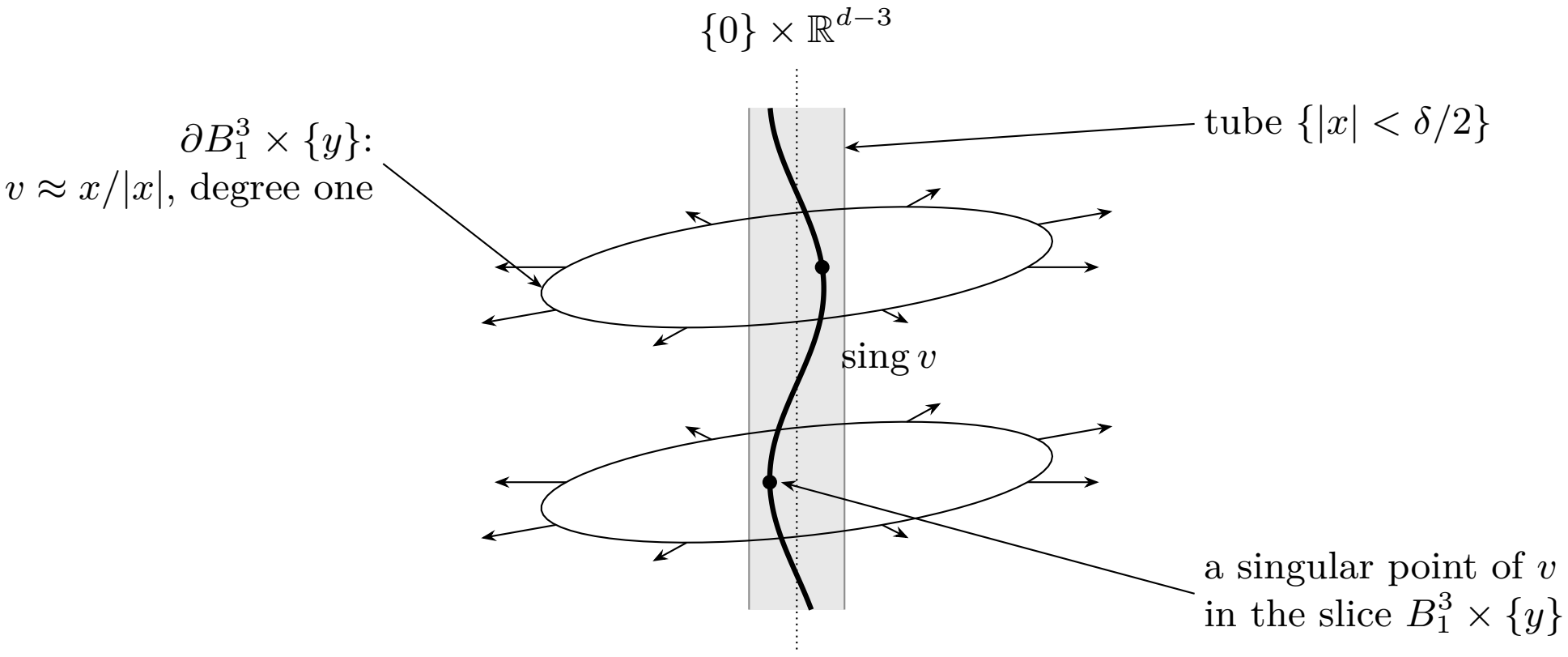
\begin{figure}[htbp]
\centering
\begin{tikzpicture}[font=\footnotesize, >={Stealth[length=3.5pt]},
  x={(1.3cm,0cm)}, y={(0.62cm,0.34cm)}, z={(0cm,1.3cm)}]
 \def\d{0.3}
 \fill[black!9] ({-\d},0,-1.55) -- ({\d},0,-1.55) -- ({\d},0,1.6)
   -- ({-\d},0,1.6) -- cycle;
 \draw[black!45] ({-\d},0,-1.55) -- ({-\d},0,1.6)
   ({\d},0,-1.55) -- ({\d},0,1.6);
 \draw[densely dotted] (0,0,-1.8) -- (0,0,1.85);
 \draw[very thick] plot[domain=-1.55:1.6, samples=60, smooth]
   ({0.17*sin(150*\x+20)},0,\x);
 \foreach \h in {-0.75,0.6}{
   \draw plot[domain=0:360, samples=72]
     ({1.45*cos(\x)},{1.45*sin(\x)},\h);
   \foreach \a in {0,45,...,315}{
     \draw[->] ({1.45*cos(\a)},{1.45*sin(\a)},\h)
       -- ({1.9*cos(\a)},{1.9*sin(\a)},\h);
   }
   \fill ({0.17*sin(150*\h+20)},0,\h) circle (1.7pt);
 }
 \node[anchor=south] at (0,0,1.85) {$\{0\}\times\R^{d-3}$};
 \draw[<-] ({1.45*cos(200)},{1.45*sin(200)},0.6) -- (-2.6,0,1.25)
   node[left, align=right, inner sep=2pt]
   {$\partial B^3_1\times\{y\}$:\\ $v\approx x/|x|$, degree one};
 \draw[<-] ({0.17*sin(150*(-0.75)+20)+0.07},0,-0.75) -- (2.5,0,-1.45)
   node[right, align=left, inner sep=2pt]
   {a singular point of $v$\\ in the slice $B^3_1\times\{y\}$};
 \draw[<-] ({\d},0,1.35) -- (2.5,0,1.5)
   node[right, inner sep=2pt] {tube $\{|x|<\delta/2\}$};
 \node[anchor=west, inner sep=2pt] at (0.22,0,0.02) {$\sing v$};
\end{tikzpicture}
\caption{Why there are no holes for maps into $\mathbb S^2$.  If the
excess of $v$ with respect to the hedgehog cylindrical cone is small, then $v$
is smooth and close to $x/|x|$ outside a thin tube around the spine.
On each sphere $\partial B^3_1\times\{y\}$ the map $v$ has therefore
degree one, so it cannot be continuous on the ball $B^3_1\times\{y\}$:
every slice contains a singular point, which lies in the tube.  The
singular points which are not in the density stratum
$\mathcal S_\Theta(v)$ form a set of dimension at most $d-4$, whose
projection on the spine is negligible; since $\mathcal S_\Theta(v)$ is
closed, it meets the tube above every point of the spine.}
\label{fig:hm-no-hole}
\end{figure}

The reason for the no-holes property is topological.  If the excess of
$v$ is small, then on each sphere $\partial B^3_1\times\{y\}$ the map
$v$ is close to $x/|x|$, so it has degree one and cannot be extended
continuously to the ball.  Hence every slice $B^3_1\times\{y\}$
contains a singular point of $v$, and the singular points which do not
belong to the density stratum form a set which is too small to matter;
see \cref{fig:hm-no-hole}.

\begin{lemma}[Automatic no-holes property]
\label{lem:hm-no-hole}
For every $\delta\in(0,1/4)$ there is $\varepsilon_\delta>0$,
depending only on $d,\delta$, with the following property.  If
$v:B_8^d\to\mathbb S^2$ is locally energy minimizing,
$\vartheta_v(0,8)\leq2\Theta_d$ and
$\mathcal E_{\rm hm}(v,u_*)\leq\varepsilon_\delta$, then for every
$y\in B_1^n$ there is $x\in B_\delta^3$ with
$(x,y)\in\mathcal S_\Theta(v)$.  The same conclusion holds at every
scale and in coordinates adapted to any $H\in\mathscr H$.
\end{lemma}

The next lemma is the counterpart of \cref{prop:Simon-package}.  Under
the excess-decay hypothesis, the singular set is locally a
$C^{1,\sigma}$ graph, the tangent maps are unique, and $u$ converges to
them with a power rate on annuli around the graph.

\begin{lemma}[Initial regularity from cylindrical excess decay]
\label{lem:hm-initial-regularity}
Assume \cref{hyp:CIP}.  Near every point of
$\Sigma_{\mathrm{top}}$, after translation and orthogonal changes
of domain and target coordinates, there are $\tau>0$,
$\psi\in C^{1,\sigma}(B_{2\tau}^n;\R^3)$ and
$Q\in C^{0,\sigma}(B_{2\tau}^n;SO(3))$ with the following properties.
Writing $s(y)=(\psi(y),y)$ and
$\mathcal U_\rho=B_\rho^3\times B_\rho^n$, one has
\begin{align}
 \psi(0)&=0, &D\psi(0)&=0, &Q(0)&=I,\notag\\
 \sing u\cap\mathcal U_{2\tau}
 &=\mathcal S_\Theta(u)\cap\mathcal U_{2\tau}
 =\{s(y):|y|<2\tau\}\cap\mathcal U_{2\tau}.
 \label{eq:hm-initial-graph}
\end{align}
The tangent map at $s(y)$ is unique and is $u_{D\psi(y),Q(y)}$
in coordinates centered there.  For every integer $N\geq2$ there
is a finite constant $C_N$ such that
\begin{align}
 \bigl\|u\bigl(s(y_0)+\rho R_{D\psi(y_0)}(\cdot)\bigr)
                -Q(y_0)u_*\bigr\|_{C^N(\mathcal A)}
 &\leq C_N\rho^\sigma,
 \label{eq:hm-initial-annular}
\end{align}
for $|y_0|<\tau$, $0<\rho<\tau$, where
$\mathcal A=\{(x,\eta):1/4<|x|<4,\ |\eta|<4\}$.
The neighborhood and the constants may depend on the local map.
\end{lemma}

\subsubsection{Local normalization}

Let $\sigma$ be the exponent in \cref{hyp:CIP}.  Fix a point of $\Sigma_{\mathrm{top}}$ and use
\cref{lem:hm-initial-regularity} to translate it to the origin and
align its unique tangent map with $u_*$.  A target reflection is
allowed at this step.  The entire local singular set is then
\[
 s(y)=(\psi(y),y),\qquad
 \psi\in C^{1,\sigma},\qquad \psi(0)=0,\quad D\psi(0)=0.
\]
Its unique tangent map at $s(y)$ is
$u_{D\psi(y),Q(y)}$ from \eqref{eq:hm-tangent-cylinder}, expressed
in coordinates centered at $s(y)$, where $Q$ is $C^{0,\sigma}$ and
$Q(0)=I$.

The smallness used below is local.  Recall that $s=4$, and fix a
finite integer $N_*\geq s+6$.  For any prescribed sufficiently small
$\varepsilon_{\rm hm}>0$, a further dilation makes
\[
 \|\psi\|_{C^{1,\sigma}}+
 \|Q-I\|_{C^{0,\sigma}}\leq\varepsilon_{\rm hm}
\]
on a fixed working neighborhood and makes the constants in the
annular comparison in \eqref{eq:hm-initial-annular}, for $2\leq N\leq N_*$,
at most $\varepsilon_{\rm hm}$.  Indeed, dilation by $\lambda$
replaces $\psi$ by $\lambda^{-1}\psi(\lambda\,\cdot)$ and $Q$
by $Q(\lambda\,\cdot)$; the indicated seminorms and each annular
error constant acquire the factor $\lambda^\sigma$.  There are only
finitely many constants to make small.  In particular, after choosing
a fixed smaller neighborhood,
\begin{align}
 \|u(s(y_0)+\rho R_{D\psi(y_0)}(\cdot))
       -Q(y_0)u_*\|_{C^N(\mathcal A)}
 &\leq\varepsilon_{\rm hm}\rho^\sigma,
 \qquad 2\leq N\leq N_*,
 \label{eq:hm-normalized-CIP}
\end{align}
where $\mathcal A$ is the annular region of
\cref{lem:hm-initial-regularity}, and the centers and radii are
restricted so that these annuli remain in the working neighborhood.

\subsubsection{The radial gauge}
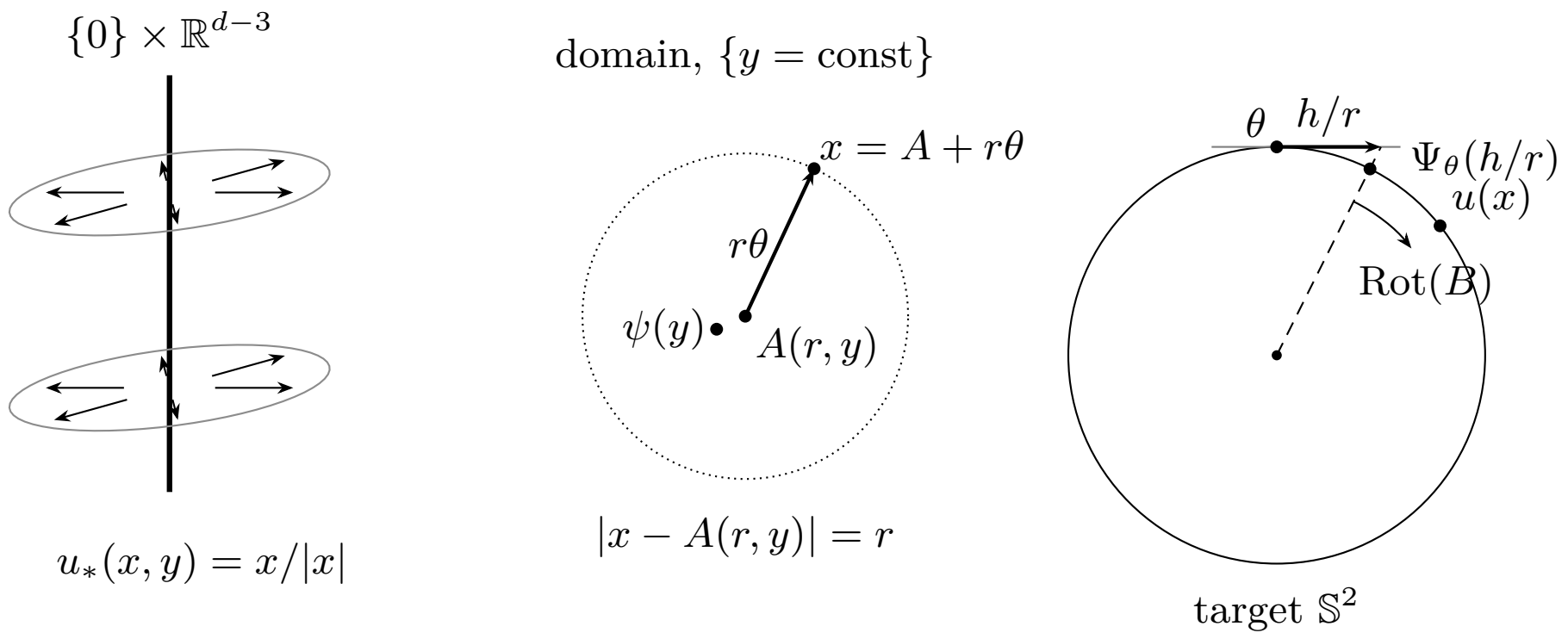
\begin{figure}[tbp]
\centering
\begin{tikzpicture}[font=\footnotesize, >={Stealth[length=3.5pt]}]
\begin{scope}[x={(1cm,0cm)}, y={(0.5cm,0.3cm)}, z={(0cm,1cm)}]
 \draw[very thick] (0,0,-1.5) -- (0,0,1.7);
 \foreach \h in {-0.7,0.8}{
   \draw[black!45] plot[domain=0:360, samples=60]
     ({1.1*cos(\x)},{1.1*sin(\x)},\h);
   \foreach \a in {0,60,...,300}{
     \draw[->] ({0.35*cos(\a)},{0.35*sin(\a)},\h)
               -- ({0.95*cos(\a)},{0.95*sin(\a)},\h);
   }
 }
 \node[anchor=south] at (0,0,1.7) {$\{0\}\times\R^{d-3}$};
 \node at (0.25,0,-2.05) {$u_*(x,y)=x/|x|$};
\end{scope}
\begin{scope}[xshift=4.3cm, yshift=-0.2cm]
 \draw[densely dotted] (0.12,0.05) circle (1.25);
 \fill (-0.1,-0.05) circle (1.4pt);
 \fill (0.12,0.05) circle (1.4pt);
 \node[anchor=east, inner sep=2pt] at (-0.1,-0.05) {$\psi(y)$};
 \node[anchor=north west, inner sep=2pt] at (0.12,0.05) {$A(r,y)$};
 \draw[->, thick] (0.12,0.05) -- ({0.12+1.25*cos(65)},{0.05+1.25*sin(65)});
 \node[anchor=east, inner sep=2pt] at ({0.12+0.62*cos(65)},{0.05+0.62*sin(65)})
   {$r\theta$};
 \fill ({0.12+1.25*cos(65)},{0.05+1.25*sin(65)}) circle (1.4pt);
 \node[anchor=south west, inner sep=1pt] at ({0.12+1.25*cos(65)},{0.05+1.25*sin(65)})
   {$x=A+r\theta$};
 \node[anchor=north] at (0.12,-1.35) {$|x-A(r,y)|=r$};
 \node[anchor=south] at (0.12,1.75) {domain, $\{y=\text{const}\}$};
\end{scope}
\begin{scope}[xshift=8.5cm, yshift=-0.45cm]
 \draw (0,0) circle (1.6);
 \fill (0,0) circle (1.1pt);
 \coordinate (th) at (0,1.6);
 \coordinate (tq) at (0.8,1.6);
 \coordinate (ps) at (0.716,1.431);
 \coordinate (ux) at (1.254,0.994);
 \draw[black!50] (-0.5,1.6) -- (0.95,1.6);
 \draw[thick, ->] (th) -- (tq);
 \draw[densely dashed] (0,0) -- (tq);
 \fill (th) circle (1.4pt) node[anchor=south east, inner sep=2pt] {$\theta$};
 \node[anchor=south, inner sep=2pt] at (0.4,1.6) {$h/r$};
 \fill (ps) circle (1.4pt);
 \node[anchor=west, inner sep=1pt] at (0.98,1.5) {$\Psi_\theta(h/r)$};
 \fill (ux) circle (1.4pt);
 \node[anchor=south west, inner sep=1pt] at (1.3,1.0) {$u(x)$};
 \draw[->] (63.4:1.32) arc[start angle=63.4, end angle=38.4, radius=1.32];
 \node[anchor=north west, inner sep=1pt] at (52:0.95) {$\operatorname{Rot}(B)$};
 \node[anchor=north] at (0,-1.65) {target $\mathbb S^2$};
\end{scope}
\end{tikzpicture}
\caption{Left: the hedgehog cylindrical cone $u_*$, whose values $x/|x|$ are
drawn on two horizontal sections (with $\R^3$ drawn as a plane); it is
singular exactly along the line $\{0\}\times\R^{d-3}$.  Middle and
right: the radial gauge \eqref{eq:hm-gauge-form} in one horizontal
section.  The domain is translated so that the circles of radius $r$
are centered at $A(r,y)$, close to the singular point $\psi(y)$; the
value of $u$ at $x=A+r\theta$ is obtained from $\theta$ by moving along
the tangent field $h/r$ through the chart $\Psi_\theta$, and then
rotating by $\operatorname{Rot}(B)$.}
\label{fig:hedgehog}
\end{figure}

As for minimal submanifolds, we write the map, at each radius, as a
small perturbation of a translated and rotated copy of the model:
the domain is translated by $A(r,y)$, the target is rotated by a
parameter $B(r,y)$, and the residual is a tangent field $h/r$ on the
fixed sphere, read through a chart of $\mathbb S^2$.  For $B\in\R^3$,
let
$\operatorname{Rot}(B)=\exp([B]_\times)$, where
$[B]_\times v=B\times v$.  For $q\in T_\theta\mathbb S^2$, put
\begin{align}
 \Psi_\theta(q)&:=\frac{\theta+q}{\sqrt{1+|q|^2}},
 &\Psi_\theta^{-1}(v)&:=\frac{v}{v\cdot\theta}-\theta
 \quad(v\cdot\theta>0).
 \label{eq:hm-target-chart}
\end{align}
Write $B_0(y)$ for the small vector satisfying
$\operatorname{Rot}(B_0(y))=Q(y)$.
The harmonic analogue of the nonlinear slice is
\begin{align}
 \mathsf F_A(r\theta,y)&:=(r\theta+A(r,y),y),\notag\\
 u\circ\mathsf F_A
 &=\operatorname{Rot}(B)\Psi_\theta(h/r),
 &\Pi_Hh&=h.
 \label{eq:hm-gauge-form}
\end{align}
We denote its variables by $U=U^{\rm hm}=(h,A,B)$, retaining $u$
for the sphere-valued map.  Thus $A$ is a translation, $B$ is a
target-rotation parameter, and $h$ is a tangent section on the fixed
sphere with both distinguished modes removed; see \cref{fig:hedgehog}.

As an example, for the model $u=u_{P,\operatorname{Rot}(B_*)}$ in
\eqref{eq:hm-tangent-cylinder}, the three quantities are
\begin{align}
 A(r,y)&=Py,& B(r,y)&=B_*,& h(r,\theta,y)&=r q_P(\theta),
 \label{eq:hm-frozen-gauge}
\end{align}
where $M_P=(I+PP^T)^{-1/2}$ and
\begin{align}
 q_P(\theta)&:=\frac{M_P\theta}{\theta\cdot M_P\theta}-\theta.
 \label{eq:hm-frozen-height}
\end{align}
Indeed, substituting $x=Py+r\theta$ into the model gives
\[
 \operatorname{Rot}(B_*)^{-1}u(Py+r\theta,y)
 =\frac{M_P\theta}{|M_P\theta|}.
\]
Applying $\Psi_\theta^{-1}$ yields the displayed formula for $q_P$.
This field is tangent, odd, and analytic in $P$, with $q_0=0$.
It is orthogonal to $\mathsf T$ by oddness.  To check orthogonality
to $\mathsf R$, diagonalize the symmetric matrix $M_P$; each
component of $\theta\times M_P\theta$ is odd in a coordinate,
whereas $\theta\cdot M_P\theta$ is even.  Consequently
$\Pi_Hq_P=q_P$, and
$\Psi_\theta(q_P)=M_P\theta/|M_P\theta|$.
In particular, the trace of $h/r$ need not be zero for a tilted
cylindrical cone.  For instance, if $n=1$ and $P=te$ with $|e|=1$, then
$M_P=I-c\,e\otimes e$ with $c=1-(1+t^2)^{-1/2}$, and
\eqref{eq:hm-frozen-height} becomes
\[
 q_P(\theta)
 =-\frac{c\,(e\cdot\theta)}{1-c\,(e\cdot\theta)^2}\,I_\theta e
 =-\frac{t^2}{4}\,\nabla_{\mathbb S^2}(e\cdot\theta)^2+O(t^4).
\]
This field points from the poles $\pm e$ to the equator $e^\perp$, and
its leading term is the gradient of a spherical harmonic of degree two,
i.e.\ an eigenfield of $\mathsf A_{\rm hm}$ for its first eigenvalue
$4$; see \cref{fig:hm-spectrum}.  It is the counterpart of the residual
height of a tilted cylindrical cone computed in \cref{subsec:tangent-slices}.

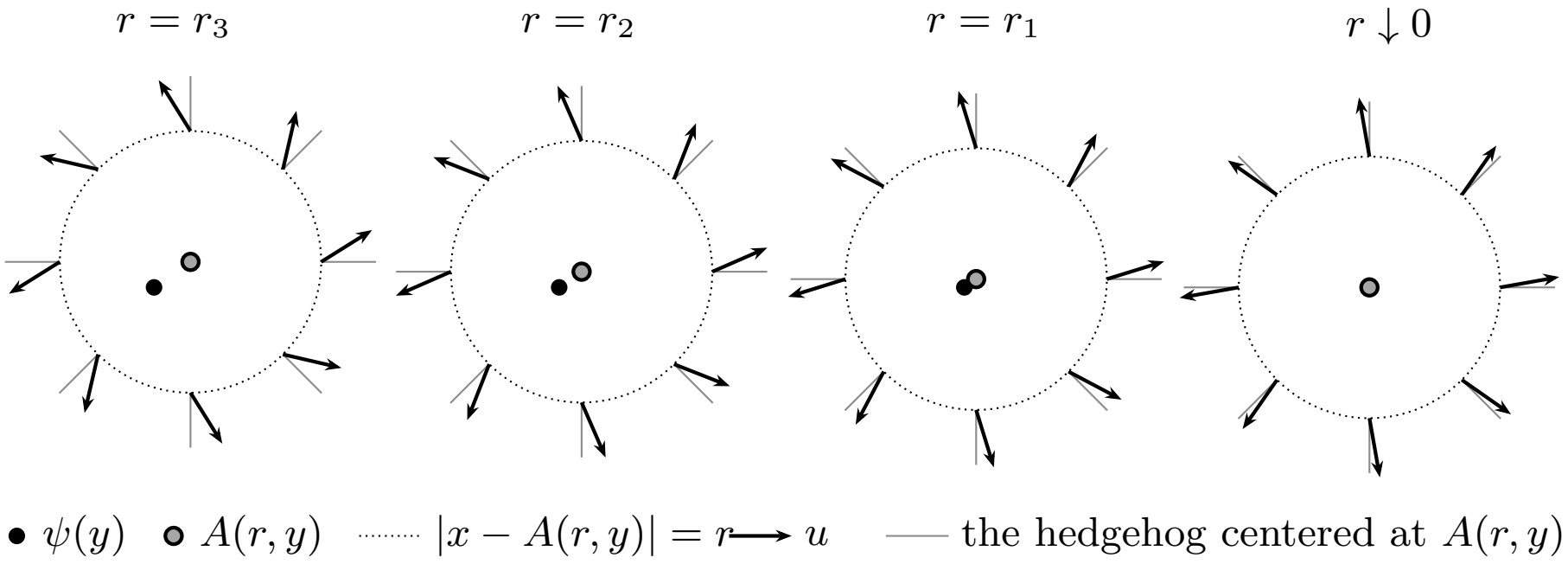
\begin{figure}[htbp]
\centering
\begin{tikzpicture}[font=\footnotesize, >={Stealth[length=3.5pt]},
  declare function={
    ghx(\s)=0.279*pow(\s,0.7);
    ghy(\s)=0.195*pow(\s,0.7);
    rot(\s)=10+22*pow(\s,0.7);}]
\foreach \rad/\sh/\lab in {1/0/{$r=r_3$}, 0.5/3.1/{$r=r_2$},
                           0.2/6.2/{$r=r_1$}, 0/9.3/{$r\downarrow0$}}{
 \begin{scope}[shift={(\sh,0)}, scale=1.0]
  \draw[densely dotted] ({ghx(\rad)},{ghy(\rad)}) circle (1);
  \foreach \a in {0,45,...,315}{
    \draw[black!45] ({ghx(\rad)+cos(\a)},{ghy(\rad)+sin(\a)})
      -- ({ghx(\rad)+1.42*cos(\a)},{ghy(\rad)+1.42*sin(\a)});
    \draw[thick, ->] ({ghx(\rad)+cos(\a)},{ghy(\rad)+sin(\a)})
      -- ++({\a+rot(\rad)}:0.46);
  }
  \fill (0,0) circle (1.8pt);
  \filldraw[fill=black!35, draw=black, thick] ({ghx(\rad)},{ghy(\rad)}) circle (1.8pt);
  \node at (0.15,2.0) {\lab};
 \end{scope}
}
\begin{scope}[shift={(-1.15,-1.9)}]
 \fill (0.1,0) circle (1.8pt);
 \node[anchor=west, inner sep=2pt] at (0.22,0) {$\psi(y)$};
 \filldraw[fill=black!35, draw=black, thick] (1.3,0) circle (1.8pt);
 \node[anchor=west, inner sep=2pt] at (1.42,0) {$A(r,y)$};
 \draw[densely dotted] (2.72,0) -- (3.2,0);
 \node[anchor=west, inner sep=2pt] at (3.22,0) {$|x-A(r,y)|=r$};
 \draw[thick, ->] (5.55,0) -- (6.03,0);
 \node[anchor=west, inner sep=2pt] at (6.05,0) {$u$};
 \draw[black!45] (6.75,0) -- (7.23,0);
 \node[anchor=west, inner sep=2pt] at (7.25,0)
   {the hedgehog centered at $A(r,y)$};
\end{scope}
\end{tikzpicture}
\caption{The radial gauge at several radii.  As in
\cref{fig:slice-radii}, each panel shows the same horizontal section
\mbox{$\{y=\text{const}\}$}, magnified by the factor $1/r$ about the
singular point $\psi(y)$, for three radii $r_3>r_2>r_1$ and in the limit
$r\downarrow0$ (schematic: $\R^3$ is drawn as a plane and the values of
$u$ as arrows).  On the sphere of radius $r$ around $A(r,y)$ the map
$u$ is compared with the hedgehog centered at $A(r,y)$: by
\eqref{eq:hm-gauge-form}, the two differ by the rotation
$\operatorname{Rot}(B(r,y))$ of the target and by the residual field
$h/r$, which is not drawn.  By \eqref{eq:hm-gauge-annular} and
\eqref{eq:hm-translation-neumann}, as $r\downarrow0$ we have
$(A(r,y)-\psi(y))/r\to0$, $\operatorname{Rot}(B(r,y))\to Q(y)$ and
$h(r,\cdot,y)/r\to q_{D\psi(y)}$, with the rate $r^\sigma$; the limits are the gauge
\eqref{eq:hm-frozen-gauge} of the tangent map $u_{D\psi(y),Q(y)}$.  In
contrast with \cref{fig:slice-radii}, the centers of the spheres leave
the singular set with zero velocity, $\partial_rA(0,y)=0$.  This is the
Neumann condition of \cref{fig:hm-neumann}.}
\label{fig:hm-gauge-radii}
\end{figure}

The following lemma is the counterpart of
\cref{lem:nonlinear-coordinates}.  The gauge exists and is unique, and
on annuli it converges to the gauge of the tangent maps, with the rate
of the excess decay.  In particular, the radial derivative of the
translation vanishes at the spine; see \cref{fig:hm-gauge-radii}.

\begin{lemma}[The radial gauge]\label{lem:hm-gauge}
After the local normalization above, there is $R_{\rm g}>0$ such
that \eqref{eq:hm-gauge-form} determines a unique small gauge on
$\Omega^{\rm hm}_{R_{\rm g}}:=(0,R_{\rm g})\times\mathbb S^2
\times B^n_{R_{\rm g}}$.  Smallness is measured by
$|A-\psi(y)|/r$, $|B-B_0(y)|$, and $\|h/r\|_{C^2}$.
The gauge is smooth for $r>0$, and $\mathsf F_A$ is a
diffeomorphism onto an open set containing a smaller punctured
neighborhood of the singular graph.

Use the annuli $Q_\rho(y_0)$ from \eqref{eq:small-annulus}, with
angular link $\mathbb S^2$.  For $|y_0|,\rho<R_{\rm g}/4$, set
$P=D\psi(y_0)$ and
$\ell_{y_0}(y)=\psi(y_0)+P(y-y_0)$.  On $Q_1$, put
\begin{align}
 \widehat A&:=\rho^{-1}(A-\ell_{y_0})(\rho R,y_0+\rho Y),\notag\\
 \widehat B&:=(B-B_0(y_0))(\rho R,y_0+\rho Y),\notag\\
 \widehat h&:=\rho^{-1}(h-rq_P)(\rho R,\theta,y_0+\rho Y).
 \label{eq:hm-gauge-rescaling}
\end{align}
For every finite $N$ these quantities satisfy
\begin{align}
 \|\widehat A\|_{C^N(Q_1)}+
 \|\widehat B\|_{C^N(Q_1)}+
 \|\widehat h\|_{C^N(Q_1)}
 &\leq C_N\rho^\sigma.
 \label{eq:hm-gauge-annular}
\end{align}
For $N\leq N_*-1$, the right side is
$C_N\varepsilon_{\rm hm}\rho^\sigma$, using order $N+1$ in
\eqref{eq:hm-normalized-CIP}.
In particular, on a smaller domain,
\begin{align}
 r^{-1}|A(r,y)-\psi(y)|+|\partial_rA(r,y)|
       +|B(r,y)-B_0(y)|&\leq C r^\sigma,
 &\partial_rA(0,y)&=0.
 \label{eq:hm-translation-neumann}
\end{align}
\end{lemma}

As in \cref{cor:minimal-initial-control}, the annular estimates of the
gauge give the initial bound in the weighted norm.

\begin{corollary}[Initial harmonic-map mixed control]
\label{cor:hm-initial-control}
For $n\geq1$, after a fixed local dilation and restriction, the radial
gauge is defined on a neighborhood of $\Omega^{\rm hm}_1$ and satisfies
\begin{align}
 \|U^{\rm hm}\|_{\X_{\rm hm}(1)}
 +\|h\|_{L^\infty(E_s)}+\|A\|_{L^\infty}+\|rB\|_{L^\infty}
 &\leq C_0\varepsilon_{\rm hm}.
 \label{eq:hm-initial-mixed-bound}
\end{align}

The exponent is $0<\alpha<\sigma$ and the angular index is $s=4$.
The smallness parameter $\varepsilon_{\rm hm}$ can be chosen arbitrarily
small by the preceding local normalization.
\end{corollary}

\subsection{Ingredient 2: the three PDEs, Neumann conditions, and estimates}
\label{subsec:hm-projected-system}
We state the projected system and the compatibility conditions at the
spine needed for the linear estimates and the analytic upgrade.
The energy calculation, linearization, and proofs of
\cref{prop:hm-projected-system,lem:hm-source-edge-compatibility}
are given in \cref{sec:harmonic-pde}.
Write $U=(h,A,B)$, $q=h/r$, and $D=(\partial_r,D_y)$, and retain
$\mathcal O_R=(0,R)\times B_R^n$.

Introduce the three model operators
\begin{align}
 \mathscr L_H^{\rm hm}&:=\partial_{rr}+\Delta_y-r^{-2}\mathsf A_{\rm hm},
 \notag\\
 \mathscr L_0^{\rm hm}&:=\partial_{rr}+\Delta_y,
 &\mathscr L_1^{\rm hm}&:=\partial_{rr}+2r^{-1}\partial_r+\Delta_y.
 \label{eq:hm-model-operators}
\end{align}
The high operator acts on $\Pi_H$ fields.  The two low operators
act componentwise on $\R^3$ and have radial dimensions $1$ and $3$,
respectively.  As in \eqref{eq:projected-mode-identities}, the three
operators are induced by the Jacobi operator $\mathcal L_{\rm hm}$ of
\eqref{eq:hm-Jacobi} on the three components of the infinitesimal
target field of the gauge, which is
$w=r^{-1}(h-I_\theta A)+B\times\theta$:
\begin{gather*}
 \mathcal L_{\rm hm}(r^{-1}h)=r^{-1}\mathscr L_H^{\rm hm}h,
 \qquad
 \mathcal L_{\rm hm}(B\times\theta)
   =(\mathscr L_1^{\rm hm}B)\times\theta,\\
 \mathcal L_{\rm hm}(r^{-1}I_\theta A)
   =r^{-1}I_\theta\,\mathscr L_0^{\rm hm}A.
\end{gather*}
Indeed, $(\partial_{rr}+\frac2r\partial_r)(r^{-1}v)
=r^{-1}\partial_{rr}v$, while $I_\theta A$ and $B\times\theta$ belong
to the kernel of $\mathscr J_{\rm hm}$.  In particular, the factor
$r^{-1}$ in front of the translation field removes the first-order
term in $r$: the translation equation has radial dimension one, and
this is the reason for the Neumann condition discussed below.

The nonlinear sources depend on the weighted quantities
\begin{align}
 q,\qquad rDq,\qquad r^2D^2q,\qquad
 DA,\qquad rD^2A,\qquad B,\qquad rDB,\qquad r^2D^2B.
 \label{eq:hm-normalized-jet}
\end{align}
The first three are measured componentwise in $E_{s+2}$,
$E_{s+1}$ and $E_s$, respectively; the remaining quantities use
Euclidean norms.  Their joint H\"older norms are controlled by
$\|U\|_{\X_{\rm hm}(R)}$.

The following proposition is the counterpart of
\cref{prop:projected-pde}.

\begin{proposition}[The projected harmonic-map system]
\label{prop:hm-projected-system}
For $r>0$, the radial gauge satisfies
\begin{align}
 \mathscr L_H^{\rm hm}h&=r^{-1}\mathcal Q_H^{\rm hm}[U],
 &\mathscr L_0^{\rm hm}A&=r^{-1}\mathcal Q_0^{\rm hm}[U],
 &\mathscr L_1^{\rm hm}B&=r^{-2}\mathcal Q_1^{\rm hm}[U].
 \label{eq:hm-projected-system}
\end{align}
Write $\mathcal Q^{\rm hm}[U]
=(\mathcal Q_H^{\rm hm}[U],\mathcal Q_0^{\rm hm}[U],
\mathcal Q_1^{\rm hm}[U])$.
These sources depend analytically on the quantities in
\eqref{eq:hm-normalized-jet}, with the indicated angular norms, and
vanish to second order at the model:
\begin{align}
 \mathcal Q^{\rm hm}[0]&=0,\qquad
 D\mathcal Q^{\rm hm}[0]=0.
 \label{eq:hm-Q-quadratic}
\end{align}
They define an analytic operator from triples with sufficiently
small $\X_{\rm hm}(R)$ seminorm to $\Y_{\rm hm}(R)$, with a bounded
holomorphic extension to a smaller complex neighborhood of zero.
The sources are defined for arbitrary small triples, not only for
gauges of harmonic maps.  They are local in $(r,y)$, independent
of the value of $A$, and quasilinear, with analytic dependence on
the first-order variables in \eqref{eq:hm-first-jet}.
\end{proposition}

\subsubsection{The low-mode equations across the spine}
For the exact tilted gauge in \eqref{eq:hm-frozen-gauge},
the nonlinear sources satisfy
\begin{align}
 \mathcal Q^{\rm hm}[rq_P,Py,B_*]
 &=(-\mathsf A_{\rm hm}q_P,0,0).
 \label{eq:hm-frozen-source}
\end{align}
The high source can therefore have a nonzero spine trace; the two
low sources vanish on every frozen tilted model.
The finite-order annular comparisons give, pointwise in the base,
\begin{align}
 &\|q-q_{D\psi(y)}\|_{E_{s+2}}
   +\|rDq\|_{E_{s+1}}+\|r^2D^2q\|_{E_s}\notag\\
 &\quad+|DA-(0,D\psi(y))|+|rD^2A|+|B-B_0(y)|
   +|rDB|+|r^2D^2B|
 \leq C r^\sigma.
 \label{eq:hm-frozen-jet-comparison}
\end{align}
This estimate uses only finitely many angular and base derivatives
and does not require a joint H\"older estimate at $r=0$.

\begin{lemma}[Spine compatibility and the weak low equations]
\label{lem:hm-source-edge-compatibility}
On a sufficiently small domain, put
$f_0=\mathcal Q_0^{\rm hm}[U]$ and
$f_1=\mathcal Q_1^{\rm hm}[U]$.  Then
$|f_0(r,y)|+|f_1(r,y)|\leq C r^\sigma$.
In particular, their traces at $r=0$ vanish.  For every scalar
$\varphi$ compactly supported in $[0,R)\times B^n_R$ and
extending smoothly and evenly in $r$,
\begin{align}
 \int_{\mathcal O_R}A\,\mathscr L_0^{\rm hm}\varphi\,dr\,dy
 &=\int_{\mathcal O_R}f_0\varphi\,r^{-1}\,dr\,dy,
 \notag\\
 \int_{\mathcal O_R}B\,\mathscr L_1^{\rm hm}\varphi\,r^2\,dr\,dy
 &=\int_{\mathcal O_R}f_1\varphi\,dr\,dy.
 \label{eq:hm-low-weak-system}
\end{align}
\end{lemma}

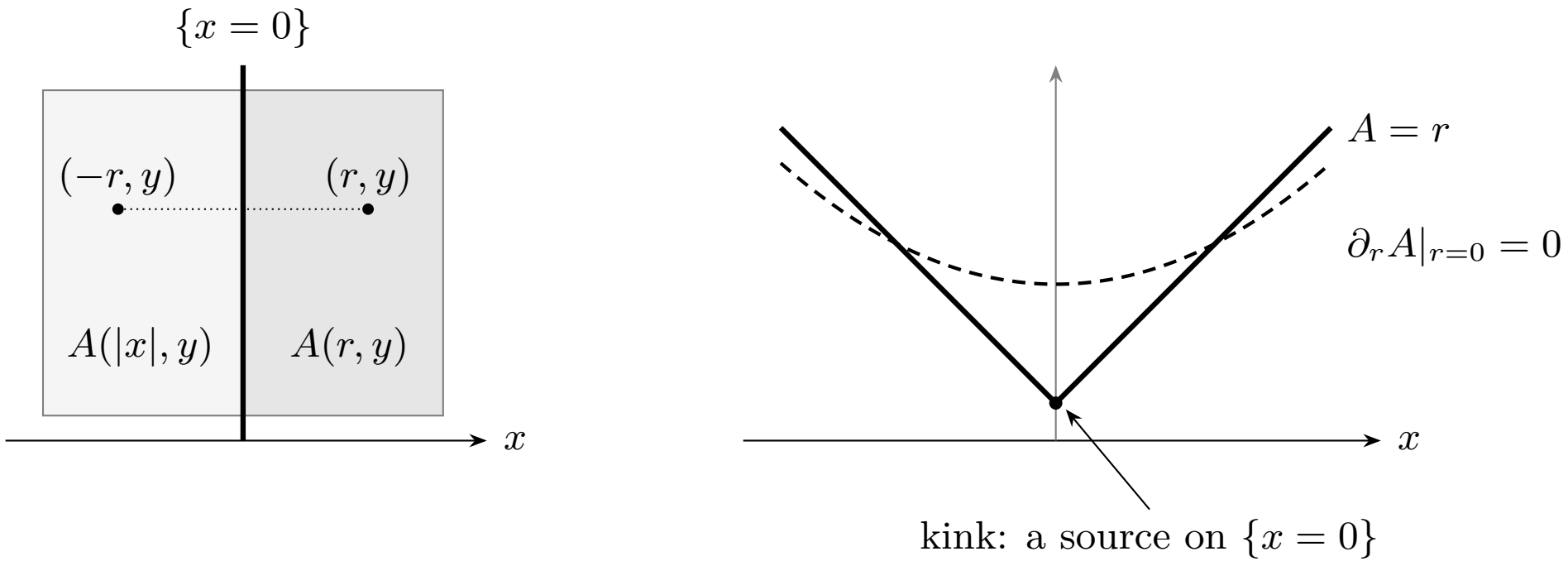
\begin{figure}[tbp]
\centering
\begin{tikzpicture}[font=\footnotesize, >={Stealth[length=4pt]}]
\begin{scope}
 \fill[black!10] (0,-1.3) rectangle (1.6,1.3);
 \fill[black!4] (-1.6,-1.3) rectangle (0,1.3);
 \draw[black!50] (-1.6,-1.3) rectangle (1.6,1.3);
 \draw[very thick] (0,-1.5) -- (0,1.5);
 \fill (1.0,0.35) circle (1.3pt) (-1.0,0.35) circle (1.3pt);
 \draw[densely dotted] (-1.0,0.35) -- (1.0,0.35);
 \node[anchor=south, inner sep=2.5pt] at (1.0,0.35) {$(r,y)$};
 \node[anchor=south, inner sep=2.5pt] at (-1.0,0.35) {$(-r,y)$};
 \node at (0.85,-0.75) {$A(r,y)$};
 \node at (-0.82,-0.75) {$A(|x|,y)$};
 \draw[->] (-1.9,-1.5) -- (1.95,-1.5) node[right] {$x$};
 \node[above] at (0,1.5) {$\{x=0\}$};
\end{scope}
\begin{scope}[shift={(6.5,-1.5)}]
 \draw[->] (-2.5,0) -- (2.6,0) node[right] {$x$};
 \draw[->, black!50] (0,0) -- (0,3.0);
 \draw[very thick] (-2.2,2.5) -- (0,0.3) -- (2.2,2.5);
 \draw[thick, densely dashed] plot[domain=-2.2:2.2, samples=50, smooth]
   (\x,{1.25+0.2*\x*\x});
 \fill (0,0.3) circle (1.5pt);
 \node[anchor=west, inner sep=2pt, align=left] at (2.25,2.5)
   {$A=r$};
 \node[anchor=west, inner sep=2pt, align=left] at (2.25,1.55)
   {$\partial_rA|_{r=0}=0$};
 \draw[<-] (0.08,0.25) -- (0.75,-0.55)
   node[below, inner sep=2pt, align=center]
   {kink: a source on $\{x=0\}$};
\end{scope}
\end{tikzpicture}
\caption{The Neumann condition in radial dimension one.  Left: for the
translation equation of \cref{part:harmonic} the lift of
\cref{fig:spine-lift} is the even reflection
$\widetilde A(x,y)=A(|x|,y)$, $x\in\R$, and the spine $\{x=0\}$ is a
hyperplane.  Right: the function $A=r$ is bounded and solves
$\mathscr L_0^{\rm hm}A=0$ for $r>0$, but its reflection $|x|$ has a
kink, i.e.\ a source on the spine, and
\eqref{eq:hm-linear-weak-zero} fails.  The weak identity excludes such
a kink: for a solution which is $C^1$ up to the spine it holds only if
$\partial_rA|_{r=0}=0$ (dashed).  In contrast with the case of radial dimension at least two,
this is not a consequence of the boundedness of $A$: it is a condition
at the spine, which for the radial gauge follows from the geometry.}
\label{fig:hm-neumann}
\end{figure}

The linear system to be estimated is
\begin{align}
 h_{rr}+\Delta_yh-r^{-2}\mathsf A_{\rm hm}h&=r^{-1}f_H,
 & A_{rr}+\Delta_yA&=r^{-1}f_0,
 \notag\\
 B_{rr}+2r^{-1}B_r+\Delta_yB&=r^{-2}f_1.
 \label{eq:hm-linear-system}
\end{align}
For the low blocks, admissibility includes the full weak identities
\begin{align}
 \int_{\mathcal O_R}A(\varphi_{rr}+\Delta_y\varphi)\,dr\,dy
 &=\int_{\mathcal O_R}r^{-1}f_0\varphi\,dr\,dy,
 \label{eq:hm-linear-weak-zero}\\
 \int_{\mathcal O_R}B(\varphi_{rr}+2r^{-1}\varphi_r
                       +\Delta_y\varphi)r^2\,dr\,dy
 &=\int_{\mathcal O_R}f_1\varphi\,dr\,dy.
 \label{eq:hm-linear-weak-one}
\end{align}
These hold componentwise for smooth test functions compactly
supported away from the outer boundary and extending evenly across
$r=0$.  In \eqref{eq:hm-linear-weak-zero}, we require
$f_0(0,y)=0$, so that the right-hand side is integrable.
The geometric solution satisfies these conditions by
\cref{lem:hm-source-edge-compatibility}.  The first identity is a
Neumann condition: for example, the bounded function $A=r$ solves
the homogeneous equation away from the spine but does not satisfy
\eqref{eq:hm-linear-weak-zero}.  Indeed, for $A=r$ the term with
$\Delta_y\varphi$ integrates to zero, and an integration by parts in $r$
gives
\[
 \int_{\mathcal O_R}r\,(\varphi_{rr}+\Delta_y\varphi)\,dr\,dy
 =\int_{B^n_R}\varphi(0,y)\,dy,
\]
which does not vanish in general.  In other words, the even reflection
$|x|$ of $A$ has a kink along the spine, which is a source there; see
\cref{fig:hm-neumann}.  More generally, for a solution which is $C^1$ up
to the spine the boundary term in the integration by parts is
$\int\partial_rA(0,y)\,\varphi(0,y)\,dy$, so that
\eqref{eq:hm-linear-weak-zero} is equivalent to
$\partial_rA|_{r=0}=0$.  In terms of the map, $A=rc$ corresponds to the
target field $-I_\theta c$, which is an infinitesimal conformal boost of
$\mathbb S^2$; as mentioned in the introduction, these fields do not
come from stationary maps.  In radial dimension at least two there is no
bounded solution of this kind, and no condition is needed; compare with
\cref{fig:spine-lift}.

\leanproof{Proposition69Proof}{9}
\begin{proposition}[Fixed-domain harmonic-map estimate]
\label{prop:hm-fixed-estimate}
Suppose that $h,A,B$ solve \eqref{eq:hm-linear-system} classically
for $r>0$, that $q\in C^2(\mathcal O_1;E_s)$ takes values in
$E_{s+2}$ and is bounded in $E_s$, and that $A,B$ are bounded.
Suppose also that $\|F\|_{\Y_{\rm hm}(1)}<\infty$,
$f_0(0,\cdot)=0$, and
\eqref{eq:hm-linear-weak-zero}--\eqref{eq:hm-linear-weak-one} hold.
Then
\begin{align}
 \|Z\|_{\X_{\rm hm}(1/2)}
 &\leq C\bigl(\|F\|_{\Y_{\rm hm}(1)}
                    +\|Z\|_{\mathbb A^0_{s,\rm hm}(1)}\bigr).
 \label{eq:hm-fixed-estimate}
\end{align}
The constant depends only on $n,s,\alpha$.  Moreover,
\begin{align}
 A|_{r=0}&\in C^{1,\alpha},
 &A_r|_{r=0}&=0,
 &(rD^2A)|_{r=0}&=0,
 \notag\\
 f_1|_{r=0}&=0,
 &(rDB)|_{r=0}&=0,
 &(r^2D^2B)|_{r=0}&=0,
 \notag\\
 q|_{r=0}&=-\mathsf A_{\rm hm}^{-1}f_H|_{r=0},
 &(rDq)|_{r=0}&=0,
 &(r^2D^2q)|_{r=0}&=0.
 \label{eq:hm-linear-traces}
\end{align}
The last line holds in $E_{s+2},E_{s+1},E_s$, respectively.
\end{proposition}

The proof in \cref{sec:harmonic-pde} establishes the new
dimension-one translation estimate and imports the remaining
linear estimates from Part~\ref{part:minimal} with the specified
operators and spectrum.

\subsection{Ingredient 3: localized estimates in the spine variables}
The harmonic-map localization statement has the same loss between
radii as its minimal-submanifold counterpart.  Its proof in
\cref{sec:harmonic-localization} checks that the Neumann condition
is preserved by all tangential operations.

\begin{lemma}[Harmonic-map localization in the spine variables]
\label{lem:hm-one-derivative}
Let $1/2\leq R<R'\leq1$, $d=R'-R$, and let $Z$ solve
\eqref{eq:hm-linear-system} on $\mathcal O_{R'}$, with the
admissibility conditions of \cref{prop:hm-fixed-estimate} and
$\|Z\|_{\X_{\rm hm}(R')}<\infty$.  For $0<|t|<d/8$,
\begin{align}
 \|\Dq{t}{j}Z\|_{\X_{\rm hm}(R)}
 &\leq C\|\Dq{t}{j}F\|_{\Y_{\rm hm}(R'-d/4)}
                 +\frac{C}{d}\|Z\|_{\X_{\rm hm}(R')}.
 \label{eq:hm-difference-localization}
\end{align}
In particular, if $\partial_{y_j}F\in\Y_{\rm hm}(R')$, then
\begin{align}
 \|\partial_{y_j}Z\|_{\X_{\rm hm}(R)}
 &\leq C\|\partial_{y_j}F\|_{\Y_{\rm hm}(R')}
                 +\frac{C}{R'-R}\|Z\|_{\X_{\rm hm}(R')}.
 \label{eq:hm-derivative-localization}
\end{align}
The constant depends only on $n,s,\alpha$.
\end{lemma}

\subsection{Deduction of the harmonic-map theorem}
\label{subsec:hm-analytic-upgrade}

If $n=0$, the local singular graph supplied by \cref{lem:hm-initial-regularity}
consists of one point, and its tangent map is unique.  Analyticity
on this zero-dimensional graph is immediate.  We therefore assume
$n\geq1$ in the analytic bootstrap below.

Use the locally normalized gauge above, with $s=4$ and
$0<\alpha<\sigma$.  After a further dilation it is defined on a
neighborhood of $\Omega^{\rm hm}_1$.  All constants in this
subsection refer to this fixed local normalization.

The initial bound is \cref{cor:hm-initial-control}.  The gauge is
admissible for \cref{prop:hm-fixed-estimate,lem:hm-one-derivative}
by \cref{lem:hm-source-edge-compatibility}.  These are the three
ingredients needed in the following adaptation of the proof of
\cref{thm:introduction-main}.

\emph{Analytic source estimates.}
The analytic map in \cref{prop:hm-projected-system}, its quadratic
vanishing \eqref{eq:hm-Q-quadratic}, and the Sobolev product
estimates on $\mathbb S^2$ give the counterparts of
\eqref{eq:analytic-composition-bound} and
\eqref{eq:analytic-small-linearization}:
\begin{align}
 \|D^\nu\mathcal Q^{\rm hm}[U](Z_1,\ldots,Z_\nu)\|_{\Y_{\rm hm}(R)}
 &\leq C_1\Lambda^\nu\nu!
       \prod_{j=1}^\nu\|Z_j\|_{\X_{\rm hm}(R)},
 \notag\\
 \|D\mathcal Q^{\rm hm}[U]Z\|_{\Y_{\rm hm}(R)}
 &\leq C_1\varepsilon_{\rm hm}\|Z\|_{\X_{\rm hm}(R)}.
 \label{eq:hm-composition-bounds}
\end{align}
The constants are independent of $R\leq1$ and $\nu$.
As in the proof of those estimates, Cauchy's formula for the
complexified source map supplies the factorial, and the H\"older
product inequality supplies the corresponding bound on functions
of $(r,y)$.  The source is local in these variables and has no
explicit dependence on $y$, so axial differentiation commutes
with the weighted derivatives in \eqref{eq:hm-normalized-jet},
and the chain rule applies directly to $\mathcal Q^{\rm hm}[U]$.

\emph{Tangential differentiation and the weak equations.}
We apply the finite-order argument of
\cref{subsec:analytic-factorial} using
\cref{lem:hm-one-derivative} in place of
\cref{lem:analytic-one-derivative}.  The required admissibility
is preserved during this argument.  Axial translations,
convolutions, and difference quotients commute with all three
model operators and preserve $\Pi_H$.  They also preserve the
two weak identities in \eqref{eq:hm-low-weak-system}, whose
radial dimensions are one and three.

For the dimension-one translation equation this last point
includes its Neumann condition.  For each fixed nonzero
difference increment, the full differenced translation source
has zero trace because $f_0(0,\cdot)=0$.  Once its
$C^{0,\alpha}$ norm is bounded uniformly in the increment,
its quotient by $r$ is bounded by $Cr^{\alpha-1}$, which is
integrable at zero.  The weak identity therefore passes to the
limit, with no boundary term.  The dimension-three identity
passes to the limit with its weight $r^2$.  At higher orders
the same reasoning applies inductively to the full differentiated
sources.  No boundary condition is imposed separately on the
linearized source or on an individual product in its remainder.

The finite-order iteration
\eqref{eq:analytic-finite-order-iteration} applies with coefficient
$C\varepsilon_{\rm hm}$, by
\eqref{eq:hm-composition-bounds} and
\cref{lem:hm-one-derivative}.  Its only highest-order term is
the small linearization, whose bound is independent of the
order of differentiation.  Choose $C\varepsilon_{\rm hm}<1/4$ once.  The same
successive-gap iteration, stopped at the scale of the difference
increment, gives uniform bounds and proves finiteness of every
axial derivative on smaller cylinders.  The source bounds then
justify the weak limits described above.  Boundedness of $h/r$
and $B$ follows from the mixed norms; for positive-order
derivatives of $A$ it follows from the preceding $D_yA$ bound.

\emph{Factorial bounds with one fixed smallness threshold.}
Define $N_p(R)$ and $a_p$ by
\eqref{eq:analytic-Np} and
\eqref{eq:analytic-weighted-coefficients}, with $U^{\rm hm}$
and $\X_{\rm hm}$ replacing $U$ and $\X$.
The chain rule, \eqref{eq:hm-composition-bounds}, and
\cref{lem:hm-one-derivative} give precisely
\eqref{eq:analytic-remainder-majorant} and
\eqref{eq:analytic-Np-recurrence} in these spaces.
The multiindex counting is unchanged, as expressed by
\eqref{eq:analytic-multinomial-identity}.

Each $a_p$ is finite by the finite-order argument on a slightly
larger cylinder.  Decrease $\varepsilon_{\rm hm}$ once more so
that $eC\varepsilon_{\rm hm}\leq1/2$.  The same choice of intermediate radius
and \eqref{eq:analytic-distance-bounds} then absorb the
highest-order term at every order.
We obtain the scalar recurrence
\eqref{eq:analytic-scalar-recurrence}.  The convergent majorant
\eqref{eq:analytic-majorant-equation} therefore gives constants
$C,L$ such that
\begin{align}
 \|D_y^\beta U^{\rm hm}\|_{\X_{\rm hm}(1/2)}
 &\leq C\varepsilon_{\rm hm} L^{|\beta|}|\beta|!
 \qquad(\beta\in\N_0^n).
 \label{eq:hm-nonlinear-factorial}
\end{align}
Thus the differentiations and the factorial estimate require
only one sufficiently small local dilation for the fixed
$s,\alpha$.

\emph{Recovering the singular graph and tangent maps.}
By the gauge construction, $A(r,y)\to\psi(y)$ and
$B(r,y)\to B_0(y)$ uniformly as $r\downarrow0$.
The weighted derivatives in \eqref{eq:hm-normalized-jet},
applied to every axial derivative of $U$, have continuous
traces in their stated angular spaces.  Taking traces in
\eqref{eq:hm-nonlinear-factorial} gives factorial bounds for $B_0$
and, at positive orders, for $\psi$.
The zeroth-order bound for $\psi$ is supplied by the anchor in
\eqref{eq:hm-initial-mixed-bound}.  Taylor's formula, as in
\cref{subsec:analytic-traces}, proves that both maps are real
analytic.  Hence the target frame
$\mathsf Q=\operatorname{Rot}(B_0)$ and the normal frame
$\mathbf N_{D\psi}$ are analytic.  The tangent map is the unique
hedgehog cylindrical cone specified by these two frames and the graph
slope, as identified by the frozen gauge.  Taking, for example,
$\alpha=\sigma/2$ proves the qualitative analytic assertions.

\begin{proof}[Proof of \cref{thm:introduction-harmonic}]
At every point of $\Sigma_{\mathrm{top}}$, the preceding argument
gives a neighborhood in which the entire singular set is an
analytic $(d-3)$-dimensional graph.  Every point of that graph
has a unique hedgehog tangent cylindrical cone, by \cref{lem:hm-initial-regularity}.
Thus this graph is exactly the portion of
$\Sigma_{\mathrm{top}}$ in the neighborhood.  The local graphs
give an embedded analytic submanifold, relatively open in
$\sing u$, and the tangent maps depend analytically on their
base point in the local analytic normal frames just constructed.

The remaining global assertions use the established
stratification and classification results.  The singular set
of a minimizing map is relatively closed.  By stratification,
the singular points at which no tangent map is invariant under
translations along a $(d-3)$-plane form a set of Hausdorff
dimension at most $d-4$ \cite{SU82,Simon96,White97}.
The classification of homogeneous minimizing maps
$\mathbb R^3\to\mathbb S^2$ identifies every
singular tangent map with this invariance as a hedgehog cylindrical cone
\cite{BCL86}.  Hence, for $d\geq4$,
$\sing u\setminus\Sigma_{\mathrm{top}}$ has the asserted
dimension bound.  It is relatively closed in $\Omega$ because
$\Sigma_{\mathrm{top}}$ is relatively open in the relatively
closed set $\sing u$.

For $d=3$, the same classification puts every singular point
in $\Sigma_{\mathrm{top}}$, so the remainder is empty.
The local graph conclusion in dimension zero makes each
singular point isolated.  Relative closedness of $\sing u$
then implies local finiteness: an infinite sequence in a compact
subset of $\Omega$ would have a singular accumulation point,
contradicting isolation.  This proves all assertions.  We remark that
for $d=3$ these conclusions do not need \cref{hyp:CIP}: the isolation
of the singular points of a minimizing map from a three-dimensional
domain is classical \cite{SU82}, and the classification \cite{BCL86}
then applies at each of them.
\end{proof}

It remains to prove the three ingredients used above.  This is done
in the next three sections, which follow the order of
Part~\ref{part:minimal} and detail only what changes.

\section{Proof of the harmonic-map geometric parametrization}
\label{sec:harmonic-geometry}
In this section we prove Ingredient 1 for harmonic maps, that is,
\cref{lem:hm-no-hole,lem:hm-initial-regularity,lem:hm-gauge} and
\cref{cor:hm-initial-control}.  Topology and the excess-decay
iteration produce the initial singular graph.  The coordinate
construction then solves six target moment equations for a domain
translation and a target rotation.  This differs from the
normal-intersection construction and the varying minimal-link family
used for minimal submanifolds.

\subsection{Geometric regularity and the quantitative input}
\begin{remark}[Simon's regularity theorem {\cite[Lecture~4, \S1, Theorem~3, p.~143]{Simon96Sendai}}]
\label{thm:simon-announced-harmonic}
Let $\Omega\subset\R^d$ be open, $d\geq3$, and let
$u:\Omega\to N$ be locally energy minimizing, where $N$ is the
two-sphere with its round metric or with a metric sufficiently close
to it in $C^3$.  There are a relatively closed set
$S\subset\sing u$ and $\beta\in(0,1)$ such that
\[
 \sing u=\mathcal M\mathbin{\dot\cup}S,
 \qquad \dim_{\mathcal H}S\leq d-4,
\]
where $\mathcal M$ is a $(d-3)$-dimensional $C^{1,\beta}$
submanifold properly embedded in $\Omega\setminus S$.
For $d=3$, the exceptional set is empty.  For $d=4$, $S$ is
discrete and $\mathcal M$ has finite length on compact subsets
of $\Omega$.
\end{remark}

This statement appears explicitly in Simon's published lectures.
He refers to his manuscript \emph{On the singularities of harmonic
maps}, listed there as \emph{in preparation}.  The published statement
gives the geometric regularity conclusion.  We do not use it
anywhere in the paper; instead, we retain \cref{hyp:CIP} as the
precise quantitative excess-decay assumption needed for our argument.

\subsection{The automatic no-holes property}

\begin{proof}[Proof of \cref{lem:hm-no-hole}]
The argument uses only the degree on transverse spheres and the
stratification of the singular set; compare
\cite{Miskiewicz19} and see \cref{fig:hm-no-hole}.
Write $\pi(x,y)=y$ and $n=d-3$.

\emph{Step 1: smooth closeness away from the spine.}
Compactness of minimizing maps and $\varepsilon$-regularity imply
that, under the stated energy bound, small excess gives smooth
closeness to $u_*$ on compact sets away from the model spine
\cite{SU82,Simon96}.  Hence, for $\varepsilon_\delta$ sufficiently
small, $v$ is $C^1$-close to $u_*$ on
$\{(x,y)\in\overline{B_2^d}:|x|\geq\delta/2\}$, and in particular
\[
 \sing v\cap \overline{B_2^d}\subset\{(x,y):|x|<\delta/2\},
 \qquad
 \deg\bigl(v|_{\partial B_1^3\times\{y\}}\bigr)=1
 \quad\text{for every }y\in\overline{B_1^n}.
\]

\emph{Step 2: every transverse slice meets the singular set.}
Fix $y\in\overline{B_1^n}$.  If the compact slice
$\overline{B_1^3}\times\{y\}$ did not meet the closed set $\sing v$,
then $v(\cdot,y)$ would be continuous on $\overline{B_1^3}$, and the
degree of its boundary values would vanish.  This contradicts Step~1.
Hence there is $x$ with $(x,y)\in\sing v$ and, by Step~1, $|x|<\delta/2$.

\emph{Step 3: singular points outside the density stratum are
negligible.}  Let $p\in\sing v$ have a tangent map that is invariant
under translations along a $(d-3)$-dimensional subspace.  This tangent
map is not constant, by $\varepsilon$-regularity, since $p$ is singular;
by the classification \cite{BCL86}, it is therefore a hedgehog cylindrical cone,
so $\vartheta_v(p)=\Theta_d$ and $p\in\mathcal S_\Theta(v)$.
Consequently the set
$\mathcal N:=(\sing v\setminus\mathcal S_\Theta(v))\cap B_2^d$
consists of singular points none of whose tangent maps has
$(d-3)$-dimensional invariance, so $\dim_{\mathcal H}\mathcal N\leq
d-4$ \cite{SU82,Simon96,White97}.  In particular
$\mathcal H^n(\mathcal N)=0$, and therefore
$\mathcal H^n(\pi(\mathcal N))=0$.

\emph{Step 4: closure.}  The set
$K:=\mathcal S_\Theta(v)\cap\bigl(\overline{B^3_{\delta/2}}\times
\overline{B_1^n}\bigr)$ is compact, because $\mathcal S_\Theta(v)$ is
relatively closed, and so $\pi(K)$ is closed.  Let
$y\in B_1^n\setminus\pi(\mathcal N)$.  Step~2 gives a singular point
$p=(x,y)$ with $|x|<\delta/2$, so $p\in B_2^d$; since
$y\notin\pi(\mathcal N)$, $p$ lies in $\mathcal S_\Theta(v)$, hence in
$K$, and $y\in\pi(K)$.  Thus $\pi(K)$ contains
$B_1^n\setminus\pi(\mathcal N)$, which is dense in $B_1^n$ by Step~3.
Since $\pi(K)$ is closed, $B_1^n\subset\pi(K)$, which is the claim, with
$|x|\leq\delta/2<\delta$.

For $n=0$, Step~2 gives a singular point in $B^3_{\delta/2}$, and the
three-dimensional classification \cite{BCL86} shows that it lies in
$\mathcal S_\Theta(v)$.  Translation, dilation and orthogonal
invariance give the final assertion.
\end{proof}

\subsection{Initial regularity from cylindrical excess decay}

\begin{proof}[Proof of \cref{lem:hm-initial-regularity}]
\emph{Iteration at nearby density points.}
Fix a point of $\Sigma_{\mathrm{top}}$ and align one of its tangent
maps with $u_*$.  Strong convergence along a blow-up sequence on
$B_{16}^d$ permits a normalization in which the map is as close to
$u_*$ as needed on $B_{12}^d$.  By continuity of translations in
$W^{1,2}$, there is $\eta>0$ such that, for every
$p\in\mathcal S_\Theta(u)\cap B_\eta^d$, the map $u(p+\cdot)$
on $B_8^d$ satisfies the energy bound and has initial excess at
most a fixed small $e_0$.  Choose $e_0$ below both the threshold in
\cref{hyp:CIP} and that in \cref{lem:hm-no-hole} for $\delta_0/2$.

Put $r_j=\vartheta^j$.  The hypothesis, monotonicity and
\cref{lem:hm-no-hole} apply successively at the same center and
produce $H_j(p)\in\mathscr H$ with
\begin{align}
 \mathcal E_{\rm hm}\bigl(u(p+r_j\,\cdot),H_j(p)\bigr)
 &\leq e_0r_j^\sigma.
 \label{eq:hm-decay-iteration}
\end{align}
Comparing two successive models on $B_4^d$ gives
$\|H_{j+1}(p)-H_j(p)\|_{L^2(B_4)}\leq C e_0r_j^\sigma$.
The local model coordinates $(P,Q)$ are controlled by this norm;
a verification, including translations, is given below.
Their increments are summable, so all models stay in a fixed
small coordinate neighborhood and converge to a cylindrical cone $H_p$.
The centered model family is locally Lipschitz into $L^2(B_8)$:
its parameter derivatives are bounded by
$C(1+|y|/|x|)$ in adapted coordinates, which is square integrable
in transverse dimension three.  Summing the increments and
interpolating between successive radii therefore yields
\begin{align}
 \mathcal E_{\rm hm}\bigl(u(p+\rho\,\cdot),H_p\bigr)
 &\leq C e_0\rho^\sigma,
 &0<\rho&\leq1.
 \label{eq:hm-limit-excess}
\end{align}
Compactness of blow-ups identifies every tangent map with $H_p$.
In particular its density is $\Theta_d$, and the limiting cylindrical cone
at the original center is $u_*$.  Write $H_p=u_{P_p,Q_p}$.

\emph{Comparison on annuli.}
After restricting to a fixed sufficiently small range of $\rho$,
the compactness argument in \cref{lem:hm-no-hole} and
\eqref{eq:hm-limit-excess} give uniform smooth bounds on fixed
annuli away from the spine of $H_p$, uniformly over the centers.
One smallness threshold gives the initial gradient bound;
elliptic bootstrapping then supplies every finite derivative order.
In coordinates aligned with that spine take
\[
 \mathcal A'=\{(x,\eta):1/8<|x|<9/2,\ |\eta|<9/2\}
 \Subset B_8^d,
 \qquad \overline{\mathcal A}\subset\mathcal A'.
\]
For $v=u(p+\rho R_{P_p}(\cdot))$, $H=Q_pu_*$ and $w=v-H$,
the harmonic-map equations give the linear system
\begin{align}
 \Delta w+|Dv|^2w+
       \bigl((Dv+DH):Dw\bigr)H&=0.
 \label{eq:hm-annular-difference-equation}
\end{align}
Here the colon denotes contraction over domain and target indices.
Its coefficients have uniform bounds in every fixed smooth norm
on a slightly larger annulus.  Interior elliptic estimates and
\eqref{eq:hm-limit-excess} imply
\begin{align}
 \|v-H\|_{C^N(\mathcal A)}
 &\leq C_N\|v-H\|_{L^2(\mathcal A')}
 \leq C_N e_0\rho^\sigma.
 \label{eq:hm-annular-from-excess}
\end{align}

\emph{Comparing centers.}
Consider the affine models
$H_{a,P,Q}(x,y)=u_{P,Q}(x-a,y)$ on
$\mathcal B=\{1<|x|<2,\ |y|<1\}$.
At $(a,P,Q)=(0,0,I)$ their differential is
\[
 (a,P,A)\longmapsto A\theta-r^{-1}I_\theta(a+Py),
 \qquad A^T=-A,\qquad
 I_\theta c=c-(c\cdot\theta)\theta.
\]
Varying $y$, then $r$ and $\theta$, shows that this differential
is injective.  Finite dimensionality and continuity give, in a
small parameter neighborhood,
\begin{align}
 |a-a'|+|P-P'|+|Q-Q'|
 &\leq C\|H_{a,P,Q}-H_{a',P',Q'}\|_{L^2(\mathcal B)}.
 \label{eq:hm-model-coercivity}
\end{align}
This also proves the centered comparison used in the iteration;
compactness of $\mathscr H$ first ensures that sufficiently
$L^2$-close cylindrical cones lie in the same local coordinate neighborhood.

For $p=(x,y)$ and $p'=(x',y')$ in the density stratum, compare
\eqref{eq:hm-limit-excess} at radius
$\rho=K|p-p'|$, where $K$ is fixed and sufficiently large.
After shrinking the working neighborhood, $\rho\leq1$.
In coordinates centered at $p$, the second affine model has
translation parameter
$a=(x'-x-P_{p'}(y'-y))/\rho$.
The common annulus lies in both balls of comparison, so
\eqref{eq:hm-model-coercivity} gives
\begin{align}
 |P_p-P_{p'}|+|Q_p-Q_{p'}|
 &\leq C e_0|p-p'|^\sigma,\notag\\
 |x'-x-P_p(y'-y)|
 &\leq C e_0|p-p'|^{1+\sigma}.
 \label{eq:hm-whitney-estimates}
\end{align}

\emph{The singular graph and exclusion of other singularities.}
The slopes $P_p$ are small.  The second estimate in
\eqref{eq:hm-whitney-estimates}, on a sufficiently small
neighborhood, implies $|x-x'|\leq C|y-y'|$ and hence injectivity
of axial projection on the density stratum.  To see that this
projection covers a neighborhood of the origin, apply
\cref{lem:hm-no-hole}, with $\delta=1/8$, to $u(\rho\,\cdot)$
for one sufficiently small $\rho$.  Equation~\eqref{eq:hm-limit-excess} at the origin,
where $H_0=u_*$, gives its smallness assumption.  Every fiber over
$B_\rho^n$ then contains a point of $\mathcal S_\Theta(u)$ inside
$B_{\delta\rho}^3\times B_\rho^n$, all within the working
neighborhood.  Thus this stratum is a Lipschitz graph $s(y)$.
The two estimates in \eqref{eq:hm-whitney-estimates} show that
$\psi$ is differentiable with $D\psi(y)=P_{s(y)}$, that
$\psi\in C^{1,\sigma}$, and that $Q(y)=Q_{s(y)}$ is
$C^{0,\sigma}$.  When $n=0$, the same injectivity statement says
that the density stratum consists of the origin alone.

Finally, let $q$ lie in a sufficiently small neighborhood of the
origin but outside this graph, and let $p$ be its nearest point
on a closed local graph patch.  Since the patch contains the
origin, $|p|\leq2|q|$; shrinking the neighborhood makes $p$ an
interior point of the patch.  Put $t=|q-p|>0$.  Minimality of the
distance gives $q-p\perp T_p\mathcal S_\Theta(u)$.
Consequently, in the tangent-aligned coordinates at scale $t$,
the point $q$ has coordinates $(\theta,0)$ with $|\theta|=1$.
The annular regularity established above makes $u$ smooth near
$q$.  Thus there are no additional singular points near the graph.
Equations~\eqref{eq:hm-initial-graph} and
\eqref{eq:hm-initial-annular} follow after decreasing $\tau$.
Undoing the initial dilation changes only the neighborhood and
the constants in these estimates.
\end{proof}

\subsection{Construction of the radial gauge}

\begin{proof}[Proof of \cref{lem:hm-gauge}]
The construction is the finite-dimensional implicit-function
argument of \cref{lem:nonlinear-coordinates}, now applied to the
six target moments.  We give its linearization and the comparison
with tilted models, which are specific to harmonic maps.
Fix $y_0,\rho$ and write
$u_\rho(X)=u(s(y_0)+\rho X)$ and
$A=\ell_{y_0}(y)+r\widetilde A$.  The moment equations are
\begin{align}
 0={}&(\Pi_{\mathsf T}+\Pi_{\mathsf R})
 \Psi_\theta^{-1}\left(
 \operatorname{Rot}(B)^{-1}
 u_\rho(R(\theta+\widetilde A)+PY,Y)\right).
 \label{eq:hm-gauge-moments}
\end{align}
For the exact tangent map, $(\widetilde A,B)=(0,B_0(y_0))$
solves this equation by \eqref{eq:hm-frozen-gauge}.  At $P=0$,
$B_0=0$ and $u_\rho=u_*$, its differential in the unknowns is
\[
 (\dot A,\dot B)\longmapsto
 I_\theta\dot A-\dot B\times\theta,
\]
an isomorphism onto $\mathsf T\oplus\mathsf R$.
It remains uniformly invertible for small $P,B_0$.
For small $\widetilde A$, the evaluation points in
\eqref{eq:hm-gauge-moments} lie in $R_P\mathcal A$ on the fixed
smaller annulus, because their normal coordinate is
$RM_P(\theta+\widetilde A)$.  Thus the cylindrical estimates
apply to the moment map.  Its $C^N$ dependence uses only the
$C^{N+1}$ norm of $u_\rho$.  The parameter-dependent implicit
function theorem gives \eqref{eq:hm-gauge-annular} and smoothness
for positive radius.

The $C^{1,\sigma}$ estimate for $\psi$ and the $C^{0,\sigma}$
estimate for $B_0$ identify the same small solution on overlapping
annuli, so these solutions define a single gauge.  Taking
$y_0=y$, $\rho=r$ and $(R,Y)=(1,0)$ proves
\eqref{eq:hm-translation-neumann}.
For each fixed $y$, $|A_r|<1/2$ implies injectivity: equality of
$r_1\theta_1+A(r_1,y)$ and $r_2\theta_2+A(r_2,y)$ gives
$|r_1-r_2|\leq\tfrac12|r_1-r_2|$, and then $\theta_1=\theta_2$.
The Jacobian is $r^2(1+\theta\cdot A_r)>0$.
Finally, $A(r,y)\to\psi(y)$ and $|A-\psi|=o(r)$ show, by solving
$|x-A(r,y)|=r$, that the image contains a smaller punctured
neighborhood of the graph.  This proves the coverage assertion.
\end{proof}

\subsection{The initial mixed bound}
We prove \cref{cor:hm-initial-control} for $n\geq1$ in the fixed
local normalization of \eqref{eq:hm-normalized-CIP}.

Let $\psi$ be the singular graph and let $B_0(y)$ be the small
rotation parameter of its tangent map.  With $y_0$ fixed, the exact
frozen gauge in \eqref{eq:hm-frozen-gauge} satisfies
\begin{align}
 q&=q_{D\psi(y_0)},& DA&=(0,D\psi(y_0)),& B&=B_0(y_0),\notag\\
 rDq&=r^2D^2q=rD^2A=rDB=r^2D^2B=0.
 \label{eq:hm-frozen-jet}
\end{align}
The high component $q_{D\psi(y_0)}$ is retained here; it need not
vanish for a tilted cylindrical cone.  Its dependence on $D\psi(y_0)$ is
analytic.  The H\"older bounds for $D\psi$ and the target frame,
and the annular estimates of \cref{lem:hm-gauge}, therefore give
the harmonic counterparts of
\eqref{eq:analytic-annular-jet} and
\eqref{eq:analytic-frozen-holder}.  More explicitly, on a base
ball of radius $c\rho$ about $(\rho,y_0)$, write
$\ell_{y_0}(y)=\psi(y_0)+D\psi(y_0)(y-y_0)$ as in
\eqref{eq:hm-gauge-rescaling}.  Then
\begin{align}
 &\sum_{j=0}^2\Bigl(
   \|r^jD^j(q-q_{D\psi(y_0)})\|_{L^\infty(E_{s+2-j})}
   +\rho^\alpha[r^jD^j(q-q_{D\psi(y_0)})]_{C^{0,\alpha}(E_{s+2-j})}
   \Bigr)\notag\\
 &\quad+\sum_{j=1}^2\Bigl(
   \|r^{j-1}D^j(A-\ell_{y_0})\|_{L^\infty}
   +\rho^\alpha[r^{j-1}D^j(A-\ell_{y_0})]_{C^{0,\alpha}}
   \Bigr)\notag\\
 &\quad+\sum_{j=0}^2\Bigl(
   \|r^jD^j(B-B_0(y_0))\|_{L^\infty}
   +\rho^\alpha[r^jD^j(B-B_0(y_0))]_{C^{0,\alpha}}
   \Bigr)
 \leq C\varepsilon_{\rm hm}\rho^\sigma,\notag\\
 &\|q_{D\psi}\|_{C^{0,\sigma}(E_{s+2})}
   +\|D\psi\|_{C^{0,\sigma}}+\|B_0\|_{C^{0,\sigma}}
 \leq C\varepsilon_{\rm hm}.
 \label{eq:hm-initial-jet-bounds}
\end{align}
The derivatives in the first three lines are in the base variables,
with $y_0$ held fixed.  The proof of
\eqref{eq:analytic-initial-bound} now applies to each of the weighted
quantities in \eqref{eq:hm-normalized-jet}.  For nearby base points
use a common annular ball; for the other pairs compare with their
respective frozen values in \eqref{eq:hm-frozen-jet}.  Since
$\alpha<\sigma$, both comparisons give the joint
$\alpha$-H\"older bound.  The gauge estimates also control the
anchor $(h,A,rB)$, including the value of $A$.
Consequently, \eqref{eq:hm-initial-mixed-bound} follows.

\section{Proof of the harmonic-map PDEs and estimates: the changes}
\label{sec:harmonic-pde}\label{app:sec:hm-projected-equations}
In this section we prove Ingredient 2 for harmonic maps, that is,
\cref{prop:hm-projected-system,lem:hm-source-edge-compatibility,prop:hm-fixed-estimate},
retaining the common analytic and spectral arguments from
\cref{sec:core-schauder}.  The new computations are the Dirichlet
energy in the radial gauge, its model Hessian, and the weak
translation equation with its Neumann condition.  The rotation and
high-mode estimates require only the operator substitutions recorded
below.

\subsection{The energy and its model Hessian}
\label{app:subsec:hm-energy}

Let $\mathcal O_R=(0,R)\times B^n_R$, as before, and use
$D=(\partial_r,D_y)$.  The first normalized variables are
\begin{align}
 \mathfrak j_{\rm hm}&:=(q,B,\ell,\varsigma,m,p,t),
 &q&:=h/r,\quad \ell:=\partial_rh,\notag\\
 \varsigma&:=r^{-1}\nabla_\theta h,
 &m&:=D_yh,\quad p:=DA,\quad t:=rDB.
 \label{eq:hm-first-jet}
\end{align}
Here $\nabla_\theta$ is the Levi-Civita connection
on $T\mathbb S^2$.  The symbols $p_j,t_j$ denote the entries with
$j\in\{r,y_1,\ldots,y_n\}$; $m_\nu$ denotes the axial entry.
For arbitrary small smooth triples with $\Pi_Hh=h$, define
$u_{A,B,h}$ by \eqref{eq:hm-gauge-form} and put
\[
 \mathscr E(h,A,B)
 :=\frac12\int_{\mathsf F_A(\Omega_R^{\rm hm})}|Du_{A,B,h}|^2.
\]
This functional has the form
\begin{align}
 \mathscr E(h,A,B)
 &=\int_{\Omega_R^{\rm hm}}
 e(\theta;\mathfrak j_{\rm hm})\,dr\,d\theta\,dy,
 \label{eq:hm-analytic-density}
\end{align}
where $e$ is analytic for small first variables and has no
explicit dependence on $r,y$ or on the value of $A$.
Indeed, in Cartesian transverse coordinates, $D\mathsf F_A$ has
blocks $I+A_r\otimes\theta$, $D_yA$, $0$ and $I$, and
$\det D\mathsf F_A=1+\theta\cdot A_r$.
Writing $V=\operatorname{Rot}(B)\Psi_\theta(q)$, the derivatives
$r\partial_rV$, $\nabla_\theta V$ and $rD_yV$ are analytic
functions of the first variables.  Hence one can take
\[
 e=\tfrac12\bigl|rDV(D\mathsf F_A)^{-1}\bigr|^2
                \det D\mathsf F_A.
\]
Here $DV$ uses the Cartesian derivative in the reference variables;
the factor $r^2$ from polar volume cancels the two derivative weights.

\begin{lemma}[The model Hessian]\label{lem:hm-model-hessian}
Put $c_0=8\pi/3$.  For a smooth variation
$\dot U=(\dot h,\dot A,\dot B)$ compactly supported in $r>0$, with
$\Pi_H\dot h=\dot h$, one has
\begin{align}
 D^2\mathscr E(0)[\dot U,\dot U]
 &=c_0\int_{\mathcal O_R}
       \bigl(|D\dot A|^2+r^2|D\dot B|^2\bigr)\,dr\,dy
 \notag\\
 &\quad+\int_{\Omega_R^{\rm hm}}
       \bigl(|D\dot h|^2+
       r^{-2}\langle\mathsf A_{\rm hm}\dot h,\dot h\rangle\bigr)
       \,dr\,d\theta\,dy.
 \label{eq:hm-positive-form}
\end{align}
\end{lemma}

\begin{proof}
On the physical domain the infinitesimal target field is
\[
 w=r^{-1}(\dot h-I_\theta\dot A)+\dot B\times\theta.
\]
The domain variation is the identity near the boundary of the
support, so differentiation of the Dirichlet energy gives
$\int(|Dw|^2-|Du_*|^2|w|^2)$.  Its angular operator is
$\mathsf A_{\rm hm}$.  The three summands belong to mutually
orthogonal invariant angular spaces, and the base derivatives
preserve this orthogonality.  Thus all cross terms integrate to
zero.  Moreover,
$\int_{\mathbb S^2}|I_\theta c|^2
 =\int_{\mathbb S^2}|c\times\theta|^2=c_0|c|^2$.
For either the high field or the translation field, the radial
identity
\[
 |\partial_rv-v/r|^2
 =|\partial_rv|^2-\partial_r(|v|^2/r)
\]
removes the total derivative.  Compact support in $r>0$ makes its
integral zero and gives exactly \eqref{eq:hm-positive-form}.
\end{proof}

\subsection{The projected equations and nonlinear remainder}
\label{app:subsec:hm-projected-system}

As in \cref{app:sec:projected-equations}, we use the complete
Euler--Lagrange expression to identify the nonlinear remainder.
It is convenient first to replace $e$ by
\[
 e^\sharp=e+q\cdot\ell-\tfrac12|q|^2.
\]
The added term is $\partial_r(|h|^2/(2r))$, so it changes neither
the equations nor the Hessian for variations compactly supported
in $r>0$.  Define currents
\begin{align}
 C^A_j&:=\int_{\mathbb S^2}e^\sharp_{p_j}\,d\theta,
 &C^B_j&:=\int_{\mathbb S^2}e^\sharp_{t_j}\,d\theta,
 &S^B&:=\int_{\mathbb S^2}e^\sharp_B\,d\theta.
 \label{eq:hm-currents}
\end{align}
Subscripts on $e^\sharp$ mean partial derivatives in independent
first variables, and $\nabla_\theta^*$ is the formal angular
adjoint.  With repeated indices summed, set
\begin{align}
 \mathcal E_H^{\rm hm}(U)
 &:=\Pi_H\bigl[r\partial_re^\sharp_\ell
       +r\partial_{y_\nu}e^\sharp_{m_\nu}
       -e^\sharp_q-(\nabla_\theta)^*e^\sharp_\varsigma\bigr],
 \notag\\
 \mathcal E_0^{\rm hm}(U)&:=c_0^{-1}r\partial_jC^A_j,
 \notag\\
 \mathcal E_1^{\rm hm}(U)&:=c_0^{-1}
       (C^B_r+r\partial_jC^B_j-S^B).
 \label{eq:hm-scaled-Euler-Lagrange}
\end{align}
Write $\mathcal E^{\rm hm}=(\mathcal E_H^{\rm hm},
\mathcal E_0^{\rm hm},\mathcal E_1^{\rm hm})$.
For the actual gauge these expressions vanish.  To see this,
compactly supported variations of $A$ give domain variations of
$u$, while variations of $B$ and $h$ give target variations in the
regular set.  Local energy minimality implies stationarity under
both.  Integration by parts in \eqref{eq:hm-analytic-density}
gives
\[
 \partial_jC^A_j=0,\qquad
 \partial_j(rC^B_j)-S^B=0,
\]
and the projected high equation in
\eqref{eq:hm-scaled-Euler-Lagrange}.  The restriction
$\Pi_H\dot h=\dot h$ accounts for its angular projection.

Differentiating
\eqref{eq:hm-scaled-Euler-Lagrange} at the model and using
\eqref{eq:hm-positive-form} yields
\begin{align}
 D\mathcal E^{\rm hm}(0)[\dot U]
 &=\bigl(r\mathscr L_H^{\rm hm}\dot h,
         r\mathscr L_0^{\rm hm}\dot A,
         r^2\mathscr L_1^{\rm hm}\dot B\bigr).
 \label{eq:hm-linearized-system}
\end{align}
In particular, the translation equation has no radial first-order
term.  The rotation energy has weight $r^2$, which gives the
coefficient $2/r$ in its equation.

\begin{proof}[Proof of \cref{prop:hm-projected-system}]
For any small triple, define
\begin{align}
 \mathcal Q^{\rm hm}[U]
 :=\bigl(r\mathscr L_H^{\rm hm}h,
         r\mathscr L_0^{\rm hm}A,
         r^2\mathscr L_1^{\rm hm}B\bigr)-\mathcal E^{\rm hm}(U).
 \label{eq:hm-remainder-definition}
\end{align}
The equations follow from stationarity.  The analytic-dependence argument
in \cref{app:sec:projected-equations} applies with the density
$e^\sharp$ and the Hessian \eqref{eq:hm-positive-form}.
For completeness, the first variables, their weighted base
derivatives, and their angular derivatives are linear expressions
in the quantities in \eqref{eq:hm-normalized-jet} and their allowed
angular derivatives.  For example,
\[
 \ell=q+rq_r,\qquad \varsigma=\nabla_\theta q,
 \qquad m=rD_yq,\qquad
 r\partial_r\ell=2rq_r+r^2q_{rr}.
\]
Thus the high scaled Euler--Lagrange term takes values in $E_s$,
and the two low terms take values in $\R^3$.  The angular Sobolev product estimates,
the analytic coefficient formulas for $e^\sharp$, and boundedness
of angular projection and integration yield the asserted analytic
dependence and bounded holomorphic extension.  The chain rule shows
that second derivatives enter linearly.  Equation
\eqref{eq:hm-linearized-system} cancels the entire linear part.
As in \cref{app:sec:projected-equations}, arbitrary smooth angular values and
symmetric base jets can be realized at a positive-radius point by
a quadratic polynomial in the base variables times a cutoff.
Density extends this cancellation to arbitrary values of the
weighted quantities in their indicated angular spaces.  In particular,
$D\mathcal Q^{\rm hm}[0]=0$ for arbitrary triples.  No quadratic-vanishing
assertion for the separate currents is needed.
\end{proof}

\subsection{The equations across the spine}
\label{app:subsec:hm-spine}

For the exact tilted model in \eqref{eq:hm-frozen-gauge}, the operators
\eqref{eq:hm-model-operators} give
\[
 r\mathscr L_H^{\rm hm}(rq_P)=-\mathsf A_{\rm hm}q_P,
 \qquad r\mathscr L_0^{\rm hm}(Py)=0,
 \qquad r^2\mathscr L_1^{\rm hm}(B_*)=0.
\]
Substitution into \eqref{eq:hm-projected-system} proves
\eqref{eq:hm-frozen-source}.  The annular estimates of
\cref{lem:hm-gauge} give \eqref{eq:hm-frozen-jet-comparison}.
We use these identities to pass the low equations across the spine.

\begin{proof}[Proof of \cref{lem:hm-source-edge-compatibility}]
Analyticity, \eqref{eq:hm-frozen-source}, and
\eqref{eq:hm-frozen-jet-comparison} give the source bound.
Hence $f_0/r$ is locally integrable in $dr\,dy$ and the rotation
source is locally integrable with its radial weight $r^2$.
Integrate the classical equations over $r>\eta$ and integrate by
parts twice.  The translation boundary term is
$\int(A_r\varphi-A\varphi_r)(\eta,y)\,dy$.
It tends to zero because \eqref{eq:hm-translation-neumann} gives
$A_r=O(\eta^\sigma)$, $A$ is bounded, and
$\varphi_r(\eta,y)=O(\eta)$.  The rotation boundary term is
$\eta^2\int(B_r\varphi-B\varphi_r)(\eta,y)\,dy$ and also tends
to zero, since $B$ and $rB_r$ are bounded by the annular estimates.
This proves the weak equations.  The condition $A_r(0,y)=0$ is
essential in radial dimension $1$; boundedness of $A$ alone would
not remove a boundary source.
\end{proof}

\subsection{The dimension-one Neumann estimate}

The following remark contains the estimate for a translation equation
of radial dimension one, under the homogeneous Neumann condition of
\cref{fig:hm-neumann}.  It applies componentwise to functions with
values in any finite-dimensional space, and it is also used in the
proof of \cref{prop:schauder-one} for $k=1$ and in
\cref{part:generalizations}.

\leanproof{Remark82Proof}{17}
\begin{remark}[Effective radial dimension one]
\label{rem:schauder-zero-dimension-one}
For $k=1$ and $n\geq1$, the estimate
\eqref{eq:schauder-zero-estimate} also holds, provided
$f_0(0,\cdot)=0$ and the full weak identity
\eqref{eq:schauder-zero-weak} is imposed with $k=1$.
The trace is $C^{1,\alpha}$, while $\partial_rz_0$ and $rD^2z_0$
have zero trace.  Indeed, the even lift
$\widetilde z_0(x,y)=z_0(|x|,y)$ satisfies
$\Delta\widetilde z_0=f_0(|x|,y)/|x|$ in distributions across
$x=0$.  Set $M=\|f_0\|_{\alpha;1}+\|z_0\|_\infty$ and extend
$f_0$ in $y$ to $\mathbb R^n$ by nearest-point projection, preserving
its joint H\"older bound and zero trace.  With the mollifier and
operators $S_t$ from \eqref{eq:zero-trace-lifting}, define
componentwise
\begin{align*}
 b(r,y)&:=\int_0^r S_t\bigl(f_0(t,\cdot)\bigr)(y)\,\frac{dt}{t},\\
 c(r,y)&:=\int_{\mathbb R^n}\eta(\zeta)\zeta
               \int_0^1 f_0(r,y-sr\zeta)\,ds\,d\zeta.
\end{align*}
The zero trace gives
\[
 \bigl\|S_tf_0(t,\cdot)\bigr\|_\infty\leq CMt^\alpha,
 \qquad
 \bigl\|D_yS_tf_0(t,\cdot)\bigr\|_\infty
       \leq CMt^{\alpha-1}.
\]
Radial increments of $b$ are controlled by integrating
$t^{\alpha-1}$; for axial increments, split the integral at
$t=|y-y'|$ and use the two displayed bounds.
The formula for $c$ directly preserves joint H\"older continuity.
Thus
$\|b\|_\alpha+\|c\|_\alpha\leq CM$ and
$|b(r,y)|+|c(r,y)|\leq CMr^\alpha$.
Moreover, in distributions,
\[
 \partial_rb=\frac{S_rf_0(r,\cdot)}r,
 \qquad
 \diver_y c=\frac{f_0-S_rf_0(r,\cdot)}r.
\]
Consequently the vector field
$\mathbf F(x,y):=(\operatorname{sgn}(x)b(|x|,y),c(|x|,y))$
is $C^{0,\alpha}$ across $x=0$, with norm at most $CM$, and
$\Delta\widetilde z_0=\diver_{x,y}\mathbf F$ there.
Interior divergence-form Schauder estimates give the required
$C^{1,\alpha}$ bound for $\widetilde z_0$.  Evenness gives
$\partial_rz_0(0,y)=0$.  Finally,
\[
 \Delta(x\widetilde z_0)
 =\operatorname{sgn}(x)f_0(|x|,y)+2\partial_x\widetilde z_0.
\]
The right side is $C^{0,\alpha}$ because $f_0$ has zero trace.
The coordinate-product argument
\eqref{eq:zero-coordinate-product} therefore gives the weighted
Hessian estimate and its zero trace.
\end{remark}

\subsection{Changes in the three block estimates}

\begin{proof}[Proof of \cref{prop:hm-fixed-estimate}]
We adapt the three corresponding estimates proved above.

\emph{Translations.}
Apply \cref{rem:schauder-zero-dimension-one} to $A$, whose
effective radial dimension is one.  Its compatibility conditions
are $f_0(0,\cdot)=0$ and \eqref{eq:hm-linear-weak-zero}.
This gives the translation part of \eqref{eq:hm-fixed-estimate}
and its stated traces.

\emph{Rotations.}
Apply \cref{prop:schauder-one} with $k=1$ and $z_1=B$.
The operator is $\partial_{rr}+2r^{-1}\partial_r+\Delta_y$, and
its weak formulation is exactly \eqref{eq:hm-linear-weak-one}.
The proposition gives $f_1(0,\cdot)=0$, the rotation estimate
with anchor $\|rB\|_\infty$, and the stated zero traces.

\emph{The angular complement.}
The equation for $q=h/r$ is
\begin{align}
 r^2(q_{rr}+\Delta_yq)+2rq_r-\mathsf A_{\rm hm}q&=f_H.
 \label{eq:hm-normalized-linear-high}
\end{align}
In the spectral norm on $E_s$, $\mathsf A_{\rm hm}$ is
self-adjoint, $\mathsf A_{\rm hm}\geq4$, and its graph norms are
equivalent to the $E_{s+2}$ and $E_{s+1}$ norms.
The proof of \cref{lem:super-uniform-interior} applies to this
operator: every multiplier bound used there holds uniformly for
a scalar spectral value $\lambda\geq0$.
For the boundary argument in \cref{prop:schauder-superlinear},
replace $k+1$ by $2$, $a_*$ by $4$, and $\alpha_{\rm sp}$ by
\[
 \gamma_*:=\frac{\sqrt{17}-1}{2}>1,
 \qquad \gamma_*(\gamma_*+1)=4.
\]
The required barrier inequality becomes
$4-\alpha(\alpha+1)>0$, valid for every $0<\alpha<1$.
The decaying inner-boundary term in the truncated comparison is
$\|q\|_\infty(\epsilon/r)^{1+\gamma_*}$; it disappears as
$\epsilon\downarrow0$.  The outer boundary is controlled by
$\|rq\|_\infty=\|h\|_\infty$ as in that proof.
For a source with nonzero trace, subtract
$-\mathsf A_{\rm hm}^{-1}S_rf_H(0,\cdot)$.
The resulting source has zero trace, and the same mollifier
estimates and spectrum-uniform interior estimate control
$q,rDq,r^2D^2q$ in the indicated angular spaces.
These substitutions prove the high estimate and all its traces.
Adding the three estimates proves the proposition.
\end{proof}

\section{Proof of harmonic-map localization: the changes}
\label{sec:harmonic-localization}
In this section we prove Ingredient 3 for harmonic maps,
\cref{lem:hm-one-derivative}, by specifying the changes to
\cref{sec:minimal-localization}.  The smoothing and covering argument
is unchanged; the new point is preservation of the dimension-one
Neumann identity.

\begin{proof}[Proof of \cref{lem:hm-one-derivative}]
Apply the proof of \cref{lem:analytic-one-derivative} with
\cref{prop:hm-fixed-estimate} as the fixed-domain estimate.
The dilation remains
$(h,A,B)\mapsto(\rho^{-1}h,\rho^{-1}A,B)(\rho r,y_0+\rho y)$;
it composes each weighted quantity in \eqref{eq:hm-normalized-jet}
and the source with the dilation, and multiplies the anchor by
$\rho^{-1}$.
The split into an axially smoothed difference quotient and its
remainder is therefore unchanged.  In particular,
\eqref{eq:analytic-smoothed-bound} and
\eqref{eq:analytic-smoothing-errors} hold in the harmonic spaces,
with anchor $(h,A,rB)$.  The rescaled fixed-domain estimate gives
\eqref{eq:analytic-local-jet-bound} near the spine.

Away from the spine, the even-mollifier bounds in
\eqref{eq:analytic-even-smoothing} also hold unchanged.
For the high block, replace the drift coefficient $k+1$ in
\eqref{eq:analytic-off-spine-equation} by $2$ and the angular
operator by $\mathsf A_{\rm hm}$.  The resolvent proof of
\cref{lem:super-uniform-interior} is uniform for
$\omega^2\mathsf A_{\rm hm}$, $\omega=\rho/r_0$, because its
scalar bounds hold for every nonnegative spectral value.
Thus \eqref{eq:analytic-off-spine-spectral} and
\eqref{eq:analytic-off-spine-bound} apply to the entire high
block; there is no exceptional angular component.
The low blocks use ordinary interior Schauder estimates, with
radial drifts $0$ and $2/r$.  The same covering and two-point
comparison prove \eqref{eq:hm-difference-localization}, with
only one inverse power of $R'-R$.

All operations act in $y$, so they preserve both weak identities
and $f_0(0,\cdot)=0$.  Letting $t\to0$ proves
\eqref{eq:hm-derivative-localization} by lower semicontinuity of
the H\"older quotients.  The weak equations pass to this limit:
the translation source divided by $r$ is bounded by
$Cr^{\alpha-1}$, which is integrable, and the rotation identity
has the integrable radial weight $r^2$.
\end{proof}

This completes the proof of the three ingredients for harmonic maps,
and hence, by \cref{subsec:hm-analytic-upgrade}, of
\cref{thm:introduction-harmonic}.

\clearpage
\part{Generalizations}
\label{part:generalizations}

\section{Extensions under cylindrical power decay}
\label{sec:generalizations}

In this section we consider extensions of the main theorems under
explicit assumptions on the initial cylindrical regularity and excess
decay: \cref{thm:nonintegrable-minimal}, for minimal submanifolds
modeled on cones that need not be integrable, and
\cref{thm:general-harmonic-target}, for stationary maps into general
analytic targets.  For minimal submanifolds, we retain the full
degree-one Jacobi space and allow the reference link family to be
nonminimal.  The proofs follow the three ingredients of
Part~\ref{part:minimal}; the geometric and variational computations
needed for general targets are collected in
\cref{sec:general-target-proofs}.

\subsection{Minimal surfaces: non-integrable cones}
\label{subsec:generalization-non-int-cones}
The complement equation \eqref{app:eq:link-complement-equation} gives
an analytic family $v_b=\mathcal I_1b+H(b)$ without assuming
\cref{hyp:integrability}.  Define $\Theta(b,\cdot)$ and $\C_b^{(0)}$
by \eqref{eq:comparison-cylinder-coordinates}.  Every sufficiently
close minimal link occurs uniquely in this family, precisely for
$b\in\mathcal R^{-1}(0)$, where $\mathcal R$ is the analytic obstruction
in \eqref{app:eq:link-obstruction}.

\begin{generaltheorem}[Analyticity under cylindrical power decay]
\label{thm:nonintegrable-minimal}
Assume \cref{hyp:class} and, for some $\sigma\in(0,1)$, the geometric
conclusions \textup{(i)--(iii)} of \cref{prop:Simon-package}, with
$\sigma_{\rm S}=\sigma$ and the family just defined.  Thus we assume
a $C^{1,\sigma}$ stratum, unique H\"older-continuous tangent cylindrical cones,
and the uniform excess and annular bounds
\eqref{eq:Simon-excess-decay} and \eqref{eq:annular-conclusion-S}.
No integrability of $E_1$ is assumed.

For sufficiently small $\varepsilon$, the geometric conclusions
\eqref{eq:intro-analytic-stratum}--\eqref{eq:intro-analytic-cylinders}
hold: the singular stratum and the map
$y\mapsto(D\Phi_0(y),b_y)$ are real analytic, with
$\mathcal R(b_y)=0$.  For each fixed integer $s>(k-1)/2+2$ and
$0<\alpha<\min\{\sigma,\alpha_{\rm sp}\}$, the factorial estimate
\eqref{eq:tangential-factorial-bound} holds for the corresponding slice after
further decreasing $\varepsilon$ if necessary.  The thresholds and
constants may also depend on the assumed geometric bounds and,
for the factorial estimate, on $s,\alpha$.
\end{generaltheorem}

\begin{proof}
Use the family $v_b$ in \cref{lem:nonlinear-coordinates}, retaining
all of $E_1$ in the degree-one block.  Its linearization is unchanged,
and elliptic regularity for the complement equation gives the same
analytic dependence in the angular spaces.  The assumed annular
bounds therefore give \eqref{eq:analytic-initial-bound}.

The area calculation in \cref{app:sec:projected-equations} has the
same model second variation.  The normalized sources may now contain
nonzero analytic terms depending only on $B$, of order $O(|B|^2)$.
Although
\eqref{eq:constant-link-cancellation} no longer holds for every $b$,
\eqref{eq:Q-quadratic} and \eqref{eq:Q-mixed-estimates} remain valid,
as do the weak identities \eqref{eq:low-weak-system}.
Hence the linear estimates and the factorial argument of
\cref{subsec:analytic-factorial} apply unchanged.  The same trace
reconstruction and analytic moment inversion
\eqref{eq:analytic-cylinder-parameters} give the analytic spine and
tangent-cylindrical-cone parameters; minimality of the tangent links gives
$\mathcal R(b_y)=0$.
\end{proof}

\subsection{Harmonic maps: general analytic targets}
\label{subsec:generalization-harmonic-map}
Let $(\mathcal T,g_{\mathcal T})$ be a compact real-analytic Riemannian
manifold, and let $\phi:\mathbb S^{k-1}\to\mathcal T$ be a smooth
nonconstant harmonic map, with $k\geq3$.  Write $\mathscr J_\phi$
for its angular Jacobi operator, with the sign convention of
\eqref{eq:hm-Jacobi}, and set
\begin{align}
 T_a(\theta)&:=d\phi_\theta\bigl(a-(a\cdot\theta)\theta\bigr),
 &\mathsf T_\phi&:=\{T_a:a\in\R^k\},\notag\\
 \mathscr J_\phi T_a&=(k-3)T_a,
 &\mathsf K_\phi&:=\ker\mathscr J_\phi\cap\mathsf T_\phi^\perp.
 \label{eq:general-hm-modes}
\end{align}
Thus $\mathsf K_\phi=\ker\mathscr J_\phi$ for $k>3$, whereas
$\ker\mathscr J_\phi=\mathsf T_\phi\oplus\mathsf K_\phi$ for $k=3$.
Here \emph{stationary} means critical for the Dirichlet energy under
compactly supported target and domain variations.

\begin{generaltheorem}[Analytic targets under cylindrical power decay]
\label{thm:general-harmonic-target}
Let $u\in W^{1,2}_{\mathrm{loc}}(\Omega;\mathcal T)$, where
$\Omega\subset\R^{k+n}$ and $n\geq1$, be stationary.  Assume that locally
its entire singular set is $s(y)=(\psi(y),y)$, where
$\psi\in C^{1,\sigma}$ and
$0<\sigma<1$, and that its tangent maps are unique and, in the
normal frame $R_{D\psi(y)}$, equal to $\phi_y(x/|x|)$.
Assume $\psi(0)=D\psi(0)=0$, $\phi_0=\phi$, and that $y\mapsto\phi_y$
is $C^{0,\sigma}$ in every fixed angular $C^j$ norm.  Require the
uniform annular estimates \eqref{eq:hm-initial-annular}, with
$\R^3$ replaced by $\R^k$ and $Q(y_0)u_*$ replaced by
$\phi_{y_0}(x/|x|)$, for every integer $N\geq2$, interpreted in exponential target charts.

Then $\psi$ and the field of tangent maps are real analytic locally.
The corresponding gauge satisfies \eqref{eq:hm-nonlinear-factorial}
after a sufficiently small dilation, with angular bundle
$\phi^*T\mathcal T$, any fixed integer $s>(k-1)/2+2$, and
$0<\alpha<\min\{\sigma,\gamma_\phi\}$, where
\[
 \gamma_\phi:=\min\{\gamma>0:
       \gamma(\gamma+k-2)\in\operatorname{spec}(-\mathscr J_\phi)\}>0.
\]
No Jacobi-field integrability is assumed.  The neighborhood and
constants may depend on the model, the annular bounds, $s$, and $\alpha$.
\end{generaltheorem}

\begin{proof}
The annular gradient bounds give uniformly $O(\delta^{k-2})$ energy
in tubes of radius $\delta$ about the rescaled spines.  Thus convergence
to each tangent cylindrical cone is strong in $W^{1,2}_{\mathrm{loc}}$, and
domain stationarity passes to the limit.

\emph{Coordinates and equations.}
\Cref{app:prop:general-hm-parametrization} constructs the analytic
link family $\phi_b$ and the unique radial gauge $U=(h,A,B)$, with
$q=h/r\perp\mathsf T_\phi\oplus\mathsf K_\phi$ and
$B\in\mathsf K_\phi$.  In dimension three, balance determines the
$\mathsf T_\phi$ coordinates in the link family.
\Cref{app:prop:general-hm-equations} gives the projected equations
\eqref{app:eq:general-hm-system}, with model operators
\eqref{eq:general-hm-operators} and analytic normalized sources
vanishing to second order.  Put $f_0=\mathcal Q_0[U]$.

\emph{The spine condition.}
By \cref{app:prop:general-hm-parametrization}, the weighted translation
flux is \eqref{eq:general-hm-flux}.  For $k>3$ it vanishes automatically,
and the translation estimate applies with effective radial dimension
$k-2$.  For $k=3$ the same proposition gives $f_0|_{r=0}=0$, the
analytic nonlinear Neumann condition \eqref{eq:general-hm-neumann},
and the weak identity \eqref{eq:general-hm-weak-neumann}.
Write $g_0(y)=g(q_0(y),B_0(y),D_yA_0(y))$, where the subscript $0$
denotes the spine trace.  In general this boundary condition is not
$A_r=0$.

\emph{Estimates and analyticity.}
Apply the block estimates of \cref{sec:core-schauder} with the
parameter $k-2$ in place of $k$: \cref{prop:schauder-one} to $B$,
whose radial dimension is $k$, and
\cref{prop:schauder-superlinear,prop:schauder-exceptional} to the
superlinear and exceptional parts of $h$; the last proposition holds
also when $k-2=1$.  For $k>3$ the translation block is
\cref{prop:schauder-zero} with parameter $k-2\geq2$.  For $k=3$ it is
\cref{prop:neumann-datum}, with Neumann datum $G=g_0$.  Summing, we
obtain, for the linear system with interior source $F$ and Neumann
datum $G$ (with $G=0$ when $k>3$),
\begin{align}
 \|Z\|_{\X_{\rm hm}(1/2)}
 &\leq C\bigl(\|F\|_{\Y_{\rm hm}(1)}+\|G\|_{C^{0,\alpha}(B^n_1)}
              +\|Z\|_{\mathbb A^0_{s,\rm hm}(1)}\bigr),
 \label{eq:general-fixed-estimate}
\end{align}
together with the corresponding trace identities, as in
\cref{prop:hm-fixed-estimate}, except that now $A_r|_{r=0}=G$.
Under the dilations
\eqref{eq:analytic-dilation} the datum transforms like the source.
For $k>3$ the localized estimate is \cref{lem:analytic-one-derivative}
with parameter $k-2$, and for $k=3$ it is
\cref{lem:neumann-localization}; in both cases only one factor
$(R'-R)^{-1}$ is lost between radii $R<R'$.

For the gauge, the datum is $g_0=g(\mathcal J_0(U))$, where
$\mathcal J_0(U):=(q,B,D_yA)|_{r=0}$ collects the spine traces of
weighted derivatives in the norm $\X_{\rm hm}$.  Hence
$\|D_y^\gamma\mathcal J_0(U)\|_{C^{0,\alpha}(B^n_R)}\leq
\|D_y^\gamma U\|_{\X_{\rm hm}(R)}$.  Since $g$ is analytic with
$g(0)=Dg(0)=0$, the argument giving
\eqref{eq:analytic-composition-bound}--\eqref{eq:analytic-source-remainder}
also gives, for $|\beta|=p\geq1$,
\[
 D_y^\beta g_0=Dg(\mathcal J_0(U))\,D_y^\beta\mathcal J_0(U)
               +\mathcal R^g_\beta,
 \qquad
 \|Dg(\mathcal J_0(U))\|\leq C\varepsilon,
\]
where $\mathcal R^g_\beta$ satisfies the majorant
\eqref{eq:analytic-remainder-majorant}, and $\varepsilon$ is the
smallness parameter of the initial mixed bound.  The latter follows
from the annular gauge comparisons in
\cref{app:prop:general-hm-parametrization}.  Testing
\eqref{eq:general-hm-weak-neumann} with $D_y^\beta\varphi$ shows that
$D_y^\beta U$ satisfies the weak identity with datum $D_y^\beta g_0$,
and difference quotients are treated in the same way.  Thus the
boundary datum enters the finite-order argument and the recurrence
\eqref{eq:analytic-Np-recurrence} exactly as the interior source
does: its highest-order part is linear, with coefficient of size
$C\varepsilon$, and its remainder satisfies the same majorant.  The
rest of \cref{subsec:analytic-factorial} applies verbatim and gives
\eqref{eq:hm-nonlinear-factorial}.

Analytic traces recover $\psi$ and the tangent links: by
\eqref{app:eq:general-hm-frozen}, the frozen coordinate map
$(P,b)\mapsto\beta(P,b)$ satisfies $\beta(0,b)=b$, so $b$ is recovered
analytically from $P=D\psi$ and $B_0$.
\end{proof}

The distinction at $k=3$ is therefore a boundary phenomenon, with
the same analytic conclusion in both cases.  The second radial
solution of $L_0A=0$ is $r^{4-k}$, or $\log r$ when $k=4$;
only for $k=3$ is it bounded and capable of carrying an undetermined
normal derivative.  Stationarity supplies \eqref{eq:general-hm-neumann},
so no independent Neumann hypothesis is added to the theorem.

\section{Geometric and variational ingredients for general targets}
\label{sec:general-target-proofs}
In this section we supply the link-family, radial-gauge, and
projected-equation computations used in the proof of
\cref{thm:general-harmonic-target}.  In transverse
dimension three, stationarity gives a nonlinear Neumann datum; it need
not be the homogeneous datum specific to the round-sphere model of
Part~\ref{part:harmonic}.  The linear estimates with such a datum are
proved in \cref{subsec:neumann-datum}.

\subsection{The model and projected equations}
\label{app:subsec:general-hm}

Retain the target $\mathcal T$, link $\phi$, and spaces
$\mathsf T_\phi,\mathsf K_\phi$ of
\cref{subsec:generalization-harmonic-map}, and suppose that the
homogeneous extension of $\phi$ is stationary.  Put
\[
 E=\phi^*T\mathcal T,\qquad
 \mathsf H_\phi=(\mathsf T_\phi\oplus\mathsf K_\phi)^\perp,
 \qquad E_j=H^j(\mathbb S^{k-1};E)\cap\mathsf H_\phi,
\]
where orthogonality is in $L^2$, and write $\Pi_H$ for the corresponding
projection.  We give $\mathsf K_\phi$ its $L^2$ inner product and set
$G_{ij}=\langle T_{e_i},T_{e_j}\rangle_{L^2}$.
This matrix is positive definite: if $T_a=0$ for $a\ne0$, then $\phi$
is constant along the gradient curves of $\theta\mapsto a\cdot\theta$;
continuity at their common limiting pole would make $\phi$ constant.

Let $\phi_b$, $b\in\mathsf K_\phi$ near $0$, be an analytic family
with $\phi_0=\phi$ and $D_b\phi_0[b]=b$.  Such a family containing
all nearby harmonic links whose homogeneous extensions are stationary
is constructed in \cref{app:prop:general-hm-parametrization} below.
Let $\mathcal P_b:E\to\phi_b^*T\mathcal T$ be parallel transport
along the short target geodesics, and define
\begin{align}
 \Psi(b,q)&:=\exp_{\phi_b}(\mathcal P_bq),
 &\Xi_b(v)&:=\mathcal P_b^{-1}\log_{\phi_b}v,\notag\\
 u\circ\mathsf F_A&=\Psi(B,q),
 &\mathsf F_A(r\theta,y)&=(r\theta+A(r,y),y),\qquad q=h/r\in\mathsf H_\phi.
\end{align}
The exponential, logarithm, and parallel transport are pointwise in
$\theta$; $v$ is a map close to $\phi_b$.  Here $A\in\R^k$ and
$B\in\mathsf K_\phi$.

\begin{proposition}[The general-target projected equations]
\label{app:prop:general-hm-equations}
For every sufficiently small gauge $U=(h,A,B)$ of a stationary map,
the equations on $r>0$ are
\begin{align}
 L_Hh&=r^{-1}\mathcal Q_H[U],
 &L_0A&=r^{-1}\mathcal Q_0[U],
 &L_1B&=r^{-2}\mathcal Q_1[U],
 \label{app:eq:general-hm-system}
\end{align}
where
\begin{align}
 L_0&=\partial_{rr}+\frac{k-3}{r}\partial_r+\Delta_y,
 &L_1&=\partial_{rr}+\frac{k-1}{r}\partial_r+\Delta_y,\notag\\
 L_H&=L_0+r^{-2}\bigl(\mathscr J_\phi-(k-3)\Id\bigr).
 \label{eq:general-hm-operators}
\end{align}
For each integer $s>(k-1)/2+2$, use the mixed norms of
\cref{def:hm-mixed-spaces} with angular spaces $E_j$, translation
space $\R^k$, and link-parameter space $\mathsf K_\phi$.
The source triple
$\mathcal Q[U]:=(\mathcal Q_H[U],\mathcal Q_0[U],\mathcal Q_1[U])$
is analytic for $U$ sufficiently small in $\X_{\rm hm}(R)$,
with values in $\Y_{\rm hm}(R)$, and
\begin{align}
 \mathcal Q[0]&=0,
 &D\mathcal Q[0]&=0.
 \label{app:eq:general-hm-quadratic}
\end{align}
At each $(r,y)$ it depends only on
\[
 q,\quad rDq,\quad r^2D^2q,\quad DA,\quad rD^2A,
 \quad B,\quad rDB,\quad r^2D^2B,
\]
and their allowed angular derivatives, with no explicit dependence
on $r,y$, or the value of $A$.  It has a bounded holomorphic extension
on a smaller ball and is affine in the second derivatives.
These assertions hold for arbitrary small triples, whether or not
they are gauges of stationary maps.
\end{proposition}

\begin{proof}
Write $V=\Psi(B,q)$ and use the first variables
$\mathfrak j=(q,B,\ell,\varsigma,m,p,t)$ of
\eqref{eq:hm-first-jet}, with the pullback connection on $E$.
The energy and its analytic density are
\begin{align}
 \mathscr E(U)&=\int r^{k-3}e(\theta;\mathfrak j)\,dr\,d\theta\,dy,
 &e&=\tfrac12\bigl|rDV(D\mathsf F_A)^{-1}\bigr|_{g_{\mathcal T}}^2
                    \det D\mathsf F_A.
 \label{app:eq:general-hm-density}
\end{align}
Here $D$ in the density denotes Cartesian differentiation in the
reference domain; the integration is over
$\mathcal O_R\times\mathbb S^{k-1}$.  As before,
$\det D\mathsf F_A=1+\theta\cdot A_r$.
The density has no explicit dependence on $r,y,A$.
Set
\[
 e^\sharp=e+\langle q,\ell\rangle+\tfrac{k-4}{2}|q|^2;
 \qquad
 r^{k-3}(e^\sharp-e)=\tfrac12\partial_r(r^{k-4}|h|^2).
\]
This changes no interior equation and leaves the $A$-currents unchanged.
Define $C_j^A,C_j^B,S^B$ as in \eqref{eq:hm-currents}, integrating
now over $\mathbb S^{k-1}$ and taking $B$-derivatives in its $L^2$
inner product.  The scaled Euler--Lagrange expressions are
\begin{align}
 \mathcal E_H(U)&=\Pi_H\bigl[r\partial_re^\sharp_\ell
 +(k-3)e^\sharp_\ell+r\partial_{y_\nu}e^\sharp_{m_\nu}
 -e^\sharp_q-\nabla_\theta^*e^\sharp_\varsigma\bigr],\notag\\
 \mathcal E_0(U)&=G^{-1}\bigl[r\partial_jC_j^A+(k-3)C_r^A\bigr],\notag\\
 \mathcal E_1(U)&=r\partial_jC_j^B+(k-2)C_r^B-S^B.
 \label{app:eq:general-hm-euler}
\end{align}
Repeated base indices run over $r,y_1,\ldots,y_n$.
Target and domain stationarity give $\mathcal E(U)=0$ on $r>0$.

For a variation compactly supported in $r>0$, the physical target
field is $w=r^{-1}(\dot h-T_{\dot A})+\dot B$.
Differentiating translated homogeneous harmonic maps gives
\[
 0=\left(\partial_{rr}+\frac{k-1}{r}\partial_r
              +r^{-2}\mathscr J_\phi\right)(r^{-1}T_a)
   =r^{-3}\bigl(\mathscr J_\phi T_a-(k-3)T_a\bigr).
\]
The orthogonality of the three angular spaces and integration by parts
therefore give
\begin{align}
 D^2\mathscr E(0)[\dot U,\dot U]
 &=\int_{\mathcal O_R}r^{k-3}
       \bigl(\langle GD\dot A,D\dot A\rangle+r^2|D\dot B|^2\bigr)
       \,dr\,dy\notag\\
 &\quad+\int_{\mathcal O_R\times\mathbb S^{k-1}}r^{k-3}
       \left(|D\dot h|^2+r^{-2}
       \langle((k-3)\Id-\mathscr J_\phi)\dot h,\dot h\rangle\right)
       \,dr\,d\theta\,dy.
\end{align}
Here $D=(\partial_r,D_y)$.  The radial integration uses
$r^{k-3}|v_r-v/r|^2
 =r^{k-3}|v_r|^2+(k-3)r^{k-5}|v|^2
 -\partial_r(r^{k-4}|v|^2)$.
Thus $D\mathcal E(0)[U]=(rL_Hh,rL_0A,r^2L_1B)$.
Define
\[
 \mathcal Q[U]=(rL_Hh,rL_0A,r^2L_1B)-\mathcal E(U).
\]
The weighted derivatives of the first variables are expressions in
the derivatives displayed above and their angular derivatives.
The analytic Sobolev product estimates, together with the realization
of prescribed derivatives by smooth triples as in the proof of
\cref{prop:hm-projected-system}, therefore give
\eqref{app:eq:general-hm-quadratic}, including the stated holomorphic
extension and quasilinearity.  The full linearization cancels;
no positivity of the complementary Hessian is required.
\end{proof}

\begin{proposition}[Link parameters, radial gauge, and the spine condition]
\label{app:prop:general-hm-parametrization}
There is an analytic family $\phi_b$, tangent to $\mathsf K_\phi$ at
$0$, containing every sufficiently close harmonic link whose
homogeneous extension is stationary, with a unique parameter $b$.
Its members need not all be harmonic; when $k=3$ they are all balanced.
If $u$ is stationary and satisfies the geometric and annular hypotheses of
\cref{thm:general-harmonic-target}, the moment equations
\eqref{app:eq:general-hm-moments} determine a unique small radial gauge,
smooth for $r>0$, and $\mathsf F_A$ is a diffeomorphism covering a
smaller punctured neighborhood of the singular graph.

For the tilted comparison cylindrical cone
$\phi_b(M_P(x-Py)/|M_P(x-Py)|)$, where $M_P=(I+PP^T)^{-1/2}$,
its gauge has the form
\begin{align}
 A&=Py+ra(P,b),& B&=\beta(P,b),& h&=r\chi(P,b),\notag\\
 a(0,b)&=0,&\beta(0,b)&=b,&\chi(0,b)&=0.
 \label{app:eq:general-hm-frozen}
\end{align}
These functions are analytic, with $\chi(P,b)\in E_{s+2}$ for every
fixed $s$.  The actual gauge satisfies the corresponding scaled
annular comparisons with error $O(\rho^\sigma)$ at every finite order.
In particular, writing $P=D\psi(y)$ and $\phi_y=\phi_{b_y}$, its traces are
\begin{align}
 A_0&=\psi,&(A_r)_0&=a(P,b_y),&B_0&=\beta(P,b_y),&q_0&=\chi(P,b_y),\notag\\
 (rDq)_0&=0,&(rDB)_0&=0,&(rD^2A)_0&=0.
 \label{app:eq:general-hm-traces}
\end{align}
The $A$ equation for $k>3$ and the $B$ equation for all $k\geq3$
extend across the spine in the weighted weak sense, with measures
$r^{k-3}\,dr\,dy$ and $r^{k-1}\,dr\,dy$, respectively.
For $k=3$ there is an analytic map
$g:E_{s+2}\times\mathsf K_\phi\times\R^{3\times n}\to\R^3$
near $0$ such that
\begin{align}
 A_r|_{r=0}&=g(q_0,B_0,D_yA_0),&g(0)&=Dg(0)=0.
 \label{eq:general-hm-neumann}
\end{align}
In this case $f_0:=\mathcal Q_0[U]=O(r^\sigma)$, and, with
$g_0(y)=g(q_0,B_0,D_yA_0)$, every smooth, compactly supported test
function on $[0,R)\times B_R^n$ that is even in $r$ satisfies
\begin{align}
 \int_{\mathcal O_R}A(\varphi_{rr}+\Delta_y\varphi)\,dr\,dy
 &=\int_{\mathcal O_R}r^{-1}f_0\varphi\,dr\,dy
       +\int_{B_R^n}g_0(y)\varphi(0,y)\,dy.
 \label{eq:general-hm-weak-neumann}
\end{align}
The boundary condition is a consequence of stationarity.
\end{proposition}

\begin{proof}
\emph{The link family.}
For a small section $\xi$ of $E$, let $\mathscr F(\xi)$ be the tension
field of $\exp_\phi\xi$, transported back to $E$ along the short
geodesics.  This is analytic from $H^{s+2}(E)$ to $H^s(E)$, with
$D\mathscr F(0)=\mathscr J_\phi$.  Put $K=\ker\mathscr J_\phi$.
The analytic implicit function theorem \cite{Whittlesey65} gives
\begin{align}
 \Pi_{K^\perp}\mathscr F(z+H(z))&=0,
 &H(z)&\in K^\perp,&H(0)&=DH(0)=0,
\end{align}
for $z\in K$ near $0$.  All nearby harmonic links occur uniquely in
this family and satisfy the remaining finite-dimensional equation
$\Pi_K\mathscr F(z+H(z))=0$.
For $k>3$ take $z=b\in\mathsf K_\phi$.
For a nearby map $v:\mathbb S^{k-1}\to\mathcal T$, define
\begin{align}
 \mathfrak b(v)&:=\tfrac12\int_{\mathbb S^{k-1}}\theta|dv|^2\,d\theta,
 &D\mathfrak b_\phi[w]\cdot a
 &=-\int_{\mathbb S^{k-1}}\langle T_a,w\rangle\,d\theta,
 \label{eq:general-hm-balance}
\end{align}
where $w$ is a section of $E$ and $a\in\R^k$.
The derivative follows by angular integration by parts and harmonicity
of $\phi$.  Stationarity of the homogeneous extension requires
$\mathfrak b(v)=0$; for $k>3$ the analogous condition follows from
harmonicity \cite[Proposition~2.1]{GianoccaGuerraZiener26}.
Write $z=T_c+b$ in dimension three.  The derivative of
$\mathfrak b(\exp_\phi(z+H(z)))$ in $c$ is $-G$, whereas its
$b$-derivative is zero.  Hence balance determines
$c=c(b)=O(|b|^2)$ analytically.  Set
$\phi_b=\exp_\phi(z(b)+H(z(b)))$.
This proves the asserted completeness without any integrability
assumption.  Moreover, $b=\Pi_{\mathsf K_\phi}\log_\phi\phi_b$, so the
assumed H\"older tangent-link field gives H\"older parameters $b_y$.
The reduced equation has forcing in the kernel of the analytic
elliptic operator $\mathscr J_\phi$, whose eigensections are analytic.
Analytic elliptic estimates \cite[Section~6.7]{Morrey}, uniformly on a
smaller parameter neighborhood, give angular factorial bounds.
Together with analytic parameter dependence, these give joint
analyticity in $(b,\theta)$.

\emph{The radial moment equations.}
Put $\Pi_{\rm low}=\Pi_{\mathsf T_\phi}+\Pi_{\mathsf K_\phi}$.
At each positive radius solve
\begin{align}
 \Pi_{\rm low}\Xi_B\bigl(u(r\theta+A,y)\bigr)&=0.
 \label{app:eq:general-hm-moments}
\end{align}
At the flat model its differential, in the scaled translation
$a=A/r$ and the link parameter, is
$(\dot a,\dot B)\mapsto T_{\dot a}-\dot B$, an isomorphism onto
$\mathsf T_\phi\oplus\mathsf K_\phi$.
For a tilted model these equations become
\[
 \Pi_{\rm low}\Xi_\beta\bigl(\phi_b(\nu_P(\theta+a))\bigr)=0,
 \qquad \nu_P(z)=M_Pz/|M_Pz|.
\]
The analytic implicit function theorem gives
\eqref{app:eq:general-hm-frozen}, with
$\chi=\Xi_\beta(\phi_b\circ\nu_P(\theta+a))$.
Joint angular analyticity of the finite family justifies analytic
dependence in each fixed angular Sobolev space here.
For the actual map, the smooth finite-dimensional implicit function
theorem on rescaled annuli transfers the assumed comparisons;
$C^N$ control uses only $C^{N+1}$ control of the annular map.
Uniqueness patches the gauges, as in \cref{lem:hm-gauge}, and gives
\eqref{app:eq:general-hm-traces} and $(D_yA)_0=D\psi$.
After shrinking the neighborhood, $|A_r|<1/2$ and
$|A-\psi|\leq cr$ for some $c<1$; the injectivity and coverage argument
of that lemma applies to $|x-A(r,y)|=r$ with these bounds.
No analytic dependence on arbitrary Sobolev data is asserted.

\emph{The conormal current.}
For the derivatives of a gauge, direct differentiation of
\eqref{app:eq:general-hm-density} gives
\begin{align}
 C_r^A|_{\mathfrak j=0}&=\mathfrak b(\phi)=0,
 &C_r^A&=GA_r+O(\mathfrak j^2).
 \label{app:eq:general-hm-current}
\end{align}
For clarity, define $(T^*w)_i=\langle T_{e_i},w\rangle_{L^2}$.
The linear contribution from the target variables is
\[
 D\mathfrak b_\phi[q+B]-T^*(\ell-q+t_r)
 =-T^*(\ell+B+t_r)=0.
\]
Indeed, $q,\ell\in\mathsf H_\phi$ and $B,t_r\in\mathsf K_\phi$;
the $A_r$ contribution is $GA_r$, and $D_yA$ has no linear
contribution.  This calculation uses $\varsigma=\nabla_\theta q$,
by the definition of the angular derivative variable.

Take a variation $\delta A(r,y)=\eta(r)\zeta(y)$, where
$\eta\in C_c^\infty([0,R))$ equals $1$ near $0$ and
$\zeta\in C_c^\infty(B_R^n;\R^k)$.
Its physical domain vector field equals $(\zeta(y),0)$ near the
singular graph, so it is a legitimate smooth domain variation there.
Stationarity and the interior current equation in
\eqref{app:eq:general-hm-euler} give
\begin{align}
 \lim_{r\downarrow0}r^{k-3}C_r^A(r,y)&=0.
 \label{eq:general-hm-flux}
\end{align}
The limit follows first after testing in $y$, and then pointwise
from the continuous traces.  For $k>3$ it is automatic from
boundedness of the current.  For $k=3$ it imposes $(C_r^A)_0=0$.
Define the analytic boundary current by substituting the spine traces:
\[
 \overline C(q,B,a,P)
 :=C_r^A(q,B,\ell=q,\varsigma=\nabla_\theta q,m=0,p=(a,P),t=0).
\]
By \eqref{app:eq:general-hm-current},
$\overline C(0)=0$, $D_a\overline C(0)=G$, and all other first
derivatives vanish.  The analytic implicit function theorem therefore
solves $\overline C=0$ uniquely as $a=g(q,B,P)$, with
$g(0)=Dg(0)=0$.  Substituting \eqref{app:eq:general-hm-traces} proves
\eqref{eq:general-hm-neumann}.

Finally, for an actual tangent link $\phi_b$, apply
\cref{app:prop:general-hm-equations} to the frozen gauge in
\eqref{app:eq:general-hm-frozen}.  With $P,b$ fixed, this gives
\[
 \mathcal Q\bigl[r\chi(P,b),\ Py+ra(P,b),\ \beta(P,b)\bigr]
   =(\mathscr J_\phi\chi(P,b),(k-3)a(P,b),0).
\]
Writing $f_i=\mathcal Q_i[U]$, $i=0,1$, the annular comparisons give
$f_0(r,y)=(k-3)a(D\psi(y),b_y)+O(r^\sigma)$ and $f_1=O(r^\sigma)$.
For the same even test functions as above, integration by parts yields
\begin{align}
 \int_{\mathcal O_R}A L_0\varphi\,r^{k-3}\,dr\,dy
 &=\int_{\mathcal O_R}f_0\varphi\,r^{k-4}\,dr\,dy
 &&(k>3),\notag\\
 \int_{\mathcal O_R}B L_1\varphi\,r^{k-1}\,dr\,dy
 &=\int_{\mathcal O_R}f_1\varphi\,r^{k-3}\,dr\,dy
 &&(k\geq3).
\end{align}
Indeed, the boundary terms at $r=\eta$ are bounded by
$C\eta^{k-3}$ and $C\eta^{k-2}$, respectively, using boundedness of
$A,A_r,B,rB_r$ and $\varphi_r=O(\eta)$.
For $k=3$ the source bound instead gives integrability of $f_0/r$.
Twice integrating $L_0A=f_0/r$ on $r>\eta$, the boundary term is
$\int(A_r\varphi-A\varphi_r)(\eta,y)\,dy$.
It converges to $\int g_0(y)\varphi(0,y)\,dy$, proving
\eqref{eq:general-hm-weak-neumann} with the displayed sign.
\end{proof}

\subsection{The translation estimate with a Neumann datum}
\label{subsec:neumann-datum}
For $k=3$ the translation equation of \cref{thm:general-harmonic-target}
has radial dimension one, and by \eqref{eq:general-hm-weak-neumann} it
carries the Neumann datum $g_0$, which in general does not vanish: in
the picture of \cref{fig:hm-neumann}, the even reflection of $A$ now has
a kink of prescribed size.  The
estimates of \cref{rem:schauder-zero-dimension-one} and
\cref{lem:hm-one-derivative} assume a zero datum.  We reduce to that case
by subtracting a lift of the datum, smoothed at the scale of the
distance to the spine, as in the proof of \cref{prop:schauder-zero}.
Throughout, $n\geq1$, $0<\alpha<1$, and $S_r$ is the mollification at
scale $r$ in \eqref{eq:zero-trace-lifting}.

\begin{lemma}[Neumann lift]
\label{lem:neumann-lift}
Let $G\in C^{0,\alpha}(\overline{B^n_1};\R^k)$, extended to $\R^n$ by
composition with the nearest-point projection onto $\overline{B^n_1}$,
and put $a_G(r,y):=rS_rG(y)$.  Then $\partial_ra_G(r,\cdot)\to G$
uniformly as $r\downarrow0$, the function
\[
 f_G:=r(\partial_{rr}+\Delta_y)a_G
     =2r\partial_rS_rG+r^2(\partial_{rr}+\Delta_y)S_rG
\]
has zero trace, $(rD^2a_G)|_{r=0}=0$, and
\begin{align}
 \|a_G\|_{L^\infty(\mathcal O_1)}+\|Da_G\|_{\alpha;1}
 +\|rD^2a_G\|_{\alpha;1}+\|f_G\|_{\alpha;1}
 &\leq C\|G\|_{C^{0,\alpha}(\overline{B^n_1})},
 \label{eq:neumann-lift-bounds}
\end{align}
with $C$ depending only on $n,\alpha$.  Moreover, for every smooth test
function $\varphi$ that is even in $r$ and compactly supported in
$[0,1)\times B^n_1$,
\begin{align}
 \int_{\mathcal O_1}a_G(\varphi_{rr}+\Delta_y\varphi)\,dr\,dy
 &=\int_{\mathcal O_1}r^{-1}f_G\varphi\,dr\,dy
   +\int_{B^n_1}G(y)\varphi(0,y)\,dy.
 \label{eq:neumann-lift-weak}
\end{align}
\end{lemma}

\begin{proof}
We have $\partial_ra_G=S_rG+r\partial_rS_rG$,
$D_ya_G=rD_yS_rG$, and the second derivatives of $a_G$, multiplied by
$r$, are sums of terms $r^jD^jS_rG$ with $j=1,2$.  By
\eqref{eq:zero-mollifier-bounds} and the discussion following it,
$S_rG$ is jointly $C^{0,\alpha}$, while the terms $r^jD^jS_rG$,
$j\geq1$, are jointly $C^{0,\alpha}$ with zero trace, all with norm at
most $C\|G\|_{C^{0,\alpha}}$.  This gives \eqref{eq:neumann-lift-bounds},
the zero traces of $f_G$ and $rD^2a_G$, and the uniform convergence
$\partial_ra_G(r,\cdot)\to G$, since $S_rG\to G$ uniformly.
For \eqref{eq:neumann-lift-weak}, integrate by parts twice on
$\{r>\eta\}$.  The boundary term is
$\int(\partial_ra_G\,\varphi-a_G\varphi_r)(\eta,y)\,dy$.  Since
$a_G=O(\eta)$, $\varphi_r=O(\eta)$ by evenness, and
$\partial_ra_G(\eta,\cdot)\to G$ uniformly, it converges to
$\int G\varphi(0,\cdot)$.  The interior term converges because
$|f_G|\leq Cr^\alpha\|G\|_{C^{0,\alpha}}$, so $f_G/r$ is integrable.
\end{proof}

\begin{proposition}[Radial dimension one with a Neumann datum]
\label{prop:neumann-datum}
Let $A\in C^2(\mathcal O_1;\R^k)$ be bounded and satisfy
$A_{rr}+\Delta_yA=r^{-1}f_0$ for $r>0$, where $\|f_0\|_{\alpha;1}<\infty$
and $f_0(0,\cdot)=0$.  Let $G\in C^{0,\alpha}(\overline{B^n_1};\R^k)$,
and suppose that
\[
 \int_{\mathcal O_1}A(\varphi_{rr}+\Delta_y\varphi)\,dr\,dy
 =\int_{\mathcal O_1}r^{-1}f_0\varphi\,dr\,dy
  +\int_{B^n_1}G(y)\varphi(0,y)\,dy
\]
for all test functions as in \cref{lem:neumann-lift}.  Then
\begin{align}
 \|DA\|_{\alpha;1/2}+\|rD^2A\|_{\alpha;1/2}
 &\leq C\bigl(\|f_0\|_{\alpha;1}+\|G\|_{C^{0,\alpha}(\overline{B^n_1})}
              +\|A\|_{L^\infty(\mathcal O_1)}\bigr),
 \label{eq:neumann-datum-estimate}
\end{align}
with $C$ depending only on $n,\alpha$.  Moreover
$A|_{r=0}\in C^{1,\alpha}(B^n_{1/2})$, $A_r|_{r=0}=G$, and
$(rD^2A)|_{r=0}=0$.
\end{proposition}

\begin{proof}
Put $v:=A-a_G$.  By \cref{lem:neumann-lift}, $v$ is bounded by
$\|A\|_\infty+C\|G\|_{C^{0,\alpha}}$ and solves
$v_{rr}+\Delta_yv=r^{-1}(f_0-f_G)$ for $r>0$, with a source $f_0-f_G$
of zero trace and $C^{0,\alpha}$ norm at most
$C(\|f_0\|_{\alpha;1}+\|G\|_{C^{0,\alpha}})$.  Subtracting
\eqref{eq:neumann-lift-weak} from the assumed identity shows that $v$
satisfies the weak identity with zero datum.  Therefore
\cref{rem:schauder-zero-dimension-one} applies to $v$: it gives the
estimate \eqref{eq:neumann-datum-estimate} for $v$, a $C^{1,\alpha}$
trace, and zero traces of $\partial_rv$ and $rD^2v$.  Adding the
bounds of \cref{lem:neumann-lift} for $a_G$, and using
$a_G|_{r=0}=0$ and $\partial_ra_G|_{r=0}=G$, proves the proposition.
\end{proof}

Under the dilation $(h,A,B)\mapsto(\rho^{-1}h,\rho^{-1}A,B)(\rho r,
y_0+\rho y)$, the datum transforms as $G\mapsto G(y_0+\rho\,\cdot)$,
exactly like the source: its supremum is unchanged and its H\"older
seminorm is multiplied by $\rho^\alpha$.  This is what makes the
localization below lose only one factor $(R'-R)^{-1}$.

\begin{lemma}[Localization with a Neumann datum]
\label{lem:neumann-localization}
Let $k=3$, $1/2\leq R<R'\leq1$ and $d=R'-R$.  Let $Z$ solve the linear
system with model operators \eqref{eq:general-hm-operators} and
interior source $F$ on $\mathcal O_{R'}$, with the admissibility
conditions of \cref{prop:hm-fixed-estimate}, except that the
translation identity is \eqref{eq:general-hm-weak-neumann} with $g_0$
replaced by a datum $G\in C^{0,\alpha}(\overline{B^n_{R'}})$.  Assume
$\|Z\|_{\X_{\rm hm}(R')}<\infty$.  Then the conclusions of
\cref{lem:hm-one-derivative} hold, with
$\|\Dq{t}{j}F\|_{\Y_{\rm hm}(R'-d/4)}$ replaced by
\[
 K:=\|\Dq{t}{j}F\|_{\Y_{\rm hm}(R'-d/4)}
    +\|\Dq{t}{j}G\|_{C^{0,\alpha}(\overline{B^n_{R'-d/4}})},
\]
and with the corresponding replacement in the derivative estimate.
\end{lemma}

\begin{proof}
Follow the proof of \cref{lem:analytic-one-derivative}, as adapted in
\cref{sec:harmonic-localization}.  The smoothed part $S_\ell W$ is
estimated directly, without the equation, so
\eqref{eq:analytic-smoothed-bound} is unchanged.  The remainder
$\widetilde W=(I-S_\ell)\Dq{t}{j}Z$ satisfies the same system, with
source $\widetilde F$ and Neumann datum
$\widetilde G:=(I-S_\ell)\Dq{t}{j}G$.  The mollifier bounds give
$\|\widetilde G\|_\infty\leq Cd^\alpha K$ and
$[\widetilde G]_\alpha\leq2K$, which are the bounds
\eqref{eq:analytic-smoothing-errors} for $\widetilde F$.  Near the
spine, apply \eqref{eq:general-fixed-estimate}, rescaled to cylinders
of radius comparable to $d$; since the datum transforms like the
source, this gives \eqref{eq:analytic-local-jet-bound}.  The off-spine
balls lie in $\{r\geq cd\}$, where the datum does not enter.  The
covering argument and the passage $t\to0$ are unchanged.
\end{proof}

\makeatletter
\renewcommand{\@biblabel}[1]{#1.}
\makeatother
\providecommand{\bysame}{\leavevmode\hbox to3em{\hrulefill}\thinspace}
\providecommand{\MR}{\relax\ifhmode\unskip\space\fi MR }
\providecommand{\MRhref}[2]{%
  \href{http://www.ams.org/mathscinet-getitem?mr=#1}{#2}
}
\providecommand{\href}[2]{#2}

\end{document}